%% file: main.tex
\documentclass[a4paper,10pt]{amsart}
\usepackage[margin=24mm,top=22mm,bottom=24mm]{geometry}
\usepackage{microtype}
\usepackage{amsmath,amssymb,amsthm,mathtools,booktabs,array,capt-of}
\usepackage[unicode,hidelinks]{hyperref}
\newcommand{\Q}{\mathbb Q}
\newcommand{\Z}{\mathbb Z}
\newcommand{\LL}{\mathcal L}
\newcommand{\A}{\mathcal A_n}
\newcommand{\M}{\mathcal M_{g,1}}
\newcommand{\Sp}{\mathrm{Sp}}
\newcommand{\GL}{\mathrm{GL}}
\newcommand{\df}{\mathfrak n}
 \newcommand{\dCM}{d_{\mathrm{CM}}}
 \newcommand{\dcCM}{\overline d_{\mathrm{CM}}}
 \newcommand{\Ub}{\operatorname{Ub}}
 \newcommand{\ub}{\operatorname{ub}}
\DeclareMathOperator{\Ker}{Ker}
\DeclareMathOperator{\Aut}{Aut}
\DeclareMathOperator{\Der}{Der}
\theoremstyle{plain}
\newtheorem{maintheorem}{Theorem}

\newtheorem{theorem}{Theorem}[section]
\newtheorem{citedtheorem}{Theorem}

\newtheorem*{knownresult}{Theorem}
\newtheorem{lemma}[theorem]{Lemma}

\newcommand{\G}{\mathcal G}
\newcommand{\im}{\operatorname{Im}}
\newcommand{\gr}{\operatorname{gr}}
\newcommand{\Div}{\operatorname{div}}
\newcommand{\IA}{\mathrm{IA}_n}
\usepackage{tikz}
\newcommand{\degreehat}[1]{\mathpalette\degreehatstyle{#1}}
\newcommand{\degreehatstyle}[2]{\tikz[baseline=(sum.base)]{
  \node[inner sep=0pt,outer sep=0pt] (sum) {$\mathsurround=0pt #1#2$};
  \draw[line width=.4pt,line join=round]
    ([yshift=1pt]sum.north west)--([yshift=3.3pt]sum.north)--([yshift=1pt]sum.north east);}}
\newcommand{\treeThree}[3]{\vcenter{\hbox{\tikz[thick,inner sep=1.4pt]{
 \draw (-.43,.31) node[left] {$#1$}--(0,0)--(-.43,-.31) node[left] {$#2$};
 \draw (0,0)--(.48,0) node[right] {$#3$};
 \fill (0,0) circle (1.4pt);}}}}
\newcommand{\treeFour}[4]{\vcenter{\hbox{\tikz[thick,inner sep=1.4pt]{
 \draw (-.43,.31) node[left] {$#1$}--(0,0)--(-.43,-.31) node[left] {$#2$};
 \draw (.98,-.31) node[right] {$#3$}--(.55,0)--(.98,.31) node[right] {$#4$};
 \draw (0,0)--(.55,0);
 \fill (0,0) circle (1.4pt) (.55,0) circle (1.4pt);}}}}

\usetikzlibrary{arrows.meta}
\definecolor{ink}{HTML}{204563}
\definecolor{redchord}{HTML}{A34227}

\usepackage{mathrsfs}
\theoremstyle{definition}
\newtheorem{remark}[theorem]{Remark}
\newtheorem{definition}[theorem]{Definition}
\theoremstyle{plain}
\newtheorem{proposition}[theorem]{Proposition}
\providecommand{\rtrioplusglyph}[1]{%
  \vcenter{\hbox{\scalebox{#1}{%
    \tikz[x=1em,y=1em,line width=.045em,line join=round,line cap=round]{%
      \draw (.78,0)--(0,.36)--(0,-.36)--cycle;
      \draw (.14,0)--(.38,0) (.26,-.12)--(.26,.12);
    }%
  }}}%
}
\providecommand{\rtrioplus}{%
  \mathbin{\mathchoice
    {\rtrioplusglyph{1}}{\rtrioplusglyph{1}}
    {\rtrioplusglyph{.7}}{\rtrioplusglyph{.5}}}%
}

\hypersetup{pdfauthor={Ryotaro Kosuge},pdftitle={Rational abelianizations of terms of the Johnson filtration and Lie bracket cokernels}}
\title[Rational abelianizations and Lie bracket cokernels]{Rational abelianizations of terms of the Johnson filtration\\and Lie bracket cokernels}
\author{Ryotaro Kosuge}
\let\amsemail\email
\renewcommand{\email}[1]{\amsemail{\href{mailto:#1}{\nolinkurl{#1}}}}
\email{kosuge.ryotaro@gmail.com}
\date{}

\newtheorem{cor}[theorem]{Corollary}

\newcommand{\pr}{\operatorname{pr}}

\newcommand{\Hom}{\operatorname{Hom}}
\newcommand{\ad}{\operatorname{ad}}

\begin{document}
\begin{abstract}
The Johnson homomorphisms and Morita's refinements for surfaces provide abelian quotients of terms of the Johnson filtration. We determine the rational abelianizations of higher terms of the filtration for automorphism groups of free groups and mapping class groups of surfaces with one boundary component in sufficiently large rank and genus, respectively.

Our approach is based on the study of abelianizations of ideals in the associated graded Lie algebras. For free groups of sufficiently large rank, we show that the bracket map between two Johnson images is surjective over the rationals if and only if their degrees are coprime, and describe the cokernels of sums of such maps in terms of cyclotomic fields and Lie algebra homology. For surfaces with one boundary component and genus at least four, we prove that the corresponding graded Lie ideals have finite-dimensional abelianizations.

For closed surfaces, we give negative answers to both parts of a question of Morita, Sakasai and Suzuki at depth three, and determine the rational abelianizations of the two groups in question in sufficiently large genus.
\end{abstract}
\maketitle
\tableofcontents
\input{paper/introduction}
\input{paper/filtration}
\input{paper/free}
\input{paper/andreadakis}
\input{paper/closed}
\input{paper/surface}
\input{paper/stopping}
\input{paper/group}
\input{paper/universal}
\input{paper/trace}

\appendix
\renewcommand{\thetheorem}{\Alph{section}.\arabic{theorem}}
\input{paper/finite}

\input{paper/verification}
\input{paper/tables}
\input{paper/layers}

\input{paper/references}
\end{document}

%% file: paper/introduction.tex
\section{Introduction}\label{sec:intro}

The automorphism group of a free group and the mapping class group of a surface both admit filtrations arising from their actions on nilpotent quotients of the free group and the surface group, respectively. For a free group this filtration was introduced by Andreadakis \cite{Andreadakis}. For surfaces, Johnson's study of the Torelli group led to the Johnson homomorphisms and to the corresponding filtration of the mapping class group \cite{Johnson,Johnson85,Morita93}.

How much of the rational abelianization of a term of the Johnson filtration can we recover from its finite truncations? At depth $d$ the layers in degrees $d\le k<2d$ are given in each case by the corresponding Johnson images. Beyond this range the answers for free groups and surfaces differ.

Let $F_n$ be the free group of rank $n$, and let $\Sigma_{g,1}$ and $\Sigma_g$ denote the oriented surfaces of genus $g$ with one boundary component and with no boundary, respectively. We write the $j$-th terms of the Andreadakis filtration of $\Aut(F_n)$ and the Johnson filtrations of the two mapping class groups as $\mathcal A_n(j)$, $\mathcal M_{g,1}(j)$ and $\mathcal M_g(j)$, using the indexing for which the first term is the kernel of the action on first homology. The first terms for surfaces are the Torelli groups $\mathcal I_{g,1}=\M(1)$ and $\mathcal I_g=\mathcal M_g(1)$. Write $J_n^F(j)$, $J_{g,1}^{\Sigma}(j)$ and $J_g^{\Sigma}(j)$ for the corresponding rational Johnson images, and $J$ for the associated graded Lie algebra in any of these cases. Thus $J(j)$ is the rationalization of the quotient of the $j$-th term of the corresponding Johnson filtration by its $(j+1)$-st term. Throughout this paper homology is taken with rational coefficients unless stated otherwise. We use $H$ for the rational first homology of the corresponding free group or surface.

Writing $\G(j)$ for the terms of any of these filtrations, we study the natural map
\[
 H_1(\G(d);\Q)\longrightarrow\varprojlim_{k\ge d} E_{d,k},
 \qquad E_{d,k}=H_1(\G(d)/\G(k+1);\Q).
\]
The transition maps are projections. We ask which layers occur, when these projections become isomorphisms, which classes vanish at every finite stage, and how conjugation connects the layers.

For $g\ge3$, the first Johnson homomorphism gives the rational abelianization of the Torelli group \cite[Thms.~3(a), 6(a)]{Johnson85}. For free groups, the integral abelianization of the IA-automorphism group $\IA=\mathcal A_n(1)$ is given by the first Johnson homomorphism (Cohen--Pakianathan, Farb and Kawazumi, as recalled by Pettet \cite[Thm.~1.1]{Pettet}). At depth $d$, the Johnson homomorphism detects the first layer $J(d)$ of the rational abelianization. For a surface with one boundary component, Morita constructed a refinement of this homomorphism \cite[Thm.~3.1]{Morita93}. Heap identified its kernel with $\mathcal M_{g,1}(2d)$ by comparison with a bordism invariant \cite[Thm.~22, Cor.~23]{Heap}. Massuyeau gave another proof of the kernel formula and described the rational refinement using symplectic expansions \cite[Thm.~4.4, Cor.~4.6]{Mass}. A Magnus expansion gives a similar abelian quotient for automorphisms of free groups.

For closed surfaces, Dimca, Hain and Papadima proved that the Torelli action on the first homology of the Johnson kernel with complex coefficients is nontrivial and unipotent for $g\ge4$. For $g\ge6$ they gave an explicit module description \cite[Thms.~A--B]{DHP}. In this range Morita, Sakasai and Suzuki described the rational abelianization explicitly by means of the Casson--Morita homomorphism and Morita's refinement \cite[Thm.~1.4]{MSS}. In the same paper they asked whether these types of homomorphisms suffice at higher depths \cite[Problem~7.6]{MSS}. For surfaces of genus $g\ge6$ with one boundary component, Faes and Massuyeau described the corresponding abelianization with its full mapping class group action \cite[Thm.~3.2, Props.~3.3--3.4]{FM}.

For free groups, Papadima and Suciu \cite[Thms.~1.2, 1.6, 1.7]{PSJohnson} studied the commutator subgroups of $\IA$ and of its image $\mathrm{IO}_n$ in $\operatorname{Out}(F_n)$. For $n\ge4$ we determine the rational abelianizations of these two commutator subgroups, answering the question following Gaifullin's Problem~15.1 \cite{Gaif}. In each case the conjugation action has nilpotency index three (Theorem~\ref{main:C} and Corollary~\ref{cor:outer}).

The inclusion $[\G(a),\G(b)]\subseteq\G(a+b)$ makes $\G(d)/\G(2d)$ abelian. This explains the degree range in Morita's refinement. To describe the higher layers of the abelianization of $\G(d)$, we must determine the relations imposed by commutators in degrees $k\ge2d$. The graded analogue is to compute the first Lie algebra homology of the ideal of Johnson images in degrees at least $d$.

For $k\ge d$ put
\[
 F^k\coloneqq \im\bigl(H_1(\G(k);\Q)\to H_1(\G(d);\Q)\bigr),\qquad
 Q_{d,k}(J)\coloneqq J(k)\Big/\!\!\sum_{\substack{a+b=k\\a,b\ge d}}[J(a),J(b)].
\]
By right exactness, $E_{d,k}=H_1(\G(d);\Q)/F^{k+1}$. Thus the natural map to $\varprojlim_k E_{d,k}$ always has kernel $F^\infty\coloneqq\bigcap_{k\ge d}F^k$. Surjectivity does not follow from the quotient description alone. If the quotients stabilize, the limit is a finite stage and we obtain the exact sequence
\[
 0\longrightarrow F^\infty\longrightarrow H_1(\G(d);\Q)
 \longrightarrow\varprojlim_k E_{d,k}\longrightarrow0.
\]
Finite dimensionality of $H_1(\G(d);\Q)$ suffices for stabilization, since the descending chain $F^k$ then stabilizes.
The associated graded module is
\[
 \gr^F H_1(\G(d);\Q)=\bigoplus_{k\ge d} F^k/F^{k+1}.
\]
We compare this graded module with the abelianization of $J_{\ge d}=\bigoplus_{j\ge d}J(j)$. In Chevalley--Eilenberg homology the differential in degree two is given by the bracket, so
\[
 H_1^{\mathrm{Lie}}(J_{\ge d};\Q)
 =J_{\ge d}/[J_{\ge d},J_{\ge d}]
 =\bigoplus_{k\ge d}Q_{d,k}(J).
\]
Since commutators induce the graded bracket, inclusion $\G(k)\hookrightarrow\G(d)$ gives a canonical surjection
\[
 Q_{d,k}(J)\twoheadrightarrow
 \gr^F_k H_1(\G(d);\Q)=F^k/F^{k+1}.
\]
Proposition~\ref{prop:canonical-comparison} proves that this is an isomorphism for $d\le k\le 2d$. For general filtrations injectivity can fail in higher degrees.

The difficulty is that abelianization need not commute with passage to the associated graded. If the leading terms of several brackets cancel, the first nonzero term of their sum need not lie in the span of the corresponding homogeneous brackets in that degree. For a surface with one boundary component and $g\ge3$, we show that no such additional relations occur at any depth $d\ge1$. We use Hain's compatible splittings of the weight filtrations~\cite[Thm.~6]{HainGoldman} to make the entire logarithmic span homogeneous (Proposition~\ref{prop:hain-expansion}). Lemma~\ref{prop:graded} then gives the canonical graded isomorphism
\[
 H_1^{\mathrm{Lie}}(J_{\ge d};\Q)
 \xrightarrow{\sim}\gr^F H_1(\mathcal M_{g,1}(d);\Q),
 \qquad J=J_{g,1}^\Sigma.
\]
The map is induced by inclusion, independently of the splitting used to prove injectivity.

For $d\ge2$, the Casson--Morita homomorphism $\dCM$ on $\M(d)$ induces $(\dCM)_*:H_1(\M(d);\Q)\to\Q$. We denote the corresponding maps for closed surfaces by $\dcCM$ and $(\dcCM)_*$.

For free groups we use a comparison with the lower central series in a finite range to show that $F^\infty=0$ under the hypotheses of Theorem~\ref{main:C}(3). For a surface with one boundary component, $(\dCM)_*$ maps $F^\infty$ onto $\Q$ for $d\ge3$ and $g\ge4$ (Theorem~\ref{th:casson}). Theorem~\ref{main:E} gives sufficient conditions for this map to be an isomorphism.

For free groups, contracting derivations turns the bracket relations into relations among words. The resulting quotient is described by coinvariants, or zeroth homology with coefficients (Theorem~\ref{main:B}). For surfaces we ask how to recover an abelian ideal together with its action from the lower degrees. The classification of extensions by second cohomology leads to a module presentation (Theorem~\ref{main:D}).

We begin with the free group case. Satoh described the stable rational cokernel of the Johnson homomorphism on the lower central series of the IA-automorphism group using cyclic words \cite[Thm.~3.1]{Sat}. Building on Satoh's calculation, Massuyeau and Sakasai proved rational surjectivity of the comparison map from this lower central series to the Andreadakis filtration in the stable range \cite[Thm.~5.1]{MassSak}. Darn\'e independently proved integral surjectivity in the same range \cite[Thm.~2.35]{Darne}. Since the graded Lie algebra over $\Z$ of the lower central series is generated in degree one, integral surjectivity in degree $m\ge2$ implies that the bracket in degrees $(1,m-1)$ is surjective. We ask which other pairs of input degrees give a surjective bracket.

Theorem~\ref{th:free} treats a single pair of degrees. Write $J_n^F(k;\Z)\cong\A(k)/\A(k+1)$ for the integral Johnson image.

\begin{maintheorem}[Surjectivity of the bracket for free groups]\label{main:A}\label{th:intro-main-cuts}
Let \(a,b\ge1\), \(m=a+b\) and \(n\ge m+2\). Then
\begin{equation}\label{eq:intro-gcd}
 [J_n^F(a),J_n^F(b)]=J_n^F(m)
 \quad\Longleftrightarrow\quad \gcd(a,b)=1.
\end{equation}
If $a$ and $b$ are relatively prime, then for $n\ge m+2$
$[J_n^F(a;\mathbb Z),J_n^F(b;\mathbb Z)]=J_n^F(m;\mathbb Z)$.
If $\gcd(a,b)>1$, the rational bracket fails to be surjective for every
$n\ge4$.
\end{maintheorem}

For words $u,v$ of lengths $p,m-p$, respectively, the commutator $uv-vu$ is the difference between $uv$ and its left rotation by $p$ letters. For several pairs of input degrees, their greatest common divisor determines the subgroup of rotations generated by these shifts. The smallest input degree determines the shortest Lie words inserted by derivations. These two integers determine the joint cokernel (Theorems~\ref{th:words} and~\ref{th:fixed}).

For $m\ge2$ we call a pair of positive input degrees $(p,m-p)$ a \emph{cut} of $m$. Let $\varnothing\ne\mathscr P\subseteq\{1,\dots,m-1\}$ specify the cuts and set

\[c\coloneqq \min_{p\in\mathscr P}\min(p,m-p),\qquad h\coloneqq \gcd(\{m\}\cup\mathscr P).\]

For $1<r\mid h$ consider the subalgebra of the free nilpotent Lie algebra of class $c$ on $H$ given by
\[
 \df_{c,r}(H)=\bigoplus_{\substack{1\le j\le c\\r\mid j}}\LL_j(H),
\]
where $\LL_j(H)$ is the degree-$j$ part of the free Lie algebra and brackets above degree $c$ are zero. For a graded Lie algebra $\mathfrak l$ extend its adjoint action to $S(\mathfrak l)$ by derivations. The coinvariants are
\[
 H_0^{\mathrm{Lie}}(\mathfrak l;S(\mathfrak l))
 = S(\mathfrak l)_{\mathfrak l}
 = \frac{S(\mathfrak l)}{\mathfrak l\cdot S(\mathfrak l)} .
\]
The denominator is the linear span of the elements $x\cdot u$ for $x\in\mathfrak l$ and $u\in S(\mathfrak l)$. It need not be an ideal. The subscript $m$ below denotes the sum of the Lie degrees of the factors (internal degree).

\begin{maintheorem}[Cokernel for several cuts]\label{main:B}\label{th:intro-several-cuts}
For $n\ge m+2$ there is a $\GL(H)$-equivariant isomorphism
\[
 \frac{J_n^F(m)}{\displaystyle\sum_{p\in\mathscr P}[J_n^F(p),J_n^F(m-p)]}
 \cong\bigoplus_{\substack{r\mid h\\r>1}}\Q(\zeta_r)\otimes_\Q
 H_0^{\mathrm{Lie}}(\df_{c,r}(H);S(\df_{c,r}(H)))_m .
\]
Here $\zeta_r$ is a primitive $r$-th root of unity and $\GL(H)$ acts trivially on the cyclotomic field.
\end{maintheorem}
For example, take $d$ prime, $m=2d$ and $\mathscr P=\{d\}$. Then $c=h=d$, so only $r=d$ occurs. The Lie algebra $\df_{d,d}(H)=\LL_d(H)$ is abelian and the part of its symmetric algebra in internal degree $2d$ is the symmetric square. Thus for $n\ge2d+2$,
\[
 Q_{d,2d}(J_n^F)\cong\Q(\zeta_d)\otimes_\Q S^2(\LL_d(H)).
\]
Choosing a rational basis of $\Q(\zeta_d)$ gives $d-1$ copies of the symmetric square as a $\GL(H)$-module. The field factor also records the rotation of words (Proposition~\ref{prop:word-structure}).

For any $d\ge2$ and $n\ge2d+3$, the cuts $(d,d)$ and $(d,d+1)$ give $Q_{d,2d}\ne0$ and $Q_{d,2d+1}=0$. At fixed rank these calculations alone do not show that the bracket cokernels vanish in all higher degrees or that the projection $\A(d)\to\A(d)/\A(2d+1)$ induces an isomorphism on rational first homology. In Theorem~\ref{th:andreadakis-h1} we combine Dotsenko's vanishing theorem~\cite{Dot} with the nilpotence theorem of Ershov and He~\cite[Cor.~1.5]{EH}, and at depth two also use the Chen Lie algebra of $\IA$.

\begin{maintheorem}[Rational abelianization of $\A(d)$]\label{main:C}
\label{th:main}\label{th:intro-main-aut-h1}

Let $d\ge2$.
\begin{enumerate}
\renewcommand{\labelenumi}{(\arabic{enumi})}
\item Give the homology of each truncation the filtration $F$ induced by the images of the deeper terms. There is a canonical isomorphism of graded $\Q[\Aut(F_n)]$-modules
\[
 \gr^F H_1(\A(d)/\A(2d+1);\Q)
 \cong \bigoplus_{k=d}^{2d-1}J_n^F(k)
 \oplus\frac{J_n^F(2d)}{[J_n^F(d),J_n^F(d)]}.
\]
The final summand is in degree $2d$.
\item For $n\ge2d+2$ the quotient in degree $2d$ is nonzero and is given by Theorem~\ref{main:B} with $\mathscr P=\{d\}$. At depth two the final summand in (1) is given, already for $n\ge4$, by
\[
 Q_{2,4}(J_n^F)=J_n^F(4)/[J_n^F(2),J_n^F(2)]\cong S^2(\Lambda^2 H).
\]
\item
If $d=2$ and $n\ge4$, or $d\ge3$ and $n\ge8d-4$, then the quotient map
$\operatorname{pr}_{2d+1}:\mathcal A_n(d)\to
\mathcal A_n(d)/\mathcal A_n(2d+1)$ induces an isomorphism of
$\mathbb Q[\operatorname{Aut}(F_n)]$-modules
\begin{equation}\label{eq:intro-aut-h1}
 H_1(\mathcal A_n(d);\mathbb Q)
 \xrightarrow[\cong]{(\operatorname{pr}_{2d+1})_*}
 H_1(\mathcal A_n(d)/\mathcal A_n(2d+1);\mathbb Q).
\end{equation}
This map therefore identifies the associated graded of $H_1(\A(d);\Q)$ with the direct sum in part (1). The least $s>d$ for which projection to $\A(d)/\A(s)$ induces an isomorphism on rational first homology is $2d+1$.
\end{enumerate}
\end{maintheorem}
In the range of (3), projection to $\operatorname{Out}(F_n)$ induces the quotient by inner derivations on each layer below degree $2d$ and an isomorphism on the degree-$2d$ layer (Corollary~\ref{cor:outer}). Thus the least truncation index is $2d+1$ in both groups. The conjugation actions of $\IA$ and $\mathrm{IO}_n$ both have nilpotency index $d+1$.

For a surface of genus $g\ge4$ with one boundary component, Sakasai's calculation (Theorem~\ref{known:four}) gives $[J_{g,1}^\Sigma(2),J_{g,1}^\Sigma(2)]=J_{g,1}^\Sigma(4)$, or equivalently $Q_{2,4}(J_{g,1}^\Sigma)=0$. Thus at depth two, degree four contributes an additional layer only in the free group case.

The graded isomorphism in Theorem~\ref{main:C}(1) does not furnish an equivariant splitting of the filtration.
The action of $\G(1)$ by conjugation is trivial on each layer, since $[\G(1),\G(k)]\subseteq\G(k+1)$. Its action on the filtered abelianization depends on the extensions between layers. For a positively graded Lie algebra $L$, the analogue is the adjoint action of $L/L_{\ge d}$ on the abelianization of $L_{\ge d}$. For $L$ generated in degree one, $L_{\ge2}=[L,L]$, so at depth two we recover the infinitesimal Alexander invariant
\[
 H_1^{\mathrm{Lie}}(L_{\ge2};\Q)=[L,L]/[[L,L],[L,L]]=\mathfrak b(L).
\]
Papadima and Suciu gave a presentation over a symmetric algebra in the quadratic case \cite[Thm.~6.2]{PSChen}. For $d\ge3$ the Lie algebra acting on $H_1^{\mathrm{Lie}}(L_{\ge d};\Q)$ need no longer be abelian.

We extend the infinitesimal approach of Faes and Massuyeau \cite{FM} to higher terms. The lower central series of the Torelli group filters $\Ker((\dCM)_*)$ in rational homology. In the range of Theorem~\ref{main:D}, this filtration is finite by the nilpotence theorem of Ershov and He~\cite[Cor.~1.5]{EH}. Let $\mathfrak u$ be the Lie algebra of the prounipotent radical of the relative completion and $U$ its associated graded for the weight filtration (\S\ref{sec:group-comparison}). With a choice of weight splitting, Malcev logarithms identify the kernel with the abelianization of $U_{\ge d}$ and conjugation with the exponential of the adjoint action. We must also compare the lower central series with the Johnson filtration and determine in which degrees the joint bracket cokernel is nonzero.

For a surface with one boundary component, Theorem~\ref{main:D} presents the kernel of $(\dCM)_*$ using only the Johnson images and brackets below degree $d$. It describes the Torelli action without requiring prior knowledge of the stopping degree. Theorem~\ref{main:E} instead identifies the kernel by a natural projection to a finite-stage quotient.

\begin{maintheorem}[A presentation of $\Ker((\dCM)_*)$ and the Torelli action]\label{main:D}\label{th:intro-trace}
For a surface with one boundary component assume $d\ge3$ and $g\ge8d-4$. Put $J=J_{g,1}^\Sigma$ and $\mathfrak q=J/J_{\ge d}$. For a suitable rational symplectic expansion $\theta$, there is an isomorphism of $\Q[\mathcal I_{g,1}]$-modules
\[
 \Ker\bigl((\dCM)_*:H_1(\M(d);\Q)\to\Q\bigr)
 \cong\operatorname{Coker}\left(
 U(\mathfrak q)\otimes\Lambda^3\mathfrak q\xrightarrow{\partial^{\mathrm{CE}}}
 U(\mathfrak q)\otimes(\Lambda^2\mathfrak q)_{\ge d}\right).
\]
The action on the left is by conjugation. On the right, $\varphi\in\mathcal I_{g,1}$ acts on a class $m'$ in the cokernel by
\[
 \varphi\cdot m'=\exp(X)\cdot m'=\sum_{i\ge0}\frac{X^i\cdot m'}{i!},\qquad
 X=X(\varphi)=\sum_{1\le j<d}r_j^\theta(\varphi)\in\mathfrak q.
\]
Here $r_j^\theta(\varphi)$ is the degree-$j$ component of the logarithm of the action of $\varphi$ in the expansion $\theta$. Since $X$ raises degree, it acts nilpotently on the finite-dimensional graded cokernel. Thus the exponential is a finite sum. This presentation has generators in degrees between $d$ and $2d-2$ and relations in degrees at most $3d-3$.
\end{maintheorem}

Here $U(\mathfrak q)$ is the universal enveloping algebra and $\partial^{\mathrm{CE}}$ is the Chevalley--Eilenberg differential followed by projection to exterior factors of total degree at least $d$.

Hain's quadratic presentation of the graded Lie algebra $U=\bigoplus_{j\ge1}\gr^W_{-j}\mathfrak u$~\cite[Thm.~8.2]{Hain} allows us to apply Theorem~\ref{th:uniform-trace} to obtain Theorem~\ref{th:casson-presentation}. We use the same weight splitting to identify the module with the kernel in group homology and to construct the expansion (Lemma~\ref{lem:residual-model} and Proposition~\ref{prop:hain-expansion}). This splitting need not be equivariant under the full mapping class group.

At depth four this gives a presentation from $J(1),J(2),J(3)$ and their brackets below degree four for $g\ge28$. By Theorem~\ref{main:G}, the stopping degree is $11$ for $g\ge13$. For $g\ge33$, the Casson--Morita homomorphism and the projection $\M(4)\to\M(4)/\M(11)$ together induce an isomorphism on rational first homology, and $11$ is the least truncation index with this property.

Fix the output degree $m$ of the bracket. For a surface with one boundary component and $g\ge m+2$, the joint cokernel has no constituents indexed by partitions of size $m+2$. For partitions of size $m$, Theorem~\ref{th:surface} determines their multiplicities by signed reversal on the quotient of cyclic differences in Theorem~\ref{th:words}. The surface cokernel may also contain irreducible summands indexed by partitions of size less than $m$. For example, in degree seven the bracket of the third and fourth Johnson images is surjective for free groups of rank at least nine, whereas for surfaces of genus at least three its cokernel has a quotient isomorphic to $S^3H$. The latter persists after capping and forgetting the marked point (Theorem~\ref{th:pointpush}).

For equal input degrees we prove a separate obstruction (Corollary~\ref{cor:border}). For a surface with one boundary component, $g\ge4$ and every $d\ge3$, we have $Q_{d,2d}(J_{g,1}^\Sigma)\ne0$. The pair consisting of the Casson--Morita homomorphism and Morita's refinement has a nonzero kernel on $H_1(\M(d))$. In fact some classes in this kernel have nonzero image in $E_{d,2d}=H_1(\M(d)/\M(2d+1);\Q)$. We seek a single projection with kernel $F^\infty$ and conditions under which adjoining $(\dCM)_*$ recovers the whole abelianization.

For a surface with one boundary component the rational Lie algebra of Johnson images is generated in degree one in genus at least three \cite[Cor.~8.3]{Hain}. Under this hypothesis Lemma~\ref{lem:propagate} shows that once $Q_{d,k}$ vanishes for some $k\ge2d$, the Jacobi identity implies its vanishing in all higher degrees. We call the least such degree the stopping degree.

We denote the stopping degrees by $s_{g,1}^\Sigma(d)$ and $s_g^\Sigma(d)$ for surfaces with one boundary component and for closed surfaces, respectively, and use $\infty$ if there is no such degree.

\begin{maintheorem}[Stopping degrees and rational abelianization]\label{main:E}\label{th:intro-main-general}
For each fixed $g\ge4$, we have $s_{g,1}^\Sigma(d)<\infty$ for every
$d\ge2$. For $d\ge2$ set
\[
 K(d)\coloneqq d^2+2d-1,\qquad
 g_0(d)\coloneqq \max\left\{4,
 \left\lfloor\frac{2K(d)}{3}\right\rfloor+
 \left\lfloor\frac{K(d)+2}{2}\right\rfloor\right\}.
\]
If $g\ge g_0(d)$, then $s_{g,1}^\Sigma(d)\le K(d)$.

For $d\ge3$ and $g\ge3K(d)$, the Casson--Morita homomorphism and the
quotient map $\operatorname{pr}_{K(d)}:\mathcal M_{g,1}(d)\to
\mathcal M_{g,1}(d)/\mathcal M_{g,1}(K(d))$ induce a natural isomorphism
of $\mathbb Q[\mathcal M_{g,1}]$-modules
\[
 (\dCM)_*\oplus (\operatorname{pr}_{K(d)})_*:
 H_1(\mathcal M_{g,1}(d);\mathbb Q)
 \xrightarrow{\ \cong\ }
 \mathbb Q\oplus
 H_1(\mathcal M_{g,1}(d)/\mathcal M_{g,1}(K(d));\mathbb Q).
\]
The action on the first summand $\mathbb Q$ is trivial. In this range Lemma~\ref{prop:graded} gives a canonical isomorphism of graded $\Q[\M]$-modules for the induced filtration
\[
 \gr^F H_1(\M(d)/\M(K(d));\Q)
 \cong \bigoplus_{k=d}^{2d-1}J_{g,1}^\Sigma(k)
 \oplus\bigoplus_{k=2d}^{K(d)-1}Q_{d,k}(J_{g,1}^\Sigma).
\]

\end{maintheorem}

For $g\ge4$, stopping at $s=s_{g,1}^\Sigma(d)$ gives $F^s=F^\infty$ and $\varprojlim_k E_{d,k}\cong E_{d,s-1}$ in the opening exact sequence. Proposition~\ref{prop:finite-stop} gives finiteness via the support of an adjoint module, and Corollary~\ref{cor:general} gives the bound by counting the available leaves of trees. For $d\ge3$ the stronger bound $g\ge3K(d)$ ensures that $(\dCM)_*$ identifies $F^\infty$ with $\Q$ (Corollary~\ref{cor:boundary-h1}(1)).

\phantomsection\label{sec:intro-closed}We now return to Problem~7.6 of Morita, Sakasai and Suzuki \cite{MSS}. Write $\Gamma_j\mathcal I_g$ for the $j$-th term of the lower central series of the Torelli group. For closed surfaces and $d\ge3$ they asked whether the following maps give the rational abelianizations of their domains:

\begin{equation}\label{eq:mss-question}
 \begin{aligned}
 \dcCM\oplus \widetilde\tau_g(d):\mathcal M_g(d)
  &\longrightarrow\Q\oplus\bigoplus_{j=d}^{2d-1}J_g^\Sigma(j),\\
 \widetilde\tau_g(d):\Gamma_d\mathcal I_g
  &\longrightarrow\bigoplus_{j=d}^{2d-1}J_g^\Sigma(j).
 \end{aligned}
\end{equation}

We write $\widetilde\tau_g(d)$ for their refinement. We have rescaled their $d_1$ by a nonzero constant to use our normalization of $\dcCM$ in \S\ref{sec:descent}. Their question concerns the stable range. At depth three we give a negative answer to both parts (Theorem~\ref{th:closed-six} and Proposition~\ref{cor:closed-mss}). Theorem~\ref{th:pointpush} and Corollary~\ref{cor:closed-h1} determine the stopping degree and recover both abelianizations.

\begin{maintheorem}[Depth three for closed surfaces]\label{main:F}\label{th:intro-closed}\label{th:intro-main-closed}
\begin{enumerate}
\renewcommand{\labelenumi}{(\arabic{enumi})}
\item
For $g\ge3$ neither map in~\eqref{eq:mss-question} at $d=3$ induces an injection on rational abelianizations. The same sixfold commutator in $\Gamma_6\mathcal I_g$ gives a nonzero class in each kernel. Moreover, $S^2H$ occurs with multiplicity one in $Q_{3,6}(J_g^\Sigma)$.
\item
We have $s_g^\Sigma(3)=8$ for $g\ge10$.
\item
For the comparison with the two groups and the minimality assertion, assume $g\ge24$. Let $\operatorname{pr}_8:\mathcal M_g(3)\to
\mathcal M_g(3)/\mathcal M_g(8)$ be the quotient map and
$\iota:\Gamma_3\mathcal I_g\hookrightarrow\mathcal M_g(3)$ the inclusion.
The following are natural isomorphisms of $\mathbb Q[\mathcal M_g]$-modules.
\begin{align*}
 (\operatorname{pr}_8\circ\iota)_*:
 H_1(\Gamma_3\mathcal I_g;\mathbb Q)
 &\xrightarrow{\ \cong\ }
 H_1(\mathcal M_g(3)/\mathcal M_g(8);\mathbb Q),\\
 (\dcCM)_*\oplus (\operatorname{pr}_8)_*:
 H_1(\mathcal M_g(3);\mathbb Q)
 &\xrightarrow{\ \cong\ }
 \mathbb Q\oplus
 H_1(\mathcal M_g(3)/\mathcal M_g(8);\mathbb Q).
\end{align*}
The action on the summand $\mathbb Q$ in the second isomorphism is
trivial.
The least $s>3$ for which $(\dcCM)_*\oplus(\operatorname{pr}_s)_*$ is an isomorphism is $8$, where $\operatorname{pr}_s$ denotes projection modulo $\mathcal M_g(s)$.
\end{enumerate}
\end{maintheorem}
Morita's refinement uses degrees three through five. For $g\ge24$, part (3) uses the projection $\operatorname{pr}_8$ modulo $\mathcal M_g(8)$ in two ways. On $\Gamma_3\mathcal I_g$ we restrict it along $\iota$, whereas on $\mathcal M_g(3)$ we combine it with $\dcCM$. The minimality assertion concerns only $(\dcCM)_*\oplus(\operatorname{pr}_8)_*$. The conjecture following (10) in \cite{MSS} concerns a different quotient, $\mathcal M_g(d)/\Gamma_{2d}\mathcal I_g$. Since the sixfold commutator in (1) maps to the identity in this quotient for $d=3$, it does not contradict that conjecture.

For surfaces with one boundary component, Theorem~\ref{th:stop34} determines the stopping degrees under weaker genus bounds than those used to prove the isomorphisms on rational first homology in Corollary~\ref{cor:boundary-h1}(2).

\begin{maintheorem}[Depths three through five for surfaces with one boundary component]\label{main:G}\label{th:summary}\label{th:intro-main-surface}
The stopping degrees are
\[
 s_{g,1}^\Sigma(3)=8\quad(g\ge10),\qquad
 s_{g,1}^\Sigma(4)=11\quad(g\ge13),\qquad
 s_{g,1}^\Sigma(5)=13\quad(g\ge15).
\]
For the isomorphism and minimality below, assume $g\ge24$ for $(d,s)=(3,8)$, $g\ge33$ for $(4,11)$, or $g\ge39$ for $(5,13)$.
The Casson--Morita homomorphism and the quotient map
$\operatorname{pr}_s:\mathcal M_{g,1}(d)\to
\mathcal M_{g,1}(d)/\mathcal M_{g,1}(s)$ induce a natural isomorphism of
$\mathbb Q[\mathcal M_{g,1}]$-modules
\begin{equation}\label{eq:intro-surface-h1}
 (\dCM)_*\oplus (\operatorname{pr}_s)_*:
 H_1(\mathcal M_{g,1}(d);\mathbb Q)
 \xrightarrow{\ \cong\ }
 \mathbb Q\oplus
 H_1(\mathcal M_{g,1}(d)/\mathcal M_{g,1}(s);\mathbb Q).
\end{equation}
The action on $\mathbb Q$ is trivial. In each case $s$ is the least integer greater than $d$ for which this map is an isomorphism.
\end{maintheorem}
Capping with a marked disk induces an isomorphism on the terms of the Johnson filtration from depth three onward \cite[Prop.~3.5(i)]{MSS15}. Thus the same description of rational first homology applies to a surface with one marked point.

At depths three through five the least truncation indices are $7,9,11$ for free groups in the range of Theorem~\ref{main:C}(3) and $8,11,13$ for surfaces in the respective ranges of~\eqref{eq:intro-surface-h1}. The corresponding nilpotency indices are $4,5,6$ and $5,7,8$ (Corollaries~\ref{cor:outer} and~\ref{cor:intro-action}).

\phantomsection\label{sec:credit}At depth three, $F^k$ is the image of $H_1(\G(k);\Q)$ in $H_1(\G(3);\Q)$. For free groups of rank $n\ge20$ we have $F^7=0$. For a surface of genus $g\ge10$ with one boundary component, we have $F^7\supsetneq F^8=F^\infty$. For $g\ge24$, $(\dCM)_*$ identifies $F^\infty$ with $\Q$.

Appendix~\ref{app:finite} gives the computational methods. Appendix~\ref{app:tables} lists the bracket cokernels, with the irreducible decompositions at depths three and four in Appendix~\ref{app:layers}.

\paragraph{Use of AI tools.}
OpenAI's ChatGPT and Codex, primarily using GPT-6.2 and GPT-6.2 Astra, respectively, were used in developing and checking mathematical arguments, carrying out computations, searching the literature, and drafting and revising the manuscript. Their use included the analysis of bracket images, the determination of representation-theoretic decompositions and stopping degrees, and the development of the corresponding proofs. The author takes full responsibility for the content of the paper.

%% file: paper/filtration.tex
\section{The Johnson filtration and further abelian quotients}\label{sec:filtration}
For $\Aut(F_n)$ and $\M$, we compare the layers of $H_1(\G(d);\Q)$, $d\ge1$, with bracket cokernels. To describe how conjugation acts between layers we use the logarithm associated with a Magnus expansion.

\subsection{The Johnson homomorphism and the first commutators}

\begin{definition}[Johnson filtration and Johnson images]\label{def:johnson}
The lower central series of a group $N$ is given by $\Gamma_1N\coloneqq N$
and $\Gamma_{j+1}N\coloneqq [N,\Gamma_jN]$. Let $F_n$ be the free group of
rank $n$ and $\Sigma_{g,1}$ an oriented surface of genus $g$ with one
boundary component. Put $\pi\coloneqq\pi_1(\Sigma_{g,1},\ast)$, with base point
on the boundary. Let $\M$ be the group of orientation-preserving mapping
classes fixing the boundary pointwise. For $j\ge0$ set
\[
 \A(j)\coloneqq \Ker\bigl(\Aut(F_n)\to\Aut(F_n/\Gamma_{j+1}F_n)\bigr),\qquad
 \M(j)\coloneqq \Ker\bigl(\M\to\Aut(\pi/\Gamma_{j+1}\pi)\bigr).
\]
We write $\G(j)$ for either group. For $N=F_n$ or
$\pi$, respectively, let $H_{\Z}\coloneqq H_1(N;\Z)$ and $H\coloneqq H_{\Z}\otimes\Q$.
For $j\ge1$ set
\[
 J(j)\coloneqq \bigl(\G(j)/\G(j+1)\bigr)\otimes\Q,\qquad
 J\coloneqq \bigoplus_{j\ge1}J(j).
\]
We write $J_n^F(j)$ and $J_{g,1}^\Sigma(j)$ for the respective graded pieces. Group commutators induce a Lie bracket on $J$ satisfying
$[J(a),J(b)]\subseteq J(a+b)$.
\end{definition}

By definition $\A(0)=\Aut(F_n)$ and $\A(1)=\IA$. Since the first Johnson homomorphism gives the integral abelianization of $\IA$ \cite[Thm.~1.1]{Pettet}, its kernel is $\A(2)=[\IA,\IA]$ (see also Section~\ref{sec:second}). For surfaces $\M(1)$ is the Torelli group and $\M(2)$ the Johnson kernel. Our $\M(j)$ is $\M[j+1]$ in \cite[Def.~2.1]{Kosuge}.

The group $\G(0)$ acts on $H$ through its action on $H_\Z$. In the surface case $\M$ preserves the intersection form $\omega$, hence acts through $\Sp(H_\Z,\omega)\subset\Sp(H,\omega)$. Write $\Sp(H)$ for the latter group and $\Omega\coloneqq \sum_{i=1}^g a_i\wedge b_i$ for a symplectic basis with $\omega(a_i,b_j)=\delta_{ij}$.

When treating free groups and surfaces with one boundary component together, $\pi$ denotes the relevant free group, either $F_n$ or $\pi_1(\Sigma_{g,1},\ast)$. For closed surfaces we use outer automorphisms and outer derivations instead (Section~\ref{sec:closed}).
\begin{definition}\label{def:johnson-map}
For $j\ge1$ the integral Johnson homomorphism is given by
\[
 \tau(j):\G(j)\longrightarrow
 \Hom_{\Z}(H_{\Z},\Gamma_{j+1}\pi/\Gamma_{j+2}\pi),\qquad
 \tau(j)(f)([x])\coloneqq f(x)x^{-1}\bmod\Gamma_{j+2}\pi.
\]
We write $\tau_n^F(j)$ for free groups and $\tau_{g,1}(j)$ for
surfaces with one boundary component, abbreviating either to $\tau(j)$
when the group is understood.
Our convention for group commutators is $[x,y]\coloneqq xyx^{-1}y^{-1}$.
\end{definition}

The subgroup $\Gamma_{j+1}\pi/\Gamma_{j+2}\pi$ is central in
$\pi/\Gamma_{j+2}\pi$, and $\G(1)$ acts trivially on it. Thus the expression
on the right is additive in both $[x]$ and $f$. We have $\Ker(\tau(j))=\G(j+1)$.
Write $\LL(H_\Z)$ for the free Lie algebra on $H_\Z$ and $\LL(H)$ for its rationalization. The canonical isomorphism $\bigoplus_{r\ge1}\Gamma_r\pi/\Gamma_{r+1}\pi\cong\LL(H_\Z)$ for the free group $\pi$ gives
\[
 \begin{aligned}
 \Hom_{\Z}(H_{\Z},\Gamma_{j+1}\pi/\Gamma_{j+2}\pi)
 \otimes\Q
 &\cong\Hom_{\Q}(H,\LL_{j+1}(H))\\
 &\cong\Der(\LL(H))_j.
 \end{aligned}
\]
The second isomorphism extends a map on the generators by the Leibniz rule, with inverse given by restriction to $H$.
We denote the resulting derivation by $\tau(j)(f)$. The rational span of $\tau(j)(\G(j))$ identifies with $J(j)$ by the kernel calculation above. For $f\in\G(i)$ and $h\in\G(j)$, $i,j\ge1$, the Johnson homomorphisms preserve brackets:
\[
 \tau(i+j)([f,h])=[\tau(i)(f),\tau(j)(h)].
\]
Indeed, Habiro and Massuyeau prove bracket compatibility over $\Z$ for the action on the lower central series \cite[Thm.~6.4, Prop.~9.1, Examples~9.4--9.5]{HM}. With the left action used here, the discrepancy on $x$ is $f(x)x^{-1}$ and the bracket on derivations is $[D,E]=D\circ E-E\circ D$.

Together the Johnson maps therefore give an injection of graded Lie algebras over $\Q$
\[
 J\lhook\joinrel\longrightarrow\bigoplus_{j\ge1}\Der(\LL(H))_j,
 \qquad [f]\otimes1\longmapsto\tau(j)(f)\quad(f\in\G(j)).
\]
For a surface with one boundary component, the boundary word has initial class $\Omega$ up to sign. Since $f$ fixes this word, its variation in degree $j+2$ is zero, so $\tau_{g,1}(j)(f)(\Omega)=0$. Thus the target in degree $j$ can be restricted to
\[
 \mathfrak h_{g,1}(j)\coloneqq \{D\in\Der(\LL(H))_j:D(\Omega)=0\},
 \qquad \Omega\in\Lambda^2H=\LL_2(H).
\]
In degree one this space identifies with $\Lambda^3H$ by the tripod formula following Definition~\ref{def:tripod}. For $g\ge3$, Johnson proved that the image of the integral first Johnson homomorphism $\tau_{g,1}(1)$ is $\Lambda^3 H_\Z$ \cite[Thm.~1]{Johnson}.

\begin{definition}[Images and cokernels of brackets, stopping degree]\label{def:bracket-quotient}
For a positively graded rational Lie algebra $L=\bigoplus_{k\ge1}L(k)$
and $k\ge d\ge1$, set
\[
 B_{d,k}(L)\coloneqq \sum_{\substack{a+b=k\\d\le a\le b}}
 \im\bigl(L(a)\otimes L(b)\xrightarrow{[-,-]}L(k)\bigr),\qquad
 Q_{d,k}(L)\coloneqq L(k)/B_{d,k}(L).
\]
For $a=b$ the alternating bracket factors through $\Lambda^2L(a)$ with the same image. An empty sum
is zero, and $[L(a),L(b)]$ denotes the linear span of the brackets.
For $L_{\ge d}\coloneqq \bigoplus_{k\ge d}L(k)$ we have
$Q_{d,k}(L)=H_1^{\mathrm{Lie}}(L_{\ge d};\Q)_k$. The \emph{stopping degree} is the
first degree at least $2d$ in which this cokernel vanishes, namely
\[
 s_L(d)\coloneqq \min\{k\ge2d:Q_{d,k}(L)=0\},\qquad\min\varnothing=\infty.
\]
When $L$ is understood we write $B_{d,k}$ and $Q_{d,k}$ for $B_{d,k}(L)$ and $Q_{d,k}(L)$.
\end{definition}
For a surface with one boundary component, the usual Johnson cokernel is the quotient $\mathfrak h_{g,1}(k)/J_{g,1}^\Sigma(k)$ of the space of symplectic derivations by the Johnson image. The Enomoto--Satoh trace detects classes in this quotient \cite{ES,Conant}. In contrast, $Q_{d,k}$ is a quotient of the Johnson image itself by the span of brackets with both input degrees at least $d$.
For $k\ge d\ge1$ the quotient maps induce equivariant surjections $p_{d,k}:E_{d,k}\to E_{d,k-1}$, where
\[
 E_{d,k}\coloneqq H_1(\G(d)/\G(k+1);\Q),\qquad E_{d,d-1}\coloneqq 0.
\]
Relations in degree $j$ come from $[\G(d),\G(d)]\cap\G(j)$. A product of commutators of lower degrees can belong to this intersection even when none of its factors does.

Since $\G(d)/\G(2d)$ is abelian, we have
\begin{equation}\label{eq:intro-first-layer}
 E_{d,2d-1}\cong(\G(d)/\G(2d))\otimes\Q .
\end{equation}

\begin{proposition}[The map from the bracket cokernel to the filtration layer]\label{prop:canonical-comparison}
Let $\{\G(i)\}_{i\ge0}$ be a descending filtration satisfying
$[\G(i),\G(j)]\subseteq\G(i+j)$, and let $J$ be its rational associated
graded Lie algebra in positive degrees. Fix $d\ge1$. For $j\ge d$ write
$F^j$ for the image of $H_1(\G(j))$ in $H_1(\G(d))$. Inclusion induces a
canonical $\G(0)$-equivariant exact sequence
\[
 Q_{d,j}(J)\xrightarrow{\iota_{d,j}} E_{d,j}
 \xrightarrow{p_{d,j}}E_{d,j-1}\longrightarrow0.
\]
Here $\Ker(p_{d,j})=F^j/F^{j+1}$, and $\iota_{d,j}$ is injective for $d\le j\le2d$.
\end{proposition}
\begin{proof}
For $k\ge d$, inclusion and projection induce the right exact sequence
\[
 H_1(\G(k+1);\Q)\longrightarrow H_1(\G(d);\Q)
 \longrightarrow H_1(\G(d)/\G(k+1);\Q)\longrightarrow0.
\]
The first map has image $F^{k+1}$ and the third term is $E_{d,k}$. Thus
\[
 E_{d,k}\cong
 \left(\frac{\G(d)}{[\G(d),\G(d)]\G(k+1)}\right)\otimes\Q
 \cong H_1(\G(d);\Q)/F^{k+1}.
\]
In particular, $p_{d,j}$ is reduction modulo $F^j$ and has kernel $F^j/F^{j+1}$. Inclusion $\G(j)\hookrightarrow\G(d)$ gives
\[
 J(j)\longrightarrow F^j/F^{j+1},\qquad
 (x\bmod\G(j+1))\otimes1\longmapsto [x]+F^{j+1}.
\]
Changing $x$ by an element of $\G(j+1)$ changes its class by an element of $F^{j+1}$. The map is onto by definition of $F^j$ and commutes with conjugation. Each bracket with both input degrees at least $d$ is a linear combination of classes of commutators in $\G(d)$, hence maps to zero. This gives the stated surjection from $Q_{d,j}(J)$.

For $j<2d$, the group $\G(d)/\G(j+1)$ is abelian, so the inclusion of $\G(j)/\G(j+1)$ remains injective after tensoring with $\Q$.

For $j=2d$ let $q:\G(2d)\to\G(2d)/\G(2d+1)$ be projection. The kernel of abelianization on this central subgroup of $\G(d)/\G(2d+1)$ is $q([\G(d),\G(d)])$. For $x,y\in\G(d)$ and $u,v\in\G(d+1)$,
\[
 q([xu,yv])=q([x,y]),\qquad [\G(d+1),\G(d)]\subseteq\G(2d+1).
\]
Thus the generators $q([x,y])$ depend only on the degree-$d$ classes and give precisely their brackets. By exactness of rationalization the kernel of $J(2d)\to E_{d,2d}$ is $[J(d),J(d)]$. The image of $J(2d)\to E_{d,2d}$ is $\Ker(p_{d,2d})$ by the first part of the proof.
\end{proof}

In particular, at the first degree where a bracket occurs we obtain
\begin{equation}\label{seq}
 0\longrightarrow J(2d)/[J(d),J(d)]
 \xrightarrow{\iota_{d,2d}} E_{d,2d}
 \xrightarrow{p_{d,2d}} E_{d,2d-1}\longrightarrow0.
\end{equation}
The left map sends the class of the leading term of $x\in\G(2d)$ to
the homology class of $x$ and extends rationally. The map $p_{d,2d}$ is induced by the projection $\G(d)/\G(2d+1)\twoheadrightarrow\G(d)/\G(2d)$. Both maps commute with conjugation by $\G(0)$
and are independent of the choices below.

A product whose degree-$2d$ brackets sum to zero may have a leading term in degree $2d+1$. We show that for Johnson filtrations every such term lies in the span of mixed brackets. A lift of $-1_H$ acts positively on brackets of two degree-$d$ classes but negatively on both $J(2d+1)$ and the mixed brackets of degrees $d,d+1$. We use the eigenspace decomposition of $E_{d,d+1}$ and the equivariance of the commutator map to isolate the mixed brackets.
\begin{lemma}\label{lem:parity}
For $d\ge2$ the map $\iota_{d,2d+1}$ of Proposition~\ref{prop:canonical-comparison} is an isomorphism
\[
 \frac{J(2d+1)}{[J(d),J(d+1)]}\xrightarrow{\cong}\Ker(p_{d,2d+1})
\]
for free groups, surfaces with one boundary component and closed surfaces of genus at least three.
\end{lemma}
\begin{proof}
We compute the relations on the last two layers before restricting to degree $2d+1$. For $i=d,2d$ we have $2i\ge i+2$, so $E_{i,i+1}=(\G(i)/\G(i+2))\otimes\Q$. Commutation and inclusion give a sequence exact at the middle term
\[
 \Lambda^2 E_{d,d+1}\xrightarrow{\kappa}E_{2d,2d+1}
 \longrightarrow E_{d,2d+1}.
\]
Indeed, modulo $\G(2d+2)$, changing a representative by an element of $\G(d+2)$ leaves $[x,y]$ unchanged for $x,y\in\G(d)$. These commutators are central since $3d\ge2d+2$, so $[xx',y]=[x,y][x',y]$ in $\G(d)/\G(2d+2)$, and likewise in the second variable. Thus $x\wedge y\mapsto[x,y]$ induces $\kappa$ after rationalization. Its image is the rational span of the derived subgroup of $\G(d)/\G(2d+2)$, precisely the kernel of the second arrow.

Choose $s\in\G(0)$ acting by $-1_H$ by inverting the free generators or lifting $-1_H$ under $\M\twoheadrightarrow\Sp(2g;\Z)$. For a closed surface cap this lift. The sign on $H^*\otimes\LL_{j+1}(H)$ is $(-1)^j$, hence so is the sign on $J(j)$, using~\eqref{eq:closed-capping} in the closed case. Consider
\[
 0\longrightarrow J(i+1)\longrightarrow E_{i,i+1}
 \longrightarrow J(i)\longrightarrow0,\qquad i=d,2d.
\]
Since $s-(-1)^i$ maps the middle term into $J(i+1)$, the operator $s^2-1$ vanishes there. We impose no order condition on the group element $s$. Over $\Q$, projection identifies the $(-1)^i$-eigenspace with $J(i)$, and inclusion identifies the opposite eigenspace with $J(i+1)$.

By equivariance of $\kappa$, only mixed pairs contribute to the negative eigenspace $J(2d+1)$. For such a pair the second factor lies in $J(d+1)$, so changing the first lift by $J(d+1)$ contributes zero modulo $\G(2d+2)$. The mixed map is therefore exactly the graded bracket. Hence
\[
 \Ker(J(2d+1)\to E_{d,2d+1})
 =\im(\kappa)\cap J(2d+1)=[J(d),J(d+1)].
\]
This proves injectivity of the comparison induced by inclusion, which is independent of $s$.

\end{proof}

For a general filtration these signs do not suffice in degree $2d+2$. Consider the integral Heisenberg group with the filtration
\[
 G\coloneqq\langle a,b,z\mid [a,b]=z,\ [a,z]=[b,z]=1\rangle,\quad
 \G(i)\coloneqq\begin{cases}G&0\le i\le d,\\
 \langle z\rangle&d<i\le2d+2,\\1&i>2d+2.\end{cases}
\]
This filtration is strongly central because $[G,G]=\langle z\rangle$ is central. The automorphism $a\mapsto a^{(-1)^d}, b\mapsto b^{(-1)^d}, z\mapsto z$ acts by $(-1)^j$ in degree $j$. The bracket in degree $2d$ is zero, since $z\in\G(2d+1)$. Thus the associated graded Lie algebra is abelian, and $z$ gives a nonzero class in $Q_{d,2d+2}$ mapping to zero in $H_1(G;\Q)$. In this filtration $\Ker(\iota_{d,2d+2})\ne0$. For the Johnson filtration of a surface with one boundary component and $g\ge3$, Lemma~\ref{prop:graded} proves injectivity in every degree.
\subsection{Trees, contractions and reversal}
We use the tree description of symplectic derivations to keep track of signs in brackets and contractions \cite[Defs.~2.10--2.12]{Kosuge}\cite{FM}.
\begin{definition}\label{def:tripod}
Let $j\ge1$. An \emph{$H$-colored tree diagram of degree $j$} is a finite tree with $j$ trivalent vertices and $j+2$ univalent vertices, called leaves. Each trivalent vertex is equipped with a cyclic order of its incident half-edges, and each leaf is colored by an element of $H$. Isomorphisms preserve the cyclic orders and the colors.

Let $\mathcal T_j(H)$ be the $\Q$-vector space generated by the isomorphism classes of these diagrams modulo the following local relations. The diagrams agree outside the portions shown. In the first relation $x,y\in H$ and $\lambda,\mu\in\Q$. For antisymmetry (AS) and Jacobi (IHX), attach the same external branches at the same positions in each term. Cyclic orders are read counterclockwise. A crossing without a dot is not a vertex.
\begingroup
\newcommand{\leafpart}[1]{\tikz[baseline=-.5ex,thick]{
  \draw (0,-.31)--(0,.21) node[above,inner sep=2pt] {$#1$};
  \fill (0,.21) circle (1.35pt);}}
\newcommand{\aspart}[1]{\tikz[baseline=-.5ex,thick]{
  \draw (0,-.35)--(0,0);
  \ifcase#1
    \draw (-.45,.56)--(0,0)--(.45,.56);
  \or
    \draw (0,0)..controls (-.62,.24) and (.10,.35)..(.45,.56);
    \draw[preaction={draw=white,line width=3pt}] (0,0)..controls (.62,.24) and (-.10,.35)..(-.45,.56);
  \fi
  \fill (0,0) circle (1.35pt);}}
\newcommand{\ihxpart}[1]{\tikz[baseline=-.5ex,thick]{
  \ifcase#1
    \draw (-.48,.39)--(.48,.39) (-.48,-.39)--(.48,-.39) (0,.39)--(0,-.39);
    \fill (0,.39) circle (1.35pt) (0,-.39) circle (1.35pt);
  \or
    \draw (-.48,.39)--(-.48,-.39) (.48,.39)--(.48,-.39) (-.48,0)--(.48,0);
    \fill (-.48,0) circle (1.35pt) (.48,0) circle (1.35pt);
  \or
    \draw (-.48,.39)--(.48,-.39);
    \draw[preaction={draw=white,line width=3.4pt}] (-.48,-.39)--(.48,.39);
    \draw (-.28,-.2275)--(.28,-.2275);
    \fill (-.28,-.2275) circle (1.35pt) (.28,-.2275) circle (1.35pt);
  \fi}}
\[
\begin{array}{@{}c@{\qquad}c@{\qquad}c@{}}
 \leafpart{\lambda x+\mu y}=\lambda\,\leafpart{x}+\mu\,\leafpart{y}
 &\aspart{0}=-\aspart{1}
 &\ihxpart{0}-\ihxpart{1}+\ihxpart{2}=0\\[5pt]
 \text{Multilinearity}&\text{AS}&\text{IHX}
\end{array}
\]
\endgroup
\end{definition}
Choose a leaf as the root.
At each vertex take the Lie bracket of the two branches following the
edge toward the root in cyclic order. Interpret the root color $u$ as
$\omega(u,-)\in H^*$ and sum over all roots to define
$\eta_j:\mathcal T_j(H)\to\Der(\LL(H))_j$.
The three relations express multilinearity, antisymmetry and the Jacobi identity for the Lie bracket, respectively.
In degree one $u\wedge v\wedge w\in\Lambda^3H$ corresponds to the tripod below. Summing over its three roots gives, for $h\in H$,
\[
 \eta_1\!\left(\treeThree{u}{v}{w}\right)(h)
 =\omega(u,h)[v,w]+\omega(v,h)[w,u]+\omega(w,h)[u,v].
\]
To read the rooted examples in \cite[Def.~2.12]{Kosuge} and \cite[(2.2)]{FM} with our rule, reflect the drawings, keeping the colors attached to their leaves. With the drawing fixed, reversing the order at every vertex multiplies a degree-$j$ word by $(-1)^j$. The identification $u\mapsto\omega(u,-)$ is unchanged, with $\omega(a_i,b_j)=\delta_{ij}$.

To bracket two trees, sum over all pairs of leaves, one from each tree. Glue the chosen leaves and weight the result by the intersection of their colors in left-to-right order. The dashed line indicates one such pairing. Rooting the resulting tree at $p$ gives $[q,[r,s]]$ before multiplication by $\omega(u,v)$.
\[
\begin{tikzpicture}[baseline=-.5ex,x=.9cm,y=.9cm,thick]
\foreach \x in {0,6.6}{
 \draw (\x,0) -- ++(-.8,.62) node[left] {$p$};
 \draw (\x,0) -- ++(-.8,-.62) node[left] {$q$};
 \fill (\x,0) circle (1.6pt);}
\foreach \x in {3.1,8}{
 \draw (\x,0) -- ++(.8,.62) node[right] {$s$};
 \draw (\x,0) -- ++(.8,-.62) node[right] {$r$};
 \fill (\x,0) circle (1.6pt);}
\draw (0,0)--(.9,0) node[above] {$u$};
\draw (3.1,0)--(2.2,0) node[above] {$v$};
\draw[dashed,thin] (.9,0)--(2.2,0);
\node at (4.96,0) {$\longmapsto$};
\node at (7.3,.4) {$\omega(u,v)$};
\draw (6.6,0)--(8,0);
\end{tikzpicture}
\]
Indeed, terms rooted in the right tree give the action of the left
derivation on the right output. Interchanging the trees introduces a
minus sign by alternation of the intersection form.
With this bracket the sum over roots gives an isomorphism of graded Lie algebras over $\Q$ \cite[(2.2)--(2.3)]{FM}.
\[
 \eta:\bigoplus_{j\ge1}\mathcal T_j(H)\xrightarrow{\cong}
 \bigoplus_{j\ge1}\operatorname{Der}_{\Omega}(\LL(H))_j,\qquad
 \operatorname{Der}_{\Omega}(\LL(H))_j=\mathfrak h_{g,1}(j).
\]
Here $\operatorname{Der}_{\Omega}(\LL(H))_j$ consists of the homogeneous derivations $D$ of degree $j$ satisfying $D(\Omega)=0$.
To distinguish the input degrees of a bracket, we retain the order of the tensor factors before passing to cyclic coinvariants. We will also need the effect of reversing this order. Write $T_j(H)\coloneqq H^{\otimes j}$ and use concatenation as the product in the tensor algebra.

We identify $\Der(\LL(H))_j$ with $H^*\otimes\LL_{j+1}(H)$ by restriction to $H$.
\begin{definition}\label{def:leading-contraction}
The contraction of the first letter, or \emph{leading contraction}, $t_j:H^*\otimes\LL_{j+1}(H)\to T_j(H)$ is the restriction of
\[
 H^*\otimes T_{j+1}(H)\longrightarrow T_j(H),\qquad
 \alpha\otimes x_0x_1\cdots x_j\longmapsto \alpha(x_0)x_1\cdots x_j.
\]
We write $t$ when the degree is clear. On $T_j(H)$ put $\rho(x_1\cdots x_j)\coloneqq x_2\cdots x_jx_1$ and $R(x_1\cdots x_j)\coloneqq x_j\cdots x_1$.
Morita's trace \cite{Morita93} and the cyclic trace of Satoh \cite{Sat} are the composites of $t_j$ with the symmetric and cyclic quotient maps, respectively.
\[
 \begin{aligned}
 \operatorname{Tr}_j &: H^*\otimes\LL_{j+1}(H)
 \xrightarrow{t_j} T_j(H)\twoheadrightarrow S^jH,\\
 \operatorname{Tr}^{\mathrm{cyc}}_j &: H^*\otimes\LL_{j+1}(H)
 \xrightarrow{t_j} T_j(H)\twoheadrightarrow T_j(H)/(1-\rho)T_j(H).
 \end{aligned}
\]
We use the quotient maps without a scalar factor. On trees we first apply $\eta_j$. Over $\Z$ we denote the same first-letter contraction by $t_{j,\Z}$.
\end{definition}
For $n\ge j+2$ and $j\ge2$, the symmetric trace gives the degree-$j$ abelianization of the full positive derivation Lie algebra by Morita, Sakasai and Suzuki \cite[Thm.~4.2]{MSS13}, building on Kassabov's rational calculation. Here we prescribe the two input degrees and take brackets inside the Johnson image.

Permutations of a chosen free basis give a subgroup $\mathfrak S_n\subset\Aut(F_n)$.
On $H^{\otimes m}$ they act through the diagonal action of $\GL(H)$.
Independently, $\mathfrak S_m$ permutes the tensor positions, commuting
with $\GL(H)$. Rotation and reversal are position permutations.

For a basis word $w$ put $\partial_i(X_jw)\coloneqq \delta_{ij}w$ and extend linearly. For a derivation $D$ write $D_{ij}\coloneqq (\partial_i\circ D)(X_j)$, so that $t(D)=\sum_iD_{ii}$. Applying $D$ to the expansion $E(X_i)=\sum_j X_jE_{ji}$ and removing an initial $X_i$ gives \[(\partial_i\circ D)(E(X_i))=\sum_j(\partial_i\circ D)(X_jE_{ji})=\sum_j D_{ij}E_{ji}+D(E_{ii}).\] Thus for $D\in\Der(\LL(H))_a$ and $E\in\Der(\LL(H))_b$ with $a,b\ge1$, acting by derivations on $T(H)$,
\begin{equation}
 t_{a+b}([D,E])=D(t_b(E))-E(t_a(D))+\sum_{i=1}^n\sum_{j=1}^n[D_{ij},E_{ji}].\label{eq:contraction}
\end{equation}
The last sum consists of commutators in the tensor algebra. It disappears in the cyclic quotient \cite[\S3.5]{MassSak}, but we need it before projection.
\begin{knownresult}[Massuyeau--Sakasai {\cite[Prop.~5.3]{MassSak}}]
For $n,j\ge2$ the first-letter convention gives
\[
 \operatorname{Tr}^{\mathrm{cyc}}_j\circ\tau_n^F(j)=0.
\]
\end{knownresult}
Since the integral cyclic quotient is free abelian on the cyclic orbits of basis words, rational vanishing implies
\[
 t_{j,\Z}(J_n^F(j;\Z))\subseteq (1-\rho)T_j(H_{\Z}).
\]
For $D\in\mathfrak h_{g,1}(j)$ we use $\omega$ to identify $H^*$ with $H$. Even before passing to cyclic words we have
\begin{equation}\label{eq:revt}
 R(t_jD)=(-1)^{j+1}t_jD.
\end{equation}
Indeed, in $H\otimes\LL_{j+1}(H)$ the tensor $Z$ of $D$ satisfies $(1-\rho)Z=0$, the bracket condition $D(\Omega)=0$. Reversing its last $j+1$ letters multiplies it by $(-1)^j$, so full reversal gives $(-1)^j\rho Z$. By cyclic invariance we can rotate the last two letters of the reversed tensor to the first two positions, where they occur in reverse order. Contracting them introduces the further sign from $\omega$. For the cyclic trace see \cite[Thm.~4.2(1)]{Conant}\cite{Faes}.
\subsection{Expansions, finite truncations and abelianization}
We return to the Johnson filtrations of $\Aut(F_n)$ and $\M$. To compute $E_{d,k}$ we pass from the group $\G(d)/\G(k+1)$ to its rational Malcev Lie algebra. An expansion realizes this passage by taking logarithms and retaining degrees $d$ through $k$. We work in the degree completion of the tensor algebra
\[
 T(H)\coloneqq \bigoplus_{r\ge0} H^{\otimes r},\qquad
 \widehat{T(H)}\coloneqq \degreehat{\bigoplus_{r\ge0} H^{\otimes r}}.
\]
Here and below we complete with respect to the filtration by terms of degree at least $k$. The resulting space is the product of the homogeneous pieces.
Multiplication concatenates tensors, so $(uv)_r=\sum_{a+b=r}u_a\otimes v_b$. The coproduct is the continuous algebra map to $\widehat{T(H)}\widehat\otimes\widehat{T(H)}$ determined by $\Delta(h)=h\otimes1+1\otimes h$ for $h\in H$. Write $\widehat{T(H)}_{\ge r}$ for the series with no terms below degree $r$.

\begin{definition}\label{def:expansion}
A group-like Magnus expansion is a group homomorphism
$\theta:\pi\to\widehat{T(H)}^\times$ such that for all $x\in\pi$,
\[
 \theta(x)\equiv 1+[x]\pmod{\widehat{T(H)}_{\ge2}},\qquad
 \Delta\theta(x)=\theta(x)\otimes\theta(x).
\]
For a surface with one boundary component, choose a symplectic basis
with $\omega(a_i,b_j)=\delta_{ij}$. Orient the boundary word $\zeta$
so that its degree-two class is $\Omega=\sum_i[a_i,b_i]$. An expansion
with $\theta(\zeta)=\exp(\Omega)$ is called a symplectic expansion.
\end{definition}

We use Massuyeau's group-like expansions \cite[Def.~2.8, Prop.~2.10]{Mass}
in the setting of Kawazumi's Magnus expansions \cite[Thm.~1.3]{KawazumiMagnus}.
For example, send each free generator to the exponential of its homology
class \cite[Ex.~2.9]{Mass}. For a surface with one boundary component, Massuyeau
\cite[Def.~2.15, Lem.~2.16]{Mass} proves existence of symplectic expansions.
Our $\zeta$ is his inverse boundary word. For $g\ge3$ we will choose a symplectic expansion for which the logarithmic span is homogeneous (Proposition~\ref{prop:hain-expansion}).

The element $\log\theta(x)$ is primitive and hence belongs to the
completed free Lie algebra $\widehat{\LL(H)}\coloneqq \degreehat{\bigoplus_{j\ge1}\LL_j(H)}$.
For a free basis of $\pi$, these logarithms have linear terms forming
a basis of $H$, so they freely generate the completed Lie algebra
topologically. Thus $f\in\G(0)$ induces a continuous automorphism by
$\phi^\theta(f)(\log\theta(x))=\log\theta(f(x))$.
Write $f_H$ for the action on $H$ and its extension to Lie words by applying $f_H$ to each letter. Then $\phi^\theta(f)$ and $f_H$ induce the same graded action.
We take the logarithm of Kawazumi's total Johnson map
\cite[(2.2)]{KawazumiMagnus}. For a symplectic expansion this
recovers Massuyeau's infinitesimal Dehn--Nielsen construction \cite{Mass} in the conventions of Faes and Massuyeau
\cite[(2.10)--(2.14), Rem.~2.5]{FM}, after identifying trees with
derivations as in Definition~\ref{def:tripod}. The same construction applies to automorphisms of free groups.
Since $\phi^\theta(f)f_H^{-1}-1$ raises degree, we can define
\[
 r^\theta(f)\coloneqq \log(\phi^\theta(f)f_H^{-1})
 =\sum_{j\ge1}r_j^\theta(f),\qquad r_j^\theta(f)\in\Der(\LL(H))_j.
\]
To see that the logarithm is a derivation, work at each finite truncation.
The identity expressing preservation of brackets by integer powers of
the automorphism is polynomial in the exponent. Differentiating at zero
gives the derivation identity. Conjugation acts on derivations by $f_{H,*}D=f_HD f_H^{-1}$. Substituting $\phi^\theta(f)=\exp(r^\theta(f))f_H$ in $\phi^\theta(fh)=\phi^\theta(f)\phi^\theta(h)$ gives the following identity in terms of the Baker--Campbell--Hausdorff (BCH) series.
\[
 r^\theta(fh)=\operatorname{BCH}\bigl(r^\theta(f),f_{H,*}r^\theta(h)\bigr).
\]
For $k\ge d\ge1$ write $r^\theta_{[d,k+1)}\coloneqq \sum_{i=d}^k r_i^\theta$.

For $f\in\G(d)$ we have $f_H=1$. Comparing
$\log\theta(f(x))-\log\theta(x)$ through degree $d+1$ gives
$r_j^\theta(f)=0$ for $j<d$ and $r_d^\theta(f)=\tau(d)(f)$.
For this identification of the leading term see Kawazumi \cite[Thm.~3.1]{KawazumiMagnus}. For $f,h\in\G(d)$ a bracket of length $m$ in the BCH series has degree at least $md$. Thus $r^\theta_{[d,2d)}$ is additive.

For a surface with one boundary component put $\pi=\pi_1(\Sigma_{g,1},*)$ with $*$ on the boundary. The interval $[d,2d)$ has a homological interpretation.
\begin{knownresult}[Morita, Heap, Massuyeau]
For $d\ge1$, Morita's refinement \cite[Thm.~3.1]{Morita93} (his $k=d+1$) is a homomorphism
\[
 m_d:\M(d)\longrightarrow H_3(\pi/\Gamma_{d+1}\pi;\Z).
\]
Its kernel is $\M(2d)$ \cite[Cor.~23]{Heap}\cite[Cor.~4.6]{Mass}. For a symplectic expansion $\theta$, the composite of the map below with $\bigoplus_j\eta_j$ sends $m_d\otimes1$ to $-r^\theta_{[d,2d)}$ \cite[Thm.~1.5, Prop.~4.3, Thm.~4.4]{Mass}.
\[
 \begin{aligned}
 H_3(\pi/\Gamma_{d+1}\pi;\Q)&\xrightarrow[\cong]{\mathrm{Pickel}}
 H_3^{\mathrm{Lie}}(\mathfrak m(\pi/\Gamma_{d+1}\pi);\Q)\\
 &\xrightarrow[\cong]{\theta_*}H_3^{\mathrm{Lie}}(\LL(H)/\LL_{\ge d+1}(H);\Q)
 \xrightarrow[\cong]{\Phi^{-1}}\bigoplus_{j=d}^{2d-1}\mathcal T_j(H).
 \end{aligned}
\]
\end{knownresult}
Here $\mathfrak m$ denotes the Malcev Lie algebra. Pickel's isomorphism is canonical \cite[\S4.2, before Prop.~4.3]{Mass}. The second map uses $\theta$, and $\Phi$ is the fission map from trees to homology. Massuyeau's diagram uses the negative of the infinitesimal Morita homomorphism and the total Johnson map. In this range the latter agrees with the truncated logarithm because the first quadratic term has degree at least $2d$.

For both $\Aut(F_n)$ and $\M$, reducing the degree-$2d$ component modulo $[J(d),J(d)]$ extends the truncated logarithm by one degree. Fix $\theta$ and consider
\[
 f\longmapsto
 \left(r_d^\theta(f),\ldots,r_{2d-1}^\theta(f),\
 r_{2d}^\theta(f)+[J(d),J(d)]\right)\qquad(f\in\G(d)).
\]
The last component takes values in $\Der(\LL(H))_{2d}/[J(d),J(d)]$.
Through degree $2d$, the only nonlinear term in the Baker--Campbell--Hausdorff formula is $\tfrac12[\tau(d)(f),\tau(d)(h)]$. It vanishes in the last quotient. We therefore have a group homomorphism to an additive group, trivial on $\G(2d+1)$. Factoring through the abelianization and extending scalars gives a linear map
\[
 E_{d,2d}\longrightarrow
 \bigoplus_{j=d}^{2d-1}\Der(\LL(H))_j\oplus
 \frac{\Der(\LL(H))_{2d}}{[J(d),J(d)]}.
\]
Filter the target by minimum degree. By Proposition~\ref{prop:canonical-comparison} and the leading term formula, the graded maps are the Johnson inclusions below $2d$ and the inclusion of $J(2d)/[J(d),J(d)]$ in the last summand. Thus the induced map on associated graded spaces is injective. Since the filtrations are finite and separated, the displayed map is a strict filtered embedding. Its image is the rational span of the displayed tuples.

\begin{lemma}[Logarithms of finite-stage quotients]\label{rem:log-image}
For a free group or a surface with one boundary component, fix a group-like expansion $\theta$ and $k\ge d\ge1$. In $\Der(\LL(H))_{\ge1}/\Der(\LL(H))_{\ge k+1}$ put
\[
 V\coloneqq V^\theta_{d,k}\coloneqq \operatorname{span}_{\Q}
 \{r^\theta_{[d,k+1)}(f): f\in\G(d)\}.
\]
Then $V$ is a Lie subalgebra. For the filtration by minimum degree we have
\[
 F^jV=V^\theta_{j,k},\qquad F^jV/F^{j+1}V\xrightarrow{\cong}J(j)
 \quad(d\le j\le k),\qquad F^{k+1}V=0.
\]
The isomorphism is projection to degree $j$. Moreover, the following map is a filtered isomorphism:
\[
 E_{d,k}\xrightarrow{\cong}V/[V,V],\qquad
 [f]\longmapsto r^\theta_{[d,k+1)}(f)+[V,V].
\]
\end{lemma}
\begin{proof}
The Johnson filtration gives $\G(d)/\G(k+1)$ a central series with factors in finite-rank free abelian groups. Thus this quotient is finitely generated, torsion-free and nilpotent. The action through Lie degree $k+1$ is faithful. Indeed, if the first nonzero Johnson value has degree $i\le k$, then the action changes some generator by a term with nonzero component in degree $i+1$. In a basis ordered by decreasing degree the matrices are upper unitriangular. Replacing the $i$-th basis vector by $B^i$ times itself clears denominators for a finite generating set if $B$ is a common denominator.

Let $L$ be the Lie algebra generated by the logarithms of the matrices representing $\G(d)/\G(k+1)$ in this faithful representation. By Ben-Ezra--Lubotzky \cite[Thm.~2.1]{BL}, the Malcev completion of $\G(d)/\G(k+1)$ is $\exp L$, and every $\exp X\in\exp L$ has a positive power in the image of the representation. Hence
\[
 L=\{M^{-1}r^\theta_{[d,k+1)}(f):M\in\Z_{>0},\ f\in\G(d)\}=V.
\]
For $X=M^{-1}r^\theta_{[d,k+1)}(f)$ we have $X\in F^jV$ precisely when $f\in\G(j)$, by successively applying $\Ker(\tau(i))=\G(i+1)$ for $d\le i<j$. Thus $F^jV=V^\theta_{j,k}$ and projection to degree $j$ has image $J(j)$ and kernel $F^{j+1}V$.

The logarithm of this faithful action gives an additive homomorphism by the BCH formula modulo $[V,V]$,
\[
 \G(d)/\G(k+1)\longrightarrow V/[V,V],\quad
 f\G(k+1)\longmapsto r^\theta_{[d,k+1)}(f)+[V,V].
\]
Its kernel is the isolator of the commutator subgroup by \cite[Lemmas~2.2--2.3]{BL}. Its image spans $V/[V,V]$ over $\Q$ by definition of $V$. The induced isomorphism sends the image of $H_1(\G(j);\Q)$ in $E_{d,k}$ onto $(F^jV+[V,V])/[V,V]$.
\end{proof}

Lemma~\ref{rem:log-image} identifies the associated graded of the Lie algebra $V^\theta_{d,k}$. Can we abelianize this graded Lie algebra to compute the layers of $E_{d,k}$? The obstruction can be described for any filtered Lie algebra $V$.
Give $[V,V]$ the filtration $[V,V]\cap F^jV$ and $V/[V,V]$ the image filtration. Taking leading terms of brackets gives $[\gr^F V,\gr^F V]\subseteq\gr^F[V,V]$.
The left side is spanned by brackets of initial forms. The right side also includes the initial forms of sums of brackets, even when cancellation raises their filtration degree. Taking associated gradeds of the inclusion and quotient therefore gives the canonical exact sequence
\[
 0\to\frac{\gr^F[V,V]}{[\gr^F V,\gr^F V]}
 \to H_1^{\mathrm{Lie}}(\gr^F V;\Q)
 \to\gr^F H_1^{\mathrm{Lie}}(V;\Q)\to0.
\]
Now take $V=V^\theta_{d,k}$ and $d\le j\le k$.
In degree $j$ the middle term is $Q_{d,j}(J)$ and the right term is $\Ker(p_{d,j})$. On a leading term $\tau(j)(f)$ the map gives the class of $f$, so it is $\iota_{d,j}$ with codomain restricted to $\Ker(p_{d,j})$. The left term in degree $j$ is $\Ker(\iota_{d,j})$. It vanishes through degree $2d$ by Proposition~\ref{prop:canonical-comparison} and in degree $2d+1$ for $d\ge2$ by Lemma~\ref{lem:parity}.

For surfaces with one boundary component and $g\ge3$, Proposition~\ref{prop:hain-expansion} uses Hain's weight splitting to construct a single symplectic expansion for which $V^\theta_{d,k}=\bigoplus_{j=d}^k J(j)$ for every $k\ge d\ge1$. Then the derived subalgebra is homogeneous and the left term vanishes in all degrees. For an arbitrary expansion the lemma identifies only the associated graded with the Johnson images. A higher component of an individual logarithm need not lie in the corresponding image.

\paragraph{A logarithmic component outside the Johnson image}
Take $n\ge4$ and four distinct free generators $x,y,z,t$ with classes
$X,Y,Z,T$. Use the expansion sending each generator to the exponential
of its class. Put $w\coloneqq[y,[z,[z,t]]]$ and let $f$ send $x$ to $xw$ and
fix all other generators. Since $w$ involves no $x$, this is an
automorphism, and $w\in\Gamma_4 F_n$ gives $f\in\A(3)$.
Write $\log\theta(w)=W_4+W_5+\cdots$ in homogeneous degrees.
No $W_i$ involves $X$, and $W_4=[Y,[Z,[Z,T]]]$.
The square of $\phi^\theta(f)-1$ raises degree by at least six.
Thus through degree six on $X$ the logarithm of the operator acts as
$\operatorname{BCH}(X,\log\theta(w))-X$, giving
\[
 \begin{aligned}
 r_3^\theta(f)(X)&=W_4,\\
 r_4^\theta(f)(X)&=W_5+\tfrac12[X,W_4],\\
 r_5^\theta(f)(X)&=W_6+\tfrac12[X,W_5]+\tfrac1{12}[X,[X,W_4]].
 \end{aligned}
\]
All other generators have zero image under these derivations.
Write $u\mapsto |u|$ for the projection $T_5(H)\twoheadrightarrow T_5(H)/(1-\rho)T_5(H)$ to cyclic coinvariants. Contracting the
first letter (Definition~\ref{def:leading-contraction}) gives
\[
 |t_5(r_5^\theta(f))|
 =\tfrac12|W_5|+\tfrac1{12}|XW_4-2W_4X|
 =-\tfrac1{12}|XW_4|\ne0.
\]
Indeed, $W_5$ is a sum of commutators, and each orbit with exactly one $X$
has a unique word starting with $X$. The coefficient of $XYZZT$ in
$XW_4$ is one. Since the cyclic trace vanishes on $J_n^F(5)$
\cite[Prop.~5.3]{MassSak}, the fifth component lies outside this space.
This uses the ordinary cyclic quotient. In the proof of that proposition
applied to $\A(3)$, the trace of the full logarithm is taken modulo the
ideal generated by $\LL_{\ge4}(H)$, which contains $XW_4$.

\subsection{Conjugation and linear sections}
The actions on the individual layers need not determine the action on the filtered module. We use linear sections to describe how conjugation connects the layers, beginning with a single extension.

\begin{definition}\label{def:extension}
For an exact sequence of group modules $0\to V\xrightarrow{i}E\xrightarrow{p}W\to0$,
we write $W\rtrioplus V$ for $W\oplus V$ with the action transported
from $E$ by $T_\sigma:W\oplus V\to E$, $T_\sigma(w,v)\coloneqq \sigma(w)+i(v)$ for a rational linear section
$\sigma$ of $p$. The triangle points to the kernel on the right. The section need
not be equivariant. The notation includes the extension and the chosen section.
\end{definition}

\phantomsection\label{par:sections}
When $\iota_{d,k}$ in Proposition~\ref{prop:canonical-comparison} identifies $Q_{d,k}(J)$ with $\Ker(p_{d,k})$, we take $V=Q_{d,k}(J)$, $E=E_{d,k}$ and $W=E_{d,k-1}$.

Each $f\in\G(0)$ acts on $E_{d,k}$ by $[x]\mapsto[fxf^{-1}]$ for $x\in\G(d)$. This action preserves the filtration but need not preserve the image of a linear section of $p_{d,k}$.
In the notation of Definition~\ref{def:extension}, let $\rho_E$ denote
the action on $E$. With $c_\sigma(f)\in\Hom_{\Q}(W,V)$ its matrix in these coordinates is
\[
 T_\sigma^{-1}\rho_E(f)T_\sigma
 =\begin{pmatrix}
   \rho_W(f)&0\\
   c_\sigma(f)&\rho_V(f)
  \end{pmatrix},
 \qquad
 i\,c_\sigma(f)=\rho_E(f)\sigma-\sigma\rho_W(f).
\]
We omit parentheses by associating to the left,
\[
 U\rtrioplus W\rtrioplus V\coloneqq(U\rtrioplus W)\rtrioplus V .
\]
We first extend $U$ by $W$, then extend the resulting module by $V$. This convention specifies the order of the extensions without assuming associativity.

We apply this convention to the sequences
\[
 0\longrightarrow Q_{d,k}(J)\xrightarrow{\iota_{d,k}}E_{d,k}
 \xrightarrow{p_{d,k}}E_{d,k-1}\longrightarrow0.
\]
The map $p_{d,k}$ is induced by the projection $\G(d)/\G(k+1)\twoheadrightarrow\G(d)/\G(k)$. The left arrow is the
rational linear extension of the map sending the class of $\tau(k)(x)$
to $[x]$ for $x\in\G(k)$. In the ranges of exactness below, each choice of linear section gives
\[
 E_{d,k}\cong E_{d,k-1}\rtrioplus Q_{d,k}(J).
\]

We use exactness of these sequences for free groups when $d\le k\le2d$
(Proposition~\ref{prop:canonical-comparison}), for surfaces with one boundary component when
$g\ge3$ and $k\ge d\ge1$ (Lemma~\ref{prop:graded}), and for closed
surfaces when $g\ge3$, $d=3$ and $3\le k\le7$
(Proposition~\ref{prop:canonical-comparison} and Lemma~\ref{lem:parity}).

For a free group or a surface with one boundary component, $u\in\G(0)$ acts by conjugation on the degree completion of the positive derivations. For $D$ in this completed Lie algebra the action is
\begin{equation}\label{eq:full-ad}
 D\longmapsto\operatorname{Ad}(\phi^\theta(u))D
 =\exp(\operatorname{ad}r^\theta(u))\bigl(u_{H,*}D\bigr).
\end{equation}
For $f\in\G(d)$ this sends $r^\theta(f)$ to $r^\theta(ufu^{-1})$. Truncating through degree $k\ge d$ thus preserves $V^\theta_{d,k}$ and its derived subalgebra. The induced action on the abelianization is the action on $E_{d,k}$ by Lemma~\ref{rem:log-image}.

\paragraph{An example with three successive layers.}\label{ex:three-layers}
Fix a group-like Magnus expansion $\theta$ for a free group or a surface with one boundary component.
For elements of $\G(3)$ the logarithms have degree at least three and their brackets have degree at least six, so
\[
 x\longmapsto\bigl(r_3^\theta(x),r_4^\theta(x),r_5^\theta(x)\bigr)
 \qquad(x\in\G(3))
\]
is additive. Its leading term on each layer is the Johnson homomorphism.
It therefore identifies $E_{3,5}$ with the rational span of its image
in the direct sum of the three spaces of derivations.
For $f\in\G(1)$, that is, $f\in\IA$ or $f\in\mathcal I_{g,1}$,
conjugation acts on a triple in this span by
\[
\begin{aligned}
 f_*(a,b,c)=\bigl(&a,\ b+[r_1^\theta(f),a],\\
 &c+[r_1^\theta(f),b]+[r_2^\theta(f),a]
 +\tfrac12[r_1^\theta(f),[r_1^\theta(f),a]]\bigr).
\end{aligned}
\]
Indeed, $f$ acts trivially on $H$, so this follows by truncating~\eqref{eq:full-ad} in degree five.
Choosing linear sections of the successive quotients gives
\[
 E_{3,5}\cong J(3)\rtrioplus J(4)\rtrioplus J(5).
\]
The formula for $f_*$ is in logarithmic coordinates, before transport by these sections.

\paragraph{Changes of expansion and section.}
Write $\operatorname{IAut}(\widehat{\LL(H)})$ for the continuous filtered Lie automorphisms inducing the identity on $\widehat{\LL(H)}/\widehat{\LL(H)}_{\ge2}\cong H$, equivalently on the associated graded, and $\operatorname{IAut}_\Omega$ for the subgroup fixing $\Omega$ \cite{Mass}\cite[(2.10)]{FM}. By the description of expansions as filtered isomorphisms \cite[Cor.~2.11]{Mass}, two group-like expansions determine a unique $v\in\operatorname{IAut}$ by $\log\theta'=v\circ\log\theta$. Conversely each $v$ gives such an expansion. For symplectic expansions the boundary condition restricts this torsor to $\operatorname{IAut}_\Omega$. Thus
\[
 \phi^{\theta'}(u)=v\phi^\theta(u)v^{-1},\qquad
 r^{\theta'}(f)=\operatorname{Ad}(v)r^\theta(f)\quad(f\in\G(1)).
\]
The second formula identifies the logarithmic spans and their derived algebras by $\operatorname{Ad}(v)$, and the first intertwines the conjugation actions.
We can also change the sections independently of the expansion. In Definition~\ref{def:extension}, replacing $\sigma$ by $\sigma+i b$ for $b\in\Hom_\Q(W,V)$ replaces $c_\sigma(f)$ by $c_\sigma(f)+\rho_V(f)b-b\rho_W(f)$. More generally, suppose $\iota_{d,j}$ maps $Q_{d,j}(J)$ isomorphically onto $\Ker(p_{d,j})$ for $d\le j\le k$. Linear sections of
the $p_{d,j}$ then give filtered coordinates
$c:E_{d,k}\xrightarrow{\cong}\bigoplus_{j=d}^k Q_{d,j}(J)$.
For two choices $c,c^{\prime}$ and the action $\rho$ on $E_{d,k}$ we have
\[
 \rho_c(u)=c\rho(u)c^{-1},\qquad T=c'c^{-1},\qquad \rho_{c'}(u)=T\rho_c(u)T^{-1},\qquad\gr^F T=1.
\]
In increasing degree $T$ is block lower triangular with identity diagonal.
The sections need not come from expansions. We now describe the action of $\G(1)$ without choosing any section.

Under the following generation hypothesis the action recovers the filtration. The proof uses only the surjectivity of $\iota_{d,j}$ onto $\Ker(p_{d,j})$ and requires no choice of sections.
\begin{lemma}[Conjugation on a finite-stage quotient]\label{lem:finite-action}
Let $\{\G(j)\}_{j\ge0}$ be a strongly central filtration as in Proposition~\ref{prop:canonical-comparison}. Let $\mathfrak a$ be the augmentation ideal of $\Q[\G(1)]$ acting by conjugation. For $1\le d\le k$ give $E_{d,k}$ the filtration by the rational spans of the images of $\G(j)$, so $F^d E_{d,k}=E_{d,k}$ and $F^jE_{d,k}=0$ for $j\ge k+1$.
If $[J(1),J(j)]=J(j+1)$ for every $d\le j<k$, then
\[
 \mathfrak a F^j E_{d,k}=F^{j+1}E_{d,k}\quad(d\le j\le k),\qquad
 \mathfrak a^i E_{d,k}=F^{d+i}E_{d,k}\quad(i\ge0).
\]
\end{lemma}
\begin{proof}
For $u\in\G(1)$ and $x\in\G(j)$ the difference $(u-1)[x]$ is represented by the commutator $[u,x]\in\G(j+1)$. Hence $\mathfrak a F^j\subseteq F^{j+1}$, and on adjacent layers $u-1$ induces the bracket with the class of $u$ in $J(1)$. Indeed, under the canonical surjection $J(j+1)\twoheadrightarrow F^{j+1}/F^{j+2}$ this bracket maps to the class of $(u-1)[x]$.
The generation hypothesis therefore gives $F^{j+1}=\mathfrak a F^j+F^{j+2}$ for $d\le j<k$. Descending from $F^{k+1}=0$, we have $F^{j+2}=\mathfrak a F^{j+1}\subseteq\mathfrak a F^j$ at each step. Iteration gives the second equality.
\end{proof}
Pulling back along the equivariant projection from $M=H_1(\G(d);\Q)$ gives
\[
 F^{d+i}M=\mathfrak a^i M+F^{k+1}M\qquad(0\le i\le k+1-d),
\]
since $F^{k+1}M$ is its kernel.

\subsection{Propagation of vanishing at fixed depth}
We use the prefix K for previously known results cited repeatedly below.
\begin{citedtheorem}[Church--Ershov--Putman {\cite[Thms.~A, C, E]{CEP}}]\label{known:cep}
For $d\ge2$ the group $\A(d)$ is finitely generated if $n\ge2d+3$. For closed surfaces and surfaces with one boundary component, the $d$th term of the Johnson filtration is finitely generated if $d=2$ and $g\ge4$, or if $d\ge3$ and $g\ge2d-1$.
\end{citedtheorem}
\begin{citedtheorem}[Ershov--He {\cite[Thm.~1.4, Cor.~1.5]{EH}}]\label{known:eh}
Let $d\ge2$ and let $G$ be $\IA$ with $n\ge8d-4$ (or $n\ge4$ for $d=2$), or $\mathcal I_{g,1}$ with $g\ge8d-4$. If $\Gamma_dG\subseteq K\trianglelefteq G$, then $G/[K,K]$ is nilpotent. Equivalently, a power of the augmentation ideal of $\Z[G/K]$ annihilates $H_1(K;\Z)$ under conjugation.
\end{citedtheorem}
We use the corollary both for $K=\Gamma_dG$ and for the $d$th term of the Johnson filtration, which contains $\Gamma_dG$.

For the associated Lie algebra, generation in degree one allows us
to pass from vanishing at a single degree to vanishing in higher degrees.
The next lemma extends to arbitrary depth the Jacobi argument used at $d=2$ by Morita, Sakasai and Suzuki \cite[proof of Thm.~1.4, after (11)]{MSS} and by Faes and Massuyeau \cite[proof of Thm.~3.2]{FM}.

\begin{lemma}\label{lem:propagate}
Let $J=\bigoplus_{j\ge1}J(j)$ be a positively graded Lie algebra with $[J(1),J(k)]=J(k+1)$.
If $k\ge d$, the bracket induces a surjection
\[
 J(1)\otimes Q_{d,k}\longrightarrow Q_{d,k+1},\qquad
 x\otimes(y+B_{d,k})\longmapsto [x,y]+B_{d,k+1}.
\]
\end{lemma}
\begin{proof}
By the Jacobi identity,
$[J(1),[J(a),J(b)]]\subseteq[J(a+1),J(b)]+[J(a),J(b+1)]$.
For $a+b=k$ with $a,b\ge d$, the right side lies in $B_{d,k+1}$,
so the given surjection descends to the quotients.
\end{proof}

Thus if $J$ is generated in degree one and $Q_{d,k}=0$ for some $k\ge d$, then $Q_{d,j}=0$ for every $j\ge k$. The argument does not apply to the cokernel of a single cut.

To pass from vanishing in one degree to a statement about group homology,
we use the following elementary observation. For a group $G$ write
$\gr^\Gamma_j G=\Gamma_jG/\Gamma_{j+1}G$.

\begin{lemma}[Stopping in the lower central series]\label{lemma:stop}
Let $d\ge1$ and let $K$ be a normal subgroup of $G$ containing $\Gamma_dG$.
Suppose that $G/[K,K]$ is nilpotent and that for some $s\ge2d$ we have
\[
 \gr^\Gamma_s G\otimes\Q
 =\sum_{\substack{a+b=s\\a,b\ge d}}
 [\gr^\Gamma_a G\otimes\Q,\gr^\Gamma_b G\otimes\Q].
\]
Then the image of $\Gamma_sG$ in $H_1(K;\Q)$ is zero.
\end{lemma}
\begin{proof}
The projection $G\to G/[K,K]$ carries each term of the lower central series onto the
corresponding term of the quotient. Since $\Gamma_aG,\Gamma_bG\subseteq K$
in the sum above, the commutators representing these brackets lie in
$[K,K]$. Thus $\gr^\Gamma_s(G/[K,K])\otimes\Q=0$. Generation in degree
one gives the same vanishing in every higher degree. A positive power
of each element of $\Gamma_s(G/[K,K])$ therefore lies in the
next term, and we can repeat this step. Nilpotence makes the process
finite. Each element of $\Gamma_sG$ therefore has a positive power in $[K,K]$, so its class in $K^{\mathrm{ab}}$ is torsion and its image in $H_1(K;\Q)$ is zero.
\end{proof}

We begin with free groups and use contractions
to determine which pairs of degrees give surjectivity.

%% file: paper/free.tex
\section{Brackets in the Johnson Lie algebra of free groups}\label{sec:aut}
Let $J=J_n^F$. For a cut $a+b=m$, the bracket $J(a)\otimes J(b)\to J(m)$ has image $[J(a),J(b)]$. For $a=b$ the bracket factors through $\Lambda^2J(a)$. The degree-$m$ part of $[J_{\ge d},J_{\ge d}]$ is the sum of these images for $a,b\ge d$.
Which pairs of input degrees generate a given Johnson image by brackets? We use contraction to compute the joint cokernel in Theorem~\ref{main:B} and deduce the surjectivity criterion of Theorem~\ref{main:A}. Use $X_1,\ldots,X_n$ for a free basis and its images in $H_{\Z}$ and $H$.
\subsection{Contraction and cyclic differences}\label{sec:cyclic-vanishing}
To distinguish the two cuts in degree four, we look for a map killing $[J(2),J(2)]$ but detecting a class in $[J(1),J(3)]$. Consider
\[
 \pi_4:T_4(H)\longrightarrow S^2(\textstyle\bigwedge^2 H),\qquad abcd\longmapsto(a\wedge b)(c\wedge d).
\]
For $D,E\in J(2)$, cyclic trace vanishing gives $t(D),t(E)\in(1-\rho)T_2(H)=\LL_2(H)$. Hence by~\eqref{eq:contraction},
\[
 t([D,E])\in\LL_4(H)+[T_2(H),T_2(H)],\qquad
 \pi_4\circ R=\pi_4,\qquad R|_{\LL_4(H)}=-1.
\]
\[
 \pi_4([T_2(H),T_2(H)])=0,\qquad (\pi_4\circ t)([J(2),J(2)])=0.
\]
Indeed, the symmetric product vanishes on commutators of two words of length two, and reversal forces $\pi_4$ to vanish on $\LL_4(H)$. Consequently $\pi_4\circ t$ induces a map on $Q_{2,4}(J)$.
For $n\ge4$ take distinct free generators $r,s,a,b$. If a group word $v$ avoids $i$, right multiplication $i\mapsto iv$ fixing the other generators defines an automorphism $R_i(v)$ with inverse $R_i(v^{-1})$. Take
\[
 f\coloneqq R_r([s,a])\in\A(1),\quad h\coloneqq R_s([[[r,a],b],b])\in\A(3),\quad z\coloneqq[f,h]\in\A(4).
\]
Write the same letters for the corresponding classes in $H$. Put $D\coloneqq\tau_n^F(1)(f)\in J(1)$ and $E\coloneqq\tau_n^F(3)(h)\in J(3)$. The only nonzero values of their bracket are
\[
 [D,E](s)=[[[[s,a],a],b],b],\quad [D,E](r)=-[[[[r,a],b],b],a].
\]
Keeping the terms beginning with $s$ and $r$, respectively, gives
\begin{equation}
 (t\circ\tau_n^F(4))(z)=aabb-abba,\qquad (\pi_4\circ t\circ\tau_n^F(4))(z)=(a\wedge b)^2.\label{eq:one}
\end{equation}
We have $\tau_n^F(4)(z)=[D,E]\in[J(1),J(3)]$. Its class in $Q_{2,4}(J)$ is nonzero since $\pi_4\circ t$ vanishes on $[J(2),J(2)]$ but takes $[D,E]$ to $(a\wedge b)^2\ne0$. By Proposition~\ref{prop:canonical-comparison} the class maps to a nonzero element of $E_{2,4}$. Thus the class of $z$ has infinite order in the abelianization of $\A(2)$.

For surfaces, the reversal identity~\eqref{eq:revt} implies $\pi_4\circ t=0$ in degree four. The stronger assertion $Q_{2,4}(J_{g,1}^\Sigma)=0$ for $g\ge4$ follows from Sakasai (Theorem~\ref{known:four}).

Up to sign the two words in~\eqref{eq:one} differ by one cyclic shift. For a prescribed set of cuts in degree $m$, two integers govern the relations on words. The smallest input degree $c$ makes $c+1$ the minimum length of an inserted Lie word, leading to truncation of the free Lie algebra at class $c$. The greatest common divisor $h$ determines the subgroup generated by the allowed shifts.
\begin{definition}\label{def:cuts}
For an output degree $m\ge2$ let $\mathscr P\subseteq\{1,\ldots,m-1\}$ be a nonempty set of allowed cut positions. Position $p$ prescribes input degrees $(p,m-p)$. The bracket maps for the cuts at $p$ and $m-p$ have the same image. Define the smallest input degree $c$ and the integer $h$ determining the period by
\[
 c\coloneqq \min_{p\in \mathscr P}\min(p,m-p),\qquad h\coloneqq \gcd(\{m\}\cup\mathscr P).
\]
\end{definition}
Thus $1\le c\le m/2$ and $h$ divides both $m$ and $c$. For $n\ge m+2$ we will show that each bracket image contains $\Ker(t_m)$. This reduces the computation of the joint cokernel to relations among the contracted words.
\begin{citedtheorem}[Satoh, Darn\'e]\label{known:cyc}
For $m\ge2$ and $n\ge m+2$ the following sequence over $\Q$ is exact.
\[
 0\longrightarrow J_n^F(m)\longrightarrow\Der(\LL(H))_m
 \xrightarrow{\operatorname{Tr}^{\mathrm{cyc}}_m}(H^{\otimes m})_{C_m}\longrightarrow0.
\]
\end{citedtheorem}
Satoh \cite[Lem.~3.2, Thm.~3.1]{Sat} identifies the rational cokernel for the lower central series with cyclic words by contraction. Darn\'e \cite[Props.~2.33--2.34, Thm.~2.35]{Darne} proves the integral identification and surjectivity of the comparison to the Andreadakis filtration in this range. For a prescribed cut we need the leading contraction itself, before projection to cyclic words.

Satoh used two auxiliary letters to realize a one-step cyclic difference and to compare choices of root in the lower central series \cite[Lemmas~3.4, 3.7, Props.~3.1--3.2]{Sat}. We will realize cyclic differences of step $p$ and every element of the contraction kernel using only brackets for the cut $p+(m-p)$.
For words $u,v$ of lengths $p,m-p$, the associative commutator is $[u,v]=uv-vu=(1-\rho^p)(uv)$.
Given $w=x_1\cdots x_m$, choose distinct basis letters $r,s$ absent from the word. For $1\le p<m$ put
\[
 D(r)\coloneqq [\cdots[[s,x_1],x_2],\ldots,x_p],\qquad E(s)\coloneqq [\cdots[[r,x_{p+1}],x_{p+2}],\ldots,x_m],
\]
with all other values zero. For a block of length one we take just the first bracket. Reading the same nested brackets as group commutators gives words $v_r,v_s$ avoiding $r,s$, respectively. Thus $D=\tau_n^F(p)(R_r(v_r))$ and $E=\tau_n^F(m-p)(R_s(v_s))$. In $[D,E](s)$ the term beginning with $s$ is $sw$, while in $[D,E](r)$ the term beginning with $r$ is $-r\rho^p w$. Hence
\begin{equation}
 t_{m,\Z}([D,E])=(1-\rho^p)w .\label{eq:cut}
\end{equation}
For $n\ge m+2$ we can choose two roots for every basis word. Taking $p=1$ in~\eqref{eq:cut} without restricting the input degrees gives $t_{m,\Z}(J_n^F(m;\Z))=(1-\rho)T_m(H_{\Z})$. Now restrict the construction to $p\in\mathscr P$. Since $\rho$ has order $m$, the shifts we obtain generate
\[
 \langle\rho^p:p\in\mathscr P\rangle=\langle\rho^h\rangle,
 \qquad h=\gcd(\{m\}\cup\mathscr P).
\]
For instance, the cuts $2+4$ and $3+3$ together generate all rotations of six letters. Applying $1-uv=(1-u)+u(1-v)$ to products of shifts gives
\[
 \sum_{p\in\mathscr P}(1-\rho^p)T_m(H_{\Z})=(1-\rho^h)T_m(H_{\Z}).
\]
Thus for $h=1$ the contractions of the prescribed brackets span all cyclic differences.
For $n\ge m+2$ the following lemma shows that the kernel of contraction is contained in the image of each bracket map. It follows that $[D]\mapsto[t_mD]$ gives an isomorphism
\[
 \frac{J(m)}{\sum_{p\in\mathscr P}[J(p),J(m-p)]}
 \xrightarrow{\ \cong\ }
 \frac{t_m(J(m))}{\sum_{p\in\mathscr P}t_m([J(p),J(m-p)])}.
\]
This holds integrally with $J(j)=J_n^F(j;\Z)$ and $t_{m,\Z}$ throughout. We can therefore compute the cokernel entirely in the tensor algebra.
\begin{lemma}\label{lem:kernel}
If $n\ge m+2$, then for every decomposition $a+b=m$ with $a,b\ge1$ we have
\[
 \Ker\bigl(t_{m,\Z}:H_\Z^*\otimes\LL_{m+1}(H_\Z)\to T_m(H_\Z)\bigr)\subseteq [J_n^F(a;\Z),J_n^F(b;\Z)].
\]
\end{lemma}
\begin{proof}
As the basis letter $i$ and the Lie monomial $v$ of length $m+1$ avoiding $i$ vary, put
\[
 M\coloneqq \sum_{i,v}\ \sum_{A\in\GL(H_{\Z})}\Z\,A(i^*\otimes v)
 \ \subseteq H_{\Z}^*\otimes\LL_{m+1}(H_{\Z}).
\]
Here $i^*$ is the dual basis element corresponding to $i$. We first prove that contraction induces an isomorphism
\[
 (H_{\Z}^*\otimes\LL_{m+1}(H_{\Z}))/M\xrightarrow{\cong} T_m(H_{\Z}).
\]
We then realize the generators of $M$ by brackets for the prescribed pair $(a,b)$. Equivariance of contraction gives $M\subseteq\Ker(t_{m,\Z})$. For the reverse inclusion consider words containing $i$. Suppose $i$ occurs $e>0$ times. We will separate these occurrences, proving
\[
 i^*\otimes v\equiv\sum_{j=1}^e u_j^*\otimes v_j\pmod M,
\]
where $v_j$ is obtained by replacing only the $j$-th occurrence of $i$ by $u_j$. Since $v$ contains at most $m+2-e$ distinct basis letters and $n\ge m+2$, we can choose $e$ distinct basis letters $u_1,\ldots,u_e$ absent from $v$. Replace all occurrences at once to form $w$ and let $s_j$ send $u_j$ to $u_j+i$ and fix the other letters. Since $i^*\otimes w\in M$ and $s_j(i^*)=i^*-u_j^*$, multilinearity gives
\[
 \prod_{j=1}^e(s_j-1)(i^*\otimes w)
 =i^*\otimes v-\sum_{j=1}^e u_j^*\otimes(v_j+v)\in M.
\]
In the term with $u_j^*$, the $j$-th occurrence contributes either $u_j$ or $i$, giving $v_j$ or $v$, respectively. At each other replaced position $k\ne j$, the difference $s_k-1$ forces the contribution $i$. As $u_j^*\otimes v\in M$, the congruence follows.

By Jacobi, a monomial with the root letter occurring just once is a sum of left-normed monomials beginning with that letter. The congruence for $e=1$ shows that the resulting class is independent of the choice of root $u$ outside $x_1,\ldots,x_m$. Thus the inverse is the linear extension from basis words of
\[
 T_m(H_\Z)\longrightarrow (H_\Z^*\otimes\LL_{m+1}(H_\Z))/M,\qquad
 x_1\cdots x_m\longmapsto u^*\otimes[\cdots[[u,x_1],x_2],\ldots,x_m]+M.
\]
Indeed, the only term of the bracket beginning with $u$ is $ux_1\cdots x_m$, with coefficient $1$, and the displayed classes span the quotient.

By Jacobi it suffices to realize $i^*\otimes v$ for $v=[\cdots[[x_1,x_2],x_3],\ldots,x_{m+1}]$ left-normed and avoiding $i$. If there is a basis letter $z$ distinct from $i$ and absent from $v$, define derivations, zero on the remaining generators, by
\[
 D(z)\coloneqq [\cdots[x_1,x_2],\ldots,x_{a+1}],\qquad E(i)\coloneqq [\cdots[z,x_{a+2}],\ldots,x_{m+1}].
\]
Right multiplication of the respective free generators by the corresponding group commutators defines automorphisms since each multiplier avoids the generator being changed. Hence $D\in J_n^F(a;\Z)$ and $E\in J_n^F(b;\Z)$. As $E(D(z))=0$ and $z$ occurs only once in $E(i)$,
\[
 [D,E](i)=D(E(i))=v,\qquad [D,E](y)=0\quad(y\ne i).
\]
If there is no unused letter, $n=m+2$ and the leaves are distinct. Write the initial bracket as an integral sum of terms $[x,l]$ by Jacobi, with $l$ on the other $a$ letters. For each term set $z=x$ in $E$ and take $D(x)=[x,l]$, zero elsewhere. This is the degree-$a$ Johnson value of the partial conjugation $x\mapsto L^{-1}xL$, where $L$ represents $l$ and avoids $x$. Since $x$ is absent from the tail, $[D,E](i)$ is obtained from $E(i)$ by replacing its initial $x$ by $[x,l]$, and $[D,E]$ vanishes on the other generators. Summing recovers $i^*\otimes v$. Integral basis changes lift to free group automorphisms and preserve the bracket image by equivariance, so it contains all of $M$.
\end{proof}

For $n\ge m+2$ and $h=1$, summing~\eqref{eq:cut} gives the entire contraction image $(1-\rho)T_m(H_{\Z})$. By Lemma~\ref{lem:kernel} the image of each allowed bracket contains $\Ker(t_{m,\Z})$. Thus for any such set of cuts
\[
 \sum_{p\in\mathscr P}[J_n^F(p;\Z),J_n^F(m-p;\Z)]=J_n^F(m;\Z).
\]
This argument does not require vanishing of the cyclic trace in degree one.

\subsection{Cokernels of prescribed brackets}
Suppose $h>1$. The differences obtained with two roots need no longer exhaust $(1-\rho)T_m(H)$. By~\eqref{eq:contraction} we must also consider substitutions of Lie words of length at least $c+1$. We work over $\Q$ to identify the quotient by both kinds of relations and then decompose it under cyclic rotation.

\subsubsection{A quotient of the space of cyclic differences}
\begin{definition}\label{def:word-quotient}
For a rational vector space $V$ define the following quotient of the space $(1-\rho)T_m(V)$ of cyclic differences.
\begin{equation}
 W_{m,c,h}(V)\coloneqq
 \frac{(1-\rho)T_m(V)}
 {(1-\rho^h)T_m(V)+(1-\rho)I^{\mathrm{cyc}}_{c+1,m}(V)}.
 \label{eq:W}
\end{equation}
Here $I_{c+1,m}(V)$ is the degree-$m$ part of the two-sided ideal generated by $\LL_{c+1}(V)$ in the tensor algebra, and $I^{\mathrm{cyc}}_{c+1,m}(V)\coloneqq\sum_{j=0}^{m-1}\rho^j I_{c+1,m}(V)$. The superscript denotes the linear span of cyclic translates, taken before passing to any quotient. Since $1-\rho^h=(1-\rho)(1+\cdots+\rho^{h-1})$, the denominator lies in the numerator, with equality for $h=1$.
\end{definition}

Reversal is an anti-automorphism of the tensor algebra. It preserves the two-sided ideal above since it acts by $(-1)^{j-1}$ on
$\LL_j(V)$. As $R\rho R=\rho^{-1}$, it also preserves the cyclic span
of that ideal and the numerator and denominator in~\eqref{eq:W}.
On the quotient $\rho^h=1$. Thus the dihedral group
$\langle\rho,R\mid\rho^h=R^2=1,\ R\rho R=\rho^{-1}\rangle$ of order
$2h$ acts.
The numerator $(1-\rho)T_m(V)$ has no invariant part under rotation.
In the decomposition $\Q[C_h]\cong\bigoplus_{r\mid h}\Q(\zeta_r)$
of the cyclic group algebra, only $r>1$ can therefore contribute.
The cyclotomic fields arise from the cyclic permutation of tensor factors, independently of the conjugation action of $\Aut(F_n)$.

\begin{theorem}[Reduction to cyclic differences]\label{th:words}
Assume $n\ge m+2$. Under the restriction $t_m:J_n^F(m)\to T_m(H)$, the sum $\sum_{p\in \mathscr P}[J_n^F(p),J_n^F(m-p)]$ is the inverse image of
\begin{equation}
 (1-\rho^h)T_m(H)+(1-\rho)I^{\mathrm{cyc}}_{c+1,m}(H).\label{eq:rel}
\end{equation}
Consequently the assignment $[D]\mapsto[t_m(D)]$ induces an isomorphism
\[
 \operatorname{Coker}\left(\bigoplus_{p\in\mathscr P}J_n^F(p)\otimes J_n^F(m-p)
 \xrightarrow{\sum[-,-]}J_n^F(m)\right)\xrightarrow{\cong}W_{m,c,h}(H).
\]
\end{theorem}

\begin{proof}
By Lemma~\ref{lem:kernel} it suffices to compute the contracted image. It contains $(1-\rho_m^h)T_m(H)$ by~\eqref{eq:cut}, where $\rho_j$ is left rotation in length $j$. Work modulo this subspace. For $h=1$ we are done. Otherwise, fix $p\in\mathscr P$ and $D\in J(p), E\in J(m-p)$. The final sum in~\eqref{eq:contraction} vanishes modulo this subspace, since interchanging blocks of lengths $p,m-p$ rotates by a multiple of $h$. For a letter $x$ and a word $u$ of length $m-p-1$ we have
\[
 (D\circ\rho_{m-p})(xu)=D(u)x+uD(x),\qquad
 (\rho_m\circ D)(xu)=D(u)x+\rho_m(D(x)u).
\]
Since $uD(x)=\rho_m^{p+1}(D(x)u)$ and $h\mid p$, this gives $D\circ\rho_{m-p}\equiv\rho_m\circ D$.

Since $h>1$ divides $m-p$, we have $m-p\ge2$. The cyclic trace of $E$ vanishes, so there exists a tensor $v\in T_{m-p}(H)$ such that $t(E)=(1-\rho_{m-p})v$. Then $D(t(E))\equiv(1-\rho_m)D(v)$, with $D(v)\in I_{c+1,m}(H)$ since each insertion is a Lie word of length $p+1\ge c+1$. The same argument applies to $E(t(D))$, proving one inclusion.

Conversely choose a cut with smaller input degree $c$. Let $l\in\LL_{c+1}(H)$ be a Lie monomial and $B$ a word of length $m-c-1$. By multilinearity it suffices to use basis letters in both $l$ and $B$. Choose a basis letter $z$ absent from both and set $D(z)\coloneqq l$ with all other values zero. Read the brackets of $l$ as group commutators to obtain $w\in\Gamma_{c+1}F_n$ with class $l$. Since $w$ avoids $z$, $R_z(w)\in\A(c)$ and $\tau_n^F(c)(R_z(w))=D$. In particular $t_cD=0$. Since $m-c\ge2$ we can use~\eqref{eq:cut} in output degree $m-c$ at position $1$ to prescribe $t(E)=(1-\rho)\rho^j(zB)$ for some $E\in J(m-c)$. Then $t([D,E])\equiv(1-\rho)\rho^j(lB)$. It suffices to take $j=0,\ldots,h-1$, since every $AlB'$ is a cyclic shift of $lB'A$. Lemma~\ref{lem:kernel} now determines the image before contraction as well.
\end{proof}

\subsubsection{Cyclotomic decomposition and Lie algebra homology}
To interpret the cyclic relations we first compare a twisted action with the ordinary adjoint action on the fixed subalgebra.
\begin{lemma}\label{lem:twisted-ce}
Let $\mathfrak g$ be a finite-dimensional positively graded Lie algebra over a field of characteristic zero and $\sigma$ a graded automorphism of finite order. The subscript in $U(\mathfrak g)_\sigma$ specifies the twisted left module structure on $U(\mathfrak g)$,
\[
 \mathfrak g\otimes U(\mathfrak g)_\sigma\longrightarrow U(\mathfrak g)_\sigma,
 \qquad x\otimes u\longmapsto xu-u\sigma(x).
\]
On $\mathfrak g^\sigma\coloneqq\Ker(1-\sigma:\mathfrak g\to\mathfrak g)$ this restricts to the ordinary adjoint action. Inclusion induces an isomorphism preserving internal degree for every $i\ge0$,
\[
 H_i^{\mathrm{Lie}}(\mathfrak g^\sigma;U(\mathfrak g^\sigma)_{\mathrm{ad}})
 \xrightarrow{\cong} H_i^{\mathrm{Lie}}(\mathfrak g;U(\mathfrak g)_\sigma).
\]
\end{lemma}
\begin{proof}
Averaging the powers of $\sigma$ projects onto $\mathfrak g^\sigma$ with kernel $(\mathfrak g^\sigma)^\perp\coloneqq\im(1-\sigma)$. Thus $\mathfrak g=(\mathfrak g^\sigma)^\perp\oplus\mathfrak g^\sigma$. Since the two $\mathfrak g^\sigma$-actions agree on $U(\mathfrak g^\sigma)$, we have a graded $\mathfrak g$-module map
\[
 U(\mathfrak g)\otimes_{U(\mathfrak g^\sigma)}U(\mathfrak g^\sigma)_{\mathrm{ad}}
 \longrightarrow U(\mathfrak g)_\sigma,\qquad u\otimes v\longmapsto u\cdot_\sigma v .
\]
Order a homogeneous basis of $(\mathfrak g^\sigma)^\perp$ before one of $\mathfrak g^\sigma$. By the Poincar\'e--Birkhoff--Witt theorem (PBW), tensor products of the corresponding ordered monomials form a basis of the induced module. Filter by total length. The leading action of $x$ is multiplication by $(1-\sigma)(x)$. Thus the associated graded map on $S(\mathfrak g)$ is induced by the linear automorphism acting by $1-\sigma$ on $(\mathfrak g^\sigma)^\perp$ and by the identity on $\mathfrak g^\sigma$. Hence the original map is an isomorphism. Shapiro's lemma now gives the assertion. Indeed, the right Chevalley--Eilenberg resolution for $\mathfrak g$ remains free over $U(\mathfrak g^\sigma)$ by PBW. Inclusion of the resolution for $\mathfrak g^\sigma$ lifts the identity of the trivial module. Tensoring over $U(\mathfrak g^\sigma)$ with $U(\mathfrak g^\sigma)_{\mathrm{ad}}$ and using the displayed isomorphism gives precisely the inclusion of complexes in the statement.
\end{proof}
\begin{definition}\label{def:fixed-subalgebra}
For $1<r\mid h$ let $\df_{c,r}(V)\coloneqq \bigoplus_{i=1}^{c/r}\LL_{ir}(V)$
be the subalgebra in degrees divisible by $r$ of the free nilpotent Lie
algebra of class $c$ on a rational vector space $V$. Here $\LL_j(V)$ is
the degree-$j$ part of the free Lie algebra, and brackets above degree $c$
are zero. Over $\Q(\zeta_r)$ this is the fixed subalgebra for the
automorphism acting by $\zeta_r^j$ in degree $j$, with $\zeta_r$ a
primitive $r$-th root of unity.
\end{definition}

On the cyclotomic component where $\rho$ acts by $\zeta_r^{-1}$, the insertion relations in~\eqref{eq:W} and their rotations have the same span. We first pass to degree $m$ of the enveloping algebra $T(V)/(\LL_{c+1}(V))$ over $\Q(\zeta_r)$. The images of the relations $(1-\zeta_r\rho)w$ then give the coinvariants of a twisted adjoint action. Lemma~\ref{lem:twisted-ce} compares these with the adjoint coinvariants for the fixed Lie subalgebra.

For any graded Lie algebra $\mathfrak l$ over $\Q$, the adjoint action on $S(\mathfrak l)$ preserves the number $s$ of symmetric factors. Thus in internal degree $m$ we have
\[
 H_0^{\mathrm{Lie}}(\mathfrak l;S(\mathfrak l))_m
 \cong \bigoplus_{s\ge0} H_0^{\mathrm{Lie}}(\mathfrak l;S^s(\mathfrak l))_m .
\]
We abbreviate the left side to $(S(\mathfrak l)_{\mathfrak l})_m$. The subscript $\mathfrak l$ indicates that we take the quotient by the linear span of the elements $x\cdot u$ for $x\in\mathfrak l$ and $u\in S(\mathfrak l)$. This subspace need not be an ideal.
For $s=1$ the coinvariants are $\mathfrak l/[\mathfrak l,\mathfrak l]=H_1^{\mathrm{Lie}}(\mathfrak l;\Q)$. For higher symmetric powers the natural surjection to $S^s(\mathfrak l^{\mathrm{ab}})$ can have a nonzero kernel, as in Proposition~\ref{prop:pieri-four}.

Taking $m=2d$ and $\mathscr P=\{d\}$ will give the last layer of the truncation in Theorem~\ref{th:andreadakis-h1}.
\begin{theorem}[Cyclotomic decomposition of the bracket cokernel]\label{th:fixed}
There is an isomorphism of $\GL(V)$-modules
\begin{equation}
 W_{m,c,h}(V)\ \cong\
 \bigoplus_{\substack{r\mid h\\ r>1}}
 \Q(\zeta_r)\otimes_\Q H_0^{\mathrm{Lie}}(\df_{c,r}(V);S(\df_{c,r}(V)))_m ,
 \label{eq:fixed}
\end{equation}
where $\zeta_r$ is a primitive $r$th root of unity, $\GL(V)$ acts trivially on $\Q(\zeta_r)$, and the field has degree $\varphi(r)$, Euler's totient of $r$. If $c=h$ is prime and $h\mid m$, then $\df_{h,h}(V)=\LL_h(V)$ is abelian, so as $\GL(V)$-modules
\[
 W_{m,h,h}(V)\cong\Q(\zeta_h)\otimes_\Q S^{m/h}(\LL_h(V)).
\]

If $n\ge m+2$, take $V=H$ and compose leading contraction with the quotient map in~\eqref{eq:W} and the isomorphism~\eqref{eq:fixed}. This gives a $\GL(H)$-equivariant surjection
\begin{equation}\label{eq:cut-trace}
 J_n^F(m)\xrightarrow{\,D\mapsto[t_m(D)]\,}W_{m,c,h}(H)
 \xrightarrow{\ \cong\ }
 \bigoplus_{\substack{r\mid h\\r>1}}
 \Q(\zeta_r)\otimes_\Q H_0^{\mathrm{Lie}}(\df_{c,r}(H);S(\df_{c,r}(H)))_m,
\end{equation}
with kernel $\sum_{p\in\mathscr P}[J_n^F(p),J_n^F(m-p)]$.
\end{theorem}

\begin{proof}
It suffices to take $V$ finite-dimensional. Tensor powers, the free Lie algebra and the Chevalley--Eilenberg complexes here commute with filtered colimits of finite-dimensional subspaces, and these colimits are exact. For $h=1$ both sides vanish. Otherwise, imposing $\rho^h=1$ makes the tensor quotient a module over $\Q[C_h]$. The operator $1-\rho$ vanishes on the trivial factor and is invertible on each cyclotomic factor of order $r>1$. Over $\Q(\zeta_r)$ the relation $\rho w=\zeta_r^{-1}w$ selects one eigenspace of this factor. Suppressing scalar extension, we obtain
\[
 T_m(V)\big/\bigl(I_{c+1,m}(V)+(1-\zeta_r\rho)T_m(V)\bigr),
\]
since $I^{\mathrm{cyc}}_{c+1,m}(V)$ and $I_{c+1,m}(V)$ have the same projection to this summand. Let $\mathfrak g$ be the free nilpotent Lie algebra of class $c$ on $V\otimes_{\Q}\Q(\zeta_r)$. On $\mathfrak g$ let the automorphism $\sigma$ multiply degree $j$ by $\zeta_r^j$. On $U(\mathfrak g)=T(V)/(\LL_{c+1}(V))$ use the twisted action $x\cdot u=xu-u\sigma(x)$ of $\mathfrak g$. Our quotient is then $H_0^{\mathrm{Lie}}(\mathfrak g;U(\mathfrak g)_{\sigma})_m$. Indeed, for $x\in V$ and $w=xu$ the relation is $xu-\zeta_r ux=(1-\zeta_r\rho)w=0$. Iterating this identity for a block of length $j$ supplies the factor $\zeta_r^j$ and gives all the twisted relations. We do not assume that $I_{c+1,m}$ itself admits the cyclic shift.

Since $\mathfrak g^\sigma=\df_{c,r}(V)$ after scalar extension to $\Q(\zeta_r)$, we apply the inverse of Lemma~\ref{lem:twisted-ce} in degree zero. Averaging over all orders of the factors gives the adjoint-equivariant PBW symmetrization. Inverting its induced map gives
\[
 H_0^{\mathrm{Lie}}(\mathfrak g;U(\mathfrak g)_\sigma)_m
 \cong H_0^{\mathrm{Lie}}(\mathfrak g^\sigma;U(\mathfrak g^\sigma)_{\mathrm{ad}})_m
 \cong H_0^{\mathrm{Lie}}(\mathfrak g^\sigma;S(\mathfrak g^\sigma))_m .
\]
Roots of the same order form a single Galois orbit and the fixed subalgebra is defined over the rationals. For each $r>1$ we therefore retain one such component and regard it as a $\Q$-space, as in~\eqref{eq:fixed}. Explicitly, send $w\in(1-\rho)T_m(V)$ itself to $H_0^{\mathrm{Lie}}(\mathfrak g;U(\mathfrak g)_\sigma)_m$ above and invert the isomorphisms induced by inclusion and PBW symmetrization. Thus for $w=(1-\rho)v$ the first projection gives $(1-\zeta_r^{-1})[v]$.

All these constructions commute with the action of $\GL(V)$. If $n\ge m+2$ then by Lemma~\ref{lem:kernel} and~\eqref{eq:cut}, $J_n^F(m)$ equals the kernel of the cyclic trace and is $\GL(H)$-invariant. Hence Theorem~\ref{th:words} gives surjectivity and the asserted kernel in~\eqref{eq:cut-trace}.
\end{proof}

Together with Theorem~\ref{th:words}, this proves Theorem~\ref{main:B}.
\subsection{Symmetries and examples of the cokernels}
For the application to surfaces we need to know how reversal acts on the summands in~\eqref{eq:fixed}, since each path on a tree is read in both directions. We also describe the quotient map induced by enlarging the set of cuts.

\begin{proposition}\label{prop:word-structure}
The isomorphism~\eqref{eq:fixed} commutes with every rational linear map $V\to V'$. Each summand indexed by $r$ decomposes further according to the number $s$ of symmetric factors. For $z\in\Q(\zeta_r)$ and an element of internal degree $m$ given by $P_s\in S^s(\df_{c,r}(V))$, we have
\begin{equation}\label{eq:word-dihedral}
 \begin{aligned}
 \rho(z\otimes[P_s])&=\zeta_r^{-1}z\otimes[P_s],\\
 R(z\otimes[P_s])&=\overline z\otimes(-1)^{m-s}[P_s].
 \end{aligned}
\end{equation}
Here $\overline{\zeta_r}=\zeta_r^{-1}$.

Enlarge the set of cuts to $\mathscr P\subseteq\mathscr P'$ and write $c',h'$ for the new minimum degree and period. The surjection $W_{m,c,h}(V)\to W_{m,c',h'}(V)$ induced by the identity vanishes on the summands with $r\nmid h'$. On those with $r\mid h'$ it is induced by the truncation
\[
 \bigoplus_{1\le i\le c/r}\LL_{ir}(V)
 \longrightarrow \bigoplus_{1\le i\le c'/r}\LL_{ir}(V).
\]
The map~\eqref{eq:cut-trace} commutes with this surjection of cokernels and with the usual stabilization by adding a free factor.
\end{proposition}
\begin{proof}
The maps of tensor and free Lie algebras induced by a linear map preserve degrees and commute with $\rho,R$ and $\sigma$, respectively. Thus the diagrams commute for the quotient in~\eqref{eq:W}, the inclusion of complexes above and PBW symmetrization. Since the adjoint action preserves the number of symmetric factors, the decomposition descends to coinvariants.

The action of $\rho$ follows from $w=\zeta_r\rho w$. Since $R\rho=\rho^{-1}R$ and reversal takes Lie words to signed Lie words, reversal preserves the denominator of~\eqref{eq:W} and takes the quotient for $\zeta_r$ to that for $\zeta_r^{-1}$. On a Lie word of degree $j$, the identity $R[x,y]=-[Rx,Ry]$ gives the sign $(-1)^{j-1}$. Reversing the order of factors in a PBW symmetrization leaves the sum unchanged, so for $s$ factors the product of the signs is $(-1)^{m-s}$. Over the rationals interchanging $\zeta_r$ and $\zeta_r^{-1}$ corresponds to conjugation on the coefficient field.

Since $c'\le c$ and $h'\mid h$, the denominator in~\eqref{eq:W} increases. On the summands satisfying the new relation $\rho^{h'}=1$ the remaining quotient map is induced by truncating $\mathfrak g$ through degree $c'$. The truncation map also commutes with $\sigma$, and its restriction to the fixed subalgebra gives the stated map. Finally, under $F_n\hookrightarrow F_n*F_\ell$ extend each automorphism by the identity on $F_\ell$. Its Johnson derivation vanishes on the added generators, so leading contraction commutes with the inclusion of $H^{\otimes m}$. Naturality for arbitrary linear maps here concerns the quotient in~\eqref{eq:W} and its description by Lie algebra homology.
\end{proof}

The cokernel for $3+3$ is $\Q(\zeta_3)\otimes S^2(\LL_3(H))$ for $n\ge8$. Retaining the cyclic action on the two copies, we see that $\rho$ has minimal polynomial $t^2+t+1$. Adding the cut $2+4$ gives $h'=1$, annihilating the entire cokernel.

\subsubsection{Eigenvalues of orders two and four for the cut 4+4}\label{sec:four}
The first composite value of $d$ is $4$. For the cut $4+4$ we have $c=h=4$, so the possible orders are $r=2,4$. The fixed subalgebra $\df_{4,4}(V)=\LL_4(V)$ is abelian, whereas $\df_{4,2}(V)=\Lambda^2V\oplus\LL_4(V)$ is nonabelian for $\dim V\ge3$. In degree eight we determine the kernel of the natural map from the adjoint coinvariants to the symmetric algebra of the abelianization.
Write $\operatorname{ch}$ for the character of a finite-dimensional rational $\GL(V)$-module. For $u\in\GL(V)$, the power sum $p_s(u)\coloneqq\operatorname{tr}(u^s|_V)$ is the sum of the $s$-th powers of the eigenvalues of $u$, counted with multiplicity. For the free Lie algebra we use the Witt character formula
\[
 \operatorname{ch}\LL_j(V)=\frac1j\sum_{s\mid j}\mu(s)p_s^{j/s}.
\]
It follows by taking logarithms in the PBW identity $T(V)\cong S(\LL(V))$ on graded characters and applying M\"obius inversion. We expand in Schur functions, the characters of Schur functors. By the Pieri rule \cite[Prop.~2.1]{Okada}, multiplying by the character of $S^rV$ or $\Lambda^rV$ adds a horizontal or vertical $r$-strip, respectively, omitting diagrams with more than $\dim V$ rows.

For $r=2$, the summand $\LL_4(V)$ is central. Since $\LL_2(V)^{\otimes2}\to V^{\otimes4}$ is injective, the free Lie bracket identifies $\Lambda^2(\Lambda^2V)$ with $[\LL_2(V),\LL_2(V)]$. Apply the Witt formula with $j=4$. For the exterior square use $(f^2-\psi_2f)/2$ with $f=(p_1^2-p_2)/2$, where the Adams operation $\psi_k$ substitutes $p_{ki}$ for $p_i$. Schur expansion gives
\[
 \LL_4(V)\cong\mathbb S_{(3,1)}V\oplus\mathbb S_{(2,1,1)}V,\qquad
 \Lambda^2(\Lambda^2V)\cong\mathbb S_{(2,1,1)}V.
\]
Thus $\df_{4,2}(V)^{\mathrm{ab}}=\df_{4,2}(V)/[\df_{4,2}(V),\df_{4,2}(V)]$ is isomorphic to $\Lambda^2V\oplus\mathbb S_{(3,1)}V$. Since the kernel and quotient of the degree-four projection have no common irreducible summand, there is a unique $\GL(V)$-equivariant section.

Passing to internal degree eight introduces a different kernel. We must determine which classes in the adjoint coinvariants of the symmetric algebra vanish when we abelianize $\df_{4,2}(V)$.
\begin{proposition}[The degree-four bracket and a Pieri map]\label{prop:pieri-four}
For finite-dimensional $V$ give $\df_{4,2}(V)=\Lambda^2V\oplus\LL_4(V)$ the free Lie bracket truncated above degree four. Then there is a natural short exact sequence
\[
 0\to\mathbb S_{(2,1,1)}(\Lambda^2V)\to
 (S(\df_{4,2}(V))_{\df_{4,2}(V)})_8\to S(\df_{4,2}(V)^{\mathrm{ab}})_8\to0.
\]
The left term is the cokernel of the Pieri map
\[
 \begin{aligned}
 \Lambda^2V\otimes S^3(\Lambda^2V)&\longrightarrow
 S^2(\Lambda^2V)\otimes\Lambda^2(\Lambda^2V),\\
 \alpha\otimes\beta^3&\longmapsto3\beta^2\otimes(\alpha\wedge\beta).
 \end{aligned}
\]
\end{proposition}
\begin{proof}
Consider the surjection induced by abelianization
$\bigl(S(\df_{4,2}(V))_{\df_{4,2}(V)}\bigr)_8\to S(\df_{4,2}(V)^{\mathrm{ab}})_8$.
We compute its kernel by the number of symmetric factors. There are no relations in the four-factor part $S^4(\Lambda^2V)$. In the two-factor part $S^2(\LL_4(V))$ the image of the adjoint action is $[\LL_2(V),\LL_2(V)]\LL_4(V)$, giving the quotient $S^2(\mathbb S_{(3,1)}V)$. In the three-factor part $S^2(\Lambda^2V)\otimes\LL_4(V)$, restrict attention to the kernel of abelianization. The relations from the adjoint action form the image of the Pieri map in the statement, since $\alpha\cdot\beta^3=3\beta^2[\alpha,\beta]$.
Here $\alpha,\beta\in\Lambda^2V$, and cubes span the symmetric cube. Apply the hook presentation of the Weyl functor $K_{(2,1,1)}$ in \cite[Ex.~(2.1.17)(h), Prop.~(2.1.18)(a)]{Weyman} to $\Lambda^2V$ with $(p,q)=(2,3)$. Identify divided powers with symmetric powers over $\Q$ by $\beta^{(j)}\mapsto\beta^j$. After swapping the source factors, the defining map sends $\alpha\otimes\beta^3$ to $\beta^2\otimes(\beta\wedge\alpha)$, so our map is $-3$ times that map. Thus the cokernel is naturally isomorphic to $\mathbb S_{(2,1,1)}(\Lambda^2V)$ in characteristic zero.
\end{proof}
The representation on the left need not remain irreducible upon restriction to $\GL(V)$.

Splitting the short exact sequence as $\GL(V)$-modules and adding the contribution of order $4$ gives
\begin{equation}\label{eq:four}
 W_{8,4,4}(V)\cong
 \bigl(S^2(\LL_4(V))\bigr)^{\oplus2}
 \oplus S(\df_{4,2}(V)^{\mathrm{ab}})_8
 \oplus\mathbb S_{(2,1,1)}(\Lambda^2V).
\end{equation}
The last summand comes from brackets within the fixed Lie algebra. For instance, adding to $4+4$ the cut $2+6$ gives $c'=h'=2$. By Proposition~\ref{prop:word-structure} the summand of order $4$ disappears. At order $2$ the truncation sends $\LL_4(V)$ to zero, so the only remaining quotient is $S^4(\Lambda^2V)$.
\subsection{Surjectivity and stopping degrees}
We return to a single cut. For $h>1$ the summand of order $h$ in~\eqref{eq:fixed} detects a nonzero quotient even when the rank is too small for the isomorphism of Theorem~\ref{th:words}.

Assume $h>1$ and let $V$ be a rational vector space of dimension at least two. Project $\df_{c,h}(V)$ onto its lowest degree $\LL_h(V)$. All brackets project to zero, so the induced surjection of symmetric algebras factors through adjoint coinvariants. Taking the $r=h$ summand in~\eqref{eq:fixed} and applying the normalized field trace to $\Q(\zeta_h)$ thus gives a surjection onto $S^{m/h}(\LL_h(V))$. For independent $x,y\in V$ the left-normed bracket $[-,y]^{\circ(h-1)}(x)$ of length $h$ has coefficient $1$ at $xy^{h-1}$, so the target is nonzero.

Now suppose $n\ge4$. Take $V$ to be the span of all basis letters except two, $r$ and $s$. For the coordinate projection $\pi:H\to V$ use $D\mapsto[\pi^{\otimes m}t_m(D)]$. The first inclusion in the proof of Theorem~\ref{th:words} requires no rank bound, so this map vanishes on the prescribed brackets modulo the relations in~\eqref{eq:W}. Since neither $r$ nor $s$ occurs in a basis word of $V$, we may use them as the two roots in~\eqref{eq:cut}. Taking $p=1$ therefore gives a surjection $J(m)/\sum_{p\in \mathscr P}[J(p),J(m-p)]\twoheadrightarrow W_{m,c,h}(V)$.

For a single pair of input degrees we obtain the following criterion.
\begin{theorem}[Surjectivity of a single bracket]\label{th:free}
Let $a,b\ge1$ and $m=a+b$. For free groups of rank $n\ge m+2$,
\[
 [J_n^F(a),J_n^F(b)]=J_n^F(m)\quad\Longleftrightarrow\quad \gcd(a,b)=1 .
\]
When the input degrees are relatively prime, the same range gives equality for the integral Johnson images,
\[
 [J_n^F(a;\Z),J_n^F(b;\Z)]=J_n^F(m;\Z).
\]
Here the left side is the integral span of the bracket values. For input degrees with a common divisor greater than one, surjectivity already fails for $n\ge4$.
\end{theorem}
\begin{proof}
Set $m=a+b$ and $\mathscr P=\{a\}$. Then $h=\gcd(m,a)=\gcd(a,b)$. If $h=1$ and $n\ge m+2$, Section~\ref{sec:cyclic-vanishing} gives integral surjectivity for this single cut, hence rational surjectivity by extension of scalars. If $h>1$, the preceding projection onto $W_{m,c,h}(V)$ gives a nonzero rational quotient for every $n\ge4$.
\end{proof}

More generally, for $n\ge m+2$ the sum of the prescribed bracket images equals $J(m)$ precisely when $h=1$. Indeed, Section~\ref{sec:cyclic-vanishing} gives integral surjectivity in this case, and the projection above gives a nonzero rational cokernel for $h>1$.

For $d\ge2$ we have $\gcd(d,d)=d>1$ whereas $\gcd(d,d+1)=1$. With both input degrees at least $d$, these are the only pairs up to order in degrees $2d$ and $2d+1$, respectively. Thus for $n\ge2d+3$ Theorem~\ref{th:free} gives $s_n^F(d)\coloneqq s_{J_n^F}(d)=2d+1$. At $k=2d+1$ the brackets for the two cuts at $d$ and $d+1$ have the same image. For $2d+1<k\le n-2$ both $d,d+1$ are allowed cut positions, so the criterion just proved gives vanishing of the cokernel. Since the argument only covers $k\le n-2$, we must still control the images of deeper filtration terms in $H_1(\A(d);\Q)$ at fixed $n$.

%% file: paper/andreadakis.tex
\section{Rational abelianizations of terms of the Andreadakis filtration}\label{sec:andreadakis}
The first possible contribution of commutators to the relations in $H_1(\A(d);\Q)$ occurs in degree $2d$. When does truncation at that degree already recover the abelianization?

\begin{theorem}\label{th:andreadakis-h1}
Let $d\ge2$ and write $J=J_n^F$. Give $E_{d,2d}=H_1(\A(d)/\A(2d+1);\Q)$ the filtration induced by the subgroups $\A(k)$.
\begin{enumerate}
\renewcommand{\labelenumi}{(\arabic{enumi})}
\item There is a canonical isomorphism of graded $\Q[\Aut(F_n)]$-modules
\[
 \gr^F E_{d,2d}\cong\bigoplus_{k=d}^{2d-1}J(k)\oplus Q_{d,2d}(J),
 \qquad Q_{d,2d}(J)=J(2d)/[J(d),J(d)].
\]
\item For $n\ge2d+2$ the last layer is nonzero and has the following $\GL(H)$-module decomposition
\begin{equation}\label{eq:intro-aut-final-general}
 Q_{d,2d}(J_n^F)
 \cong\bigoplus_{\substack{r\mid d\\r>1}}
 \mathbb Q(\zeta_r)\otimes_{\mathbb Q}
       H_0^{\mathrm{Lie}}(\df_{d,r}(H);S(\df_{d,r}(H)))_{2d}.
\end{equation}
At depth two, $Q_{2,4}(J)\cong S^2(\Lambda^2 H)$ for every $n\ge4$.
\item If $d=2$ and $n\ge4$, or if $d\ge3$ and $n\ge8d-4$, projection induces an isomorphism of $\Q[\Aut(F_n)]$-modules
\[
 (\pr_{2d+1})_*:H_1(\A(d);\Q)\xrightarrow{\cong}E_{d,2d}.
\]
This identifies $\gr^F H_1(\A(d);\Q)$ with the direct sum in (1). The least $s>d$ for which $(\pr_s)_*$ is an isomorphism is $2d+1$.
\end{enumerate}
\end{theorem}

\begin{proof}[Proof of (1) for all $n$ and of (2) for $n\ge2d+2$]
By Proposition~\ref{prop:canonical-comparison}, the layer in degree $k$ is $Q_{d,k}(J)$ for $d\le k\le2d$. Below $2d$ there are no brackets with both inputs of degree at least $d$. In degree $2d$ the only cut is $d+d$. Theorem~\ref{th:fixed} with $m=2d$ and $\mathscr P=\{d\}$ gives~\eqref{eq:intro-aut-final-general}, and Theorem~\ref{th:free} gives nonvanishing. For $d=2$ only $r=2$ occurs and $\df_{2,2}(H)=\Lambda^2H$ is abelian.
\end{proof}

For (3) we must show that $F^{2d+1}=0$, so that $H_1(\A(d);\Q)\to\varprojlim_k E_{d,k}\to E_{d,2d}$ are both isomorphisms. We do so first for \hyperlink{pf-deep}{$d\ge3$} and then for \hyperlink{pf-two}{$d=2$}. The depth-two argument also proves (2) for $n=4,5$.
\subsection{The lower central series and abelianization at depths three and higher}
For $d\ge3$, Theorem~\ref{th:free} gives surjectivity of the bracket in degree $2d+1$ in the range of Theorem~\ref{th:andreadakis-h1}(3). To propagate it we use generation in degree one for the lower central series, without assuming it for $J$ in all degrees at fixed rank. Inclusion induces
\[
 c_j:\gr^\Gamma_j\IA\otimes\Q\longrightarrow J_n^F(j).
\]
It suffices to show that $c_j$ is an isomorphism for $j\le2d+1$. We can then apply Lemma~\ref{lemma:stop} to the lower central series.

For the comparison we use Dotsenko's divergence. Write $D(X_i)=\sum_a u_{ia}X_a$ with $u_{ia}\in T_j(H)$. Contracting the last letter gives
\[
 \Div_j:\Der(\LL(H))_j\longrightarrow (H^{\otimes j})_{C_j},
 \qquad D\longmapsto\left[\sum_i u_{ii}\right].
\]
Indeed, $\mathrm d[u,v]=u\,\mathrm dv-v\,\mathrm du$ gives the coefficients grouped by final letter in the universal differential \cite[Prop.~3.4, Ex.~3.5]{Dot}. Reversal exchanges first and last letters and acts on $\LL_{j+1}(H)$ by $(-1)^j$. Thus $\Div_j=(-1)^j R\circ\operatorname{Tr}^{\mathrm{cyc}}_j$, with $R$ acting on cyclic words.
\begin{citedtheorem}[Dotsenko]\label{known:dot}
Let $\dim H=n$ and let $\mathfrak s\coloneqq \mathrm{SDer}^+(\LL(H))$ be the Lie algebra of positive derivations of zero divergence. In homological degree $q$ and internal degree $r$ one has
\[
 H_q^{\mathrm{Lie}}(\mathfrak s;\Q)_r=0\qquad(r\ne q,\ n>r+2q).
\]
This is the degreewise estimate in \cite[proof of Cor.~4.21, Ex.~4.22(3), Cor.~4.23]{Dot} for the Lie operad.
\end{citedtheorem}
\begin{lemma}[Rational comparison in a prescribed range]\label{lemma:comparison}
For $j\ge1$ and $n>j+4$, the comparison map $c_j$ is an isomorphism.
\end{lemma}
\begin{proof}
Dotsenko's estimate applies to the divergence kernel. We adjoin all degree-one derivations and use the Hopf formula to reduce injectivity to that of $c_2$, which follows from Pettet \cite[Cor.~1.4]{Pettet}. Fix $w\ge1$ with $n>w+4$ and compare degrees $1\le j\le w$.
To include the whole first Johnson image, put
\[
 \mathfrak e\coloneqq\Der(\LL(H))_1\oplus\mathfrak s_{\ge2}.
\]
Passing to cyclic words in the last-letter analogue of~\eqref{eq:contraction} gives the cocycle identity for divergence. Positive derivations send length-one words to brackets, hence to zero in cyclic words \cite[Prop.~3.4, Ex.~3.5]{Dot}. Thus $\mathfrak e$ is closed under brackets and fits into the exact sequence
\[
 0\longrightarrow\mathfrak s\longrightarrow\mathfrak e
 \xrightarrow{\Div} H\longrightarrow0.
\]
The quotient $\mathfrak e/\mathfrak s\simeq H$ is an abelian Lie algebra concentrated in degree one, and $i\mapsto[x,i]$ for $i\ne x$ gives surjectivity. In degree one the first Johnson homomorphism gives $J(1)=\mathfrak e_1$. Since reversal $R$ on cyclic words is invertible, $\Ker(\Div_j)=\Ker(\operatorname{Tr}^{\mathrm{cyc}}_j)$. For $2\le j\le w$ we have $n\ge j+2$, so Theorem~\ref{known:cyc} gives $J(j)=\Ker(\Div_j)=\mathfrak e_j$. The comparison $c_j$ is surjective in this range \cite[Thm.~5.1]{MassSak}. It remains to prove injectivity.

Use the increasing filtration of the Chevalley--Eilenberg complex given by
\[
 F^p C_i^{\mathrm{CE}}(\mathfrak e;\Q)=\im\left(\Lambda^{i-p}\mathfrak s\otimes\Lambda^p\mathfrak e
 \longrightarrow\Lambda^i\mathfrak e\right)\qquad(0\le p\le i).
\]
The arrow is exterior multiplication. The differential $\partial^{\mathrm{CE}}$ preserves $F^p$. Only brackets of two factors of $\mathfrak s$ preserve the filtration index, so the induced differential is that of $\mathfrak s$. In internal degree $j$ the Hochschild--Serre spectral sequence therefore starts with
\[
 E^1_{p,q}(j)=\Lambda^pH\otimes H_q^{\mathrm{Lie}}(\mathfrak s;\Q)_{j-p}
 \ \Longrightarrow\ H_{p+q}^{\mathrm{Lie}}(\mathfrak e;\Q)_j .
\]
For $p+q=2$ and $3\le j\le w$ these terms vanish by Theorem~\ref{known:dot}.
Indeed, $r=j-p>q$ and $r+2q=j+4-3p\le w+4<n$. For $q=0$ the vanishing also follows directly since $H_0^{\mathrm{Lie}}(\mathfrak s;\Q)$ is concentrated in degree zero. Hence $H_2^{\mathrm{Lie}}(\mathfrak e;\Q)_j=0$. This argument requires no assumption that $H$ acts trivially on $H_q^{\mathrm{Lie}}(\mathfrak s;\Q)$.

Present the subalgebra of $\mathfrak e$ generated in degree one as $\mathfrak f/\mathfrak r$, where $\mathfrak f$ is the free Lie algebra on $J(1)$ and $\mathfrak r_1=0$. Since $\gr^\Gamma\IA\otimes\Q$ is generated in degree one and $c_j$ is surjective, this subalgebra agrees through degree $w$ with $\mathfrak e$, as do their complexes in the same range. The Hopf formula for Lie algebras gives $H_2^{\mathrm{Lie}}(\mathfrak f/\mathfrak r;\Q)_j\cong(\mathfrak r/[\mathfrak f,\mathfrak r])_j=0$ for $3\le j\le w$. Thus all relations in this range are generated by $\mathfrak r_2$.

In particular the quadratic quotient presents this subalgebra through degree $w$. The first Johnson homomorphism identifies $\IA/[\IA,\IA]$ with $J(1)$ after rationalization, and $\Gamma_2\IA=\A(2)$. By Pettet \cite[Thm.~1.3, Cor.~1.4]{Pettet}, $\A(3)/\Gamma_3\IA$ is finite, so $c_2$ is an isomorphism. Thus the quadratic relations already hold in $\gr^\Gamma\IA\otimes\Q$. This gives the first surjection in
\[
 \mathfrak f/(\mathfrak r_2)\twoheadrightarrow \gr^\Gamma\IA\otimes\Q\longrightarrow \bigoplus_{j\ge1}J(j).
\]
Here $(\mathfrak r_2)$ denotes the ideal generated by the quadratic relations and surjectivity of the second arrow is asserted through degree $w$. For $j\le w$, lift any element of $\Ker(c_j)$ through the first surjection. The lift vanishes since the composite is an isomorphism in degree $j$. Thus $c_j$ is injective.
\end{proof}

\begin{proof}[\hypertarget{pf-deep}{Proof} of Theorem~\ref{th:andreadakis-h1}(3) for $d\ge3$]
Put $m\coloneqq 2d+1$. Since $n\ge8d-4$ and $\Gamma_d\IA\subset \A(d)$, Theorem~\ref{known:eh} gives nilpotence of $\IA/[\A(d),\A(d)]$. Since $\gcd(d,d+1)=1$, Theorem~\ref{th:free} gives $[J(d),J(d+1)]=J(m)$.

The bound $n\ge8d-4$ implies $n>m+4$, so Lemma~\ref{lemma:comparison} gives an isomorphism $c_i$ in each degree $1\le i\le m$.
Since $c_m$ is injective and the comparison maps preserve brackets,
\[
 [\gr^\Gamma_d\IA\otimes\Q,\gr^\Gamma_{d+1}\IA\otimes\Q]=\gr^\Gamma_m\IA\otimes\Q.
\]

Since $\gr^\Gamma\IA\otimes\Q$ is generated in degree one, Lemma~\ref{lem:propagate} gives $Q_{d,k}(\gr^\Gamma\IA\otimes\Q)=0$ for every $k\ge m$. The comparison maps $c_i$ for $d\le i\le2d$ therefore induce a natural graded isomorphism
\[
 H_1^{\mathrm{Lie}}((\gr^\Gamma\IA\otimes\Q)_{\ge d};\Q)
 \xrightarrow{\sim}\bigoplus_{k=d}^{2d}Q_{d,k}(J_n^F).
\]
For $J_n^F$ itself Theorem~\ref{th:fixed} gives vanishing only for $2d+1\le k\le n-2$ at fixed rank.
By the nilpotence established above, Lemma~\ref{lemma:stop} with $G=\IA$, $K=\A(d)$ and $s=m$ now shows
that $\Gamma_m\IA$ has zero image in $H_1(\A(d);\Q)$.

By right exactness, the kernel of $H_1(\A(d))\to E_{d,2d}$ is the image of $H_1(\A(m))$ under inclusion. To deduce its vanishing from that for $\Gamma_m\IA$, we show that $\A(m)$ is the isolator of $\Gamma_m\IA$ in $\IA$.

Let $x\in\A(m)$. If $x^a\in\Gamma_i\IA$ with $a>0$ and $i<m$, then its image in $J(i)$ vanishes. By injectivity of $c_i$ the class of $x^a$ in $\Gamma_i\IA/\Gamma_{i+1}\IA$ is torsion, so $x^{aa'}\in\Gamma_{i+1}\IA$ for some positive integer $a'$. Iterating from $i=1$ gives a positive power of $x$ in $\Gamma_m\IA$. The reverse inclusion follows since $\IA/\A(m)$ is torsion-free, its successive Johnson quotients being subgroups of free abelian groups.

Thus $\A(m)$ has zero image in $H_1(\A(d))$, and $(\pr_m)_*:H_1(\A(d))\to E_{d,2d}$ is an isomorphism. It is $\Aut(F_n)$-equivariant since the quotient map commutes with conjugation.

Finally, the left term of~\eqref{seq} is nonzero by Theorem~\ref{th:free} for $d+d$. Since $(\pr_{2d})_*=p_{d,2d}\circ(\pr_m)_*$, the projection at depth $2d$ has nonzero kernel on rational first homology. Every earlier projection factors through this one.
\end{proof}

For $d=3$ we need the comparison only through degree $m=7$. The uniform estimate of Dotsenko \cite[Cor.~4.21]{Dot} requires $n>3m$, hence $n\ge22$. Lemma~\ref{lemma:comparison} requires only $n>m+4=11$, so the nilpotence bound $n\ge20$ suffices in Theorem~\ref{th:andreadakis-h1}(3).
\subsection{The abelianization of the commutator subgroup of $\IA$}\label{sec:second}
For $n\ge4$, Theorem~\ref{known:eh} gives nilpotence of $\IA/[\A(2),\A(2)]$. Thus a power of the augmentation ideal of $\Z[\IA/\A(2)]$ annihilates $H_1(\A(2);\Z)$. Over $\Q$ we determine the first three successive quotients of the augmentation filtration and use two families of brackets to show that the fourth vanishes.

Cohen--Pakianathan, Farb and Kawazumi independently showed that the first Johnson homomorphism gives the integral abelianization of $\IA$ (as recalled by Pettet \cite[Thm.~1.1]{Pettet}, see also \cite[Thm.~6.1]{KawazumiMagnus}). Thus $[\IA,\IA]=\A(2)$. Let $\mathfrak a\coloneqq\Ker(\Q[\IA/\A(2)]\to\Q)$ be the kernel of the augmentation sending each group element to $1$. For $f\in\IA$ and $x\in\A(2)$, the element $(f-1)[x]$ is the class of the group commutator $[f,x]$ in $M\coloneqq H_1(\A(2);\Q)$. Thus the image of $H_1(\Gamma_{j+2}\IA;\Q)$ in $M$ equals $\mathfrak a^jM$. We use the rational Chen Lie algebra of $\IA$, the graded Lie algebra associated to the lower central series of its maximal metabelian quotient. Its degree-$j$ part is
\[
 \mathfrak c_j\coloneqq\gr^\Gamma_j\bigl(\IA/[\A(2),\A(2)]\bigr)\otimes\Q\qquad(j\ge1).
\]
The first Johnson homomorphism and Massey's identification of the graded Alexander invariant \cite[Prop.~5.4, (5.6)]{PSJohnson} give
\[
 \mathfrak c_1\cong H^*\otimes{\textstyle\bigwedge^2}H,\qquad \mathfrak c_{j+2}\cong \mathfrak a^jM/\mathfrak a^{j+1}M\quad(j\ge0).
\]
Pettet \cite[Cor.~1.4]{Pettet} proved that $\A(3)/\Gamma_3\IA$ is finite. As $[\A(2),\A(2)]\subseteq\Gamma_4\IA$, the comparison maps give
\[
 \mathfrak c_2\xrightarrow{\ \cong\ }J(2),\qquad \mathfrak c_3\twoheadrightarrow J(3).
\]
Indeed, a positive power of each element of $\A(3)$ lies in $\Gamma_3\IA$, so triple brackets of degree-one elements span $J(3)$ over $\Q$.

\begin{proof}[\hypertarget{pf-two}{Proof} of Theorem~\ref{th:andreadakis-h1}(2)--(3) for $d=2$]
We first show that $\mathfrak c_3\cong J(3)$ and bound $\dim\mathfrak c_4$ by $\dim S^2(\Lambda^2H)$. For $n\ge9$ apply Lemma~\ref{lemma:comparison} through degree four. It gives the first isomorphism and identifies $\mathfrak c_4$ with $J(4)/[J(2),J(2)]$, since modulo $\Gamma_5\IA$ the classes from $[\A(2),\A(2)]$ span exactly $[J(2),J(2)]$. Theorem~\ref{th:fixed} gives the required dimension.

The degree-one elements act on the derived ideal by commuting operators since their brackets lie in this abelian ideal. Also $\mathfrak c_{j+1}=\mathfrak c_1\cdot\mathfrak c_j$ for $j\ge2$ by generation in degree one. For $4\le n\le8$, Appendix~\ref{app:chen} uses Jacobi to bound $\dim\mathfrak c_3$ by $\dim J(3)$, proving injectivity. With $\mathfrak c_3$ now identified, commutativity gives the bound on $\dim\mathfrak c_4$ in the same appendix.

For all $n\ge4$, $\pi_4\circ t$ kills $[J(2),J(2)]$ by \S\ref{sec:cyclic-vanishing}. Applied to Johnson values on $\Gamma_4\IA$ it thus induces
\[
 \Phi:\mathfrak c_4\longrightarrow S^2(\Lambda^2H),\qquad
 \Phi(D\cdot E)=\pi_4 t([D,E])\quad(D\in\mathfrak c_1,\ E\in J(3)).
\]
Fix a Magnus basis element $v=f\otimes[j,k]$, where $f=i^*$ and $i,j,k$ are basis letters with $j\ne k$. We will span the target by values $\Phi(D\cdot E)$ with $\Phi(v\cdot E)=0$. The choices may depend on $v$.

Write $\partial_f$ for application of $f$ to the first letter and $\partial_y$ for $\partial_{y^*}$ in a specified basis. By~\eqref{eq:contraction}, for $D=\delta\otimes r\in H^*\otimes\LL_2(H)$ and $E=\alpha\otimes L\in H^*\otimes\LL_4(H)$ we have
\[
 t([D,E])=D(\partial_\alpha L)-E(\partial_\delta r)
 +(1-\rho)\bigl((\partial_\alpha r)(\partial_\delta L)\bigr).
\]
In both constructions below $\partial_\alpha L$ is zero or a Lie word, so $\pi_4$ kills the first two terms. Unspecified generator values are zero.

First take any rational two-plane and choose a basis $x,y$ of it with $f(y)=0$. Extend to a basis of $H$ including another letter $s$. Set
\[
 D(y)=[s,x],\qquad E(s)=L=[[[x,y],y],y].
\]
These rational basis changes are allowed since $\mathfrak c_1=H^*\otimes\Lambda^2H$ and $E=[[s^*\otimes[x,y],B],B]$ with $B=s^*\otimes[s,y]$. Now $\partial_y L=-3xy^2+3yxy-y^2x$, so
\[
 \Phi(D\cdot E)=\pi_4(1-\rho)(x\partial_y L)=-2(x\wedge y)^2.
\]
Since $\partial_f L=f(x)y^3$ and $\pi_4$ kills both $uy^3$ and $y^3u$ for every $u\in H$, we obtain $\Phi(v\cdot E)=0$. The squares obtained span the kernel of exterior multiplication $S^2(\Lambda^2H)\to\Lambda^4H$. Indeed, modulo their span, polarization makes any product of two pairs sharing a vector zero, so the product is alternating in all four entries.

Next take four distinct letters of the original basis. Choose $z$ among them outside $\{i,j,k\}$, take $x=i$ if present and name the remaining letters so that the four are $x,p,q,z$. Put
\[
 b=[p,[p,q]],\qquad D(p)=[z,x],\qquad E(z)=L=[z,b].
\]
Here $E=[P,[P,Q]]$ for $P=z^*\otimes[z,p]$ and $Q=z^*\otimes[z,q]$. We have $[v,E]=0$ since $E$ vanishes on $j,k$ and $v$ vanishes on $z,p,q$. As $\partial_p L=-(pq-2qp)z$,
\[
 \Phi(D\cdot E)=-\pi_4(1-\rho)\bigl(x(pq-2qp)z\bigr)
 \longmapsto -6\,x\wedge p\wedge q\wedge z .
\]
Thus the two families span the target and the dimension bound makes $\Phi$ an isomorphism. For each fixed $v$, the resulting generators $D\cdot E$ of $\mathfrak c_4$ satisfy $v\cdot E=0$ by injectivity. Hence
\[
 v\cdot(D\cdot E)=D\cdot(v\cdot E)=0,\qquad
 \mathfrak c_5=\mathfrak c_1\cdot\mathfrak c_4=0.
\]
It follows that $\mathfrak a^3 M=\mathfrak a^4 M$. Iteration and nilpotence give $\mathfrak a^3M=0$, so $M$ has successive quotients $\mathfrak c_2,\mathfrak c_3,\mathfrak c_4$.

Since $\Phi$ factors through $Q_{2,4}(J)$, the map $\pi_4\circ t$ induces a surjection from $Q_{2,4}(J)$ onto $S^2(\Lambda^2H)$. Using~\eqref{seq} and then the augmentation filtration of $M$, we obtain
\[
 \dim E_{2,4}\ \ge\ \dim J(2)+\dim J(3)+\dim S^2({\textstyle\bigwedge^2}H)
 \ =\ \dim M.
\]
Surjectivity of $(\pr_5)_*:M\to E_{2,4}$ forces equality. Thus $(\pr_5)_*$ and the map $Q_{2,4}(J)\to S^2(\Lambda^2H)$ induced by $\pi_4\circ t$ are both isomorphisms. By~\eqref{seq}, $(\pr_5)_*$ identifies the kernel of $(\pr_4)_*$ with the nonzero space $Q_{2,4}(J)$. Thus $5$ is the least truncation index in this case.
\end{proof}
At depth two the conjugation action thus has nilpotency index three, where the index is the least $i\ge1$ with $\mathfrak a^i M=0$. Indeed, $\mathfrak a^2M\cong\mathfrak c_4\cong S^2(\Lambda^2H)$ and $\mathfrak a^3M=0$. Since $\Gamma_4\IA\subseteq\A(4)$, the dimension comparison also gives $\mathfrak a^2M=F^4M$.

\subsection{Characters and dimensions of the abelian quotients}\label{sec:aut-characters}
For $m=6$ and $\mathscr P=\{3\}$ we have $c=h=3$. The fixed Lie algebra $\df_{3,3}(H)=\LL_3(H)$ is abelian, and $[\Q(\zeta_3):\Q]=2$. Thus Theorem~\ref{th:fixed} gives
\[
 Q_{3,6}(J_n^F)\cong \bigl(S^2(\LL_3(H))\bigr)^{\oplus 2}\qquad(n\ge8).
\]
This describes the last layer of $E_{3,6}$.
In degree eight for $n\ge10$ we use
Proposition~\ref{prop:pieri-four} and~\eqref{eq:four}. The splitting
there is $\GL(H)$-equivariant. For the conjugation action we retain
the extensions and write $J=J_n^F$ and $Q_{d,k}=Q_{d,k}(J)$.
To pass from these truncations to the group abelianizations we use the rank bounds in Theorem~\ref{th:andreadakis-h1}(3) and the short exact sequences of \S\ref{par:sections}.
\begin{cor}[Depths three and four for free groups]\label{cor:intro-aut-layers34}
Choosing linear sections gives the following filtered $\Q[\Aut(F_n)]$-module isomorphisms, with the action transported from $E_{d,2d}$.
\[
 \begin{aligned}
 H_1(\mathcal A_n(3);\mathbb Q)
 &\cong J(3)\rtrioplus J(4)\rtrioplus J(5)\rtrioplus Q_{3,6}
  \quad(n\ge20),\\
 H_1(\mathcal A_n(4);\mathbb Q)
 &\cong J(4)\rtrioplus J(5)\rtrioplus J(6)\rtrioplus J(7)\rtrioplus Q_{4,8}
  \quad(n\ge28).
 \end{aligned}
\]
\end{cor}
For $\varphi\in\IA$, the operator $\varphi-1$ sends $F^jE_{d,2d}$ into $F^{j+1}E_{d,2d}$, so $\varphi$ acts trivially on the associated graded. For $d\le j<2d$, the induced map
\[
 F^jE_{d,2d}/F^{j+1}E_{d,2d}\longrightarrow F^{j+1}E_{d,2d}/F^{j+2}E_{d,2d}
\]
corresponds under Proposition~\ref{prop:canonical-comparison} to $[\tau(1)(\varphi),-]:Q_{d,j}(J)\to Q_{d,j+1}(J)$, since $(\varphi-1)[x]$ is represented by the commutator $[\varphi,x]$. For the full action apply~\eqref{eq:full-ad} to $V^\theta_{d,2d}$ and pass to its abelianization (Lemma~\ref{rem:log-image}). For an arbitrary expansion we identify the associated graded of this span with the sum of the Johnson images.

For the layers in Corollary~\ref{cor:intro-aut-layers34}, when $j\ge2$ and $n\ge j+2$, Theorem~\ref{known:cyc} gives
\[
 \operatorname{ch}J(j)=\operatorname{ch}(H^*)\operatorname{ch}\LL_{j+1}(H)
 -\operatorname{ch}\bigl((H^{\otimes j})_{C_j}\bigr).
\]
The Witt formula of \S\ref{sec:four} and cyclic averaging give
\[
 \operatorname{ch}\LL_j(H)=\frac1j\sum_{s\mid j}\mu(s)p_s^{j/s},\qquad
 \operatorname{ch}\bigl((H^{\otimes j})_{C_j}\bigr)
 =\frac1j\sum_{s\mid j}\varphi(s)p_s^{j/s}.
\]
Here $\mu$ is the M\"obius function and $\varphi$ is Euler's totient function. For $\lambda$ of length less than $n$, the dual Pieri rule decomposes $H^*\otimes\mathbb S_\lambda H$ into one nonpolynomial summand $[\lambda;1]_{\GL}$ of last weight $-1$ and one summand for each removable box. Indeed, use $H^*=(\det H)^{-1}\otimes\Lambda^{n-1}H$ and the vertical strip rule. Removing a box acts on Schur functions by $\partial/\partial p_1$, giving
\[
 \frac{\partial}{\partial p_1}\operatorname{ch}\LL_{j+1}(H)=p_1^j.
\]
Thus the polynomial part of the character of $J(j)$ is $p_1^j$ minus the character of cyclic words. The multiplicity of type $[\lambda;1]_{\GL}$ (notation in Appendix~\ref{app:layers}) is the multiplicity in $\LL_{j+1}(H)$ of $\mathbb S_\lambda H$.

\begin{remark}
Enomoto and Satoh \cite[Tables~2--3]{ESFree} give the decompositions of cyclic words and of the Johnson images for the lower central series through degree seven. For $n\ge j+2$ the latter images coincide with $J(j)$ by Darn\'e \cite[Thm.~2.35]{Darne}. To compare two entries with Appendix~\ref{app:layers}, let $\rho$ be a $j$-cycle. For each polynomial type $\lambda$ we subtract the cyclic average of the Specht character $\chi^\lambda$ from its value at the identity, the multiplicity in $H^{\otimes j}$.
\[
\begin{array}{c|c|c|c}
 (j,\lambda)&\bigl(\chi^\lambda(\rho^i)\bigr)_{0\le i<j}
 &\frac1j\sum_{i=0}^{j-1}\chi^\lambda(\rho^i)&J(j)\\ \hline
 (6,31^3)&(10,-1,1,2,1,-1)&2&10-2=8\\
 (7,32^2)&(21,0,0,0,0,0,0)&3&21-3=18
\end{array}
\]
In degree six the printed multiplicities in Tables~2 and~3 are $1$ and $9$, respectively. In degree seven the discrepancy concerns the partition. Table~3 prints $18[32^3]_{\GL}$, whose partition has nine boxes. The seven-box type $(32^2)$ in Table~2 gives the same multiplicity $18$ in the image.
\end{remark}

To expand the final layers $2S^2(\LL_3(H))$ and~\eqref{eq:four} for $d=3,4$, respectively, let $f$ be the character of the argument of a Schur functor. In the outer character replace $p_s$ by $\psi_s f=f(p_s,p_{2s},\ldots)$. We then use $p_{\nu_1}\cdots p_{\nu_\ell}=\sum_{\lambda\vdash|\nu|}\chi^\lambda(\nu)s_\lambda$, where $s_\lambda$ is the Schur function and $\chi^\lambda$ the irreducible symmetric group character. For example, for $j=3$ the polynomial part of the character is $2(p_1^3-p_3)/3$, giving $2[21]_{\GL}$.

Finally, setting $p_s=n$ and $\dim H^*=n$ gives
\[
 \dim J(j)=\frac{n}{j+1}\sum_{s\mid j+1}\mu(s)n^{(j+1)/s}
           -\frac1j\sum_{s\mid j}\varphi(s)n^{j/s}.
\]
Together with~\eqref{eq:intro-aut-final-general} this determines the dimension of $E_{d,2d}$ for $n\ge2d+2$.

\begin{table}[htbp]
\centering
\begin{tabular}{@{}crrl@{}}
\toprule
$d$ & Formula for $Q_{d,2d}$ & $(\pr_{2d+1})_*$ isomorphism & $Q_{d,2d}(J_n^F)$\\
\midrule
2 & $n\ge4$ & $n\ge4$ & $S^2({\textstyle\bigwedge^2} H)$\\
3 & $n\ge8$ & $n\ge20$ & $2S^2(\LL_3(H))$\\
4 & $n\ge10$ & $n\ge28$ &
$2S^2(\LL_4(H))\oplus S(\df_{4,2}(H)^{\mathrm{ab}})_8\oplus\mathbb S_{(2,1,1)}(\Lambda^2H)$\\
5 & $n\ge12$ & $n\ge36$ & $4S^2(\LL_5(H))$\\
\bottomrule
\end{tabular}
\caption{Final layers for free groups and sufficient ranks}\label{tab:top}
\end{table}
At depth four the two summands of $\df_{4,2}(H)^{\mathrm{ab}}\cong\Lambda^2H\oplus\mathbb S_{(3,1)}H$ have internal degrees two and four, respectively. Integer coefficients denote multiplicities in a direct sum.

Table~\ref{tab:top} distinguishes a sufficient rank for our description of the final layer of $E_{d,2d}$ (second column) from a sufficient rank to recover $H_1(\A(d);\Q)$ (third column). For instance, at rank $n=8$ and depth $d=3$, the natural projection induces a surjection
\[
 H_1(\mathcal A_8(3);\Q)\twoheadrightarrow E_{3,6}
 = H_1\bigl(\mathcal A_8(3)/\mathcal A_8(7);\Q\bigr).
\]
The four layers of $E_{3,6}$ are $J(3),J(4),J(5)$ and $Q_{3,6}\cong2S^2(\LL_3(H))$. At rank eight our argument leaves open whether $F^7=\Ker((\pr_7)_*)$ vanishes in $H_1(\mathcal A_8(3);\Q)$. For $n\ge20$, Theorem~\ref{th:andreadakis-h1}(3) gives the isomorphism.

\subsection{Conjugation and passage to outer automorphisms}\label{sec:outer}
Let $\mathfrak a$ be the augmentation ideal of $\Q[\IA]$. For $d\ge3$ and $n\ge8d-4$, Lemma~\ref{lemma:comparison} gives generation in degree one through degree $2d$. Lemma~\ref{lem:finite-action} therefore identifies the augmentation and Johnson filtrations on $E_{d,2d}$, which is $H_1(\A(d);\Q)$ by Theorem~\ref{th:andreadakis-h1}(3).
For $d=2$ and $n\ge4$, put $M=H_1(\A(2);\Q)$. By \S\ref{sec:second}, $\mathfrak a^2M=F^4M$ and $\mathfrak a^3M=F^5M=0$. Moreover $\mathfrak a M\subseteq F^3M$, and both have codimension $\dim J(2)$ by the description of $\mathfrak c_2$. Thus in both ranges
\[
 \mathfrak a^i H_1(\A(d);\Q)=F^{d+i}\qquad(i\ge0).
\]
Since $F^{2d}\ne0$ and $F^{2d+1}=0$, the nilpotency index is $d+1$.

Which layers survive passage to outer automorphisms?
Let $p:\Aut(F_n)\twoheadrightarrow\operatorname{Out}(F_n)$ be the quotient map and put $\mathrm{IO}_n\coloneqq p(\IA)$. The image filtration is the outer Johnson filtration. Indeed, for $j\ge1$,
\[
 \overline{\mathcal A}_n(j)\coloneqq p(\A(j))
 =\Ker\bigl(\operatorname{Out}(F_n)\longrightarrow
             \operatorname{Out}(F_n/\Gamma_{j+1}F_n)\bigr).
\]
The inclusion in the kernel follows from the definition of $\A(j)$. Conversely, lift a class in the kernel to an automorphism of $F_n$. On the nilpotent quotient this automorphism acts by conjugation. Lifting the conjugating element to $F_n$ and composing with the inverse conjugation gives a representative in $\A(j)$. In particular, $\overline{\mathcal A}_n(2)=p([\IA,\IA])=[\mathrm{IO}_n,\mathrm{IO}_n]$.

\begin{cor}\label{cor:outer}
Suppose $d=2$ and $n\ge4$, or $d\ge3$ and $n\ge8d-4$. Inner automorphisms and $p$ induce a natural exact sequence of $\Q[\Aut(F_n)]$-modules
\[
 0\longrightarrow(\Gamma_d F_n/\Gamma_{2d}F_n)\otimes\Q
 \longrightarrow H_1(\A(d);\Q)\xrightarrow{p_*}
 H_1(\overline{\mathcal A}_n(d);\Q)\longrightarrow0.
\]
The action on the last term factors through $\operatorname{Out}(F_n)$. Its filtration has layers
\[
 \gr^F_j H_1(\overline{\mathcal A}_n(d);\Q)\cong
 \begin{cases}
 J_n^F(j)/\ad\LL_j(H)&d\le j<2d,\\
 Q_{d,2d}(J_n^F)&j=2d.
 \end{cases}
\]
For both groups the least truncation index preserving rational first homology is $2d+1$. The conjugation actions of $\IA$ and $\mathrm{IO}_n$, respectively, both have nilpotency index $d+1$.
\end{cor}
\begin{proof}
Write $\operatorname{Ad}(x)$ for conjugation by $x\in F_n$ and $\ad v$ for the derivation $[v,-]$ of the free Lie algebra. Papadima and Suciu \cite[Thm.~2.1, Prop.~3.3, Cor.~9.2]{PSJohnson} give
\[
 \Ker(p)\cap\A(j)=\operatorname{Ad}(\Gamma_j F_n)\qquad(j\ge1),
\]
since $F_n$ is residually nilpotent and its graded Lie ring is centerless. The induced map on rational graded pieces is $v\mapsto\ad v$ by Definition~\ref{def:johnson-map}.
Applying rational abelianization to the exact sequence
\[
 1\longrightarrow\Gamma_d F_n\xrightarrow{\operatorname{Ad}}\A(d)
 \longrightarrow\overline{\mathcal A}_n(d)\longrightarrow1
\]
gives a right exact sequence. We determine the image of $H_1(\Gamma_d F_n;\Q)$ in $H_1(\A(d);\Q)$ and the filtration induced on this image.

In the last degree, all inner derivations map to zero in the bracket cokernel. For $n\ge2d$ we claim that
\[
 \ad\LL_{2d}(H)\subseteq[J(d),J(d)].
\]
Let $X_1,\ldots,X_{2d}$ be basis letters, possibly repeated, and $x_i$ the corresponding free generators. Put $w=[\cdots[x_1,x_2],\ldots,x_d]$ and let $W=[\cdots[X_1,X_2],\ldots,X_d]\in\LL_d(H)$ be its class. If a free generator $r$ is unused, take $R_r([w,x_{d+1}])$ as in \S\ref{sec:cyclic-vanishing}. Otherwise $n=2d$ and all letters are distinct. Take $r=x_{d+1}$ and conjugate only $r$ by $w$, so its image is $wrw^{-1}=[w,r]r$. In either case the automorphism belongs to $\A(d)$ and its degree-$d$ Johnson value $D$ sends the class $R$ of $r$ to $[W,X_{d+1}]$ and vanishes on all other basis letters.
For $v\coloneqq[\cdots[R,X_{d+2}],\ldots,X_{2d}]$ we have $\ad v\in J(d)$, and $R$ does not occur among the last $d-1$ letters. Hence
\[
 [D,\ad v]=\ad(D(v))=\ad\bigl([\cdots[W,X_{d+1}],\ldots,X_{2d}]\bigr).
\]
Such monomials span $\LL_{2d}(H)$.

By Proposition~\ref{prop:canonical-comparison} the image of $\operatorname{Ad}(\Gamma_{2d}F_n)$ in $E_{d,2d}$ is therefore zero. In lower degrees projection to $E_{d,2d-1}$ detects the entire abelian group $\Gamma_dF_n/\Gamma_{2d}F_n$ after tensoring with $\Q$, by the intersection formula above. The group is abelian since $[\Gamma_dF_n,\Gamma_dF_n]\subseteq\Gamma_{2d}F_n$. Moreover the preimage of $F^j$ in this rational group is precisely $(\Gamma_jF_n/\Gamma_{2d}F_n)\otimes\Q$ for $d\le j\le2d$, by the same formula applied modulo $\A(j)$.
By definition of the image filtration, the kernel of
\[
 \A(d)/\A(2d+1)\longrightarrow
 \overline{\mathcal A}_n(d)/\overline{\mathcal A}_n(2d+1)
\]
is the image of $\operatorname{Ad}(\Gamma_dF_n)$. Right exactness of rational abelianization now gives the asserted sequence and layers at this finite stage.

By Theorem~\ref{th:andreadakis-h1}(3) the image of $\A(2d+1)$ in $H_1(\A(d))$ is zero. Its image under $p$ therefore also vanishes in $H_1(\overline{\mathcal A}_n(d))$. Thus projection modulo $\overline{\mathcal A}_n(2d+1)$ preserves rational first homology. The maps are equivariant by naturality. The projection $p$ induces an isomorphism on the degree-$2d$ layers. Since this layer is nonzero by Theorem~\ref{th:andreadakis-h1}(2), the truncation index is minimal.

The image of $\mathfrak a^i H_1(\A(d))$ is the corresponding augmentation power for $\mathrm{IO}_n$, so the nonvanishing of the degree-$2d$ layer gives the same nilpotency index.
\end{proof}

For $n=4$ we obtain $\dim H_1(\overline{\mathcal A}_4(2);\Q)=307-6-20=281$ by subtracting the dimensions of $\LL_2(H)$ and $\LL_3(H)$ from $\dim H_1(\A(2);\Q)=70+216+21=307$ (Appendix~\ref{app:chen}, Table~\ref{tab:chen}, row $n=4$).
Papadima and Suciu \cite[Thms.~1.2, 1.6, 1.7]{PSJohnson} proved finite dimensionality of the rational abelianizations of the commutator subgroups of $\IA$ for $n\ge5$ and of $\mathrm{IO}_n$ for $n\ge4$, and nontriviality of both actions for $n\ge3$. Theorem~\ref{known:eh} implies that these conjugation actions are nilpotent for $n\ge4$, since the second module is a quotient of the first. At depth two Theorem~\ref{th:andreadakis-h1} and Corollary~\ref{cor:outer} answer the rational abelianization question following Gaifullin's Problem~15.1 \cite{Gaif} for both groups when $n\ge4$. The index three answers the rational analogue of the question about these groups raised just after his Question~15.2.

%% file: paper/closed.tex
\section{Brackets in the Johnson Lie algebra of surfaces}\label{sec:closed}
Capping the boundary and forgetting the marked point induce a surjection
\[
 Q_{d,k}(J_{g,1}^\Sigma)\twoheadrightarrow Q_{d,k}(J_g^\Sigma).
\]
For free groups, projection to the outer automorphism group induces an isomorphism on the degree-$2d$ layers in Corollary~\ref{cor:outer}. For surfaces, the kernel can be nonzero already in degree $2d$ (Theorem~\ref{th:allclosed} and its proof). After recalling the depth-two calculation we describe the kernel in terms of point-pushing. We then study the source using reversal of trees.
\subsection{The Johnson kernel at depth two}
Write $\dCM$ for Morita's homomorphism $d$ on the Johnson kernel, the core of the Casson invariant \cite{Morita89}. For its interpretation as a secondary class see \cite[Rem.~1.1 and the preceding discussion]{MSS}. If a separating simple closed curve $\gamma$ cuts off a subsurface of genus $h$ disjoint from the boundary, the Dehn twist along $\gamma$ satisfies $\dCM(T_\gamma)=4h(h-1)$ in Morita's normalization \cite[Thm.~5.3]{Morita89}\cite[Def.~5.5, Prop.~5.8]{Kosuge}.
\begin{knownresult}[Faes--Massuyeau {\cite[Thm.~3.2, Props.~3.3--3.4]{FM}}]
For $g\ge6$ and a symplectic expansion $\theta$ the following map is an isomorphism of $\Q[\M]$-modules.
\[
 H_1(\M(2);\Q)\ \xrightarrow[\cong]{(\dCM)_*\oplus (r^\theta_{[2,4)})_*}
 \Q\oplus\left(\mathcal T_2(H)\oplus\Ker(\operatorname{Tr}_3)\right).
\]
\end{knownresult}
Here $\operatorname{Tr}_3$ is the trace restricted to the symplectic derivations $\mathcal T_3(H)$ via the tree identification.
We use the formulation in \cite[Thm.~6.2, Rem.~6.3]{Kosuge}. In \cite{FM}, Theorem~3.2 gives injectivity, Proposition~3.3 gives equivariance and Proposition~3.4 identifies the image of the second component. The first coordinate can be prescribed independently since $\dCM$ is nonzero on $\M(4)$ by Faes \cite[Thm.~A, (1.1)]{FaesJ4}. The action of $\M$ on $\Q$ is trivial. On the two tree coordinates it is given by the conjugation formula of \S\ref{par:sections} for $\theta$, truncated to degrees two and three. A Torelli element $u$ acts on the tree coordinates by \cite[Lem.~6.4]{Kosuge}
\[
 (x_2,x_3)\longmapsto(x_2,x_3+[\tau_{g,1}(1)(u),x_2]).
\]
By Hain's generation theorem (Theorem~\ref{known:generation} below), the correction terms span $[J_{g,1}^\Sigma(1),J_{g,1}^\Sigma(2)]=J_{g,1}^\Sigma(3)$. By~\eqref{eq:closed-capping}, this space maps onto $J_g^\Sigma(3)$, which is nonzero by \cite[Thm.~A(3), $n=0$]{AsadaNakamura}. Thus the Torelli group acts nontrivially, so the action does not factor through the symplectic group.

We use two results on $J_{g,1}^\Sigma$.
\begin{citedtheorem}[Hain {\cite[Rem.~7.2, Cor.~8.3]{Hain}}]\label{known:generation}
For $g\ge3$, $J_{g,1}^\Sigma$ is generated in degree one.
\end{citedtheorem}
Hain considers the infinitesimal action of the relative completion of the mapping class group on the Malcev Lie algebra of the surface group. By strictness for the weight filtration, the associated graded of the image of this action equals the image of the induced graded action. In positive Johnson degrees Hain identifies the latter image with $J_{g,1}^\Sigma$.
\begin{citedtheorem}[Sakasai]\label{known:four}
\[
  [J_{g,1}^\Sigma(2),J_{g,1}^\Sigma(2)]=J_{g,1}^\Sigma(4)\qquad(g\ge4).
\]
\end{citedtheorem}
Sakasai \cite[Lem.~4.4]{Sakasai} exhibits the summands in the bracket image. By the identification of the degree-four images in \cite[Thm.~4.7]{Sakasai}, their multiplicities agree with those in the target. Faes and Massuyeau \cite{FM} use this equality for the Johnson filtration and pass to the lower central series under the stronger assumption $g\ge6$.
Thus $Q_{2,4}(J_{g,1}^\Sigma)=0$ for $g\ge4$, whereas $Q_{2,4}(J_n^F)\cong S^2(\Lambda^2H)$ for $n\ge4$. We will see how the intersection form constrains the free group calculation through reversal. First we describe the effect of capping.

\subsection{Capping the boundary and forgetting the marked point}

Assume $g\ge3$. Cap the boundary of $\Sigma_{g,1}$ with a disk and mark its center $*$. Write $\mathcal M_{g,\ast}$ for the mapping class group preserving the marked point and $\mathcal M_g$ for the mapping class group of the closed surface after forgetting the point. Put $\pi\coloneqq \pi_1(\Sigma_g,*)$ and define
\[
\begin{aligned}
 \mathcal M_{g,\ast}(r)&\coloneqq \Ker\bigl(\mathcal M_{g,\ast}\longrightarrow
              \Aut(\pi/\Gamma_{r+1}\pi)\bigr),\\
 \mathcal M_g(r)&\coloneqq \Ker\bigl(\mathcal M_g\longrightarrow
              \operatorname{Out}(\pi/\Gamma_{r+1}\pi)\bigr).
\end{aligned}
\]
For the marked and closed groups we likewise take the rationalization of the successive quotients, denoted by $J_{g,\ast}^\Sigma(j)$ and $J_g^\Sigma(j)$. Johnson identifies the first layers for the surface with one boundary component and the closed surface with $\Lambda^3H$ and $\Lambda^3H/(\Omega\wedge H)$, respectively \cite[Thms.~1, 3]{Johnson}. Capping induces $J_{g,1}^\Sigma(1)\cong J_{g,\ast}^\Sigma(1)$ by \cite[Prop.~3.5(ii)]{MSS15}.

For a partition $\lambda$ with at most $g$ rows write $[\lambda]_{\Sp}$ for the irreducible $\Sp(H)$-module of highest weight $\lambda$, with $[0]_{\Sp}$ denoting the trivial module.
For $g\ge4$ the Torelli action on $H_1(\mathcal M_g(2);\mathbb C)$ is unipotent and nontrivial \cite[Thms.~A--B]{DHP}. For $g\ge6$ the same work gives a finite presentation over a symmetric algebra, and \cite[Thm.~1.4]{MSS} gives $H_1(\mathcal M_g(2);\Q)\cong [31^2]_{\Sp}\oplus[2^2]_{\Sp}\oplus\Q$ as a rational vector space.

In the marked case we use the fundamental group of the closed surface.
Write $\tau_{g,\ast}(r)$ for the Johnson homomorphism of the marked surface.
For the closed surface, $\tau_g(r)$ takes values in outer derivations,
since two lifts in $\mathcal M_{g,\ast}(r)$ differ by a point-push
whose Johnson image is an inner derivation. We use $H$ for both spaces under the capping isomorphism $H_1(\Sigma_{g,1};\Q)\cong H_1(\Sigma_g;\Q)$.

Let $\zeta$ be the boundary of the attached disk. The kernel of the capping homomorphism $\mathcal M_{g,1}\to\mathcal M_{g,\ast}$ is generated by $T_\zeta$. By Morita--Sakasai--Suzuki
\cite[Prop.~3.5(i)]{MSS15}, however, this homomorphism restricts to isomorphisms
\[
 \mathcal M_{g,1}(r)\xrightarrow{\ \cong\ }\mathcal M_{g,\ast}(r)
 \qquad(r\ge3).
\]
Since we restrict the same map at each depth, these isomorphisms respect inclusions and commutators. Thus the descriptions of rational abelianizations and cokernels of bracket maps for surfaces with one boundary component also hold for marked surfaces at depths at least three.

Choose the direction of the push along $\gamma\in\pi$ so that it acts by $z\mapsto\gamma z\gamma^{-1}$. At depth $r\ge3$ we have an exact sequence
\[
 1\longrightarrow\Gamma_r\pi\longrightarrow\mathcal M_{g,\ast}(r)
 \longrightarrow\mathcal M_g(r)\longrightarrow1 .
\]
Indeed, Akin \cite[Prop.~5.1 immediately before (3.1)]{Akin} identifies the intersection of the point-pushing subgroup with $\mathcal M_{g,\ast}(r)$ as $\Gamma_r\pi$. A lift of a class in $\mathcal M_g(r)$ acts on $\pi/\Gamma_{r+1}\pi$ by an inner automorphism. Composing with the inverse push gives a lift at depth $r$.
Morita \cite[p.~370]{Morita99} attributes the intersection formula to Asada and Kaneko, who proved its pro-$\ell$ analogue \cite[Props.~2 and A, Added in proof]{AsadaKaneko}.

Comparing the sequences for $r$ and $r+1$ gives kernel $\Gamma_r\pi/\Gamma_{r+1}\pi$ on the successive quotients. To include the lower degrees we must keep track of the tangent direction. The kernel of $\mathcal M_{g,1}\to\mathcal M_g$ is $\pi_1(T^1\Sigma_g)$, and there is an exact sequence of graded Lie algebras
\begin{equation}\label{eq:closed-capping}
0\longrightarrow\gr^\Gamma\pi_1(T^1\Sigma_g)\otimes\Q
 \longrightarrow J_{g,1}^\Sigma\xrightarrow{q_J}J_g^\Sigma\longrightarrow0
\end{equation}
by \cite[proof of Prop.~3.1, diagram (5)]{MSS}. For exactness in genus $g\ge3$, see also Faes, Massuyeau and Sato \cite[proof of Lem.~8.14, diagram (8.14)]{FMS3}. The kernel $\Ker(q_J:J_{g,1}^\Sigma\to J_g^\Sigma)$ is generated in degree one, since the left term is the graded Lie algebra associated to a lower central series. The fiber contributes a central class in degree two, whereas $\Ker(q_J)_r\cong\gr^\Gamma_r\pi\otimes\Q$ for $r\ge3$.
The surface relator $\prod_{i=1}^g[a_i,b_i]$ has initial form $\sum_{i=1}^g[a_i,b_i]$ in the free Lie algebra over $\Z$ on $H_{\Z}$. This element is primitive in degree two since the coefficient of $a_1\wedge b_1$ in $\Lambda^2 H_{\Z}$ is one. By Labute's theorem \cite{Labute}, the graded Lie algebra of $\pi$ over $\Q$ is therefore the free Lie algebra on $H$ modulo the ideal generated by $\sum_{i=1}^g[a_i,b_i]$. See also \cite[Thm.~4.2]{MSS15} for the surface case. We use the character of this Lie algebra below.

Since $q_J:J_{g,1}^\Sigma\twoheadrightarrow J_g^\Sigma$ is a surjection of graded Lie algebras, $q_J(B_{d,k}(J_{g,1}^\Sigma))=B_{d,k}(J_g^\Sigma)$. Thus for $d\ge3,\ k\ge d$ we have the exact sequence
\begin{equation}\label{eq:closed-quotient}
 0\longrightarrow \Ker(q_J)_k/(\Ker(q_J)_k\cap B_{d,k}(J_{g,1}^\Sigma))
 \longrightarrow Q_{d,k}(J_{g,1}^\Sigma)\longrightarrow Q_{d,k}(J_g^\Sigma)
 \longrightarrow0.
\end{equation}
Vanishing of the cokernel for a surface with one boundary component therefore implies vanishing for the closed surface. The multiplicity of each irreducible constituent in the closed-surface cokernel depends on the image of $\Ker(q_J)_k$ in $Q_{d,k}(J_{g,1}^\Sigma)$.

%% file: paper/surface.tex
\subsection{Brackets for a surface with one boundary component}

To determine the cokernel for a closed surface, we first study the cokernel for a surface with one boundary component. Put $J=J_{g,1}^\Sigma$, let $\mathscr P\subset\{1,\ldots,m-1\}$ be a nonempty set of cut positions and take $c,h$ as in Definition~\ref{def:cuts}. As for free groups, we use cyclic differences. On a surface, the two orientations of a path in a tree give two terms related by reversal.

For the chosen symplectic basis put $H^+\coloneqq \langle a_1,\ldots,a_g\rangle$, $H^-\coloneqq \langle b_1,\ldots,b_g\rangle$. The decomposition $H=H^+\oplus H^-$ depends on this choice. The identification $H^-\cong(H^+)^*$ sends $y$ to $\omega(y,-)|_{H^+}$, so $-b_i$ corresponds to $a_i^*$.
We call the subspace on which $\operatorname{diag}(z\,1_{H^+},z^{-1}1_{H^-})$ acts by $z^k$ the subspace of weight $k$. For an irreducible $\Sp(H)$-module of highest weight $\lambda$, the maximal weight for this one-parameter subgroup is the size $|\lambda|\coloneqq\sum_i\lambda_i$ of the partition. By Proposition~\ref{prop:word-structure}, reversal acts on~\eqref{eq:W}. We will use the subspace
\[
 W^-_{m,c,h}(V)\coloneqq\operatorname{Im}\bigl(1-(-1)^m R:W_{m,c,h}(V)\to W_{m,c,h}(V)\bigr).
\]
Over $\Q$ this is the negative eigenspace of signed reversal $(-1)^mR$. It need not be stable under rotation, so we regard it as a $\GL(V)$-module. For our chosen cuts write
\[
 B\coloneqq\sum_{p\in\mathscr P}[J(p),J(m-p)]\subseteq J(m).
\]
The first assertion of the following theorem gives a quotient by restricting the colors to a subspace of $H^+$. The second determines the weight spaces of weights $m+2$ and $m$ using all of $H^+$.

\begin{theorem}\label{th:surface}
Suppose $g\ge4$. Delete two letters from a basis of $H^+$ and let $V$ be the span of the remaining letters. There is a surjection
\[
 J(m)/B\twoheadrightarrow W^-_{m,c,h}(V).
\]
If $g\ge m+2$, then as $\GL(H^+)$-modules
\[
 (J(m)/B)_{m+2}=0,\qquad
 (J(m)/B)_m\cong W^-_{m,c,h}(H^+).
\]
Consequently, for $|\lambda|=m$ the multiplicity of $[\lambda]_{\Sp}$ in $J(m)/B$ equals that of $\mathbb S_\lambda H^+$ in $W^-_{m,c,h}(H^+)$.
\end{theorem}

To transfer the free group calculation to the surface, consider a tree of degree $j$ with just one leaf colored by $H^-$. Rooting there gives a derivation of $\LL(H^+)$, as in the construction of Faes \cite[Rems.~4.3--4.4]{FaesHandlebody}. Conversely, replace the root by the corresponding dual color and sum over all rootings. This gives a map
\[
 \Der(\LL(H^+))_j\longrightarrow\Der_\Omega(\LL(H))_j,\qquad
 D\longmapsto\widetilde D
\]
whose value corresponds to the tensor
\[
 -\sum_{i=1}^g\sum_{s=0}^{j+1}\rho^s\bigl(b_i\otimes D(a_i)\bigr).
\]
Here $\rho$ shifts $j+2$ letters one place to the left. The sum over rootings is symplectic by Jacobi. Conversely, a symplectic derivation of weight $j$ has a cyclically invariant tensor with exactly one dual letter in each term. The terms beginning with that letter determine the tensor and give the restriction to $\LL(H^+)$, with values in $\LL(H^+)$. Thus all rootings give an isomorphism onto weight $j$. Since weights add under brackets and restriction preserves brackets, $[\widetilde D,\widetilde E]=\widetilde{[D,E]}$.

Apply Definition~\ref{def:leading-contraction} separately to $H^+$ and $H$. The resulting leading contractions satisfy
\begin{equation}\label{eq:mirror}
\begin{aligned}
 t_{H^+}&:\Der(\LL(H^+))_j\longrightarrow T_j(H^+),\\
 t_H(\widetilde D)&=(1-(-1)^jR)t_{H^+}(D).
\end{aligned}
\end{equation}
Indeed, $\omega(-b_i,a_i)=1$ and $\omega(a_i,-b_i)=-1$, so we subtract the terms obtained by deleting a final $a_i$ in $D(a_i)$ from those obtained by deleting an initial $a_i$. Reversal acts on Lie words of length $j+1$ by $(-1)^j$.

\begin{proof}[Proof of Theorem~\ref{th:surface}]
Let $\pi:H\to V$ be the projection sending $H^-$ and the two deleted letters to zero. Consider the composite
\[
 J(m)\xrightarrow{t_H}T_m(H)\xrightarrow{\pi^{\otimes m}}T_m(V).
\]
The cyclic trace vanishes on $J(m)$ for $m\ge2$, as observed by Enomoto and Satoh \cite{ES} and recalled in \cite[Rem.~7.4]{MassSak}. Thus the projected contractions lie in $(1-\rho)T_m(V)$. By~\eqref{eq:revt} they belong to the negative eigenspace of $(-1)^mR$. By the first inclusion in the proof of Theorem~\ref{th:words}, $t_H$ takes $B$ into the relations~\eqref{eq:rel} in $T_m(H)$ without any rank hypothesis. Projection preserves these relations. We therefore obtain the asserted map on $J(m)/B$.

For surjectivity, take a basis word $w$ of length $m$ in $V$. Use the deleted letters as $r,s$ in~\eqref{eq:cut} with $p=1$. Each comb is an iterated bracket of degree-one derivations. Let $i,x$ be distinct letters and $v$ a Lie monomial of length at least two avoiding $i$. Set $D_v(i)\coloneqq v$ and $E_x(i)\coloneqq[i,x]$, with all other values zero. Then $[D_v,E_x](i)=[v,x]$ and the other values vanish. Since summing over rootings preserves brackets and the first surface Johnson homomorphism is surjective~\cite[Thm.~1]{Johnson}, both sums over rootings belong to the surface Johnson image. By~\eqref{eq:mirror} the bracket of the two resulting derivations maps to the class of $(1-(-1)^mR)(1-\rho)w$. These classes span the target.

Assume henceforth that $g\ge m+2$. Projecting onto $H^+$ now gives a surjection on weight $m$, since the bracket just constructed has this weight and we can choose two unused letters for each $w$ separately. To determine the kernel we use the free group of rank $g$ with first homology $H^+$. By Theorem~\ref{th:free} for the cuts $1+(j-1)$, its Johnson image through degree $m$ is generated in degree one. Thus all rootings send the prescribed free group brackets into $B$. Rationalizing Lemma~\ref{lem:kernel} gives, for arbitrary derivations,
\begin{equation}\label{eq:root-kernel}
 D\in\Ker\bigl(t_{H^+}:\Der(\LL(H^+))_m\to T_m(H^+)\bigr)
 \quad\Longrightarrow\quad\widetilde D\in B .
\end{equation}

In the algebraic representation $\Der_\Omega(\LL(H))_m$, both $J(m)$ and $B$ are stable under $\Sp(H_\Z)$ by equivariance and the surjection $\M\to\Sp(H_\Z)$. The stabilizer of a subspace is Zariski closed, since the composite from the subspace through the group element to the quotient must vanish. Zariski density therefore gives $\Sp(H)$-stability, and differentiation gives $\mathfrak{sp}(H)$-stability.

The weight-$(m+2)$ subspace of $\Der_\Omega(\LL(H))_m$ is spanned by trees with all leaves colored by basis letters of $H^+$~\cite{FM}. Choose a leaf of color $x$ and root there to obtain $v\in\LL_{m+1}(H^+)$. Choose $a_i$ absent from the remaining $m+1$ leaves. Define $D(a_i)\coloneqq v$ and $D(a_j)\coloneqq0$ for $j\ne i$. Since $v$ contains no $a_i$, $t_{H^+}(D)=0$. By~\eqref{eq:root-kernel}, $\widetilde D\in B$. Its tree replaces $x$ at the chosen leaf by $-b_i$. Choose $A\in\mathfrak{sp}(H)$ vanishing on $H^+$ and sending $-b_i$ to $x$ by prescribing one column of the symmetric block $H^-\to H^+$. Then $A\cdot\widetilde D$ recovers the original tree, which therefore lies in $B$. This proves vanishing in weight $m+2$.

For injectivity in weight $m$, suppose $\widetilde D\in J(m)$ maps to zero in $W^-_{m,c,h}(H^+)$. Write
\[
 u\coloneqq t_{H^+}(D),\qquad
 u=\tfrac12(u-(-1)^mRu)+\tfrac12(u+(-1)^mRu).
\]
It suffices by~\eqref{eq:root-kernel} to find $\widetilde D_\pm\in B$ with $t_{H^+}(D_\pm)=u\pm(-1)^mRu$. By~\eqref{eq:mirror} the difference belongs to~\eqref{eq:rel}. The proof of Theorem~\ref{th:words} realizes every such relation as the contraction of a sum of free group brackets. Taking all rootings gives $\widetilde D_-$.

For the sum, take a basis word $w=x_1\cdots x_m$ and a letter $r$ absent from it. The following comb lies in $B$ by the weight-$(m+2)$ argument. Rooting at the right end gives $[\cdots[[r,x_1],x_2],\ldots,x_m]$.
\[
\begin{tikzpicture}[baseline=0,x=1.05cm,y=.87cm,thick]
\draw (-1,0) node[left] {$r$}--(1.95,0) (2.95,0)--(5.9,0) node[right] {$r$};
\node at (2.45,0) {$\cdots$};
\foreach \x/\i in {0/1,1.35/2,3.55/{m-1},4.9/m}{
 \fill (\x,0) circle (1.6pt);
 \draw (\x,0)--(\x,-.65) node[below] {$x_{\i}$};}
\draw[->,thin] (-.6,.38)--(5.5,.38) node[right] {$w$};
\draw[<-,thin] (-.6,.87) node[left] {$(-1)^m Rw$}--(5.5,.87);
\end{tikzpicture}
\]
Act by the element of $\mathfrak{sp}(H)$ sending $r$ to $r^*$ and all other basis elements to zero. The result in $B$ is the sum of two trees, each with one end changed to $r^*$. Restrict to $\LL(H^+)$ and apply $t_{H^+}$. Reversing the direction of the path reverses the cyclic order at each of the $m$ vertices. The sum of the two contractions is therefore
\begin{equation}
 w+(-1)^mRw .\label{eq:lower}
\end{equation}
Linearity gives $\widetilde D_+$. Now $D-\tfrac12(D_++D_-)$ has zero leading contraction, so~\eqref{eq:root-kernel} gives $\widetilde D-\tfrac12(\widetilde D_++\widetilde D_-)\in B$. Thus $\widetilde D\in B$.

Only weights congruent to $m$ modulo two occur in $H^{\otimes(m+2)}$. Since weight $m+2$ vanishes in the quotient, only constituents of size $m$ contribute to weight $m$. The maximal weight space of $[\lambda]_{\Sp}$ is $\mathbb S_\lambda H^+$, since precisely the negative roots of $\mathfrak{gl}(H^+)$ among the negative roots preserve this weight. This proves the multiplicity assertion.
\end{proof}

\paragraph{Summands surviving reversal}
By~\eqref{eq:word-dihedral}, on the part with $s$ symmetric factors the operator $1-(-1)^mR$ corresponds to $z\mapsto z-(-1)^s\overline z$ on the coefficient field. If $r>2$, both eigenspaces of conjugation over $\Q$ have dimension $\varphi(r)/2$, since multiplication by $\zeta_r-\zeta_r^{-1}$ identifies them. Choosing bases of the appropriate eigenspaces thus gives $\varphi(r)/2$ copies of $(S(\df_{c,r}(V))_{\df_{c,r}(V)})_m$ as a $\GL(V)$-module. For $r=2$ conjugation is the identity, so the image is the sum of the terms with odd $s$. For $g\ge m+2$ this describes the subspace of weight $m$ in the cokernel relative to the Lagrangian decomposition. The multiplicities for smaller partitions require separate arguments.
The eigenspaces are intrinsic for the chosen cyclotomic description, whereas the individual copies depend on the bases.

\begin{cor}\label{cor:reversal}
For $g\ge m+2$ Theorem~\ref{th:surface} identifies the absence of constituents of size $m$ in $J(m)/B$ with the vanishing of $W^-_{m,c,h}(H^+)$. For $\dim V\ge2$,
\[
 W^-_{m,c,h}(V)=0
 \quad\Longleftrightarrow\quad h=1\quad\text{or}\quad h=c=2,\ 4\mid m .
\]
\end{cor}
\begin{proof}
For $h>2$ the summand with $r=h$ is nonzero. Now suppose $h=2$. If $m/2$ is odd, $W^-_{m,c,2}(V)$ contains $S^{m/2}(\LL_2(V))$. If $m/2$ is even and $c\ge4$, truncating $\df_{c,2}(V)$ through degree four and abelianizing gives $\Lambda^2V\oplus\mathbb S_{(3,1)}V$. Since $m/2-1$ is odd, $W^-_{m,c,2}(V)$ surjects onto $S^{m/2-2}(\Lambda^2V)\otimes\mathbb S_{(3,1)}V$. Projection onto two letters shows that $\mathbb S_{(3,1)}V\ne0$. If $m/2$ is even and $c=2$, then $\df_{c,2}(V)=\Lambda^2V$ and the only symmetric degree is $m/2$, so the image is zero.
\end{proof}

\subsection{Brackets of equal degrees and the first exception}

Assume $g\ge4$. By Sakasai's calculation (Theorem~\ref{known:four}) $Q_{2,4}(J)=0$. Hain's generation theorem (Theorem~\ref{known:generation}) and Lemma~\ref{lem:propagate} propagate this vanishing to give
\[
 \sum_{p=2}^{m-2}[J(p),J(m-p)]=J(m)\qquad(m\ge4).
\]

In contrast, for $m=6$ the individual brackets of degrees $2+4$ and $3+3$ have cokernels surjecting onto $S^3({\textstyle\bigwedge^2} V)$ and $S^2(\LL_3(V))$, respectively. Their images sum to the entire target, so each cokernel is spanned by commutators of the other type. For equal input degrees, Sakasai's calculation gives surjectivity at $d=2$. For $d\ge3$, apply Theorem~\ref{th:surface} with the single cut at $d$ in degree $2d$. Since $\df_{d,d}(V)=\LL_d(V)$ is abelian, the summand for primitive $d$th roots gives a nonzero quotient of the cokernel consisting of $\varphi(d)/2$ copies of $S^2(\LL_d(V))$. Thus for $d\ge2$,
\[
 [J(d),J(d)]=J(2d)\quad\Longleftrightarrow\quad d=2 .
\]
For $d\ge3$ the nonvanishing of the degree-$2d$ layer in~\eqref{seq} gives an obstruction to injectivity even when Morita's refinement is combined with $\dCM$.

\begin{cor}[Limits of Morita's refinement for a surface with boundary]\label{cor:border}
Suppose $g\ge4,\ d\ge3$. On $\M(d)$ the homomorphism $\dCM\oplus r^\theta_{[d,2d)}$ fails to detect the entire rational abelianization. In fact the kernel of the induced linear map contains a nonzero subspace coming from $\Gamma_{2d}\mathcal I_{g,1}$.
\end{cor}
\begin{proof}
By Theorem~\ref{known:generation}, $\tau_{g,1}(2d)(\Gamma_{2d}\mathcal I_{g,1})$ spans $J(2d)$ over the rationals. By the failure of surjectivity above, we may therefore choose an element whose image lies outside $[J(d),J(d)]$, say $x\in\Gamma_{2d}\mathcal I_{g,1}\subseteq\M(2d)$. By~\eqref{seq}, the class of $x$ in $H_1(\M(d))$ has nonzero image in $E_{d,2d}$, so it is itself nonzero. But $x\in\M(2d)$ implies $r^\theta_{[d,2d)}(x)=0$, and $x\in\Gamma_3\mathcal I_{g,1}$ implies $\dCM(x)=0$. Indeed, the right-hand side of Morita's commutator formula \cite[Prop.~5.1(iv)]{Morita89} is twice the intersection number of the values of a homomorphism from the Torelli group to $H$. It vanishes if one input is a commutator.
\end{proof}
Of the two maps in \cite[Problem~7.6]{MSS}, this corollary treats the analogue for a surface with one boundary component of the map for the Johnson filtration. Proposition~\ref{prop:closed-words} below shows that the quotients $W^-_{2d,d,d}(V)$ used here also occur for closed surfaces.

\paragraph{Degrees six, eight and ten}
With $V$ as in Theorem~\ref{th:surface}, $\dim V=g-2$. By that theorem and~\eqref{eq:four} the surjections $Q_{d,2d}(J)\twoheadrightarrow W^-_{2d,d,d}(V)$ give the quotients in Table~\ref{tab:signed}, whose dimensions bound the cokernel dimensions from below.
\begin{center}\begin{minipage}{\linewidth}\centering
\captionof{table}{Quotients of $Q_{d,2d}$ from signed reversal}\label{tab:signed}
\begin{tabular}{@{}cl@{}}
\toprule
$d$ & $W^-_{2d,d,d}(V)$\\
\midrule
3 & $S^2(\LL_3(V))$\\
4 & $S^2(\LL_4(V))\oplus\mathbb S_{(2,1,1)}(\Lambda^2V)\oplus(S^2(\Lambda^2V)\otimes\mathbb S_{(3,1)}V)$\\
5 & $2S^2(\LL_5(V))$\\
\bottomrule
\end{tabular}
\end{minipage}\end{center}
\paragraph{Multiplicities for smaller partitions}
For $g\ge m+2$ Theorem~\ref{th:surface} shows that the bracket cokernel contains no irreducible summand indexed by a partition of size $m+2$ and determines the multiplicities of those indexed by partitions of size $m$. For $|\lambda|=m-2,m-4,\ldots$, larger partitions may also contribute to weight $|\lambda|$. For $3+3$ in the stable range, Morita--Sakasai--Suzuki \cite[Table~4]{MSS} give multiplicities $1$ and $3$ for $[2]_{\Sp}$ in ${\textstyle\bigwedge^2}J(3)$ and $J(6)$, respectively. Since the bracket is $\Sp$-equivariant, its image contains at most one copy, leaving at least two in the cokernel. For $2+6$, the equality $W^-_{8,2,2}=0$ rules out constituents of size eight but does not determine the multiplicities for partitions of size at most six. In fact the image multiplicities in Table~\ref{tab:eight-types} give a nonzero cokernel (Appendix~\ref{app:single}).

\subsection{Two cokernels in degree six}\label{sec:six}
The kernel of Morita's refinement on $\M(3)$ is $\M(6)$. To determine the degree-six layer of the rational abelianization of $\M(3)$, we compute $Q_{3,6}=J(6)/[J(3),J(3)]$. We compare the bracket in degrees $3+3$ with the one in degrees $2+4$, which has the same target $J(6)$.

Let $\beta:S\to T$ be an equivariant map of finite-dimensional rational $\Sp(H)$-modules. For an absolutely irreducible module $V$, consider the pullback
\[
 \beta^*\colon\Hom_{\Sp(H)}(T,V)\longrightarrow\Hom_{\Sp(H)}(S,V).
\]
Its image is naturally isomorphic to $\Hom_{\Sp(H)}(\im(\beta),V)$, since every equivariant map $\im(\beta)\to V$ extends to $T$ by complete reducibility and pullback along $S\twoheadrightarrow\im(\beta)$ is injective. Its kernel is $\Hom_{\Sp(H)}(\operatorname{Coker}(\beta),V)$ under pullback along the quotient map. As $\operatorname{End}_{\Sp(H)}(V)=\Q$, the rank and nullity of $\beta^*$ are the multiplicities of $V$ in $\im(\beta)$ and $\operatorname{Coker}(\beta)$, respectively.

Harmonic tensors allow us to determine these multiplicities simultaneously for all partitions of a given size.
\begin{definition}\label{def:harmonic}
Let $\ell$ be the size of the partitions under consideration. Let $c_{ij}$ contract positions $i,j$ in $H^{\otimes\ell}$ using $\omega$. The space of harmonic tensors is
\[
 H^{\langle\ell\rangle}
 \coloneqq \bigcap_{1\le i<j\le\ell}\Ker(c_{ij})\subseteq H^{\otimes\ell},
\]
where for $\ell=0,1$ we take the entire space.
\end{definition}
Weyl's decomposition gives an isomorphism of $\Sp(H)\times\mathfrak S_\ell$-modules
\[
 H^{\langle\ell\rangle}\cong
 \bigoplus_{\substack{\lambda\vdash\ell\\\mathrm{length}(\lambda)\le g}}
 [\lambda]_{\Sp}\otimes S^\lambda.
\]
Thus the multiplicity of the rational Specht module $S^\lambda$ in
$\Hom_{\Sp(H)}(\im(\beta),H^{\langle\ell\rangle})$ is the multiplicity of $[\lambda]_{\Sp}$ in $\im(\beta)$.

For the bracket $\beta:J(a)\otimes J(b)\to J(m)$, where $a+b=m$, we compute the character of this $\mathfrak S_\ell$-module by contractions (Appendix~\ref{app:graphs}). When $a=b$, the bracket factors through $\Lambda^2 J(a)$ with the same image. For $g\ge3$ and $m\ge2$, the bracket in degrees $1+(m-1)$ is surjective by Theorem~\ref{known:generation} and the Jacobi identity. Subtracting the character of $\Hom_{\Sp(H)}([J(a),J(b)],H^{\langle\ell\rangle})$ from that of $\Hom_{\Sp(H)}(J(m),H^{\langle\ell\rangle})$ therefore gives the character of $\Hom_{\Sp(H)}(\operatorname{Coker}(\beta),H^{\langle\ell\rangle})$.

\begin{theorem}
Suppose $g\ge11$.\label{th:six} Then we have the following decompositions.
\begin{align*}
 \frac{J(6)}{[J(2),J(4)]}
 &\cong [3^2]_{\Sp}\oplus[2^21^2]_{\Sp}\oplus[1^6]_{\Sp}\\
 &\qquad{}\oplus 2[2^2]_{\Sp}\oplus2[1^4]_{\Sp}\oplus2[1^2]_{\Sp}\oplus2[0]_{\Sp},\\[3pt]
 \frac{J(6)}{[J(3),J(3)]}
 &\cong [42]_{\Sp}\oplus[321]_{\Sp}\oplus[31^3]_{\Sp}\oplus[2^3]_{\Sp}\\
 &\qquad{}\oplus 2[31]_{\Sp}\oplus2[2^2]_{\Sp}\oplus2[21^2]_{\Sp}\oplus2[2]_{\Sp}\oplus[1^2]_{\Sp}.
\end{align*}
\end{theorem}

\begin{proof}
For size six, Theorem~\ref{th:surface} reduces the calculation to the Schur expansions of $S^3(\Lambda^2H^+)$ and $S^2(\LL_3(H^+))$, respectively. Use $p_j(u)=\operatorname{tr}(u^j|_{H^+})$ for $u\in\GL(H^+)$ as in \S\ref{sec:aut-characters}. The characters of the two inner functors are $(p_1^2-p_2)/2$ and $(p_1^3-p_3)/3$. To these characters $f$ apply the symmetric cube and square formulas $(f^3+3f\psi_2 f+2\psi_3 f)/6$ and $(f^2+\psi_2 f)/2$, respectively, with $\psi_k(p_i)=p_{ki}$.

For sizes $0,2,4$ subtract the row of each cut in Table~\ref{tab:six} from that of $1+5$. In size four, for instance, the difference for $3+3$ is $(0,2,2,2,0)$ in the order of Appendix~\ref{app:six}. Since $Q_{2,6}(J)=0$, we have $[J(2),J(4)]+[J(3),J(3)]=J(6)$.
\end{proof}

\subsection{The third term and the characters of the Johnson images}\label{sec:seven}
At depth three the only allowed pair in degree seven is $3+4$, up to order. By Lemma~\ref{lem:parity} the image of this bracket determines the last layer of $E_{3,7}=H_1(\M(3)/\M(8);\Q)$.
\begin{theorem}\label{th:seven}
If $g\ge13$, then in $H_1(\M(3)/\M(8))$ the layers in degrees three through five are $J(3),J(4),J(5)$, the layer in degree six is the second cokernel in Theorem~\ref{th:six} and the layer in degree seven is
\[
 J(7)/[J(3),J(4)]\cong [31^2]_{\Sp}\oplus 2[3]_{\Sp}.
\]
\end{theorem}
\begin{proof}
The description of the layers follows from~\eqref{seq} and Lemma~\ref{lem:parity}. The summands indexed by partitions of sizes nine and seven in the degree-seven cokernel vanish by Theorem~\ref{th:surface}, since $\gcd(3,4)=1$ gives $W_{7,3,1}=0$. The difference of the last two columns of Table~\ref{tab:seven} gives one copy of $[31^2]_{\Sp}$ and two copies of $[3]_{\Sp}$. No constituent indexed by a partition of size one occurs.
\end{proof}
For free groups of rank $n\ge9$ the cut $3+4$ is surjective by Theorem~\ref{th:free}. For surfaces the same bracket has nonzero cokernel for $g\ge13$, although the degrees are coprime. Hence $s_{g,1}^\Sigma(3)\ge8$ by Lemma~\ref{lem:propagate}.

For higher degrees we can often avoid computing the entire target by contractions. We now obtain its character from the lower central series. Write $\mathcal I_g=\mathcal M_g(1)$. The natural map
\begin{equation}\label{eq:closed-hain}
 \gr^\Gamma_r\mathcal I_g\otimes\Q
 \longrightarrow J_g^\Sigma(r)
\end{equation}
is onto for $g\ge3$ by Theorem~\ref{known:generation} and~\eqref{eq:closed-capping}, since brackets of the generators lift to iterated commutators \cite[Cor.~8.3]{Hain} \cite{MSS}. Morita, Sakasai and Suzuki proved the isomorphism in degrees four through six in the stable range and conjectured it outside degree two \cite[Thm.~1.2, Conj.~1.8]{MSS}.
\begin{lemma}\label{lem:closed-comparison}
For $3\le j\le g/3$ the natural surjection $\gr^\Gamma_j\mathcal I_g\otimes\Q\to J_g^\Sigma(j)$ in~\eqref{eq:closed-hain} is an isomorphism.
\end{lemma}
\begin{proof}
For a surface with one boundary component, consider the composite through the graded Lie algebra $U$ of the introduction,
\[
 \gr^\Gamma_j\mathcal I_{g,1}\otimes\Q
 \twoheadrightarrow U_j\xrightarrow{p_j^U}J_{g,1}^\Sigma(j),
 \qquad U_j=\gr^W_{-j}\mathfrak u.
\]
By Hain's central extension the kernel of the first map is concentrated in degree two \cite[Thms.~3.4, 4.10]{Hain97} \cite[Thm.~5.7]{Hain}. The second map $p_j^U$ is induced by the action on the Lie algebra of the surface group \cite[(7.4)--(7.5)]{Hain}. The composite agrees with the Johnson map on degree-one generators \cite[Thm.~1]{Johnson}, hence in every degree. Its image is all of $J_{g,1}^\Sigma(j)$ by Theorem~\ref{known:generation}. Building on the work of Felder, Naef and Willwacher \cite{FNW}, Naef and Willwacher \cite[footnote~1, Thm.~1, Cor.~7]{NW} proved that $p_j^U$ is injective for $1\le j\le g/3$. Thus the composite is an isomorphism for $3\le j\le g/3$.

For $g\ge3$, capping induces an isomorphism between the kernels of the two comparison maps for the surface with one boundary component and the closed surface \cite[Prop.~3.1]{MSS}, using the exactness in~\eqref{eq:closed-capping}. Hence~\eqref{eq:closed-hain} is injective in the same range.
\end{proof}

Write $\operatorname{ch}$ for the $\Sp(H)$-character. For $3\le j\le g/3$, the capping sequence~\eqref{eq:closed-capping} and Lemma~\ref{lem:closed-comparison} give
\[
 \operatorname{ch}J(j)=\operatorname{ch}(\gr^\Gamma_j\mathcal I_g\otimes\Q)+\operatorname{ch}(\Ker(q_J)_j).
\]
For the first term on the right we use the stable character formula of Garoufalidis and Getzler \cite[Thm.~1.3]{GG}. Their tables for the closed Torelli Lie algebra \cite{GGdata} extend through weight twelve. In particular, Appendix~\ref{sec:12} uses weight twelve with $g\ge36$.

To compute the character in weight $j$, the Koszul identity in the proof of that formula is needed only through weight $j$. Kupers and Randal-Williams \cite[Thm.~3.3]{KRW} prove Koszulness in this range since $3j\le g$. To see why the stable multiplicities apply, consider first the quadratic dual for one boundary component.
In weight $i\le j$ its model is supported on sets of size at most
$3i\le g$, so realization gives the stable multiplicities
\cite[Lem.~4.17, Thm.~4.25 and proof of Prop.~4.26]{KRW}.
Koszul duality and the Poincar\'e--Birkhoff--Witt theorem therefore give
the stable character of $\gr^\Gamma_j\mathcal I_{g,1}\otimes\Q$, since all products in weight $j$ have
tensor degree at most $3j$. Subtracting the stable character of $\Ker(q_J)_j$
then gives the closed case.

For $\Ker(q_J)_j$ we use the character formula for the surface group
\cite[Thm.~4.3(ii), Rem.~4.4]{MSS15}. The following coefficient
formula is due to Filip \cite[Prop.~3.4, (4.3), Prop.~4.2]{Filip}.
For $u\in\Sp(H)$ put $p_s(u)=\operatorname{tr}(u^s\mid H)$. With
$\mu$ the Möbius function we have
\[
 \operatorname{ch}(\Ker(q_J)_j)(u)
 =\sum_{s\mid j}\frac{\mu(s)}s
 [t^{j/s}]\log\frac{1}{1-p_s(u)t+t^2}.
\]
This formula for $\Ker(q_J)_j$ itself holds for $g\ge3$ and $j\ge3$ without
the condition $g\ge3j$. Here $[t^a]$ extracts the coefficient of $t^a$
in a formal power series.

In Filip's notation take $N=j$ and $d=j/s$, so $d/N=1/s$. The identity extends from the integral symplectic group by Zariski density. The restriction $j\ge3$ excludes the contribution of the fiber of the unit tangent bundle in degree two.

To compute multiplicities, expand power sums in Schur functions using symmetric group characters and restrict to $\Sp(H)$. For example, $\operatorname{ch}(\Ker(q_J)_3)=(p_1^3-p_3)/3-p_1$ gives $\Ker(q_J)_3\cong[21]_{\Sp}$ by subtracting $H$ from the restriction of $\mathbb S_{(2,1)}H$. Adding this to $[31^2]_{\Sp}$ gives $J(3)$. We use the same procedure through degree seven in Appendix~\ref{app:layers}.

%% file: paper/stopping.tex
\section{Stopping degrees for surfaces}\label{sec:stopping}
Write $J=J_{g,1}^\Sigma$ and $Q_{d,k}=Q_{d,k}(J)$. For fixed $g\ge3$ and $d$, Theorem~\ref{known:generation} and Lemma~\ref{lem:propagate} give
\[
 Q_{d,k}=0\quad\Longrightarrow\quad Q_{d,k+1}=0\qquad(k\ge d).
\]
For $d\ge3$ and $s\ge2d$ with $Q_{d,s}=0$, Theorem~\ref{th:group} gives $H_1(\M(d);\Q)\cong\Q\oplus E_{d,s-1}$ provided $g\ge\max\{8d-4,3s\}$. Here we obtain upper bounds for the stopping degree (Theorem~\ref{th:bound} and Corollary~\ref{cor:general}). Once $Q_{d,s}=0$ is known for $s>2d$, the implication above shows that $s$ is minimal if and only if $Q_{d,s-1}\ne0$.

\subsection{Finiteness at fixed genus}
To compare $B_{d,k}(L)$ and $B_{d+1,k}(L)$, we study the action of $L(d)$ on the abelianization of the Lie ideal $L_{\ge d+1}$.
Indeed, for $k\ge2d$ we have
\[
 B_{d,k}(L)=B_{d+1,k}(L)+[L(d),L(k-d)],
\]
where an empty sum is zero.
The following implication proves the fixed-genus assertion of Theorem~\ref{main:E}.
\begin{proposition}\label{prop:finite-stop}
Let $L=\bigoplus_{j\ge1}L(j)$ be a positively graded rational Lie algebra generated by the finite-dimensional space $L(1)$. For $d\ge2$, if $s_L(d)<\infty$ then $s_L(d+1)<\infty$. In particular, at each fixed genus $g\ge4$ and for every $d\ge2$ we have $s_{g,1}^\Sigma(d)<\infty$.
\end{proposition}
\begin{proof}
We prove that the graded vector space
\[
 M\coloneqq\frac{L_{\ge d+1}}{[L_{\ge d+1},L_{\ge d+1}]},
 \qquad M_k=Q_{d+1,k}(L)\quad(k\ge d+1)
\]
is finite-dimensional over $\Q$. This will force $M_k=0$ for all sufficiently large $k$.

First, the adjoint action of $L$ descends to $M$, since $L_{\ge d+1}$ is an ideal and its derived algebra is also an ideal by Jacobi. For $x,y\in L_{\ge d+1}$ the class of $[x,y]$ in $M$ vanishes. Hence the action factors through $L/L_{\ge d+1}$, where the image of $L(d)$ is central by degree. Its commuting operators make $M$ a module over $S(L(d))$.

Put $m\coloneqq\max\{s_L(d),2d+1\}$. For $k\ge m$, generation in degree one and Lemma~\ref{lem:propagate} give $L(k)=B_{d,k}(L)$. Since $B_{d+1,k}(L)$ maps to zero in $M$, the image of $[L(d),L(k-d)]$ spans $M_k$. As $k-d\ge d+1$,
\[
 M_k=L(d)\cdot M_{k-d}.
\]
Thus $\bigoplus_{d+1\le k<m}M_k$ generates $M$ over $S(L(d))$. Each $L(k)$ is finite-dimensional because $L(1)$ is finite-dimensional and generates $L$. This proves finite generation over the symmetric algebra.

To prove finite dimensionality over $\Q$, we determine the support after extending scalars to $\overline{\Q}$. At a nonzero closed point $\chi\in L(d)^*\otimes\overline{\Q}$ consider the finite-dimensional fiber
\[
 M_\chi\coloneqq M\otimes_{S(L(d)),\chi}\overline{\Q}.
\]
Centrality implies that $L/L_{\ge d+1}$ acts by $S(L(d))$-linear maps, hence acts on this fiber. Choose $z\in L(d)$ with $\chi(z)\ne0$. Since $d\ge2$ and $L$ is generated in degree one, $z$ is a sum of brackets. Its action therefore has trace zero. But it acts as $\chi(z)$ times the identity, so $\chi(z)\dim M_\chi=0$ and $M_\chi=0$.

By Nakayama's lemma no nonzero closed point belongs to the support. By Hilbert's Nullstellensatz the radical of the annihilator after scalar extension contains the ideal of the origin. This ideal is finitely generated, so some power annihilates the extended module. By faithful flatness the same power of $S(L(d))_+$ annihilates $M$. Thus $M$ is finitely generated over a finite-dimensional quotient of $S(L(d))$ and is finite-dimensional over $\Q$.

For $g\ge4$ apply this implication to $J$ by Theorem~\ref{known:generation}. Induction on the depth starts with $s_{g,1}^\Sigma(2)=4$ by Theorem~\ref{known:four}.
\end{proof}
Thus at fixed $g\ge4$ the inverse system of abelianizations stabilizes for every $d\ge2$. Indeed, once $Q_{d,k}=0$ for $k\ge2d$, Proposition~\ref{prop:canonical-comparison} gives $F^k=F^{k+1}$, and vanishing propagates.

\subsection{A uniform bound from the number of available leaves}\label{sec:bound}
The support argument gives no uniform exponent as the genus varies. The following bound depends only on the depth.
\begin{theorem}\label{th:bound}
Let $d\ge2$ and put $K(d)=d+(d-1)(d+2)+1=d^2+2d-1$. If $g\ge2K(d)+1$ then $s_{g,1}^\Sigma(d)\le K(d)$.
\end{theorem}
To prove $Q_{d,K(d)}=0$, we reduce by generation in degree one and Jacobi to right-normed words in tripods. The innermost $d$ tripods give a class $m\in Q_{d,d}$. Reordering the adjoint action accounts for the factor $d-1$ (Lemma~\ref{lem:order}). Using Lemma~\ref{lem:pair}, we bound the number of indices $i$ with $x_i m\ne0$ by counting the inner leaves available for pairing with outer tripods.

\subsubsection{Reordering the action} Consider the value of the inner word in the abelianization of the Lie ideal $J_{\ge d}$, namely $M\coloneqq J_{\ge d}/[J_{\ge d},J_{\ge d}]$. Its part of degree $k$ is $Q_{d,k}$. As in the preceding proof, $\mathfrak q\coloneqq J/J_{\ge d}$ acts by
\[
 (x+J_{\ge d})\cdot\bar y=\overline{[x,y]}
 \qquad(x\in J,\ y\in J_{\ge d}).
\]
Thus every iterated bracket of at least $d$ degree-one elements acts trivially. We seek a necessary condition for a product of shorter brackets to act nontrivially.
\begin{lemma}\label{lem:order}
Let $m\in M_d$ and $x_1,\ldots,x_n\in J(1)$. If $x_i m\ne0$ holds for exactly $r$ indices, then $n>(d-1)r$ implies $x_1\cdots x_n m=0$.
\end{lemma}
\begin{proof}
The elements annihilating $m$ form a Lie subalgebra. Write the operator product $x_1\cdots x_n$ as a product of Lie words acting on $M$, starting with the one-letter words $x_i$. If all letters of a factor $u$ annihilate $m$, commute $u$ successively with the factors to its right using $uv=vu+[u,v]$. The term ending in $u$ annihilates $m$. Each bracket term created in the process has one fewer factor. By induction on the number of factors, only terms in which every factor contains at least one letter acting nontrivially on $m$ remain. Each index $i$ occurs exactly once in every term, so there are at most $r$ factors. A factor of length at least $d$ vanishes in $\mathfrak q$. Thus $x_1\cdots x_nm\ne0$ requires $n\le(d-1)r$.
\end{proof}

\subsubsection{Testing by complete pairings}
We represent $J(1)=\Lambda^3H$ by the tripods of \S\ref{sec:filtration}.
We have an inclusion of $J(k)$ in $H\otimes\LL_{k+1}(H)\subset H^{\otimes(k+2)}$. Two words have zero bracket if the color of each leaf of one word is orthogonal to the colors of all leaves of the other. Indeed, every term in the composition of derivations contracts at least one leaf of the other word. We reduce to substitutions in which each leaf has nonzero intersection with at most one other leaf.
Fix a bracket word in $k$ tripods. It defines an $\Sp(H)$-equivariant map $\beta:H^{\otimes3k}\to Q_{d,k}$. Since $Q_{d,k}$ is a subquotient of $H^{\otimes(k+2)}$, complete reducibility gives an equivariant embedding $\iota:Q_{d,k}\hookrightarrow H^{\otimes(k+2)}$. By injectivity and nondegeneracy, $\beta=0$ if and only if the following invariant form vanishes identically.
\[
 H^{\otimes3k}\otimes H^{\otimes(k+2)}
 \xrightarrow{(\iota\beta)\otimes1}
 H^{\otimes(k+2)}\otimes H^{\otimes(k+2)}
 \xrightarrow{\omega^{\otimes(k+2)}}\Q .
\]
Let $\dim H=2g$. By the symplectic first fundamental theorem \cite[Cor.~4.2, Thms.~4.6 and 4.8(1)]{LZ}, the invariant linear forms on $H^{\otimes 2r}$ are spanned by the following products, indexed by pair partitions $P$ of $\{1,\ldots,2r\}$.
\begin{equation}\label{eq:fft-pairs}
 C_P(v_1,\ldots,v_{2r})\coloneqq \prod_{\{i,j\}\in P,\ i<j}\omega(v_i,v_j).
\end{equation}
Spanning holds in every genus. If $g\ge r$, assigning a distinct symplectic pair to each pair of positions isolates one coefficient at a time, proving independence. In odd tensor degree $-1_H$ forces every invariant form to vanish. These statements over $\Q$ also follow by scalar extension since all the displayed forms are rational.
\begin{lemma}\label{lem:pair}
Assume $g\ge2k+1$. We call the basis pair $a_i,b_i$ the $i$th handle. To show that a fixed bracket word in $k$ tripods vanishes in $Q_{d,k}$, it suffices to test substitutions in which each handle occurs at most twice among the $3k$ input leaves, and two occurrences consist of one each of $a_i,b_i$.
Call a leaf whose handle occurs only once among the inputs a \emph{free leaf}. If every word vanishes on all these inputs with more than $b$ free leaves, then every type in $Q_{d,k}$ has size at most $b$.
\end{lemma}
\begin{proof}
Apply~\eqref{eq:fft-pairs} to the form above with $2r=4k+2$. For each pairing assign a distinct symplectic pair to each of its $2k+1$ pairs of positions, including the test positions. The first $3k$ inputs satisfy the stated condition. If the word vanishes on all these inputs, the isolated coefficient is zero for every pairing. Thus the form vanishes and $\beta=0$.

More generally, if $h$ pairs join inputs to test positions then the isolating substitution has exactly $h$ free leaves. Thus all coefficients with $h>b$ vanish under the second hypothesis. The other terms insert copies of the invariant tensor $\Omega$ at test positions paired with one another. Their images therefore lie in a sum of images of $H^{\otimes h}$ with $h\le b$. The words span $Q_{d,k}$, proving the size bound.
\end{proof}

\begin{proof}[Proof of Theorem~\ref{th:bound}]
By generation in degree one and Jacobi it suffices to test right-normed words. Since $g\ge2K(d)+1$, we may use the substitutions of Lemma~\ref{lem:pair}. Write the value in $M$ as $x_1\cdots x_n m$, where $m\in M_d=Q_{d,d}$ is the value of the innermost $d$ tripods and $n=K(d)-d$. We count the indices $i$ for which $x_i m\ne0$.
If $m=0$ we are done. Otherwise the graph joining inner tripods by paired leaves is connected, since each bracket requires a pair between its two subwords. At least $d-1$ pairs are internal, leaving at most $3d-2(d-1)=d+2$ inner leaves for external pairs. Each $i$ with $x_i m\ne0$ requires such a pair, and each leaf has at most one partner. Hence the number $r$ of these indices is at most $d+2$. Since $n>(d-1)(d+2)$, Lemma~\ref{lem:order} gives $x_1\cdots x_n m=0$.
\end{proof}

For $d=4$ the leaf count and Lemma~\ref{lem:order} show that each nonzero term has at most six factors, each of length at most three. Since $K(4)=4+6\cdot3+1=23$, we obtain $Q_{4,23}=0$ for $g\ge47$. When exactly three pairs are internal, the four inner tripods form one of the two trees below. The six remaining leaves can pair with outer tripods.
\[
\begin{tikzpicture}[baseline=0,x=.92cm,y=.78cm,thick]
\draw (0,0)--(3.6,0);
\foreach \x in {0,1.2,2.4,3.6}{\fill (\x,0) circle (1.7pt);}
\foreach \x/\a in {0/-.72,3.6/.72}{
 \draw (\x,0)--++(\a,.67) (\x,0)--++(\a,-.67);}
\draw (1.2,0)--(1.2,.86) (2.4,0)--(2.4,-.86);
\begin{scope}[shift={(7.6,-.16)}]
\fill (0,0) circle (1.7pt);
\foreach \a in {90,210,330}{
 \draw (0,0)--(\a:.91);
 \fill (\a:.91) circle (1.7pt);
 \draw (\a:.91)--++({\a+54}:.74) (\a:.91)--++({\a-54}:.74);}
\end{scope}
\end{tikzpicture}
\]
\subsection{Genus bounds for stability of multiplicities}\label{sec:gram}
The genus bound in Theorem~\ref{th:bound} comes from assigning a different handle to each pair. Generators using repeated vectors on several leaves reduce the number of intersection numbers needed. We construct such generators in low degrees and then use Gram matrices to show when the dimension of the span of the resulting polynomials in intersection numbers is independent of genus. Assume $g\ge4$ throughout.
\begin{lemma}\label{lem:two}
As $x,y,u,v$ vary in $H$, the following families span the indicated spaces.
\[
 \textup{(i)}\quad J(2)\colon\quad \treeFour{x}{y}{x}{y}
 \qquad
 \textup{(ii)}\quad J(3)\colon\quad
 \left[\treeThree{x}{u}{v},\treeFour{x}{y}{x}{y}\right].
\]
\end{lemma}
\begin{proof}
Morita's twist formula and finite-index theorem \cite[Props.~1.1--1.2]{Morita89} give $J(2)=\mathcal T_2(H)$ over $\Q$ in the tree description of \cite[Prop.~2.1, Rem.~2.2, Lem.~2.3]{FaesHandlebody} (see also the discussion before \cite[Prop.~6.6]{Kosuge}). For (i), the AS and IHX relations identify $\mathcal T_2(H)$ with $S^2(\Lambda^2H)/\Lambda^4H$. By the Pieri rule this quotient is the irreducible $\GL(H)$-module $\mathbb S_{(2,2)}H$ for changes of leaf colors. For independent $x,y$, the nonzero square $(x\wedge y)^2$ survives in the quotient since exterior multiplication kills it and acts by multiplication by three on the IHX copy of $\Lambda^4H$. Its orbit therefore spans.

For (ii), $J(3)=[J(1),J(2)]$ by Theorem~\ref{known:generation}. By (i) it suffices to bracket a tripod with the first tree. We may assume $\omega(x,y)\ne0$ by polynomial dependence on $x,y$ and density. Split the tripod colors along $U\oplus U^\perp$ for $U=\langle x,y\rangle$. If all three lie in $U^\perp$, every contraction vanishes. In every other term, by multilinearity and cyclic symmetry we may take the first color to be $x$ or $y$. Interchanging $x,y$ preserves the first tree by AS at both vertices.
\end{proof}

Let $k\ge2$ and let $W$ be either $J(k)$ or the sum of the images for prescribed cuts with both inputs of degree at least two. The subalgebra generated by $J(2)$ and $J(3)$ is stable under $\ad J(1)$ by Jacobi, since $[J(1),J(2)]=J(3)$ and $[J(1),J(3)]=J(4)=[J(2),J(2)]$ (Theorem~\ref{known:four}). As $J$ is generated in degree one, this subalgebra contains every $J(j)$ for $j\ge2$. Thus we can express each input of a prescribed cut as a linear combination of words in elements of degrees two and three. By Lemma~\ref{lem:two} the number of variables in a generating word is at most
\[
 t(k)=\max_{2a+3b=k,\ a,b\ge0}(2a+4b)=2\lfloor2k/3\rfloor.
\]
This counts the vectors that can vary independently, regardless of their number of occurrences as leaf colors. Indeed $2a+4b=k+b$, so one takes the largest $b\le k/3$ of the same parity as $k$.

\begin{lemma}\label{lem:transfer}
For $r\ge0$ the dimension $\dim\Hom_{\Sp(H)}(W,H^{\otimes r})$ is constant for $g\ge\max\{4,\lfloor(t(k)+r)/2\rfloor\}$. For $d\ge2$ the same holds for $Q_{d,k}$.
For an individual partition $\lambda$ with $\ell$ rows its multiplicity in either space is constant for
$g\ge\max\{4,\ell,\lfloor(t(k)+\ell)/2\rfloor\}$.
\end{lemma}
\begin{proof}
The space $W$ is a subrepresentation of $H^{\otimes(k+2)}$. Complete reducibility extends each equivariant map $W\to H^{\otimes r}$ to the ambient tensor power. Thus by~\eqref{eq:fft-pairs}, restrictions of complete pairings of the output and $r$ test variables span the required space. Evaluation on generating words preserves all linear relations among these forms and detects any failure of a relation. Each evaluation is a polynomial in intersection numbers alone. Bracketing trees contracts and permutes leaf colors with coefficients independent of genus. An alternating matrix of size $m$ has rank at most $2\lfloor m/2\rfloor$, so in the stated range every alternating matrix of size $m\le t(k)+r$ occurs as a Gram matrix. Thus the linear relations among the polynomials are constant. For the cokernel subtract the dimension for $W=B_{d,k}(J)$ from that for $W=J(k)$. Complete reducibility ensures that every equivariant map on the subspace extends to $J(k)$.

For the second assertion, test against a highest weight vector in $H^{\otimes|\lambda|}$, using one isotropic vector per row and alternating down the columns. Its orbit spans one copy of $[\lambda]_{\Sp}$. Every equivariant pairing with this copy extends to the tensor power by complete reducibility. Independent mutually orthogonal row vectors extend to a symplectic basis, while dependent ones give zero by alternation in the first column. Thus the polynomial test requires only $\ell$ additional vector variables, one for each row, with all mutual pairings zero. Every alternating matrix of size at most $t(k)+\ell$ with this zero block is realized in the stated range. The rank of the restrictions is therefore constant, as is the difference of ranks for a quotient.
\end{proof}

\begin{cor}\label{cor:general}
Let $d\ge2$ and $K(d)=d^2+2d-1$ as in Theorem~\ref{th:bound}. Then $s_{g,1}^\Sigma(d)\le K(d)$ for
\[
 g\ge g_0(d)\coloneqq\max\left\{4,\left\lfloor\frac{2K(d)}3\right\rfloor+
 \left\lfloor\frac{K(d)+2}2\right\rfloor\right\}.
\]
\end{cor}
\begin{proof}
Since $Q_{d,k}$ is a subquotient of $H^{\otimes(k+2)}$, complete reducibility makes vanishing of all equivariant maps into this tensor power equivalent to $Q_{d,k}=0$. Applying Lemma~\ref{lem:transfer} with $k=K(d),r=K(d)+2$ transfers the vanishing of Theorem~\ref{th:bound} to $g\ge g_0(d)$.
\end{proof}
For example, when $d=6$ we have $K(6)=47$, and the bound $g\ge95$ used for complete pairings drops to $g\ge55$. We treat the genus required to identify the abelianization of the original group separately below.

\subsubsection{Stability for a prescribed partition}
The preceding Gram matrix argument used cuts with both inputs of degree at least two. For cuts involving degree one, we can instead use tripods throughout and isolate individual coefficients as in Lemma~\ref{lem:pair}.
\begin{lemma}\label{lem:types}
Let $|\lambda|=r$ and let $\ell$ be the number of rows. Suppose that $3k-r$ is even and nonnegative. In $J(k)$, in the sum of the images for any prescribed set of cuts, and in its cokernel, the multiplicity of $[\lambda]_{\Sp}$ is constant for $g\ge\max\{4,\ell+(3k-r)/2\}$.
\end{lemma}
\begin{proof}
Express each image by the specified bracket words as the image of a map from a finite direct sum of copies of $H^{\otimes3k}$ to $H^{\otimes(k+2)}$. For $J(k)$ we take all words, by generation in degree one.
Pull back to the inputs all forms obtained by completely pairing the output positions and $r$ auxiliary positions. In the auxiliary slots insert the highest weight vector obtained by filling row $i$ of the Young diagram with $a_i$ and alternating in each column.
Its orbit spans one copy of $[\lambda]_{\Sp}$. Complete reducibility and the first fundamental theorem identify the required multiplicity with the dimension of the span of these forms.

Each bracket uses only contractions and permutations of input positions, so no closed index sum introduces a factor of $g$.
Pairings between auxiliary positions vanish. Thus each term pairs $r$ positions with prescribed $a_i$ and pairs the other inputs among themselves. Identify the labels within each row and fix the orientation of each pair.
Insert the corresponding $b_i$ in the designated positions. For the other pairs use distinct indices greater than $\ell$ and insert $a_j,b_j$. Only the chosen term is nonzero, with value $1$ up to sign.
In the stated genus range the rank of the forms thus equals the rank of a coefficient matrix independent of the genus. For a cokernel subtract the image multiplicity from the target multiplicity.
\end{proof}

\subsection{Stopping at depths three, four and five}
The general bound gives $14,23,34$ at depths three, four and five. To find the exact stopping degrees, we prove surjectivity in the proposed degree and nonvanishing of the preceding cokernel. Lemma~\ref{lem:transfer} transfers these two conclusions separately to smaller genera.
\begin{theorem}\label{th:stop34}
For a surface with one boundary component we have
\[
 s_{g,1}^\Sigma(3)=8\quad(g\ge10),\qquad s_{g,1}^\Sigma(4)=11\quad(g\ge13),\qquad s_{g,1}^\Sigma(5)=13\quad(g\ge15).
\]
\end{theorem}
For the \hyperlink{pf-stops}{proof} we reduce the tests of Lemma~\ref{lem:pair} to relations on graphs. We will use this reduction in degrees eight and eleven, and again in degrees ten and thirteen.
\begin{definition}\label{def:pair-graph}
Make each tripod a vertex, each pair an edge and each free leaf a free leg of the graph. A pair of leaves on the same tripod gives a loop. Several pairs joining the same two distinct tripods give parallel edges.
\end{definition}
Tripods at nonadjacent vertices commute.
Indeed, the value of a tripod on the generator $h\in H$ is $\omega(u,h)[v,w]+\omega(v,h)[w,u]+\omega(w,h)[u,v]$. For a disconnected graph in Definition~\ref{def:pair-graph} all words vanish, so we henceforth consider connected graphs.

With parallel edges, several contractions may contribute between the same two vertices. We use IHX to eliminate loops and parallel edges.
In the first tree below, rooting at $p$ gives $[q,[r,s]]$. Interchanging the two ends preserves the tree, whereas interchanging two leaves at the same end reverses its sign. In these orientations IHX reads
\[
 \treeFour{p}{q}{r}{s}=\treeFour{p}{r}{q}{s}-\treeFour{p}{s}{q}{r}.
\]
If the four leaf colors are pairwise orthogonal, each tree is a single bracket of two tripods. Use the same auxiliary symplectic pair for the internal edge in all three trees, orthogonal to the four colors.

\begin{lemma}\label{lem:simple}
For $k\ge4$ and $g\ge2k+1$, every word on a connected input as above is a rational linear combination of words on simple graphs with the same number of free legs.
\end{lemma}
\begin{proof}
Right-normed words (combs) with a prescribed letter innermost span. Indeed, apply $\ad_{[x,y]}=\ad_x\ad_y-\ad_y\ad_x$ on the side that does not contain the prescribed letter.

\emph{Loop.}
Place the vertex carrying the loop innermost. Its unique neighbor must come next for a nonzero word. The remaining colors $p,q$ satisfy $\omega(p,q)=0$, since otherwise the two vertices would form a separate component. Up to sign their bracket is the tree on the left of the IHX relation
\[
 \treeFour{a_i}{b_i}{p}{q}
 =\treeFour{p}{a_i}{q}{b_i}-\treeFour{q}{a_i}{p}{b_i}.
\]
In the bracket using two parallel edges,
\[
 \left[\treeThree{p}{a_i}{a_j},\treeThree{q}{b_i}{b_j}\right]
 =\treeFour{p}{a_i}{q}{b_i}+\treeFour{p}{a_j}{q}{b_j},
\]
the two terms have the same sign. Indeed, rooting at $p$ gives $[a_j,[q,b_j]]+[a_i,[q,b_i]]$. Denote this bracket by $D_{ij}(p,q)$. For a fresh index $t$, cancellation gives
\[
 2\,\treeFour{p}{a_i}{q}{b_i}=D_{ij}(p,q)+D_{it}(p,q)-D_{jt}(p,q).
\]
Fix the $k-2$ outer letters and write $A$ for the composition of their adjoint operators. Substituting in both IHX terms gives
\[
 2A\!\left(\treeFour{a_i}{b_i}{p}{q}\right)
 =\sum_{rs=ij,it,jt}\epsilon_{rs} A\bigl(D_{rs}(p,q)-D_{rs}(q,p)\bigr),
\]
where $(\epsilon_{ij},\epsilon_{it},\epsilon_{jt})=(1,1,-1)$. Here $j$ is the index of the edge joining the two tripods. Connectivity and the loop require at least $k$ pairs. Thus at most $3k-k=2k$ handles occur, and we may choose an unused index $t$. None of $i,j,t$ occurs on the other tripods. Each new pair of tripods has two edges between its vertices, with $p,q$ on separate vertices. The attachments to the remaining graph are unchanged up to their order, and one loop has disappeared. Induction removes all loops over $\Q$, before reduction modulo two.

\emph{Parallel edges.}
Let $x,y$ be the endpoints of a double edge. A triple edge would isolate a component. First suppose they have no common neighbor. Put $x$ innermost. If $y$ comes next, the third letter must meet one endpoint, say $x$ after interchanging endpoints by antisymmetry. For this letter $z$ and the remaining outer operators $A$,
\[
 A([z,[y,x]])=A([[z,y],x])+A([y,[z,x]])=A([y,[z,x]]).
\]
If $y$ does not come next, the inner pair already consists of $x$ and its outside neighbor $z$. Orient the tree for $[z,x]$ up to overall sign so that $u,v$ lead to $y$ and $r,s$ are the other legs of $z$. With $B$ denoting all the enclosing brackets, IHX gives
\[
 B\!\left(\treeFour{u}{v}{r}{s}\right)=B\!\left(\treeFour{u}{r}{v}{s}\right)-B\!\left(\treeFour{u}{s}{v}{r}\right).
\]
The four leaf colors are pairwise orthogonal since $xz$ is single and there are no loops. Each term on the right uses the same internal color but separates $u,v$. Neither $r$ nor $s$ leads to $y$, so neither new vertex has two edges to the same neighbor. The number of double edges decreases.

If $x,y$ share a neighbor $z$, its remaining edge $zw$ is a bridge. Start the comb at $z$. The first letter from outside $\{x,y,z\}$ must be $w$. Since $\ad_w\ad_v=\ad_v\ad_w$ for $v=x,y$, commute $\ad_w$ through the intervening operators to obtain $[w,z]$. In the same IHX formula take $u,v$ to lead to $x,y$ respectively and $r,s$ to be the remaining legs of $w$. Neither can lead to $x$ or $y$. Thus the two new vertices are distinct outside neighbors of $x,y$ and no double edge is added. The preceding step now strictly decreases their number.
\end{proof}

For a graph with $e$ edges put $h=3k-2e$. To test all words on simple graphs with $h$ free legs, Appendix~\ref{sec:algorithm} places their values in a lattice $\Lambda_h\subset Q_{d,k}$ and imposes cut and IHX relations modulo two. Vanishing of the resulting generators gives $\Lambda_h=2\Lambda_h$, hence $\Lambda_h=0$ since the lattice is free of finite rank. Lemma~\ref{lem:simple} then gives vanishing on all inputs of Lemma~\ref{lem:pair} with $h$ free leaves.
\begin{proof}[\hypertarget{pf-stops}{Proof} of Theorem~\ref{th:stop34}]
For $g\ge24$ consider the quotient
\[
 Q_{3,8}=J(8)/\bigl([J(3),J(5)]+[J(4),J(4)]\bigr).
\]
By Table~\ref{tab:eight-graph} in Appendix~\ref{sec:eight-graph}, $\Lambda_h=0$ for $h>0$. Lemma~\ref{lem:pair} with $b=0$ therefore leaves only the trivial type. On invariants $J(8)$ has dimension two and the bracket $3+5$ has rank two (Appendix~\ref{app:eight}). Hence $Q_{3,8}=0$. The separate cokernels are listed in Appendix~\ref{app:single}.
Since $t(8)=10$, Lemma~\ref{lem:transfer} with $r=10$ gives surjectivity for $g\ge10$.

For minimality, Theorem~\ref{th:seven} gives $Q_{3,7}\ne0$ for $g\ge13$. As a nonzero subquotient of $H^{\otimes9}$ it admits a nonzero equivariant map to this tensor power. Lemma~\ref{lem:transfer} with $t(7)=8$ and $r=9$ preserves this nonvanishing for $g\ge8$. Together with surjectivity in degree eight this proves the first assertion.

At depth four take $g\ge30$. On invariants the target in degree ten has dimension $54$. The cuts $4+6$ and $5+5$ have ranks $26$ and $31$, but their joint rank is $51$ (Appendix~\ref{app:ten}). Thus the intersection has dimension $6$ and $\dim Q_{4,10}^{\Sp(H)}=3$.
Taking $t(10)=12$ and $r=0$ transfers this nonvanishing to $g\ge6$. On the other hand, Table~\ref{tab:eleven} and the ensuing IHX calculation in Appendix~\ref{sec:eleven} give $\Lambda_h=0$ for all $h$ in degree eleven. Thus for $g\ge23$ we have $J(11)=[J(4),J(7)]+[J(5),J(6)]$. Taking $t(11)=14,r=13$ transfers this equality to $g\ge13$. Lemma~\ref{lem:propagate} now gives the result.

At depth five, Theorem~\ref{th:fifth} below gives $Q_{5,12}\ne0$ and $Q_{5,13}=0$ for $g\ge15$. By Lemma~\ref{lem:propagate}, $Q_{5,k}\ne0$ for every $10\le k<13$ in this genus range. This proves the last assertion.
\end{proof}

\subsection{The last two graded quotients for the fourth term}\label{sec:final-layers}
At depth four, nonvanishing in degree ten sufficed to prove minimality. To complete the list of irreducible decompositions in Appendix~\ref{app:layers} for surfaces with one boundary component, we still need the layers in degrees nine and ten.

\begin{theorem}\label{prop:intro-depth4-small-boxes}
Let $J=J_{g,1}^\Sigma$. For $g\ge27$ the irreducible decomposition of $Q_{4,9}(J)$ is given by~\eqref{eq:q49} in Appendix~\ref{app:layers}. For $g\ge30$ we have $Q_{4,10}(J)\cong3[0]_{\Sp}$.
\end{theorem}
\begin{proof}
The two quotients are the cokernels of the bracket maps
\[
\begin{aligned}
 \beta_9 &: J(4)\otimes J(5)\longrightarrow J(9),\\
 \beta_{10} &: (J(4)\otimes J(6))\oplus\Lambda^2 J(5)\longrightarrow J(10).
\end{aligned}
\]
We subtract image multiplicities from target multiplicities as in \S\ref{sec:six}. In degree nine, $\gcd(4,9)=1$, so by Theorem~\ref{th:surface} no irreducible summands indexed by partitions of size eleven or nine occur in the cokernel. Table~\ref{tab:paired} gives the multiplicities for sizes seven, five and three, and Appendix~\ref{app:small-boxes} gives the multiplicity of $[1]_{\Sp}$.
In degree ten, assume $g\ge30$. Appendix~\ref{sec:ten-graph} and Lemma~\ref{lem:pair} with $b=6$ exclude all constituents of $Q_{4,10}$ indexed by partitions of size at least eight. For sizes six and four, the image and target multiplicities in Table~\ref{tab:paired} agree. Appendix~\ref{app:small-boxes} gives multiplicity zero for size two. On invariants, $\beta_{10}$ has rank $51$ and its target has dimension $54$ (Appendix~\ref{app:ten}). Since only even sizes occur in $H^{\otimes12}$, we obtain $Q_{4,10}\cong3[0]_{\Sp}$.
\end{proof}
For $g\ge30$, the surjection $J(1)\otimes Q_{4,9}\to Q_{4,10}$ of Lemma~\ref{lem:propagate} remains surjective on invariants by complete reducibility. Since $J(1)\cong[1^3]_{\Sp}\oplus[1]_{\Sp}$, self-duality and~\eqref{eq:q49} give $\dim(J(1)\otimes Q_{4,9})^{\Sp(H)}=8+6=14$, whereas the target has dimension three.

Consider the two cuts $4+6$ and $5+5$ separately. For free groups of rank $n\ge12$, neither bracket is surjective, but their images together span the integral Johnson image since $\gcd(10,4,5)=1$ (Theorem~\ref{th:free} and \S\ref{sec:cyclic-vanishing}). For surfaces of genus $g\ge12$ with one boundary component, neither cokernel has constituents of size twelve (Theorem~\ref{th:surface}). The two cuts give $(c,h)=(4,2)$ and $(5,5)$, respectively, whereas together they give $h=1$. Thus by Corollary~\ref{cor:reversal} each cokernel has constituents of size ten, but none survive in the quotient by the sum of the images.

\subsection{Degrees twelve and thirteen at depth five}
\begin{theorem}\label{th:fifth}
\begin{enumerate}
\renewcommand{\labelenumi}{(\arabic{enumi})}
\item For $g\ge8$ we have $\dim Q_{5,12}^{\Sp(H)}=1$. The quotient map sends $[J(4),J(8)]^{\Sp(H)}$ onto this line.
\item For $g\ge15$ we have
\[
 J(13)=[J(5),J(8)]+[J(6),J(7)].
\]
\end{enumerate}
\end{theorem}
\begin{proof}
For $g\ge36$, applying Appendix~\ref{sec:12} to the invariant parts of the bracket maps gives
\[
\begin{gathered}
 \dim J(12)^{\Sp(H)}=353,\qquad \dim B_{5,12}(J)^{\Sp(H)}=352,\\
 B_{5,12}(J)^{\Sp(H)}+[J(4),J(8)]^{\Sp(H)}=J(12)^{\Sp(H)}.
\end{gathered}
\]
All cuts here have both inputs of degree at least two. Lemma~\ref{lem:transfer} with $r=0$ and $t(12)=16$ preserves the dimensions of the target and of both sums for $g\ge8$. By complete reducibility the invariant quotient is a line, and the cut $4+8$ maps onto it.

In degree thirteen first take $g\ge27$. By Lemmas~\ref{lem:pair} and~\ref{lem:simple} it suffices to test connected simple graphs. With $e\ge12$ edges there are $h=39-2e\le15$ free legs. For $h=15,13,\ldots,3$ the first seven rows of Table~\ref{tab:thirteen} give $\Lambda_h=0$. Thus every irreducible constituent of $Q_{5,13}$ has size at most one by Lemma~\ref{lem:pair} with $b=1$. Since $-1_H$ acts by $-1$, only $H$ can occur. By complete reducibility it suffices to prove $\Hom_{\Sp(H)}(Q_{5,13},H)=0$.

Suppose there is a nonzero equivariant map $f:Q_{5,13}\to H$. For some bracketing of the thirteen tripods, pairing the value of $f$ with a test vector gives a nonzero invariant form in $39+1$ variables, by generation in degree one (Theorem~\ref{known:generation}). Expand this form in the pairings~\eqref{eq:fft-pairs} and isolate a nonzero coefficient using twenty distinct handles. The partner of the test vector is the only free leg. By Lemma~\ref{lem:simple} some word on a simple graph with one free leg still has nonzero image under $f$.

For such a word $w$ with free letter $x$, the edge weights cancel, so $f([w])=c(w)x$. Multiply $f$ by one rational scalar so that the coefficients for all words and colorings defining $\Lambda_1$ are integers with greatest common divisor one. This is possible since the family is finite and contains a nonzero entry. The scalar relations of Appendix~\ref{sec:algorithm} and the last row of Table~\ref{tab:thirteen} force all these coefficients to be even, a contradiction.

Finally $Q_{5,13}$ is a subquotient of $H^{\otimes15}$, so it vanishes precisely when $\Hom_{\Sp(H)}(Q_{5,13},H^{\otimes15})=0$. Lemma~\ref{lem:transfer} with $t(13)=16$ and $r=15$ transfers this vanishing to $g\ge\lfloor(16+15)/2\rfloor=15$.
\end{proof}

%% file: paper/group.tex
\section{Rational abelianizations for surfaces with one boundary component}\label{sec:boundary-group}
At depth $d\ge3$ we seek to recover $H_1(\M(d);\Q)$ from the map
\[
 H_1(\M(d);\Q)\longrightarrow\Q\oplus\varprojlim_{k\ge d}E_{d,k},
 \qquad\alpha\longmapsto\bigl((\dCM)_*(\alpha),((\pr_{k+1})_*\alpha)_{k\ge d}\bigr).
\]
Here $\pr_k$ denotes projection modulo $\M(k)$. We first show that the Casson--Morita value can be prescribed independently of each finite projection. After identifying the layers of the inverse system, we ask whether the restriction of $(\dCM)_*$ to the common kernel $F^\infty$ of these projections is injective.
\subsection{The Casson--Morita homomorphism and finite projections}

For closed surfaces, the argument showing that the Casson invariant remains nonzero on deeper terms of the Johnson filtration is due to Morita--Sakasai--Suzuki \cite[proof of Cor.~1.3, equation~(8)]{MSS}. For a surface with one boundary component, Pitsch and Riba \cite[Thm.~5.1, Rem.~5.1]{PR} attribute nonvanishing in sufficiently large genus to Hain and give a proof.

\begin{theorem}\label{th:casson}
Let $g\ge4$ and $d\ge3$. For every $k>d$ the following map is surjective.
\[
 (\dCM)_*\oplus (\pr_k)_*:H_1(\M(d))\longrightarrow
 \Q\oplus H_1(\M(d)/\M(k)).
\]
Moreover, $(\dCM)_*(F^\infty)=\Q$, where $F^\infty=\bigcap_{k>d}\Ker((\pr_k)_*)$.
\end{theorem}
\begin{proof}
By Morita \cite[Prop.~6.4, proof of Cor.~6.7]{Morita89}, there exists $x$ in $\M(3)$ with $\dCM(x)=24$, and $\dCM$ vanishes on $\Gamma_3\mathcal I_{g,1}$. His $\mathcal M(4)=\Ker(\tau_3)$ is our $\M(3)$.

We adapt the closed-surface argument to a surface with one boundary component. Let $j\ge3$ and suppose $x\in\M(j)$ satisfies $\dCM(x)\ne0$. By Hain's generation theorem (Theorem~\ref{known:generation}) there are $a>0$ and $y\in\Gamma_j\mathcal I_{g,1}$ with $\tau_{g,1}(j)(y)=a\tau_{g,1}(j)(x)$. Indeed, express $\tau_{g,1}(j)(x)$ as $\sum_i b_i\tau_{g,1}(j)(y_i)$ for length-$j$ commutators $y_i$ of Torelli elements. Choose a positive integer $a$ with $ab_i\in\Z$ for all $i$ and take $y=\prod_i y_i^{ab_i}$. Then $x^ay^{-1}\in\M(j+1)$ has value $a \dCM(x)\ne0$. Inductively, $\M(k)$ contains an element on which $\dCM$ is nonzero. Since $(\pr_k)_*$ is surjective, any class in $H_1(\M(d)/\M(k))$ lifts to $H_1(\M(d))$. By adding a rational multiple of the class of the element just constructed in $\M(k)$, we can prescribe the Casson--Morita value of the lift without changing its projection.

To prescribe the value on the common kernel, take the stopping degree $s=s_{g,1}^\Sigma(d)$, which is finite by Proposition~\ref{prop:finite-stop}. Lemma~\ref{lem:propagate} gives $Q_{d,j}=0$ for every $j\ge s$. The surjections $Q_{d,j}\twoheadrightarrow F^j/F^{j+1}$ of Proposition~\ref{prop:canonical-comparison} then give $F^s=F^\infty$. For any $b\in\Q$ take a preimage of $(b,0)$ at $k=s$. It belongs to $\Ker((\pr_s)_*)=F^s$ and has Casson--Morita value $b$.
\end{proof}

For $g\ge2d-1$, finite generation (Theorem~\ref{known:cep}) also implies stabilization of the descending chain $F^k$. The proof above requires no finite-dimensionality assumption on $H_1(\M(d))$ and does not determine the dimension of $F^\infty$. The intersection $F^\infty$ is taken in rational homology, not in the mapping class group. Representatives and denominators of a class in $F^\infty$ may vary with the truncation, so its nonvanishing does not imply the existence of a nontrivial mapping class acting trivially on every nilpotent quotient.

\subsection{Homogeneous logarithmic realizations and finite truncations}\label{sec:group-comparison}
For $g\ge3$ put $J=J_{g,1}^\Sigma$. To prove injectivity of the canonical surjections $Q_{d,j}\to F^j/F^{j+1}$ for all $j\ge d\ge1$, we need logarithms whose homogeneous components lie in $J$. We obtain them by splitting weights simultaneously on the Malcev Lie algebra of the surface group and on the Lie algebra acting on it.

Relative completion retains the symplectic action and records the unipotent part of the action on nilpotent quotients. For the Zariski dense representation $\rho:\M\to\mathbf{Sp}_{2g}(\Q)=\Sp(H)$, Hain's relative completion $\mathcal R$ is universal among lifts of $\rho$ to extensions over $\Q$ by prounipotent groups \cite{Hain97}. With prounipotent radical $\mathcal U$ it gives

\[
 1\longrightarrow\mathcal U\longrightarrow\mathcal R
 \xrightarrow{p}\mathbf{Sp}_{2g}\longrightarrow1,\qquad
 \widetilde\rho:\M\longrightarrow\mathcal R(\Q),\quad
 p(\Q)\circ\widetilde\rho=\rho.
\]
For the weight filtration on $\mathfrak u=\operatorname{Lie}(\mathcal U)$ put $U_j=\gr^W_{-j}\mathfrak u$ and $U=\bigoplus_{j\ge1}U_j$. The following comparison precedes any choice of splitting.
\begin{proposition}\label{prop:weight}
For $g\ge3$ and $j\ge1$, the comparison map $c_j$ induced by inclusion is the composite of two surjections
\[
 c_j=\Bigl(\gr^\Gamma_j\mathcal I_{g,1}\otimes\Q
 \twoheadrightarrow U_j\xrightarrow{p_j^U}J(j)\Bigr).
\]
The first map is an isomorphism for $j\ne2$. For $j=2$ its kernel is one-dimensional and lies in the center of $\gr^\Gamma\mathcal I_{g,1}\otimes\Q$. The graded action $p_j^U$ is injective for $1\le j\le g/3$. Thus $c_1$ and $c_j$ for $3\le j\le g/3$ are isomorphisms. In degree two, $\dCM$ vanishes on $\Gamma_3\mathcal I_{g,1}$ and induces the first component of the isomorphism
\[
 \dCM\oplus c_2:\gr^\Gamma_2\mathcal I_{g,1}\otimes\Q\xrightarrow{\ \cong\ }\Q\oplus J(2).
\]
\end{proposition}
\begin{proof}
The assertion about the first map follows from Hain's central extension and its associated graded Lie algebra \cite[Thms.~3.4, 4.10]{Hain97} \cite[Thm.~5.7]{Hain} \cite[Lem.~3.2]{KRW}. The second is the graded action on the Lie algebra of the surface group \cite[(7.4)--(7.5)]{Hain}. As in the proof of Lemma~\ref{lem:closed-comparison}, the composite is the Johnson map and is onto $J(j)$. Thus the action has image $J(j)$, and the result of Naef and Willwacher cited there gives injectivity of $p_j^U$ for $1\le j\le g/3$. The degree-two isomorphism, including the case $3\le g<6$, follows from work of Morita \cite{Morita89,Morita91} and Hain \cite{Hain97}, as recalled by Faes and Massuyeau \cite[(3.12)]{FM}.
\end{proof}

Lemma~\ref{rem:log-image} identifies the associated graded of the logarithmic span for every expansion. To compute its derived subalgebra degree by degree, we now choose an expansion for which the span itself is homogeneous. To obtain this additional property we use the compatibility of Hain's weight splitting with the action and generation in degree one.

\begin{proposition}[A symplectic expansion from Hain's splitting]\label{prop:hain-expansion}
For $g\ge3$ there is a rational symplectic expansion $\theta$ such that
$r_j^\theta(f)\in J(j)$ for every $f\in\mathcal I_{g,1}$ and $j\ge1$.
For this choice and all $k\ge d\ge1$ we have
\[
 V^\theta_{d,k}=\operatorname{span}_{\Q}
 \{r^\theta_{[d,k+1)}(f):f\in\M(d)\}
 =\bigoplus_{j=d}^k J(j).
\]
\end{proposition}
\begin{proof}
Cap the boundary with a disk, choose a complex structure and remove the center of the disk. Take a nonzero tangent vector there as tangential base point. The real oriented blow-up identifies the resulting based surface group with $\pi=\pi_1(\Sigma_{g,1},\ast)$ and the mapping class group fixing the vector with $\M$ \cite[Rem.~2.1]{Hain}.

Hain's theorem \cite[Thm.~6]{HainGoldman} gives compatible rational splittings of the weight filtrations on the Malcev Lie algebra and completed group algebra of $\pi$ and $\operatorname{Lie}(\mathcal R)$. The resulting symplectic expansion $\theta$ satisfies $\log\theta(\zeta)=\Omega$ with the boundary orientation of Definition~\ref{def:expansion}. The action on the Malcev Lie algebra factors through $\mathcal R$. With these same splittings its differential on $\mathfrak u$ is the completion of the graded action with components $p_j^U$ \cite[(5.4), (7.4)--(7.5), Rem.~7.2]{Hain}.
For $f\in\mathcal I_{g,1}$ we have $\widetilde\rho(f)\in\mathcal U(\Q)$. Write $X_j(f)\in U_j$ for the degree-$j$ component of $\log\widetilde\rho(f)$. Since logarithms commute with homomorphisms of unipotent groups at each finite stage, we obtain
\[
 r_j^\theta(f)=p_j^U(X_j(f))\in J(j).
\]
Here we use only the image of $p_j^U$ in Proposition~\ref{prop:weight}.

For $f\in\M(j)$ the terms below degree $j$ vanish and the degree-$j$ term is its Johnson value. These values span $J(j)$. Descending from $j=k$ to $d$, we can subtract all higher components of each truncated logarithm since they already lie in the span. This proves the equality.
\end{proof}

Fix a weight splitting and a compatible expansion $\theta$ as in the proof of Proposition~\ref{prop:hain-expansion}. We do not assume that the splitting is $\M$-equivariant.

The logarithmic span $V^\theta_{d,k}$ equals $\bigoplus_{j=d}^k J(j)$ with the bracket truncated in degrees above $k$. Its derived subalgebra is therefore homogeneous, so cancellation of leading terms introduces no further relations in the associated graded of the abelianization.

\begin{lemma}\label{prop:graded}
For $g\ge3$ and $j\ge d\ge1$, the following $\M$-equivariant map is an
isomorphism.
\[
 \iota_{d,j}:Q_{d,j}\longrightarrow F^j/F^{j+1},\qquad
 \tau_{g,1}(j)(f)+B_{d,j}\longmapsto [f]+F^{j+1}\qquad(f\in\M(j)).
\]
Here $[f]$ is the rational homology class of $f$ in $\M(d)$ and we
extend the formula by rational linearity.
\end{lemma}
\begin{proof}
Proposition~\ref{prop:canonical-comparison} applied to $\G(k)=\M(k)$ gives the equivariant surjection $\iota_{d,j}$. It remains to prove injectivity.

Since $r_j^\theta(f)\in J(j)$ for every $f\in\M(d)$, we can construct the inverse using the map
\[
 \M(d)\longrightarrow Q_{d,j},\qquad
 f\longmapsto r_j^\theta(f)+B_{d,j}.
\]
Every nonlinear term in the Baker--Campbell--Hausdorff formula is a
sum of brackets of elements of $J$ with both input degrees at least $d$,
so it lies in $B_{d,j}$ in degree $j$. Thus this map
is additive. It vanishes on $\M(j+1)$ and restricts to $\tau_{g,1}(j)$ modulo
$B_{d,j}$ on $\M(j)$. The induced map on $F^j/F^{j+1}$ is therefore
inverse to $\iota_{d,j}$.
\end{proof}

Under the isomorphism $E_{d,k}\cong H_1(\M(d))/F^{k+1}$ induced by
the quotient map, the lemma identifies $\Ker(p_{d,k})$ with $Q_{d,k}$ for every $k\ge d$.
The logarithmic components define a filtered linear isomorphism
\[
 c^\theta\coloneqq \bigoplus_{j=d}^k(r_j^\theta\bmod B_{d,j}):
 E_{d,k}\xrightarrow{\cong}\bigoplus_{j=d}^k Q_{d,j}.
\]
Indeed, the induced map on each graded quotient is $\iota_{d,j}^{-1}$. These graded maps are canonical, whereas the construction of $c^\theta$ uses the chosen splitting.
To express the action of $u\in\M$ on this direct sum, choose
representatives $Y_j\in J(j)$ and put $D=\sum_{j=d}^k Y_j$. The action is
\[
 (Y_j+B_{d,j})_{d\le j\le k}\longmapsto
 \left(\bigl(\exp(\ad r^\theta(u))(u_HD u_H^{-1})\bigr)_j
       +B_{d,j}\right)_{d\le j\le k},
\]
as follows by taking the logarithm of $\phi^\theta(ufu^{-1})$.
By the span assertion above, conjugation preserves $\bigoplus_{j=d}^k J(j)$
in the truncated derivation algebra. Hence it preserves its derived
subalgebra $\bigoplus_{j=d}^k B_{d,j}$, so the formula is independent of
the representatives. A different compatible splitting changes the
coordinates by a filtered automorphism inducing the identity on the
graded quotients.

\paragraph{Dependence on the expansion.}
For sufficiently large $g$, Morita, Sakasai and Suzuki exhibit a rational invariant $D=\varepsilon\in\mathfrak h_{g,1}(6)^{\mathrm{Sp}}$ such that $[J(1),D]\not\subset J(7)$ \cite[Thm.~3.1(i), Props.~6.1--6.2]{MSS26}. Here $J(1)=\mathfrak h_{g,1}(1)$. Since $D$ raises degree and satisfies $D(\Omega)=0$, $\theta'=\exp(D)\circ\theta$ is again a rational symplectic expansion. Conjugating the action of $f\in\mathcal I_{g,1}$ gives
\[
 r^{\theta'}(f)=\exp(\ad D)r^\theta(f),\qquad
 r_7^{\theta'}(f)=r_7^\theta(f)+[D,\tau_{g,1}(1)(f)].
\]
Actual first Johnson values span $J(1)$, so we can choose $f$ with the bracket outside $J(7)$. Then $r_7^\theta(f)\in J(7)$ but $r_7^{\theta'}(f)\notin J(7)$.

Return to $g\ge3$. To compare $\theta$ from Proposition~\ref{prop:hain-expansion} with an arbitrary symplectic expansion $\theta'$, take $v\in\operatorname{IAut}_\Omega$ such that $\log\theta'=v\circ\log\theta$ as in \S\ref{sec:filtration}.

Write $\widehat J$ for the completed Johnson image. At each truncation, conjugation gives
\[
 V^{\theta'}_{1,k}=\operatorname{Ad}(v)V^\theta_{1,k},\qquad
 \widehat J\coloneqq\degreehat{\bigoplus_{j\ge1}J(j)}.
\]
Thus $\theta'$ satisfies the proposition if and only if $\operatorname{Ad}(v)\widehat J=\widehat J$. Indeed, the equalities of spans for $d=1$ give this equality by passage to the inverse limit. Conversely, truncating the equality and intersecting with degrees at least $d$ gives all the required equalities by Lemma~\ref{rem:log-image}. Thus the expansions in the proposition form a torsor under
\[
 \{v\in\operatorname{IAut}_\Omega(\widehat{\LL(H)}):\operatorname{Ad}(v)\widehat J=\widehat J\}.
\]

\subsection{Rational abelianization and the residual kernel}\label{sec:residual}
For $g\ge3$ and $d\ge3$, the successive quotients $F^j/F^{j+1}\cong Q_{d,j}(J)$ do not determine the intersection $F^\infty$. If $Q_{d,s}(J)=0$ for some $s\ge2d$, Lemmas~\ref{prop:graded} and~\ref{lem:propagate} give $F^\infty=F^s$ and $\varprojlim_{k\ge d} E_{d,k}\cong E_{d,s-1}$. It remains to determine the kernel of $(\dCM)_*$ on $F^s$.

\paragraph{Kernels at depth three.}
For $g\ge10$ the stopping degree is eight, so $F^7\supsetneq F^8=F^\infty$ and $\varprojlim_{k\ge3}E_{3,k}\cong E_{3,7}$. On rational homology we have the exact sequence
\[
 0\longrightarrow F^\infty\cap\Ker((\dCM)_*)\longrightarrow H_1(\M(3);\Q)
 \xrightarrow{(\dCM)_*\oplus(\pr_8)_*}\Q\oplus E_{3,7}\longrightarrow0.
\]
Further truncations leave the kernel of the combined map unchanged.

For $3\le d\le7$ in the stable range, Pitsch and Riba \cite[Cor.~2.2]{PR} and Morita, Sakasai and Suzuki \cite[Cor.~1.3]{MSS} prove, respectively, that the following inclusions have finite index:
\[
 \Gamma_d\mathcal I_{g,1}\subseteq\Ker(\dCM|_{\M(d)}),\qquad
 \Gamma_d\mathcal I_g\subseteq\Ker(\dcCM|_{\mathcal M_g(d)}) .
\]
Since the second Johnson homomorphism vanishes on $\M(3)$, Morita's formula \cite[(1.1)]{FaesJ4} shows that the Casson homomorphism $\lambda$ used by Pitsch and Riba is a nonzero multiple of $\dCM$ there. For closed surfaces, the values of $d_1$ on Dehn twists along separating curves characterize it up to a nonzero scalar \cite[discussion before Rem.~1.1]{MSS} and agree up to scale with those of $\dcCM$ in \S\ref{sec:descent}. For one boundary component, equality in the first inclusion at depth three gives the base case for induction on $d$.
\begin{lemma}\label{lem:positive-power}
For $g\ge3$ we have $\Ker(\dCM|_{\M(3)})=\Gamma_3\mathcal I_{g,1}$.
Let $d\ge3$ and $g\ge3(d-1)$. If $f\in\M(d)$ satisfies $\dCM(f)=0$, then $f^m\in\Gamma_d\mathcal I_{g,1}$ for some $m>0$.
\end{lemma}
\begin{proof}
By Faes, Massuyeau and Sato \cite[(3.5), Thm.~4.2(ii), proof of Cor.~4.6]{FMS2}, $(\tau_{g,1}(2),8d'')$ induces an injection on $\M(2)/\Gamma_3\mathcal I_{g,1}$ and $\dCM=2d'+48d''$, where $d'$ factors through $\tau_{g,1}(2)$. On $\M(3)=\Ker\tau_{g,1}(2)$ the second coordinate is therefore $\dCM/6$, proving the equality.

For the second assertion we now have $f\in\Gamma_3\mathcal I_{g,1}$, so we start with $j=3$ and $m=1$. If $f^m\in\Gamma_j\mathcal I_{g,1}$ with $3\le j<d$, its degree-$j$ Johnson value is zero since $f^m\in\M(d)$. By Proposition~\ref{prop:weight}, $c_j$ is injective since $j\le g/3$. The class of $f^m$ in $\gr^\Gamma_j\mathcal I_{g,1}$ is thus torsion, so a further positive power lies in $\Gamma_{j+1}\mathcal I_{g,1}$.
\end{proof}

\begin{lemma}\label{lem:residual-model}
Suppose $d\ge3$ and $g\ge8d-4$. With the splitting of \S\ref{sec:group-comparison}, the kernel of $(\dCM)_*$ on rational first homology identifies with $H_1^{\mathrm{Lie}}(U_{\ge d};\Q)$. Its intersection with $F^\infty$ identifies with the kernel of the map to $H_1^{\mathrm{Lie}}(J_{\ge d};\Q)$ induced by the graded action. In degrees this gives
\begin{align}
 H_1(\M(d))&\simeq\Q\oplus\bigoplus_{j\ge d}Q_{d,j}(U),\label{eq:tor}\\
 F^\infty\cap\Ker((\dCM)_*)
 &\simeq\bigoplus_{j\ge d}
 \frac{\Ker(p_j^U)}{\Ker(p_j^U)\cap B_{d,j}(U)}.\label{eq:res}
\end{align}
Only finitely many summands are nonzero in either direct sum.
The first component of~\eqref{eq:tor} is $(\dCM)_*$.
\end{lemma}
\begin{proof}
For $j\ge d$ set
\[
 D_j\coloneqq \im\bigl(H_1(\Gamma_j\mathcal I_{g,1})\longrightarrow H_1(\M(d))\bigr).
\]
Apply Theorem~\ref{known:eh} with $K=\M(d)$, which contains $\Gamma_d\mathcal I_{g,1}$. The quotient of the Torelli group by $[K,K]$ is nilpotent. Thus $D_{j_0}=0$ for some $j_0$.

We have $D_d\subseteq\Ker((\dCM)_*)$ since $\dCM(\Gamma_3\mathcal I_{g,1})=0$. Conversely, for $\alpha\in\Ker((\dCM)_*)$ write $a\alpha=[f]$ with $a>0$ and $f\in\M(d)$. Then $\dCM(f)=0$. Lemma~\ref{lem:positive-power} gives $ma\alpha=[f^m]\in D_d$ for some $m>0$, proving equality over $\Q$.

Next write $\log\widetilde\rho(f)=\sum_{i\ge1}X_i(f)\in\degreehat{\bigoplus_{i\ge1}U_i}$
for $f\in\M(d)$. Compatibility with the action gives
$p_i^U(X_i(f))=r_i^\theta(f)$. Since $f\in\M(d)$, we have $r_i^\theta(f)=0$ for $i<d$.
In this range $p_i^U$ is injective, so $X_i(f)=0$.
Projecting each component to $Q_{d,j}(U)$ gives a linear map on
$H_1(\M(d))$ by the Baker--Campbell--Hausdorff argument in
Lemma~\ref{prop:graded}. On $\Gamma_j\mathcal I_{g,1}$ the degree-$j$ component is the
leading term under $\gr^\Gamma_j\mathcal I_{g,1}\otimes\Q\simeq U_j$.
This identification holds for every $j\ge d$ since the central kernel
occurs only in degree two. It does not require injectivity of $p_j^U$.
The surjection
$\gr^\Gamma_j\mathcal I_{g,1}\otimes\Q\to D_j/D_{j+1}$ induced by inclusion vanishes on the images of
$[\Gamma_a\mathcal I_{g,1},\Gamma_b\mathcal I_{g,1}]$ for $a+b=j$ and $a,b\ge d$, so it factors through
$Q_{d,j}(U)$. The induced map $H_1(\M(d))\to Q_{d,j}(U)$ given by $X_j$ modulo $B_{d,j}(U)$ vanishes on $D_{j+1}$ and recovers the leading term modulo brackets on representatives in $\Gamma_j\mathcal I_{g,1}$. It thus gives a left inverse to the surjection $Q_{d,j}(U)\twoheadrightarrow D_j/D_{j+1}$, proving that it is an isomorphism.
In particular $Q_{d,j}(U)=0$ for $j\ge j_0$.

The logarithmic projections send $D_i$ into the sum of terms of degrees at least $i$. Since $D_{j_0}=0$ and $\bigoplus_{j\ge j_0}Q_{d,j}(U)=0$, descending induction on $i$ using the isomorphisms on successive quotients gives
\[
 \ell\coloneqq \bigoplus_{j\ge d}(X_j\bmod B_{d,j}(U)),\qquad
 \ell|_{D_d}:D_d\xrightarrow{\cong}\bigoplus_{j\ge d}Q_{d,j}(U).
\]
By Theorem~\ref{th:casson} we have an exact sequence
\[
 0\longrightarrow D_d\longrightarrow H_1(\M(d))
 \xrightarrow{(\dCM)_*}\Q\longrightarrow0.
\]
Thus $(\dCM)_*\oplus\ell$ induces the displayed isomorphism on the kernel and the identity on the quotient $\Q$, proving~\eqref{eq:tor}. Under the same splitting, $(\pr_k)_*$ corresponds
to applying the map $Q_{d,j}(U)\to Q_{d,j}$ induced by $p_j^U$ in each
degree $d\le j<k$, discarding the other components. Indeed,
the coordinates $c^\theta$ of its image are exactly
$(p_j^U(X_j(f))+B_{d,j})_{d\le j<k}$ on the class of $f$, by compatibility
of the two actions. Thus the $\Q$ summand in these coordinates maps to zero.
Intersecting $\Ker((\dCM)_*)$ with all the kernels $\Ker((\pr_k)_*)$ for $k>d$ amounts to taking the kernel of $Q_{d,j}(U)\to Q_{d,j}$ in each degree $j\ge d$. Since $p_j^U(B_{d,j}(U))=B_{d,j}$, this gives~\eqref{eq:res}.
\end{proof}

\begin{proposition}\label{prop:boundary-lcs}
For $d\ge3$ and $g\ge8d-4$, inclusion $\iota:\Gamma_d\mathcal I_{g,1}\hookrightarrow\M(d)$ induces an $\M$-equivariant isomorphism
\[
 H_1(\Gamma_d\mathcal I_{g,1};\Q)\xrightarrow[\cong]{\iota_*}
 \Ker\bigl((\dCM)_*:H_1(\M(d))\to\Q\bigr).
\]
\end{proposition}
\begin{proof}
The proof of Lemma~\ref{lem:residual-model} gives $\iota_*H_1(\Gamma_d\mathcal I_{g,1};\Q)=D_d=\Ker((\dCM)_*)$. To prove injectivity of $\iota_*$, filter its domain by the images of $H_1(\Gamma_j\mathcal I_{g,1};\Q)$ for $j\ge d$.
Applying Theorem~\ref{known:eh} to $\Gamma_d\mathcal I_{g,1}$ itself shows that $\mathcal I_{g,1}/[\Gamma_d\mathcal I_{g,1},\Gamma_d\mathcal I_{g,1}]$ is nilpotent. Hence this filtration also reaches zero in finitely many steps.
Denoting its $j$th graded quotient by $V_j$, we have surjections
\[
 Q_{d,j}(U)\twoheadrightarrow V_j\twoheadrightarrow D_j/D_{j+1}
 \qquad(j\ge d).
\]
Indeed, the surjection from $\gr^\Gamma_j\mathcal I_{g,1}\otimes\Q\simeq U_j$ annihilates, for $a+b=j$ and $a,b\ge d$, the image of $[\Gamma_a\mathcal I_{g,1},\Gamma_b\mathcal I_{g,1}]$. The composite is the isomorphism obtained in the proof of the lemma, so both arrows are isomorphisms. The second arrow is induced by $\iota_*$. If $0\ne v\in\Ker(\iota_*)$, choose the largest $j$ for which $v$ lies in the $j$th filtration term. Such a $j$ exists since the filtration ends in zero. The nonzero class of $v$ in $V_j$ then maps to zero, a contradiction.

\end{proof}
\subsection{Recovering the abelianization at the stopping degree}
The decomposition in~\eqref{eq:tor} uses a splitting. We now seek a natural equivariant isomorphism given by the Casson--Morita homomorphism and projection to a finite-stage quotient.
The key is to transfer the vanishing of the bracket cokernel from $J$ to $U$ in a single degree $s$. To eliminate the right side of~\eqref{eq:res} we then need the comparison $p_j^U$ only through degree $s$.

\begin{theorem}\label{th:group}
Let $d\ge3$, $s\ge2d$ and $Q_{d,s}(J_{g,1}^\Sigma)=0$.
If $g\ge\max\{8d-4,3s\}$, there is an isomorphism of $\Q[\M]$-modules
\[
 H_1(\M(d);\Q)\xrightarrow[\cong]{(\dCM)_*\oplus (\pr_s)_*}
 \Q\oplus H_1(\M(d)/\M(s);\Q).
\]
Moreover, $F^s=F^\infty$, and $(\dCM)_*$ maps this subspace
isomorphically onto $\Q$.
\end{theorem}
\begin{proof}
The maps $p_j^U$ are isomorphisms through degree $s$, so $Q_{d,s}(U)=0$.
As $U$ is generated in degree one, Lemma~\ref{lem:propagate} gives
$Q_{d,j}(U)=0$ for $j\ge s$. Thus only $d\le j<s$ contribute to the
second summand in~\eqref{eq:tor}, and $(\pr_s)_*$ maps that summand
isomorphically onto $H_1(\M(d)/\M(s);\Q)$. The group $\M$ acts on group homology
by conjugation and on $\Q$ trivially. Conjugation invariance of
$(\dCM)_*$ and equivariance of $\pr_s$ give
$\M$-equivariance of the displayed isomorphism, whose definition
requires no splitting. Finally the right side of~\eqref{eq:res}
vanishes, and precisely the first summand of~\eqref{eq:tor} maps to
zero under every $(\pr_k)_*$.
\end{proof}

\begin{remark}[An alternative argument at a stopping degree]\label{rem:direct-stop}
One can also apply Lemma~\ref{lemma:stop} to $G=\mathcal I_{g,1}$ and $K=\M(d)$. The quotient $G/[K,K]$ is nilpotent by Theorem~\ref{known:eh}. As $g\ge3s$, $c_s$ is an isomorphism and $c_a,c_b$ are surjective for every pair $a+b=s$ with $a,b\ge d$. Thus $Q_{d,s}=0$ gives the bracket hypothesis, so $\Gamma_sG$ maps to zero in $H_1(K;\Q)$. For $\alpha\in F^s\cap\Ker((\dCM)_*)$ write $a\alpha=[x]$ with $a>0$ and $x\in\M(s)$. Lemma~\ref{lem:positive-power} at depth $s$ gives $\alpha=0$. Theorem~\ref{th:casson} now identifies $F^s$ and every $F^k$ for $k\ge s$ with $\Q$ via $(\dCM)_*$. The argument with $U$ also applies before a stopping degree is known, as needed in \S\ref{sec:trace-surface}.
\end{remark}

\begin{cor}\label{cor:boundary-h1}
For a surface with one boundary component let $d\ge3$ and $J=J_{g,1}^\Sigma$. Assume either of the following conditions.
\begin{enumerate}
\renewcommand{\labelenumi}{(\arabic{enumi})}
\item Take $s=K(d)=d^2+2d-1$ and $g\ge3K(d)$.
\item Take $(d,s)=(3,8)$ for $g\ge24$, $(4,11)$ for $g\ge33$, or $(5,13)$ for $g\ge39$.
\end{enumerate}
In either case we have a natural isomorphism of $\Q[\M]$-modules
\[
 (\dCM)_*\oplus(\pr_s)_*:H_1(\M(d);\Q)\xrightarrow{\cong}
 \Q\oplus H_1(\M(d)/\M(s);\Q),
\]
with trivial action on $\Q$.
The induced filtration gives a canonical isomorphism of graded $\Q[\M]$-modules
\[
 \gr^F H_1(\M(d)/\M(s);\Q)\cong
 \bigoplus_{k=d}^{2d-1}J(k)\oplus\bigoplus_{k=2d}^{s-1}Q_{d,k}(J).
\]
In (2), $s$ is the least index greater than $d$ for which the first map is an isomorphism.
\end{cor}
\begin{proof}
In (1), $3K(d)\ge\max\{8d-4,g_0(d)\}$, so Corollary~\ref{cor:general} and Lemma~\ref{lem:propagate} give $Q_{d,K(d)}(J)=0$. In (2) Theorem~\ref{th:stop34} gives $s=s_{g,1}^\Sigma(d)$. The lower bounds on $g$ in Table~\ref{tab:extensions} are $\max\{8d-4,3s\}$. Thus Theorem~\ref{th:group} applies in both parts. Lemma~\ref{prop:graded} gives the graded isomorphism by retaining degrees below $s$. For (2) the table records the successive extensions with kernels on the right as in Definition~\ref{def:extension}.
\begin{center}\begin{minipage}{\linewidth}\centering
\captionof{table}{Successive extensions for one boundary component in Corollary~\ref{cor:boundary-h1}(2)}\label{tab:extensions}
\begin{tabular}{@{}cccl@{}}
\toprule
$d$ & $s$ & Genus & $E_{d,s-1}$ \\ \midrule
3 & 8 & $g\ge24$ & $J(3)\rtrioplus J(4)\rtrioplus J(5)\rtrioplus Q_{3,6}\rtrioplus Q_{3,7}$\\
4 & 11 & $g\ge33$ & $J(4)\rtrioplus J(5)\rtrioplus J(6)\rtrioplus J(7)\rtrioplus Q_{4,8}\rtrioplus Q_{4,9}\rtrioplus Q_{4,10}$\\
5 & 13 & $g\ge39$ & $J(5)\rtrioplus J(6)\rtrioplus J(7)\rtrioplus J(8)\rtrioplus J(9)\rtrioplus Q_{5,10}\rtrioplus Q_{5,11}\rtrioplus Q_{5,12}$\\
\bottomrule
\end{tabular}
\end{minipage}\end{center}
In each row $F^{s-1}/F^s\cong Q_{d,s-1}\ne0$. Lift a nonzero class to $F^{s-1}$ and subtract an element of $F^s$ with the same Casson--Morita value, using Theorem~\ref{th:group}. The resulting class is nonzero and lies in the kernel of $(\dCM)_*\oplus(\pr_t)_*$ for every $d<t<s$. This proves minimality.
\end{proof}

At depth three, the truncations already stabilize for $g\ge10$. For $10\le g\le23$ the argument leaves open whether $F^\infty\cap\Ker((\dCM)_*)$ vanishes.

\subsection{Conjugation and the augmentation filtration}\label{sec:augmentation}
The Torelli group acts trivially on each graded layer. Its action on the filtered module nevertheless relates successive layers, since $u-1$ induces the bracket with $\tau(1)(u)$. We ask how much of the filtration can be recovered by iterating these differences. Each difference has zero Casson--Morita coordinate. To take all products of a given length we use the powers of the augmentation ideal
\begin{equation}\label{eq:group-ideal}
 \mathfrak a\coloneqq\Ker(\Q[\mathcal I_{g,1}]\xrightarrow{u\mapsto1}\Q).
\end{equation}

\begin{proposition}[Conjugation and the stopping degree]\label{prop:group-augmentation}
Suppose that $d\ge3$, $s\ge2d$, $Q_{d,s}(J_{g,1}^\Sigma)=0$ and
$g\ge\max\{8d-4,3s\}$. For $F^j$ as in Proposition~\ref{prop:canonical-comparison}
and $\mathfrak a$ as in~\eqref{eq:group-ideal}, we have for every $i\ge1$
\begin{equation}\label{eq:group-augmentation}
 \mathfrak a^i H_1(\M(d);\Q)=F^{d+i}\cap\Ker((\dCM)_*).
\end{equation}
Consequently the least $i$ for which the left side vanishes is
$s_{g,1}^\Sigma(d)-d$.
\end{proposition}
\begin{proof}
By Theorem~\ref{known:generation}, Lemma~\ref{lem:finite-action} applies with $k=s-1$. Thus for $1\le i\le s-d$,
\[
 F^{d+i}=\mathfrak a^i H_1(\M(d))+F^s.
\]
Since $(\dCM)_*$ is invariant under conjugation, it vanishes on $\mathfrak a^i H_1(\M(d))$ for $i\ge1$. On the other hand, Theorem~\ref{th:group} identifies $F^s=F^\infty$ with $\Q$ via $(\dCM)_*$. Intersecting with $\Ker((\dCM)_*)$ proves~\eqref{eq:group-augmentation}. Both sides vanish for $i=s-d$ and hence for all larger $i$.

The hypothesis $g\ge\max\{8d-4,3s\}$ remains satisfied when we replace $s$ by the stopping degree $s_{g,1}^\Sigma(d)$. Then $s>2d$ by the proof of Corollary~\ref{cor:border}. Since $F^{s-1}/F^s\cong Q_{d,s-1}\ne0$ and $(\dCM)_*$ maps $F^s$ onto $\Q$, the intersection in~\eqref{eq:group-augmentation} is nonzero for $i=s-d-1$.
\end{proof}

\begin{cor}[Torelli coinvariants]\label{cor:group-coinvariants}
Suppose that $d\ge3$, $s\ge2d$, $Q_{d,s}(J_{g,1}^\Sigma)=0$ and
$g\ge\max\{8d-4,3s\}$. The following is an isomorphism of $\M/\mathcal I_{g,1}$-modules.
\[
 H_1(\M(d);\Q)_{\mathcal I_{g,1}}
 \xrightarrow[\cong]{(\dCM)_*\oplus (\tau_{g,1}(d))_*}
 \Q\oplus J_{g,1}^{\Sigma}(d).
\]
If $d$ is odd or if $d=4$ and $g\ge33$, every
$\M$-invariant linear form on $H_1(\M(d);\Q)$ is a multiple of
$(\dCM)_*$.
\end{cor}
\begin{proof}
The homomorphism $\dCM$ is conjugation-invariant, and
$\tau_{g,1}(d)(fxf^{-1})=f_H\cdot\tau_{g,1}(d)(x)$ for $f\in\M$ and $x\in\M(d)$.
Thus the induced maps on $H_1(\M(d);\Q)$ factor through the $\mathcal I_{g,1}$-coinvariants. The map
$(\tau_{g,1}(d))_*$ has image $J_{g,1}^{\Sigma}(d)$ and kernel $F^{d+1}$.
Since $(\dCM)_*$ is surjective on $F^s\subseteq F^{d+1}$,
the two maps together are surjective. Their common kernel is
$\mathfrak a H_1(\M(d);\Q)$ by~\eqref{eq:group-augmentation} with $i=1$.
For odd $d$, $-1_H$ acts on $J(d)\subset H^{\otimes(d+2)}$ by $(-1)^d=-1$.
For $d=4$ and $g\ge33$, Sakasai's decomposition \cite[Thm.~4.2]{Sakasai} shows that $J(4)$ has no trivial summand.
In either case, Zariski density of $\Sp(2g;\Z)$ in $\Sp(H)$ implies that every invariant linear form vanishes on $J(d)$.
\end{proof}

In the coordinates $c^\theta$ from \S\ref{sec:group-comparison}, reducing~\eqref{eq:full-ad} modulo the derived subalgebra gives the action on each $E_{d,s-1}$ in Table~\ref{tab:extensions}, including the terms that raise degree. Changing the sections conjugates the action by a filtration-preserving map inducing the identity on each layer.

Substituting the stopping degrees from Theorem~\ref{th:stop34} into Proposition~\ref{prop:group-augmentation} gives the following indices.
\begin{cor}[Nilpotency at depths three through five]\label{cor:intro-action}
The conjugation action of $\mathcal I_{g,1}$ on $H_1(\M(d);\Q)$ has nilpotency index $5$ for $d=3$ and $g\ge24$, $7$ for $d=4$ and $g\ge33$, and $8$ for $d=5$ and $g\ge39$.
\end{cor}

At depth five, for $g\ge39$, the isomorphism of Corollary~\ref{cor:boundary-h1}(2) identifies $\mathfrak a^7 H_1(\M(5);\Q)$ with the nonzero last layer $Q_{5,12}$, while $\mathfrak a^8 H_1(\M(5);\Q)=0$.

At depth four for $g\ge33$, Theorem~\ref{prop:intro-depth4-small-boxes} identifies $Q_{4,10}$ with three copies of the trivial $\Sp(H)$-module. Under the same isomorphism at depth four this layer corresponds to $\mathfrak a^6 H_1(\M(4);\Q)$. No nonzero linear form on it extends to a mapping class group invariant form on the whole abelianization, since every such form annihilates the image of $\mathfrak a$.

%% file: paper/universal.tex
\section{The universal bracket quotient and the adjoint action}\label{sec:uniform-trace}
Let $L$ be a positively graded rational Lie algebra and let $d\ge2$. Put $\mathfrak q=L/L_{\ge d}$. We give conditions for recovering $H_1^{\mathrm{Lie}}(L_{\ge d};\Q)$ with the adjoint action of $\mathfrak q$ from this quotient alone. The quotient $L/[L_{\ge d},L_{\ge d}]$ is a graded extension of $\mathfrak q$ by this abelian ideal. Since the degrees of the ideal and quotient are disjoint, the extension has a unique graded linear section. Brackets of section values in total degrees at least $d$ record the defect of this section as a Lie map.

For a graded $\mathfrak q$-module $M$ concentrated in degrees at least $d$, $H^2_{\mathrm{Lie}}(\mathfrak q;M)_0$ classifies equivalence classes of graded abelian extensions of $\mathfrak q$ by $M$ with the given action. We seek a module representing this functor. Its generators record the possible brackets and its relations express the cocycle condition, hence the use of the Chevalley--Eilenberg differential below. Theorem~\ref{th:uniform-trace} gives conditions under which this module recovers the desired abelianization. Only the application to the group in \S\ref{sec:trace-surface} uses the splitting of Lemma~\ref{lem:residual-model}.

\begin{definition}[Universal bracket quotient]\label{def:trace-module}
 Let $d\ge2$ and let $\mathfrak q$ be a rational graded Lie algebra concentrated in degrees $1,\ldots,d-1$. Write $\langle x,y\rangle$ for the projection of $x\wedge y$ onto degrees at least $d$. We define the \emph{universal bracket quotient} of $\mathfrak q$ at depth $d$ to be the graded left module over the universal enveloping algebra $U(\mathfrak q)$ given by
\begin{equation}\label{eq:trace-model}
 \Ub_d(\mathfrak q)\coloneqq \operatorname{Coker}\left(
 U(\mathfrak q)\otimes\Lambda^3\mathfrak q\xrightarrow{\partial^{\mathrm{CE}}}
 U(\mathfrak q)\otimes(\Lambda^2\mathfrak q)_{\ge d}\right),
\end{equation}
using the $U(\mathfrak q)$-linear map obtained by projecting the Chevalley--Eilenberg differential,
\[
 \partial^{\mathrm{CE}}(1\otimes x\wedge y\wedge z)=
 \sum_{\mathrm{cyc}}\left(x\otimes\langle y,z\rangle
       -1\otimes\langle[x,y]_{\mathfrak q},z\rangle\right).
\]
In $\Ub_d(\mathfrak q)$ we also denote the class of $1\otimes\langle x,y\rangle$ by $\langle x,y\rangle$.
\end{definition}

On $\mathfrak q\oplus\Ub_d(\mathfrak q)$ define a bracket by
\[
 [(x,m),(y,n)]\coloneqq ([x,y]_{\mathfrak q},xn-ym+\langle x,y\rangle).
\]
For three elements of $\mathfrak q$ the Jacobi identity says precisely that the image of $\partial^{\mathrm{CE}}$ vanishes in the cokernel. When at least one entry belongs to $\Ub_d(\mathfrak q)$, the Jacobi identity follows from the module axioms and the fact that $\Ub_d(\mathfrak q)$ is abelian. This bracket gives a graded extension of $\mathfrak q$ by the abelian ideal $\Ub_d(\mathfrak q)$. The next proposition specializes the Chevalley--Eilenberg classification of abelian extensions \cite[Thm.~7.6.3, Ex.~7.7.5]{Weibel} to this grading.

\begin{proposition}\label{prop:trace-universal}
Let \(\mathfrak q\) and \(d\) be as in Definition~\ref{def:trace-module}. For a graded left \(U(\mathfrak q)\)-module \(M\) concentrated in degrees at least \(d\), there is a natural isomorphism
\[
 \Hom_{U(\mathfrak q),\mathrm{gr}}(\Ub_d(\mathfrak q),M)
 \xrightarrow{\cong} H^2_{\mathrm{Lie}}(\mathfrak q;M)_0,\qquad
 f\longmapsto\bigl[(x,y)\mapsto f(\langle x,y\rangle)\bigr].
\]
The subscript $0$ denotes Lie algebra cohomology computed using cochains that preserve total degree.
Equivalently, the maps $f$ classify graded extensions of $\mathfrak q$ by the abelian ideal $M$ inducing the prescribed action, up to isomorphisms fixing $M$ and $\mathfrak q$. The extension corresponding to $f$ is the pushout of the extension above along $f$.
\end{proposition}
\begin{proof}
A degree-preserving alternating map $\alpha:\Lambda^2\mathfrak q\to M$ vanishes in total degrees below $d$. It therefore amounts to a degree-preserving map from the target in~\eqref{eq:trace-model} to $M$ that is $U(\mathfrak q)$-linear. Such a map annihilates the image of $\partial^{\mathrm{CE}}$ precisely when, for all $x,y,z\in\mathfrak q$,
\[
 \sum_{\mathrm{cyc}}\bigl(x\cdot\alpha(y,z)-\alpha([x,y]_{\mathfrak q},z)\bigr)=0,
\]
which is the $2$-cocycle condition. Every degree-preserving $1$-cochain $\mathfrak q\to M$ vanishes, so $H^2_{\mathrm{Lie}}(\mathfrak q;M)_0=Z^2_{\mathrm{Lie}}(\mathfrak q;M)_0$ in this complex. The correspondence commutes with composition with degree-preserving homomorphisms of coefficient modules.

Since the projection of the extension onto $\mathfrak q$ is an isomorphism in degrees below $d$, every such extension has a unique graded linear section $\sigma$. Its cocycle is $[\sigma(x),\sigma(y)]-\sigma([x,y]_{\mathfrak q})$. Conversely, replacing $\langle x,y\rangle$ in the bracket above by $f(\langle x,y\rangle)$ gives the pushout on $\mathfrak q\oplus M$ and recovers the extension.
\end{proof}

Suppose $\mathfrak q$ is generated in degree one. Put $\mathfrak r=\Ker(\LL(\mathfrak q(1))\twoheadrightarrow\mathfrak q)$. The adjoint action on the relation module $\mathfrak r_{\mathrm{ab}}=\mathfrak r/[\mathfrak r,\mathfrak r]$ factors through $\mathfrak q$ since $\mathfrak r$ acts trivially. There is an isomorphism of graded $U(\mathfrak q)$-modules
\[
 \Ub_d(\mathfrak q)\cong
 \mathfrak r_{\mathrm{ab}}/U(\mathfrak q)(\mathfrak r_{\mathrm{ab}})_{<d} .
\]
Let $\widetilde{\mathfrak q}$ be $\LL(\mathfrak q(1))/[\mathfrak r,\mathfrak r]$ modulo the indicated submodule. This extends $\mathfrak q$ by the right-hand side. Proposition~\ref{prop:trace-universal} gives a homomorphism of extensions
\[
 \mathfrak q\oplus\Ub_d(\mathfrak q)\longrightarrow\widetilde{\mathfrak q} .
\]
By the section cocycle, in total degree at least $d$ this map sends $\langle x,y\rangle$ to the bracket $[\widetilde x,\widetilde y]$ of homogeneous lifts. To construct a homomorphism in the opposite direction, extend $x\mapsto(x,0)$ on $\mathfrak q(1)$ to the free Lie algebra. This map sends $\mathfrak r$ into the abelian ideal $\Ub_d(\mathfrak q)$, so it kills $[\mathfrak r,\mathfrak r]$ and, by degree, all relations below degree $d$. Both composites fix degree one, which generates both Lie algebras. On the left, brackets of low-degree elements give the module generators and further brackets give the action. Restricting these inverse maps of extensions to the kernels of the projections onto $\mathfrak q$ gives the claimed module isomorphism.

For a positively graded Lie algebra $L$, take $\mathfrak q=L/L_{\ge d}$ and identify it as a graded vector space with $L_{<d}=\bigoplus_{1\le i<d}L(i)$. The quotient $\mathfrak q$ alone cannot detect independent defining relations in degrees at least $d$.

This is why Theorem~\ref{th:uniform-trace} assumes that relations below degree $d$ generate the defining ideal. At $d=2$ this forces $L$ to be free, whereas the presentation of Papadima and Suciu \cite[Thm.~6.2]{PSChen} allows quadratic relations at depth two.

Even without the bound on relation degrees, if $L$ is generated by the finite-dimensional space $L(1)$, then $H_1^{\mathrm{Lie}}(L_{\ge d};\Q)$ is finitely presented as a left $U(\mathfrak q)$-module. Indeed, iterating $L(j+1)=[L(1),L(j)]$ shows that $L(d)$ generates the abelianization of $L_{\ge d}$ over $U(\mathfrak q)$. By PBW the associated graded of this enveloping algebra for the length filtration is the polynomial algebra $S(\mathfrak q)$ on a finite-dimensional space, so $U(\mathfrak q)$ is left Noetherian.

\begin{theorem}[Presentation and recursion for a graded ideal]\label{th:uniform-trace}
Let $d\ge2$ and let $L$ be a positively graded rational Lie algebra. Suppose that $L$ is generated by the finite-dimensional space $L(1)$ and that the kernel of $\LL(L(1))\twoheadrightarrow L$ is generated as a Lie ideal by homogeneous relations of degree less than $d$. Put $\mathfrak q=L/L_{\ge d}$. Then there is a canonical isomorphism of graded left $U(\mathfrak q)$-modules
\[
 \Ub_d(\mathfrak q)\xrightarrow{\cong}L_{\ge d}/[L_{\ge d},L_{\ge d}],
\]
where the action on the right is given, for $x\in L$ and $y\in L_{\ge d}$, by
\[
 \bar x\cdot(y+[L_{\ge d},L_{\ge d}])=[x,y]+[L_{\ge d},L_{\ge d}],
\]
with $\bar x$ denoting the image in $\mathfrak q$. For homogeneous $x,y\in L_{<d}$ of total degree at least $d$ the isomorphism takes $\langle x,y\rangle$ to the class of $[x,y]$. Composing the quotient map $L_{\ge d}\to L_{\ge d}/[L_{\ge d},L_{\ge d}]$ with the inverse isomorphism and extending by zero on $L_{<d}$ gives the graded linear map that we call the \emph{universal bracket quotient map} $\ub_d:L\to\Ub_d(\mathfrak q)$. Writing $\bar x,\bar y$ for the images of $x,y\in L$ in $\mathfrak q$, we have
\begin{equation}\label{eq:trace-recursion}
 \ub_d([x,y])
 =\bar x\,\ub_d(y)-\bar y\,\ub_d(x)
      +\langle\bar x,\bar y\rangle.
\end{equation}
For each $j\ge d$ the restriction to $L(j)$ maps onto the degree-$j$ part of $\Ub_d(\mathfrak q)$ with kernel $B_{d,j}(L)$. The generators in this presentation have degrees from $d$ to $2d-2$ and the relations have degrees at most $3d-3$.
\end{theorem}
Thus $\Ub_d(\mathfrak q)_j\cong Q_{d,j}(L)$ for $j\ge d$. The map $\ub_d$ need not preserve Lie brackets. It vanishes on $[L_{\ge d},L_{\ge d}]$, while a bracket with an entry of degree below $d$ acts on the higher degrees via $\mathfrak q$.
\begin{proof}[Proof of Theorem~\ref{th:uniform-trace}]
Write $L=\LL(L(1))/I$, so $\mathfrak r=I+\LL(L(1))_{\ge d}$. Since $\mathfrak r_{<d}=I_{<d}$ generates $I$ by hypothesis, $I$ has image $U(\mathfrak q)(\mathfrak r_{\mathrm{ab}})_{<d}$ in $\mathfrak r_{\mathrm{ab}}$. Thus
\[
 \Ub_d(\mathfrak q)\cong\mathfrak r/(I+[\mathfrak r,\mathfrak r])
 \cong L_{\ge d}/[L_{\ge d},L_{\ge d}] .
\]
These identifications respect the adjoint action and are natural for graded maps, since the two maps of Lie algebra extensions are determined in degree one. Under the inverse isomorphism from $\widetilde{\mathfrak q}=L/[L_{\ge d},L_{\ge d}]$, the projection from $L$ becomes $x\mapsto(\bar x,\ub_d(x))$. The second bracket component gives~\eqref{eq:trace-recursion}, and the kernel in degree $j\ge d$ is $B_{d,j}(L)$ by definition.

In~\eqref{eq:trace-model}, $\Lambda^2\mathfrak q$ and $\Lambda^3\mathfrak q$ have degrees at most $2d-2$ and $3d-3$, respectively.
\end{proof}

By the PBW theorem, both modules in~\eqref{eq:trace-model} are finite-dimensional in each degree when \(\mathfrak q\) is finite-dimensional. Thus the presentation yields a finite matrix in each degree, without implying that \(\Ub_d(\mathfrak q)\) is finite-dimensional.

To read~\eqref{eq:trace-recursion} on a binary tree representing an iterated bracket, start at the root. If both branches have degree at least $d$, the value is zero. If just one has degree at least $d$, follow that branch and let the element on the other branch act on the left. Insert a minus sign precisely when following the left branch. At the first vertex where both branches have degree below $d$, take $\langle\bar x,\bar y\rangle$. For example, if $d=3$, $x,y\in L(1)$ and $z,w\in L(2)$, then
\[
 \ub_3([x,[y,[z,w]]])=xy\langle z,w\rangle .
\]
Subtracting the value with $x$ and $y$ interchanged gives $[x,y]_{\mathfrak q}\langle z,w\rangle$.

\subsection{A presentation in low degrees and conjugation for a surface with one boundary component}\label{sec:trace-surface}

For a surface with one boundary component we use the relative completion of Section~\ref{sec:group-comparison} without assuming a quadratic presentation for the Johnson image itself. The graded Lie algebra $U=\bigoplus_{j\ge1}\gr^W_{-j}\mathfrak u$ associated to the Lie algebra of the prounipotent radical is generated in degree one with quadratic relations for $g\ge4$ by \cite[Thm.~8.2]{Hain} (for $g\ge6$ see also \cite[Cor.~7.8]{Hain97}). Thus if $d\ge3$, the relations have degree less than $d$, and Theorem~\ref{th:uniform-trace} applies to $L=U$. In what follows we construct $\Ub_d(\mathfrak q)$ from the truncation of $U$ given by $\mathfrak q\coloneqq U/U_{\ge d}$.

\paragraph{Comparison with the layers of the Johnson image}
Since $U\to J$ is surjective, for every $j\ge d$ we obtain $\Ub_d(\mathfrak q)_j\cong Q_{d,j}(U)\twoheadrightarrow Q_{d,j}(J)$, where $\Ub_d(\mathfrak q)_j$ denotes the part of degree $j$. If $g\ge3j$, then for $i\le j$ the map $p_i^U:U_i\to J(i)$ is an isomorphism. Hence the composite
\[
 J(j)\xrightarrow[(p_j^U)^{-1}]{\cong}U_j
 \xrightarrow{\ub_d}\Ub_d(\mathfrak q)_j
\]
is surjective with kernel $B_{d,j}(J)$. Every contraction vanishing on $B_{d,j}(J)$ therefore factors uniquely through this surjection.

Under the hypotheses of Theorem~\ref{th:group} $p_j^U:U_j\to J(j)$ is an isomorphism for $j\le s$, and $Q_{d,j}(U)=Q_{d,j}(J)=0$ for $j\ge s$. Thus at fixed genus we obtain
\[
 \Ub_d(\mathfrak q)\xrightarrow{\cong}\bigoplus_{j\ge d}Q_{d,j}(J_{g,1}^\Sigma).
\]
The map induced by $U\to J$ respects the adjoint actions under the identification of the truncations.

This presentation gives the Torelli action without first determining the stopping degree. Passing to group homology requires a weight splitting in addition to the unique graded section above.

\begin{theorem}\label{th:casson-presentation}
For a surface with one boundary component assume $d\ge3$ and $g\ge8d-4$. Put $J=J_{g,1}^\Sigma$ and $\mathfrak q=J/J_{\ge d}$. For a suitable rational symplectic expansion $\theta$, there is an isomorphism of $\Q[\mathcal I_{g,1}]$-modules
\[
 \Ker\bigl((\dCM)_*:H_1(\M(d);\Q)\to\Q\bigr)
 \cong\operatorname{Coker}\left(
 U(\mathfrak q)\otimes\Lambda^3\mathfrak q\xrightarrow{\partial^{\mathrm{CE}}}
 U(\mathfrak q)\otimes(\Lambda^2\mathfrak q)_{\ge d}\right).
\]
Here $\partial^{\mathrm{CE}}$ is the map of Definition~\ref{def:trace-module}. The action on the left is by conjugation. On the right, $\varphi\in\mathcal I_{g,1}$ acts on a class $m'$ in the cokernel by
\[
 \varphi\cdot m'=\exp(X)\cdot m'=\sum_{i\ge0}\frac{X^i\cdot m'}{i!},\qquad
 X=X(\varphi)=\sum_{1\le j<d}r_j^\theta(\varphi)\in\mathfrak q.
\]
Since $X$ raises degree, it acts nilpotently on the finite-dimensional graded cokernel. Thus the exponential is a finite sum. This presentation has generators in degrees between $d$ and $2d-2$ and relations in degrees at most $3d-3$.
\end{theorem}
\begin{proof}
By Proposition~\ref{prop:weight}, $p_j^U$ is an isomorphism for $j<d$, so $U/U_{\ge d}\cong J/J_{\ge d}=\mathfrak q$. Choose the weight splitting of \S\ref{sec:group-comparison}. Lemma~\ref{lem:residual-model} identifies $\Ker((\dCM)_*)$ with the finite-dimensional abelianization of $U_{\ge d}$ by~\eqref{eq:tor}. Applying Theorem~\ref{th:uniform-trace} to $U$ identifies this abelianization with $\Ub_d(\mathfrak q)$, the displayed cokernel. The bounds on degrees are those of the same theorem.

Write $X_j(\varphi)\in U_j$ for the components of $\log\widetilde\rho(\varphi)$ in this splitting. For the expansion $\theta$ obtained from the same splitting, Proposition~\ref{prop:hain-expansion} gives $p_j^U(X_j(\varphi))=r_j^\theta(\varphi)$. Conjugation on logarithms is the exponential of the adjoint action. Since $U_{\ge d}$ acts trivially on its own abelianization, the adjoint action factors through $\mathfrak q$, where the logarithm projects to $X$. Since $\widetilde\rho$ is a homomorphism, $X(\varphi\psi)=\operatorname{BCH}(X(\varphi),X(\psi))$ in $\mathfrak q$. The action of $\mathfrak q$ raises degree on the finite-dimensional graded cokernel, so exponentiation gives a group action.
\end{proof}
In~\eqref{eq:tor}, conjugation fixes the first coordinate $(\dCM)_*$ and acts on the second as above. The splitting need not be equivariant under the full mapping class group. At a finite stage the formula for a general mapping class also uses its action on $H$, as in \S\ref{sec:group-comparison}.

For example, when $d=4$, already for $g\ge28$ we obtain a finite presentation using only $J(1),J(2),J(3)$ and the brackets within this range. The space of generators is
\[
 (J(1)\otimes J(3))\oplus\Lambda^2J(2)\oplus(J(2)\otimes J(3))\oplus\Lambda^2J(3),
\]
and the relations are generated by the values of $\partial^{\mathrm{CE}}$ in total degree at most nine.

For instance, let $d=3$, $g\ge20$ and $\varphi\in\M(2)=\mathcal K_{g,1}$. Since $\tau_{g,1}(1)(\varphi)=0$, the formula for the three layers in \S\ref{ex:three-layers} gives
\[
 \varphi_*(a,b,c)=(a,b,c+[\tau_{g,1}(2)(\varphi),a]).
\]
The correction term can be nonzero. Indeed, Theorems~\ref{known:generation} and~\ref{known:four} and the Jacobi identity give
$J(5)=[J(1),[J(2),J(2)]]=[J(2),J(3)]$.
This space is nonzero by generation in degree one and the surjection in Theorem~\ref{th:pointpush} in degree seven.

%% file: paper/trace.tex
\section{Brackets and rational abelianizations for closed surfaces}\label{sec:trace}
Which contractions on the bracket cokernel factor through the quotient obtained by forgetting the marked point? Set $J=J_{g,1}^\Sigma$. For an irreducible $V$, applying $\Hom_{\Sp(H)}(-,V)$ to~\eqref{eq:closed-quotient} gives an exact sequence
\[
 0\to\Hom_{\Sp(H)}(Q_{d,k}(J_g^\Sigma),V)
 \to\Hom_{\Sp(H)}(Q_{d,k}(J),V)
 \to\Hom_{\Sp(H)}(\Ker(q_J)_k,V).
\]
The last arrow is precomposition with $\Ker(q_J)_k\to Q_{d,k}(J)$. Its kernel consists of the equivariant maps that factor through $Q_{d,k}(J_g^\Sigma)$. We first construct one such map in degree six, then determine the full cokernel in that degree before turning to degree seven.
\subsection{The symmetric square in degree six for closed surfaces}\label{subsec:closed-six}

At depth three Morita's refinement records degrees three through five. In degree six we must divide out by brackets of degree-three elements. For Theorem~\ref{main:F}(1) we use the surviving copy of $S^2H$ to detect the same sixfold commutator in the kernels of both maps in~\eqref{eq:mss-question} for every $g\ge3$.
\begin{theorem}\label{th:closed-six}
Suppose $g\ge3$. For the bracket map between the Johnson images of a closed surface
\[
 \Lambda^2J_g^\Sigma(3)\longrightarrow J_g^\Sigma(6),
\]
the multiplicity of $S^2H$ is zero in the source and one in the target. Consequently $Q_{3,6}(J_g^\Sigma)$ contains exactly one copy of $S^2H$.
\end{theorem}

\begin{proof}
\textbf{Multiplicity in the source.}\enspace By Asada--Nakamura \cite[Thm.~A(3), $n=0$]{AsadaNakamura}, we have $J_g^\Sigma(3)=[31^2]_{\Sp}$. More generally, if an irreducible representation $V$ is indexed by a partition of odd size, then $\Lambda^2 V$ does not contain $S^2H$. Indeed, $H\otimes V$ decomposes by the Pieri rule for adding or removing one box
\cite[Cor.~3.6(1)]{Okada} as a sum of distinct irreducible representations indexed by partitions of even size. Each summand is self-dual and its invariant bilinear form is symmetric. To see this, take the representative of the longest element given by $a_i\mapsto-b_i,\ b_i\mapsto a_i$ and denote it by $w$. A highest weight vector $v$ and the lowest weight vector $wv$ span lines of opposite weights. Nondegeneracy implies that their pairing is nonzero. Since $w^2=-I$ acts trivially on each summand, interchanging $v,wv$ preserves this pairing. Thus by Schur's lemma $H\otimes V$ admits no nonzero invariant alternating form. But
\[
 \Lambda^2(H\otimes V)
 \cong (S^2H\otimes\Lambda^2V)\oplus(\Lambda^2H\otimes S^2V),
\]
so the assertion about the source follows by self-duality of $S^2H$.

\textbf{Multiplicities in $J_{g,1}^\Sigma(6)$ and $\Ker(q_J)_6$.}\enspace In sufficiently large genus Morita--Sakasai--Suzuki
\cite[Thm.~1.7, Table~1]{MSS15} give multiplicity one for $S^2H$ in $J_g^\Sigma(6)$ and two in $\Ker(q_J)_6$. Hence by~\eqref{eq:closed-capping} the multiplicity in $J_{g,1}^\Sigma(6)$ is three. To pass to smaller genus we compute the multiplicities in $J_{g,1}^\Sigma(6)$ and in $\Ker(q_J)_6$ separately.

First, the multiplicity in $J_{g,1}^\Sigma(6)$ is at most three for $g\ge3$. Indeed, any map from $J_{g,1}^\Sigma(6)$ to $S^2H$ equivariant under $\Sp(H)$ extends by complete reducibility to $H^{\otimes8}$. By the first fundamental theorem for the symplectic group
\cite[Thm.~4.8(1)]{LZ}, the extension is a linear combination of maps that contract three pairs by $\omega$ and take the symmetric product of the two remaining letters. Terms pairing the two output slots vanish upon symmetrization. For $g'>g$ embed $H$ as a symplectic subspace of the first homology in genus $g'$, denoted by $H'$.
By \cite[Prop.~3.4(i)]{MSS15}, the inclusion of tensor powers maps $J_{g,1}^\Sigma(6)$ into $J_{g',1}^\Sigma(6)$. Thus the same contractions on $H'$ give an equivariant map restricting to the original one. Equivariant maps that are linearly independent in smaller genus remain linearly independent after extension, giving the bound.

Next, the multiplicity in $\Ker(q_J)_6$ is constant for $g\ge3$. By the character formula for the surface group \cite[Thm.~4.3(ii)]{MSS15}, \cite[Prop.~4.2]{Filip} (see \S\ref{sec:seven} for the coefficients), $\operatorname{ch}(\Ker(q_J)_6)$ is a linear combination of characters of Schur functors of size $m\le6$ with coefficients independent of the genus. Indeed, the products of power sums in the formula have weight at most six. For even $2\le m\le6$ a basis of $\Hom_{\Sp(H)}(H^{\otimes m},S^2H)$ consists of contractions leaving two letters free and pairing the others. These contractions span by the first fundamental theorem for the symplectic group. For independence, insert $a_1$ in both free positions and use successively as many of the pairs $(a_2,b_2),(a_3,b_3)$ as needed in the other positions. Only the specified contraction gives $\pm a_1^2$, and all others vanish. The symmetric group permutes this basis with signs determined by the orientations of the pairs, independently of genus. For $m=0$ or for odd tensor degree the space of homomorphisms vanishes. Schur--Weyl duality therefore gives constant multiplicity in each Schur functor, so the stable multiplicity of two in $\Ker(q_J)_6$ from \cite[Table~1]{MSS15} holds for every $g\ge3$.

\textbf{Three contractions and their values.}\enspace We now show that the multiplicity of $S^2H$ in $J_{g,1}^\Sigma(6)$ equals the upper bound of three. Number the slots in $H\otimes\LL_7(H)\subset H^{\otimes8}$ from the root as $1,\ldots,8$. For three prescribed pairs, let $\varphi_{ij,kl,pq}:H^{\otimes8}\to S^2H$ evaluate $\omega$ on each pair in the indicated order and multiply the symmetric product of the letters in the remaining slots $1,2$ by the three resulting scalars. Each chord runs from left to right. The two open circles mark the unpaired slots.
\newcommand{\threechords}[3]{%
\begin{tikzpicture}[x=.405cm,y=.49cm,baseline=-.3ex]
\draw[gray!65,-{Stealth[length=1.6mm]}] (.5,0)--(8.65,0);
\foreach \i/\j in {#1,#2,#3}{
 \draw[ink,thick,preaction={draw=white,line width=2.5pt}]
   (\i,0) arc[start angle=180,end angle=0,radius={(\j-\i)/2}];}
\foreach \x in {1,...,8}{
 \fill (\x,0) circle (1.4pt);
 \node[below,font=\scriptsize] at (\x,0) {\x};}
\foreach \x in {1,2}{\draw[fill=white] (\x,0) circle (2pt);}
\end{tikzpicture}}
\[
\begin{array}{@{}ccc@{}}
 \threechords{3/4}{5/7}{6/8} &
 \threechords{3/4}{5/8}{6/7} &
 \threechords{3/5}{4/8}{6/7}\\
 \varphi_1=\varphi_{34,57,68}&
 \varphi_2=\varphi_{34,58,67}&
 \varphi_3=\varphi_{35,48,67}.
\end{array}
\]
To obtain two independent evaluations from $\Ker(q_J)_6$ we use the following derivations. Put $\Omega=\sum_i[a_i,b_i]\in\LL_2(H)$. For $x\in H$ define
\[
 D_x(z)\coloneqq [x,z]+\omega(z,x)\Omega\qquad(z\in H).
\]
Our convention identifies a root $u$ with $z\mapsto\omega(u,z)$, so this derivation corresponds to $-\sum_i x\wedge a_i\wedge b_i\in J_{g,1}^\Sigma(1)$. For example, $D_{a_1}(b_1)=[a_1,b_1]-\Omega$. Capping the boundary sends $\Omega$ to zero, so $D_x$ becomes $\operatorname{ad}(x)$. For $x=[\gamma]$ this is the degree-one derivation of the inner automorphism $z\mapsto\gamma z\gamma^{-1}$ induced by pushing the marked point along $\gamma$. This is Johnson's disk-pushing formula in our sign convention \cite[Lem.~2.8]{Putman}. Since $\Ker(q_J)_1\cong H$ is the unique copy of the standard representation in $\Lambda^3H$, the derivations $D_x$ span $\Ker(q_J)_1$. By generation in degree one in~\eqref{eq:closed-capping}, $\Ker(q_J)_r$ is spanned by the right-normed brackets
\[
 D(x_1,\ldots,x_r)\coloneqq [D_{x_1},[D_{x_2},\ldots,[D_{x_{r-1}},D_{x_r}]\ldots]]
 \qquad(r\ge2).
\]
Let $D$ be the derivation obtained from the inner brackets. Since $D(\Omega)=D_x(\Omega)=0$, setting $\delta_x=D_x-\operatorname{ad}(x)$ gives
\begin{equation}\label{eq:push-rec}
 [D_x,D](z)=\delta_x(D(z))+[z,D(x)],\qquad
 \delta_x(y)\coloneqq \omega(y,x)\Omega,\qquad \delta_x(\Omega)=-[x,\Omega].
\end{equation}
Indeed, apply $D$ to $[x,z]+\omega(z,x)\Omega$ and subtract. This allows us to expand in the tensor algebra while treating $\Omega$ as a single symbol. Since the root letter $u$ represents $z\mapsto\omega(u,z)$, a factor $\omega(z,u)$ places $-u$ at the root. When the letter $z$ remains in the output, substitute $z=\sum_i(\omega(a_i,z)b_i-\omega(b_i,z)a_i)$. Thus we insert $\Omega$ into the root slot and the slot of $z$, in that order.

Read a triple $(u,v,w)$ as $u\wedge v\wedge w$ with the indicated cyclic order. Let $W\in J_{g,1}^\Sigma(6)$ be the right-normed bracket of the following six tripods.
\[
 (b_2,b_3,a_2),\ (a_1,a_3,b_3),\ (a_1,a_2,b_1),\ (b_1,a_1,a_3),\ (b_1,a_1,b_3),\ (a_1,a_3,b_2).
\]
Evaluating $uv\in S^2H$ by $(a_1^*)^2(uv)=a_1^*(u)a_1^*(v)$ gives the following values, where $X=2g$.
\begin{equation}\label{eq:closed-six-values}
\begin{array}{c|rrr}
 &(a_1^*)^2 \varphi_1&(a_1^*)^2 \varphi_2&(a_1^*)^2 \varphi_3\\ \hline
 D(a_1,a_2,b_2,a_3,b_3,a_1)&-1&-1&0\\
 D(a_1,a_2,a_3,b_2,b_3,a_1)&X-3&2-4X&-5\\
 W&1&-1&0
\end{array}.
\end{equation}
For the first two rows use~\eqref{eq:push-rec}. Each closed contraction contributes $\pm X$ according to its orientation (Appendix~\ref{app:push-six}). For the third row take the difference of the two compositions of derivations at every step. In $W(b_1)$ retain the words starting with $a_1$ and contract the remaining six letters in the prescribed order. Expansion along the third column gives determinant $5(1+1)=10$, so the multiplicity in $J_{g,1}^\Sigma(6)$ is three. By~\eqref{eq:closed-capping} the multiplicity for the closed surface is $3-2=1$.
\end{proof}

To detect this symmetric square we determine which linear combinations of the three contractions descend to the closed surface.
\begin{proposition}\label{prop:square}
Suppose $g\ge3$. The $\Sp(H)$-equivariant map
\[
 \Phi_6\coloneqq \left.(\varphi_1-\varphi_2+(2g-1)\varphi_3)\right|_{J_{g,1}^\Sigma(6)}
\]
induces a surjection from $Q_{3,6}(J_g^\Sigma)$ onto $S^2H$.
\end{proposition}
\begin{proof}
The first two rows of~\eqref{eq:closed-six-values} are independent. Since $\Hom_{\Sp(H)}(\Ker(q_J)_6,S^2H)$ is two-dimensional, these two evaluations determine the restrictions. Up to a scalar the only coefficients annihilating both rows are $(1,-1,2g-1)$. Hence $\Phi_6$ vanishes on $\Ker(q_J)_6$ and descends to the closed surface. By Theorem~\ref{th:closed-six} the resulting map also annihilates the bracket of degrees $3+3$. Since $(a_1^*)^2\Phi_6(W)=2$, irreducibility of $S^2H$ gives surjectivity.
\end{proof}

We now realize the six tripods defining $W$ by mapping classes, using bounding pairs that we will also need in \S\ref{sec:marked}.
For positive indices write $e_i\coloneqq a_i$ and for negative indices write $e_{-i}\coloneqq b_i$.
For $i>0,\ j\ne0,\ |j|\ne i$ choose a genus-one bounding pair enclosing handle $i$, with common homology class $\operatorname{sgn}(j)e_j$. Denote the two curves by $\alpha$ and $\beta$.
In $\Sigma_{g,1}$ join an annular neighborhood of a standard curve in this class to the $i$th one-holed torus by an embedded band meeting each subsurface in a single boundary arc. Smoothing the corners gives a genus-one subsurface with boundary $\alpha\cup\beta$ (Figure~\ref{fig:bp-band}). By Johnson's formula \cite[Lem.~4B]{Johnson} we may order them so that
\[
 f_{i,j}\coloneqq T_\alpha T_\beta^{-1},\qquad
 \tau_{g,1}(1)(f_{i,j})=-\operatorname{sgn}(j)\,a_i\wedge b_i\wedge e_j.
\]
Here and below, the values of iterated brackets of these tripods are independent of the bands.
\input{paper/bp_band}

Morita, Sakasai and Suzuki use a stable genus convention unless a range is specified \cite[end of the introduction]{MSS}. The following obstruction holds for every $g\ge3$.
\begin{proposition}[A common obstruction at depth three]\label{cor:closed-mss}
Let $g\ge3$ and set $d=3$ in the two maps~\eqref{eq:mss-question} of \cite[Problem~7.6]{MSS}. There is a sixfold commutator $x\in\Gamma_6\mathcal I_g$ whose classes in $H_1(\Gamma_3\mathcal I_g;\Q)$ and $H_1(\mathcal M_g(3);\Q)$ are both nonzero and lie in the kernels of $(\widetilde\tau_g(3))_*$ and $(\dcCM)_*\oplus(\widetilde\tau_g(3))_*$, respectively. Thus neither map induces an injection on rational abelianizations.
\end{proposition}

\begin{proof}
Choose $h\in\M$ inducing $b_1\mapsto b_1+a_3$, $b_3\mapsto b_3+a_1$ and fixing the remaining basis vectors. Such a lift exists since the indicated integral shear is symplectic and $\M$ surjects onto $\Sp(2g;\Z)$. Set
\[
 (f_1,\ldots,f_6)\coloneqq(f_{2,-3},f_{3,1}^{-1},f_{1,2},f_{1,3},f_{1,-3}^{-1},[h,f_{1,-2}]).
\]
All six elements lie in $\mathcal I_{g,1}$. The first five Johnson values are the first five tripods defining $W$, and equivariance gives the sixth,
\[
 \tau_{g,1}(1)([h,f_{1,-2}])=(h_*-1)(a_1\wedge b_1\wedge b_2)=a_1\wedge a_3\wedge b_2.
\]
For the projection $q:\M\to\mathcal M_g$ obtained by capping the boundary and forgetting the marked point, put
\[
 x\coloneqq q\bigl([f_1,[f_2,[f_3,[f_4,[f_5,f_6]]]]]\bigr)\in\Gamma_6\mathcal I_g.
\]
By bracket compatibility $\tau_g(6)(x)=q_J(W)$, so $(a_1^*)^2\Phi_6$ takes the value $2$ on this class by Proposition~\ref{prop:square}. Thus it lies outside the bracket image in degrees $3+3$. Applying~\eqref{seq} with $d=3$ to the closed surface gives an injection
\[
 Q_{3,6}(J_g^\Sigma)\lhook\joinrel\longrightarrow
 H_1\bigl(\mathcal M_g(3)/\mathcal M_g(7);\Q\bigr).
\]
By construction the injection sends the class of $q_J(W)$ to the homology class of $x$. Thus under the composite
\[
 H_1(\Gamma_3\mathcal I_g;\Q)\longrightarrow H_1(\mathcal M_g(3);\Q)
 \longrightarrow H_1\bigl(\mathcal M_g(3)/\mathcal M_g(7);\Q\bigr)
\]
the class of $x$ has nonzero image and hence is nonzero in both the first and the middle groups.

Before projection our commutator belongs to $\M(6)$, so the depth-three refinement for the surface with one boundary component vanishes on it \cite[Thm.~22, Cor.~23]{Heap}. The closed refinement is obtained by descent \cite[discussion of (9)]{MSS}, so $\widetilde\tau_g(3)(x)=0$. Also $\dcCM$ is conjugation-invariant on $\mathcal M_g(2)$ \cite{MSS} and therefore vanishes on $[\mathcal I_g,\Gamma_2\mathcal I_g]=\Gamma_3\mathcal I_g$. This proves both assertions.
\end{proof}

Morita--Sakasai--Suzuki \cite[Prop.~7.7]{MSS} described the rationalization of $\mathcal M_g(3)/\Gamma_5\mathcal I_g$ by $\dcCM$ and the components in degrees three and four, and that of $\mathcal M_g(4)/\Gamma_7\mathcal I_g$ by $\dcCM$ and the components in degrees four through six. Their conjecture concerning equation~(10) asks for injectivity modulo torsion on $\mathcal M_g(d)/\Gamma_{2d}\mathcal I_g$. The element $x$ above is trivial in both depth-three quotients, by $\Gamma_5\mathcal I_g$ and by $\Gamma_6\mathcal I_g$. Thus the failure of injectivity for the two maps of Problem~7.6 is compatible with the conjecture concerning equation~(10).

\input{paper/closed_six}

\subsection{Degrees seven and eight for closed surfaces}\label{subsec:closed-seven}
For $g\ge21$, Lemma~\ref{lem:closed-comparison} identifies $\gr^\Gamma_j\mathcal I_g\otimes\Q$ with $J_g^\Sigma(j)$ via~\eqref{eq:closed-hain} for $j=3,4,7$. In this range the following multiplicities obstruct surjectivity of the bracket in degrees $3+4$.
\begin{equation}\label{eq:seven-obstruction}
 \begin{aligned}
 \dim\Hom_{\Sp(H)}(S^3H,J_g^\Sigma(3)\otimes J_g^\Sigma(4))&=3,\\
 \dim\Hom_{\Sp(H)}(S^3H,J_g^\Sigma(7))&=4.
 \end{aligned}
\end{equation}
Indeed, the characters in \cite{GGdata} give $\gr^\Gamma_3\mathcal I_g\otimes\Q\cong[31^2]_{\Sp}$, and the irreducible summands of $\gr^\Gamma_4\mathcal I_g\otimes\Q$ are
\[
 [42]_{\Sp},\quad [31^3]_{\Sp},\quad [2^3]_{\Sp},\quad [31]_{\Sp},\quad [2]_{\Sp},
\]
each with multiplicity one. The same tables give multiplicity $4$ for $[3]_{\Sp}$ in $\gr^\Gamma_7\mathcal I_g\otimes\Q$.

By self-duality and the symplectic Pieri rule \cite[Thm.~3.2(1)]{Okada}, the multiplicity in $[31^2]_{\Sp}\otimes[\lambda]_{\Sp}$ of $[3]_{\Sp}$ is the number of ways to remove a horizontal strip from each of $(3,1,1)$ and $\lambda$ to obtain a common partition, removing three boxes in total. Denoting the remaining partition by $\nu$, we obtain for the five types above precisely the pairs
\[
 (\lambda,\nu)
 =\bigl((3,1),(2,1)\bigr),\
   \bigl((4,2),(3,1)\bigr),\
   \bigl((3,1,1,1),(2,1,1)\bigr).
\]
Thus $J_g^\Sigma(3)\otimes J_g^\Sigma(4)$ contains only three copies of $[3]_{\Sp}$ whereas the target contains four. By equivariance the image contains at most three.

\begin{cor}\label{cor:closed-eight}
If $g\ge21$, then $Q_{3,7}(J_g^\Sigma)$ contains at least one copy of $S^3H$, and $s_g^\Sigma(3)=8$.
\end{cor}
\begin{proof}
The first assertion follows from~\eqref{eq:seven-obstruction} by complete reducibility.
On the other hand, surjectivity in degree eight for a surface with one boundary component (Theorem~\ref{th:stop34}), together with
\eqref{eq:closed-quotient} gives $Q_{3,8}(J_g^\Sigma)=0$.
By~\eqref{eq:closed-hain} the Johnson image for the closed surface is also generated in degree one. Hence Lemma~\ref{lem:propagate} gives vanishing of all subsequent cokernels at the same genus.
\end{proof}

For every $g\ge3$, Theorem~\ref{th:pointpush} below constructs a surjection $Q_{3,7}(J_g^\Sigma)\twoheadrightarrow [31^2]_{\Sp}\oplus S^3H$ by contraction. Which linear combinations of the two $S^3H$-valued contractions in Theorem~\ref{t} descend to the closed surface?
\input{paper/marked}
\input{paper/pointpush}

\input{paper/descent}

%% file: paper/bp_band.tex
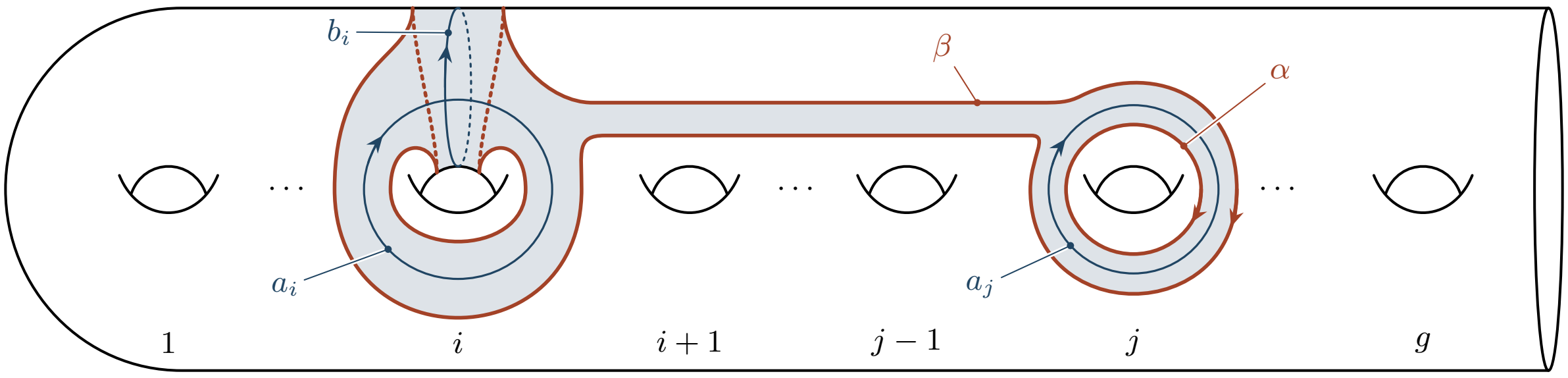
\begin{figure}[htbp]
\centering
\begin{tikzpicture}[x=.97cm,y=1cm,font=\small,line cap=round,line join=round,
  rim/.style={line width=.76pt},bp/.style={redchord,line width=1.05pt},
  hidden/.style={dash pattern=on .85pt off 1.6pt},
  directed/.style={-{Stealth[length=1.75mm,width=1.45mm]}}]
 \def\outline{(-.47,1.82)
  .. controls (-.47,1.30) and (-1.28,1.33) .. (-1.28,0)
  .. controls (-1.28,-1.72) and (1.28,-1.72) .. (1.28,0)
  .. controls (1.28,.38) and (1.22,.54) .. (1.52,.54)
  -- (5.94,.54) .. controls (6.13,.54) and (5.93,.32) .. (5.93,0)
  .. controls (5.93,-1.4) and (8.07,-1.4) .. (8.07,0)
  .. controls (8.07,.98) and (7.14,1.27) .. (6.46,.94)
  .. controls (6.32,.87) and (6.22,.87) .. (6.03,.87)
  -- (1.39,.87)
  .. controls (.95,.87) and (.47,1.33) .. (.47,1.82)}
 \def\inside{(-.22,.167) .. controls (-.22,.49) and (-.70,.56) .. (-.70,0)
  .. controls (-.70,-.70) and (.70,-.70) .. (.70,0)
  .. controls (.70,.56) and (.22,.49) .. (.22,.167)}
 \fill[ink!15,even odd rule] \outline -- cycle
   \inside -- cycle (7,0) ellipse (.70 and .65);
 \draw[rim] (11.3,1.82)--(-2.87,1.82) arc (90:270:1.82)--(11.3,-1.82);
 \draw[rim] (11.3,0) ellipse (.145 and 1.82);
 \foreach \x in {-3,0,2.4,4.65,7,10}{
  \begin{scope}[shift={(\x,0)}]
   \fill[white] (-.385,-.04) .. controls (-.25,.32) and (.25,.32) .. (.385,-.04)
    .. controls (.25,-.29) and (-.25,-.29) .. cycle;
   \draw[rim] (-.51,.14) .. controls (-.30,-.36) and (.30,-.36) .. (.51,.14);
   \draw[rim] (-.385,-.04) .. controls (-.25,.32) and (.25,.32) .. (.385,-.04);
  \end{scope}
 }
 \foreach \x in {-1.75,3.525,8.52} \node at (\x,0) {$\cdots$};
 \draw[bp] \outline;
 \draw[bp] \inside;
 \foreach \s in {-1,1}
  \draw[bp,hidden] (\s*.47,1.82) .. controls (\s*.47,1.40)
     and (\s*.21,.53) .. (\s*.22,.167);
 \draw[bp] (7,0) ellipse (.70 and .65);
 \draw[bp,directed] (8.07,0) .. controls (8.07,-.14) and (8.049,-.266) .. (8.010,-.378);
 \draw[bp,directed] (7.70,0) arc (0:-31:.70 and .65);
 \draw[ink,semithick] (0,0) ellipse (.975 and .90);
 \draw[ink,semithick,directed] (0,0) ++(163:.975 and .90) arc (163:143:.975 and .90);
 \draw[ink,semithick,hidden] (0,.23) .. controls (.18,.23) and (.18,1.82) .. (0,1.82);
 \draw[ink,semithick] (0,.23) .. controls (-.18,.23) and (-.18,1.82) .. (0,1.82);
 \draw[ink,semithick,directed] (-.135,1.025) .. controls (-.135,1.19) and (-.130,1.33) .. (-.114,1.45);
 \draw[ink,semithick] (7,0) ellipse (.88 and .845);
 \draw[ink,semithick,directed] (7,0) ++(163:.88 and .845) arc (163:143:.88 and .845);
 \tikzset{pointer/.style={line width=.38pt,
   preaction={draw=white,line width=1.4pt,shorten >=1.5pt}}}
 \path (222:.975 and .90) coordinate (ai);
 \coordinate (bi) at (-.10125,1.57156);
 \path (7,0) ++(222:.88 and .845) coordinate (aj);
 \path (7,0) ++(42:.70 and .65) coordinate (alpha);
 \coordinate (beta) at (5.38,.87);
 \foreach \p/\t/\c/\x/\y in {
   ai/a_i/ink/-1.79/-.98,bi/b_i/ink/-1.23/1.58,aj/a_j/ink/5.42/-.98,
   alpha/\alpha/redchord/8.52/1.18,beta/\beta/redchord/5.02/1.42}{
  \node[\c,inner sep=1.2pt] (label-\p) at (\x,\y) {$\t$};
  \draw[\c,pointer] (label-\p) -- (\p);
  \fill[\c] (\p) circle (1.02pt);
 }
 \foreach \x/\t in {-3/1,0/i,2.4/{i+1},4.65/{j-1},7/j,10/g}
  \node at (\x,-1.54) {$\t$};
\end{tikzpicture}

\caption{A bounding pair on $\Sigma_{g,1}$ for $1<i<j<g$. The curves $\alpha$ and $\beta$ represent $a_j$ and bound the shaded genus-one subsurface.}
\label{fig:bp-band}
\end{figure}

%% file: paper/closed_six.tex
\subsection{Descent of contractions and the decomposition in degree six}

For $m=2d$ we show that the map to the quotient of cyclic differences constructed in Section~\ref{sec:closed} factors through the surjection $Q_{d,m}(J_{g,1}^\Sigma)\twoheadrightarrow Q_{d,m}(J_g^\Sigma)$ induced by $q_J$.
\begin{proposition}\label{prop:closed-words}
Let $g,d\ge3$ and $m=2d$. Let $V$ be spanned by a subset of the chosen basis of $H^+$, and let $\pi:H\to V$ kill the other basis letters and $H^-$. The rule
\[
 [q_J(D)]\longmapsto [\pi^{\otimes m}t_H(D)]\qquad (D\in J_{g,1}^\Sigma(m))
\]
defines a map $Q_{d,m}(J_g^\Sigma)\to W^-_{m,d,d}(V)$.
It is surjective if $g\ge4$ and $\dim V=g-2$. For $V=H^+$ and $g\ge m+2$ it restricts to an isomorphism on weight $m$.
\end{proposition}
\begin{proof}
The first paragraph of the proof of Theorem~\ref{th:surface} gives the map on $Q_{d,m}(J_{g,1}^\Sigma)$.
Indeed, vanishing of the cyclic trace and the inclusion of contracted brackets in~\eqref{eq:rel} need no spare letters.
By~\eqref{eq:closed-quotient} it remains to show that the map kills $\Ker(q_J)_m$.

Contraction preserves weight, and projection retains only weight $m$. Hence in the spanning brackets of the $D_x$ in the proof of Theorem~\ref{th:closed-six} we need only take $x\in H^+$ at every entry. Then $D_x$ restricts to $\ad(x)$ on $\LL(H^+)$, so each right-normed bracket restricts to $\ad(w)$ with $w=[x,w']$ and $w'\in\LL_{m-1}(H^+)$. There is exactly one dual letter at this weight, so~\eqref{eq:mirror} applies. Writing $w=\sum_i a_i w_i$ and contracting the first letter of $wa_i-a_iw$ before projecting gives
\[
 t_{H^+}(\ad(w))=\sum_i w_i a_i-gw=\rho w-gw,
 \qquad w=(1-\rho)(xw').
\]
Since $m-1\ge d+1$, $w'$ belongs to the two-sided ideal generated by $\LL_{d+1}(H^+)$.
Thus $w$ and $\rho w$ lie in $(1-\rho)I^{\mathrm{cyc}}_{d+1,m}(H^+)$.
Reversal and projection preserve these relations, proving descent. Both assertions about the resulting map now follow from Theorem~\ref{th:surface}, since $q_J$ is surjective and preserves weights.
\end{proof}

We now determine the full decomposition of $Q_{3,6}(J_g^\Sigma)$. For partitions of size less than six we determine the image of point-pushing by characters and minors.
\begin{theorem}\label{th:allclosed}
For $g\ge18$ the cokernel in degree six for a closed surface decomposes as follows.
\[
 Q_{3,6}(J_g^\Sigma)\cong
 [42]_{\Sp}\oplus[321]_{\Sp}\oplus[31^3]_{\Sp}\oplus[2^3]_{\Sp}
 \oplus[31]_{\Sp}\oplus[2^2]_{\Sp}\oplus[21^2]_{\Sp}\oplus[2]_{\Sp}.
\]
\end{theorem}
\begin{proof}
By Theorem~\ref{th:surface}, weight eight vanishes in the cokernel for a surface with one boundary component, hence also in its closed-surface quotient. At weight six the capping map is an isomorphism, since the isomorphism to $W^-_{6,3,3}(H^+)$ of that theorem factors through it by Proposition~\ref{prop:closed-words}. Thus the four constituents of size six in Theorem~\ref{th:six} retain their multiplicities.

For partitions of sizes two and four we first obtain lower bounds from characters. Since $6\le g/3$, the comparison~\eqref{eq:closed-hain} preserves the multiplicities of the four irreducible representations in Table~\ref{tab:closed-six}. The stable character \cite{GGdata,KRW} gives the first row. The second is obtained by taking the exterior square of $J_g^\Sigma(3)=[31^2]_{\Sp}$. In each column the target multiplicity exceeds the source multiplicity by one, so by equivariance each of these representations occurs at least once in the cokernel.
\begin{center}\begin{minipage}{\linewidth}\centering
\captionof{table}{Source and target multiplicities for $3+3$ on a closed surface}\label{tab:closed-six}
\begin{tabular}{@{}lrrrr@{}}\toprule
 & $[31]_{\Sp}$ & $[2^2]_{\Sp}$ & $[21^2]_{\Sp}$ & $[2]_{\Sp}$\\ \midrule
$J_g^\Sigma(6)$ &2&5&2&1\\
$\Lambda^2J_g^\Sigma(3)$ &1&4&1&0\\ \bottomrule
\end{tabular}
\end{minipage}\end{center}
By Theorem~\ref{th:six}, in $Q_{3,6}(J_{g,1}^\Sigma)$ each of these representations occurs twice, and $[1^2]_{\Sp}$ occurs once.
Thus in $Q_{3,6}(J_{g,1}^\Sigma)$ the image of $\Ker(q_J)_6$ contains at most one copy of each of these five representations. Weighting the multiplicities by the dimensions of the corresponding Specht modules gives upper bounds of $1+1=2$ and $3+2+3=8$ for sizes two and four, respectively.
The two minors in Appendix~\ref{app:push-six} attain these bounds. The multiplicity of each of the five representations in the image of $\Ker(q_J)_6$ must therefore equal its upper bound. In the resulting quotient $Q_{3,6}(J_g^\Sigma)$ each of the four types in Table~\ref{tab:closed-six} has multiplicity one, and $[1^2]_{\Sp}$ has multiplicity zero.
\end{proof}

%% file: paper/marked.tex
\subsection{Detection in degree seven by contraction before passage to cyclic words}\label{sec:marked}

\begin{theorem}\label{t}
For $g\ge3$ there is an $\Sp(H)$-equivariant surjection
\[
 J(7)/[J(3),J(4)]\ \longrightarrow\
 [31^2]_{\Sp}\oplus(S^3 H)^{\oplus2}.
\]
This map is $\Phi_7^{(3)}\oplus\Phi_7^{(1)}\oplus\Phi_7^{(2)}$. Each component factors through the contraction of the first letter $t_7:J(7)\to H^{\otimes7}$.
For $g\ge13$ this surjection is an isomorphism. The images of three explicit iterated commutators and their conjugates under $\M$ span the target over the rationals.
\end{theorem}
Appendix~\ref{app:det} verifies that the three contractions vanish on $[J(3),J(4)]$. Only injectivity uses the multiplicities in Theorem~\ref{th:seven}. Additional summands may occur for $3\le g<13$.

The Enomoto--Satoh trace \cite{ES} on $\mathfrak h_{g,1}(7)$ is $\operatorname{Tr}^{\mathrm{cyc}}_7$ in the convention of Definition~\ref{def:leading-contraction}. It vanishes on $J(7)$ \cite[Rem.~7.4]{MassSak}. Before passage to cyclic coinvariants, however, $t_7(J(7))\subset(1-\rho)H^{\otimes7}$ retains the differences arising from a change of initial position. We use the order of the seven letters to find contractions vanishing on $t_7([J(3),J(4)])$ that distinguish the images of three iterated commutators.

\subsubsection{Two maps to the symmetric cube}
For four distinct positions with $1\le i<j\le7$ and $1\le k<l\le7$, define $C_{ij,kl}:H^{\otimes7}\to S^3H$ by
\[
 C_{ij,kl}(v_1\cdots v_7)=
 \omega(v_i,v_j)\omega(v_k,v_l)\prod_{s\notin\{i,j,k,l\}}v_s,
\]
where the product is taken in the symmetric algebra. The two maps to the symmetric cube are
\[
 \Phi_7^{(1)}\coloneqq (C_{16,57}+C_{36,57})\circ t_7,\qquad
 \Phi_7^{(2)}\coloneqq (C_{13,26}-C_{14,57})\circ t_7 .
\]
\newcommand{\chord}[5]{%
\begin{tikzpicture}[x=.45cm,y=.48cm,baseline=-.3ex]
\draw[gray!65,-{Stealth[length=1.6mm]}] (.5,0)--(7.65,0);
\draw[ink,thick] (#1,0) to[out=75,in=105] (#2,0);
\draw[redchord,thick] (#3,0) to[out=75,in=105] (#4,0);
\foreach \x in {1,...,7}{\fill (\x,0) circle (1.4pt);\node[below,font=\scriptsize] at (\x,0) {\x};}
\foreach \x in {#5}{\draw[fill=white] (\x,0) circle (2pt);}
\end{tikzpicture}}
\begin{center}
$\chord{1}{6}{5}{7}{2,3,4}\ +\ \chord{3}{6}{5}{7}{1,2,4}
\qquad
\chord{1}{3}{2}{6}{4,5,7}\ -\ \chord{1}{4}{5}{7}{2,3,6}$

{\small The sum on the left gives $\Phi_7^{(1)}$ and the difference on the right gives $\Phi_7^{(2)}$. Each chord contracts from left to right. The three open circles represent the symmetric product.}
\end{center}

\subsubsection{The map associated with the partition \texorpdfstring{$(3,1,1)$}{(3,1,1)}}
The third map takes values in $[31^2]_{\Sp}$. For $D\in J(7)$ we specify its value on generators of the dual representation. Choose $u^*,v^*,w^*\in H^*$ pairwise orthogonal for the dual intersection form. We evaluate $\Phi_7^{(3)}(D)$ on $(u^*)^2\otimes(u^*\wedge v^*\wedge w^*)$ by the rule in Table~\ref{tab:det-words}.
Each seven-letter word represents a functional. Contract the two positions labeled $x$ from left to right using $\omega$.
Evaluate the two positions labeled $a$ against $u^*$. Order the remaining vectors according to the labels $d,b,c$ and apply $u^*\wedge v^*\wedge w^*$ to them, using the determinant without division by $3!$.
For example,
\[
 \texttt{bdxacxa}(v_1\cdots v_7)=
 \omega(v_3,v_6)u^*(v_4)u^*(v_7)
 (u^*\wedge v^*\wedge w^*)(v_2,v_1,v_5).
\]
For $D\in J(7)$ the value of the indicated linear combination of the functionals on $t_7(D)$ defines $\Phi_7^{(3)}(D)(u^*,v^*,w^*)$.
\begin{center}\begin{minipage}{\linewidth}\centering
\captionof{table}{Coefficients of the contractions defining $\Phi_7^{(3)}$}\label{tab:det-words}
\begin{tabular}{@{}lrlrlr@{}}
\toprule
Word & Coeff. & Word & Coeff. & Word & Coeff.\\
\midrule
\texttt{bdxacxa}&6&\texttt{bdxcxaa}&3&\texttt{acxbdxa}&5\\
\texttt{baxdaxc}&12&\texttt{bdxaxac}&3&\texttt{baxdxca}&5\\
\texttt{cxbadxa}&$-4$&\texttt{baxdcxa}&$-11$&\texttt{adxcxba}&$-1$\\
\texttt{axbdcxa}&$-3$&\texttt{cxbaxda}&8&&\\
\bottomrule
\end{tabular}
\end{minipage}\end{center}

To identify the target, consider in $S^2H^*\otimes{\textstyle\bigwedge^3}H^*$ the subspace spanned by the tensors $(u^*)^2\otimes(u^*\wedge v^*\wedge w^*)$. Every independent isotropic triple extends to a symplectic basis, so this subspace is the span of the orbit of a highest weight vector.
Its weight is $2\varpi_1+\varpi_3$, corresponding to the partition $(3,1,1)$, where the $\varpi_i$ are the fundamental weights.
Each expression is a linear functional on this span, so $\Phi_7^{(3)}(D)$ belongs to its dual $[31^2]_{\Sp}$.

\begin{lemma}\label{lem:det}
For $g\ge3$ the maps $\Phi_7^{(1)},\Phi_7^{(2)},\Phi_7^{(3)}$ vanish on $[J(3),J(4)]$.
\end{lemma}
\begin{proof}
By Theorem~\ref{known:generation} and Jacobi it suffices to bracket two left-normed words in three and four tripods. Contract the first two letters of the resulting nine-tensor and apply the three formulas above. In the first two components evaluate against $(u^*)^3$ and polarize. In the third use an isotropic triple $(u^*,v^*,w^*)$. Every coefficient of the resulting products of pairings and evaluations vanishes by Appendix~\ref{app:det}. This identity holds even when the products are linearly dependent.
\end{proof}
To prove surjectivity in Theorem~\ref{t} it thus suffices to construct elements that detect the three summands independently.

\subsubsection{Three iterated commutators on the surface}
Recall the bounding pair maps $f_{i,j}$ fixed just before Proposition~\ref{cor:closed-mss}.
For example, summing over the three roots gives
\[
 \tau_{g,1}(1)(f_{1,2})=-\treeThree{a_1}{b_1}{a_2}
 \quad\Longrightarrow\quad
 \begin{cases}
 a_1\longmapsto [a_2,a_1],\\
 b_1\longmapsto -[b_1,a_2],\\
 b_2\longmapsto -[a_1,b_1].
 \end{cases}
\]
The derivation vanishes on all other basis vectors.

For seven mapping classes $f_0,\ldots,f_6$ put
\[
 W(f_0,\ldots,f_6)\coloneqq [f_0,[[[[[f_1,f_2],f_3],f_4],f_5],f_6]],
\]
where $[f,h]=fhf^{-1}h^{-1}$. If every $f_i$ lies in the Torelli group, then $W\in\Gamma_7\mathcal I_{g,1}\subset\M(7)$. In Table~\ref{tab:commutators}, $(i,j)$ stands for $f_{i,j}$.
\begin{center}\begin{minipage}{\linewidth}\centering
\captionof{table}{Torelli elements in the three sevenfold commutators}\label{tab:commutators}
\begin{tabular}{@{}clllllll@{}}
\toprule
&$f_0$&$f_1$&$f_2$&$f_3$&$f_4$&$f_5$&$f_6$\\
\midrule
$W_1$&$(1,2)$&$(1,-2)$&$(3,1)$&$(3,1)$&$(2,-1)$&$(2,1)$&$(3,1)$\\
$W_2$&$(1,2)$&$(2,1)$&$(1,-2)$&$(1,-2)$&$(1,2)$&$(2,1)$&$(2,1)$\\
$W_3$&$(3,1)$&$(3,2)$&$(1,-2)$&$(2,1)$&$(1,2)$&$(2,3)$&$(2,1)$\\
\bottomrule
\end{tabular}
\end{minipage}\end{center}
Put $D_i\coloneqq \tau_{g,1}(7)(W_i)$ and let $a_i^*$ denote the dual basis vector extracting the coefficient of $a_i$.
\begin{center}\begin{minipage}{\linewidth}\centering
\captionof{table}{Degree-seven contractions and cyclic trace on the commutators}\label{tab:det-values}
\begin{tabular}{@{}crrrr@{}}
\toprule
&$\Phi_7^{(1)}(D_i)$&$\Phi_7^{(2)}(D_i)$&$\Phi_7^{(3)}(D_i)(a_1^*,a_2^*,a_3^*)$&$\operatorname{Tr}^{\mathrm{cyc}}_7(D_i)$\\
\midrule
$W_1$&$-2a_1^3$&$2a_1^3$&0&0\\
$W_2$&$-12a_1^3$&$16a_1^3$&0&0\\
$W_3$&0&0&8&0\\
\bottomrule
\end{tabular}
\end{minipage}\end{center}
For Table~\ref{tab:det-values} replace $f_{i,j}$ by the derivation corresponding to $-\operatorname{sgn}(j)\,a_i\wedge b_i\wedge e_j$ and take commutators of derivations. To obtain $t_7$, sum over basis letters $e_j$ the terms of the image of $e_j$ beginning with $e_j$, deleting that initial letter.

\begin{proof}[Proof of Theorem~\ref{t}]
Let $g\ge3$. The images of the $W_i$ and their conjugates span an $\Sp(2g;\Z)$-stable subspace, hence an $\Sp(H)$-submodule by the stabilizer argument in the proof of Theorem~\ref{th:surface}. In the third row of Table~\ref{tab:det-values} both symmetric components vanish and the evaluation of $\Phi_7^{(3)}(D_3)$ is nonzero. Thus this submodule contains the irreducible summand $[31^2]_{\Sp}$.
In the first two rows the coefficients of $a_1^3$ in the two symmetric components form a matrix of determinant $-8$. The projection of the submodule to $(S^3H)^{\oplus2}$ therefore contains $(a_1^3,0)$ and $(0,a_1^3)$, so it is surjective by irreducibility of $S^3H$.
This proves surjectivity in Theorem~\ref{t}. For $g\ge13$ comparison of dimensions with Theorem~\ref{th:seven} gives injectivity.
\end{proof}

For $g\ge5$ we have $2g\ge9$. Since $\gcd(3,4)=1$, Theorem~\ref{th:free} shows that on passing to the free group the Johnson image of each $W_i$ is a linear combination of brackets of type $3+4$. For the surface, Lemma~\ref{lem:det} shows that all three contractions vanish on such brackets, whereas each row of Table~\ref{tab:det-values} has a nonzero entry.

For every $g\ge3$ the three evaluations above show that the $D_i$ are independent modulo $[J(3),J(4)]$. By Lemma~\ref{lem:parity} their classes correspond to the images of the $W_i$ in $F^7/F^8$. Thus the $W_i$ are independent in $H_1(\M(3);\Q)$. The detecting maps are defined on the seventh graded quotient. We assume no natural projection onto it from the full abelianization.

Sending the class of $D$ to that of $t_7(D)$ and then applying the three contractions above gives successive surjections
\[
 J(7)/[J(3),J(4)]\ \longrightarrow\
 \frac{t_7(J(7))}{t_7([J(3),J(4)])}\ \longrightarrow\
 [31^2]_{\Sp}\oplus(S^3 H)^{\oplus2}.
\]
By Theorem~\ref{t} both maps are isomorphisms for $g\ge13$. Hence for $g\ge13$ and $D\in J(7)$ we have
\[
 D\in[J(3),J(4)]\quad\Longleftrightarrow\quad t_7(D)\in t_7([J(3),J(4)]).
\]

%% file: paper/pointpush.tex
\subsection{Point-pushing and the cokernel in degree seven for closed surfaces}\label{sec:pointpush}

We restrict the three contractions of Theorem~\ref{t} to $\Ker(q_J)_7$ in~\eqref{eq:closed-capping}. For $g\ge13$ this determines the full cokernel, refining Corollary~\ref{cor:closed-eight}.

\begin{theorem}\label{th:pointpush}
For $g\ge3$ the following two maps descend to the closed surface and together induce a surjection
\[
 \Phi_7^{(3)}\oplus\bigl((g+2)\Phi_7^{(1)}+(g+1)\Phi_7^{(2)}\bigr)\colon
 Q_{3,7}(J_g^\Sigma)\longrightarrow [31^2]_{\Sp}\oplus S^3H,
\]
which is an isomorphism for $g\ge13$. Moreover, for $g\ge10$ we have $s_g^\Sigma(3)=8$.
\end{theorem}

\begin{proof}
By \S\ref{subsec:closed-six} the iterated brackets $D(x_1,\ldots,x_7)$ span $\Ker(q_J)_7$. On these brackets the polynomial identities in Appendix~\ref{app:push-seven} give
\[
 \Phi_7^{(3)}|_{\Ker(q_J)_7}=0,\qquad \bigl((g+2)\Phi_7^{(1)}+(g+1)\Phi_7^{(2)}\bigr)|_{\Ker(q_J)_7}=0
 \quad (g\ge3).
\]
Indeed, the two symmetric evaluations in Table~\ref{tab:push-seven} are proportional to $(2g+2,-2g-4)$. For the input $D(a_1,a_2,a_1,a_3,b_2,b_3,a_1)$ the factor $m$ is one.
Equation~\eqref{eq:closed-quotient} and Theorem~\ref{t} give the asserted surjection.
For $m=1$ the first evaluation is $2g+2\ne0$. Hence the image of $\Ker(q_J)_7$ in the two symmetric cubes is nonzero and, being contained in the kernel of the displayed linear combination, equals that single copy of $S^3H$ by irreducibility.
For $g\ge13$ the cokernel for a surface with one boundary component is $[31^2]_{\Sp}\oplus(S^3H)^{\oplus2}$, so the induced surjection for a closed surface is an isomorphism. Finally, for $g\ge10$, Theorem~\ref{th:stop34} gives vanishing in degree eight for one boundary component. The projection in~\eqref{eq:closed-capping} preserves brackets, so it induces a surjection of cokernels and the closed-surface cokernel also vanishes. Nonvanishing in degree seven and Lemma~\ref{lem:propagate} now give the stopping degree.
\end{proof}

%% file: paper/descent.tex
\subsection{Closed surfaces and the lower central series of the Torelli group}\label{sec:descent}

Formula~\eqref{eq:closed-quotient} describes the effect of point-pushing on the bracket cokernel. To pass to closed surfaces at the group level, we compare the kernels of capping on $\Gamma_d\mathcal I_{g,1}$ and on $\M(d)$ in rational first homology.

The capping homomorphism $q:\M\to\mathcal M_g$ induces $q_J$ in~\eqref{eq:closed-capping}. As shown there, $q:\M(j)\twoheadrightarrow\mathcal M_g(j)$ is surjective for $j\ge3$.
For $j=1$ the map between Torelli groups is also surjective, since every lift acts trivially on first homology.

For a surface with one boundary component we use the normalization $\dCM(T_\gamma)=4h(h-1)$. On a closed surface, let $\gamma$ separate components of genera $h$ and $g-h$. We normalize the Casson--Morita homomorphism $\dcCM:\mathcal M_g(2)\to\Q$ by $\dcCM(T_\gamma)=h(g-h)$.
Morita's formula \cite[Thm.~5.7]{Morita91} in the notation of \cite{FM} reads
\[
 q^*\dcCM=-\frac{2g+1}{12}\dCM+\frac{g-1}{3}d'
 \qquad\text{on }\M(2).
\]
Here $d'(T_\gamma)=h(2h+1)$, and $d'$ factors through the second Johnson homomorphism (denoted by $\tau_3$ in the original paper) \cite[Def.~5.2, Prop.~5.3]{Morita91}.
Thus on $\M(3)$ we have $d'=0$.
For $d\ge3$ and $x\in \Ker(q)\cap\M(d)$ we therefore have $0=\dcCM(q(x))=-(2g+1)\dCM(x)/12$, so $\Ker(q)\cap\M(d)\subseteq\Ker(\dCM:\M(d)\to\Q)$.

\begin{theorem}\label{th:descend}
Suppose $d\ge3$ and $g\ge8d-4$. The inclusion $\iota:\Gamma_d\mathcal I_g\hookrightarrow\mathcal M_g(d)$ induces a $\mathcal M_g$-equivariant isomorphism
\[
 H_1(\Gamma_d\mathcal I_g;\Q)\xrightarrow[\cong]{\iota_*}
 \Ker\bigl((\dcCM)_*:H_1(\mathcal M_g(d))\to\Q\bigr).
\]
If, in addition, $s\ge2d$, $Q_{d,s}(J_{g,1}^\Sigma)=0$ and $g\ge3s$, the quotient map $\pr_s:\mathcal M_g(d)\to\mathcal M_g(d)/\mathcal M_g(s)$ for the closed surface gives isomorphisms of $\Q[\mathcal M_g]$-modules
\begin{align*}
 H_1(\mathcal M_g(d);\Q)&\xrightarrow[\cong]{(\dcCM)_*\oplus (\pr_s)_*}
 \Q\oplus H_1(\mathcal M_g(d)/\mathcal M_g(s);\Q),\\
 H_1(\Gamma_d\mathcal I_g;\Q)&\xrightarrow[\cong]{(\pr_s\circ\iota)_*}
 H_1(\mathcal M_g(d)/\mathcal M_g(s);\Q),
\end{align*}
where the action on the summand $\Q$ in the first line is trivial.
\end{theorem}
\begin{proof}
We descend the isomorphism of Proposition~\ref{prop:boundary-lcs} along the vertical maps in the commutative square
\[
\begin{array}{ccc}
\Gamma_d\mathcal I_{g,1}&\xrightarrow{\iota}&\M(d)\\
\downarrow q_\Gamma&&\downarrow q_d\\
\Gamma_d\mathcal I_g&\xrightarrow{\iota}&\mathcal M_g(d).
\end{array}
\]
Write $q_\Gamma$ and $q_d$ for the restrictions of the capping homomorphism $q:\M\to\mathcal M_g$ to $\Gamma_d\mathcal I_{g,1}$ and $\M(d)$, respectively. Both are surjective onto the corresponding closed-surface groups, the former because $q$ is surjective on Torelli groups. We show that $\Ker(q_\Gamma)=\Ker(q_d)$ at the group level. For $\Ker(q)\cong\pi_1(T^1\Sigma_g)$ we have
\[
 \Gamma_d(\Ker(q))\ \subseteq\ \Ker(q)\cap\Gamma_d\mathcal I_{g,1}\ \subseteq\ \Ker(q)\cap\M(d).
\]
By the capping isomorphism and the point-pushing sequence preceding~\eqref{eq:closed-capping}, projection $\Ker(q)\to\pi_1(\Sigma_g)$ maps the last subgroup isomorphically onto $\Gamma_d\pi_1(\Sigma_g)$ for $d\ge3$. The first subgroup already surjects onto it, so both inclusions are equalities. Right exactness of rational abelianization therefore gives
\[
 \iota_*\bigl(\Ker((q_\Gamma)_*)\bigr)=\Ker((q_d)_*).
\]
Now $(q_d)_*$ maps $\Ker((\dCM)_*)$ onto $\Ker((\dcCM)_*)$ since the two homomorphisms agree under pullback up to the nonzero factor $-(2g+1)/12$. The isomorphism of Proposition~\ref{prop:boundary-lcs} therefore gives the first assertion upon dividing its domain by $\Ker((q_\Gamma)_*)$ and its codomain by $\Ker((q_d)_*)$.

Finally consider the isomorphism of Theorem~\ref{th:group}. At depth $s$ the map $q$ is again surjective, so
\[
 q^{-1}(\mathcal M_g(s))\cap\M(d)=\bigl(\Ker(q)\cap\M(d)\bigr)\M(s).
\]
Thus the map $\M(d)/\M(s)\to\mathcal M_g(d)/\mathcal M_g(s)$ has kernel the image of $\Ker(q)\cap\M(d)$. By right exactness, the kernel on rational abelianizations is the span of the classes of this image. Since $\dCM(\Ker(q)\cap\M(d))=0$, these classes affect only the second summand.
Thus the isomorphism sends the span of the classes of $\Ker(q)\cap\M(d)$ on the left onto the span of their projected classes in $H_1(\M(d)/\M(s);\Q)$ on the right. Taking the quotient by these subspaces leaves the Casson--Morita summand unchanged.
Multiplication of the first component by $-(2g+1)/12$ gives $(\dcCM)_*$. Restricting the resulting isomorphism to $\Ker((\dcCM)_*)$ and using the identification of this kernel by $\iota_*$ gives the asserted isomorphism induced by $\pr_s\circ\iota$.
All maps commute with conjugation, and surjectivity of $\M\to\mathcal M_g$ yields $\mathcal M_g$-equivariance.
\end{proof}

For closed surfaces of genus $g\ge3$, we identify $\Ker(p_{3,k})$ with $Q_{3,k}(J_g^\Sigma)$ for $3\le k\le7$.
For $3\le k\le5$ the group $\mathcal M_g(3)/\mathcal M_g(k+1)$ is abelian.
For $k=6$ we use \eqref{seq}, and for $k=7$ the argument of Lemma~\ref{lem:parity} applies.
Indeed, each $J_g^\Sigma(j)$ is a quotient of $J_{g,1}^\Sigma(j)$ and inherits the action of $-1_H$ by $(-1)^j$.
Thus for the closed surface the terms $E_{3,k}$ also fit into short exact sequences
\[
 0\longrightarrow Q_{3,k}(J_g^\Sigma)
 \xrightarrow{\iota_{3,k}}E_{3,k}\xrightarrow{p_{3,k}}E_{3,k-1}
 \longrightarrow0\qquad(3\le k\le7).
\]
For $x\in\mathcal M_g(k)$ the first map is given by
\[
 \iota_{3,k}\bigl(\tau_g(k)(x)+B_{3,k}(J_g^\Sigma)\bigr)=[x]\in E_{3,k}
\]
and extended by $\Q$-linearity. The projection $\mathcal M_g(3)/\mathcal M_g(k+1)\to\mathcal M_g(3)/\mathcal M_g(k)$ induces $p_{3,k}$.
\begin{cor}\label{cor:closed-h1}
For a closed surface of genus $g\ge24$, let $\iota:\Gamma_3\mathcal I_g\hookrightarrow\mathcal M_g(3)$ be inclusion and $\pr_s$ projection modulo $\mathcal M_g(s)$ for $s>3$. The following maps are natural isomorphisms of $\Q[\mathcal M_g]$-modules, with trivial action on $\Q$:
\begin{align*}
 (\pr_8\circ\iota)_*:\ H_1(\Gamma_3\mathcal I_g;\Q)
 &\xrightarrow{\cong} H_1(\mathcal M_g(3)/\mathcal M_g(8);\Q),\\
 (\dcCM)_*\oplus(\pr_8)_*:\ H_1(\mathcal M_g(3);\Q)
 &\xrightarrow{\cong} \Q\oplus H_1(\mathcal M_g(3)/\mathcal M_g(8);\Q).
\end{align*}
The five layers of $H_1(\mathcal M_g(3)/\mathcal M_g(8);\Q)$ are
\[
 J_g^\Sigma(3),\quad J_g^\Sigma(4),\quad J_g^\Sigma(5),
 \quad Q_{3,6}(J_g^\Sigma),\quad Q_{3,7}(J_g^\Sigma).
\]
The least $s>3$ for which $(\dcCM)_*\oplus(\pr_s)_*$ is an isomorphism is $8$.
\end{cor}
\begin{proof}
Theorem~\ref{th:stop34} gives $Q_{3,8}(J_{g,1}^\Sigma)=0$, so Theorem~\ref{th:descend} applies with $d=3$ and $s=8$. The short exact sequences above give the five layers of $E_{3,7}=H_1(\mathcal M_g(3)/\mathcal M_g(8);\Q)$, with last layer $\Ker(E_{3,7}\to E_{3,6})\cong Q_{3,7}(J_g^\Sigma)$.

By Corollary~\ref{cor:closed-eight} the last layer is nonzero. Under Theorem~\ref{th:descend} it contributes $0\oplus Q_{3,7}(J_g^\Sigma)$ to the kernel of $(\dcCM)_*\oplus(\pr_7)_*$. Every $\pr_s$ with $3<s\le7$ factors through $\pr_7$, proving minimality.
\end{proof}
The computation of~\eqref{eq:seven-obstruction} gives the first two layers, $J_g^\Sigma(3)$ and $J_g^\Sigma(4)$. Since $5\le g/3$, Lemma~\ref{lem:closed-comparison} identifies the third with $\gr^\Gamma_5\mathcal I_g\otimes\Q$. Evaluating the stable character of Garoufalidis--Getzler \cite{GGdata} as in \S\ref{subsec:closed-seven} gives
\begin{align*}
 J_g^\Sigma(5)={}&[51^2]_{\Sp}+[421]_{\Sp}+[3^21]_{\Sp}+[321^2]_{\Sp}+[2^21^3]_{\Sp}\\
                    &{}+[41]_{\Sp}+[32]_{\Sp}+[31^2]_{\Sp}+[2^21]_{\Sp}+[21^3]_{\Sp}+[21]_{\Sp}+[1^3]_{\Sp}.
\end{align*}
The remaining two graded quotients are those of Theorems~\ref{th:allclosed} and~\ref{th:pointpush}.

To describe the action, put $J=J_g^\Sigma$ and $Q_{d,j}=Q_{d,j}(J)$. For $g\ge3$ the short exact sequences above give, in the notation of Definition~\ref{def:extension},
\[
 E_{3,7}\cong J(3)\rtrioplus J(4)\rtrioplus J(5)\rtrioplus Q_{3,6}\rtrioplus Q_{3,7}.
\]
For the surjection $q_*:H_1(\M(3)/\M(8))\to E_{3,7}$, we have $f\cdot q_*(v)=q_*(\widetilde f\cdot v)$ for any lift $\widetilde f\in\M$ of $f\in\mathcal M_g$. Compute $\widetilde f\cdot v$ by~\eqref{eq:full-ad} on the logarithmic quotient. The result after projection is independent of the lift since $\Ker(q)$ acts trivially on $E_{3,7}$.

The last two layers already give a nonsplit extension of Torelli modules. In fact, $F^6 E_{3,7}=\Ker(E_{3,7}\to E_{3,5})$ fits into
\[
 0\longrightarrow Q_{3,7}\longrightarrow F^6 E_{3,7}
 \xrightarrow{p_{3,7}} Q_{3,6}\longrightarrow0,
\]
where we identify $Q_{3,6}$ with its image in $E_{3,6}$. By~\eqref{eq:closed-hain}, $J$ is generated in degree one. Lemma~\ref{lem:finite-action} therefore gives, for the augmentation ideal $\mathfrak a$ of $\Q[\mathcal I_g]$,
\[
 \mathfrak a F^6 E_{3,7}=F^7 E_{3,7}\cong Q_{3,7}\ne0,\qquad
 \mathfrak a^2 F^6 E_{3,7}=0.
\]
Nonvanishing follows from the surjection in Theorem~\ref{th:pointpush}. Since $\mathcal I_g$ acts trivially on both ends, a splitting would force $\mathfrak a F^6 E_{3,7}$ to vanish.
Moreover, the image of $\Gamma_6\mathcal I_g$ spans $F^6 E_{3,7}$. Indeed, by~\eqref{eq:closed-hain} in degree six it spans the quotient $Q_{3,6}$, and the image of $\Gamma_7\mathcal I_g$ spans $\Ker(p_{3,7})$ by the same surjection in degree seven.

For $g\ge24$ Corollary~\ref{cor:closed-h1} identifies this extension with the kernel of projection from $H_1(\Gamma_3\mathcal I_g)$ to $E_{3,5}$. Inclusion identifies that kernel with the kernel of $(\dcCM)_*\oplus(\pr_6)_*$ on $H_1(\mathcal M_g(3))$. These are statements about the natural projections, independent of the choice of coordinates for the refinement in~\eqref{eq:mss-question}.

%% file: paper/finite.tex
\clearpage
\section{Computational methods}\label{app:finite}
For surfaces we use ranks to determine multiplicities in a bracket image. For vanishing of a cokernel we also use relations among generators. For $\IA$, we bound the dimensions of the third and fourth Chen layers using the Jacobi identity and the commutativity of the degree-one actions on the derived ideal, respectively.

For a rational matrix $M$, choose a nonzero integer $c$ such that $N=cM$ has integral entries. For each prime $p$,
\[
 \operatorname{rank}_{\mathbb F_p}(N\bmod p)
 \le\operatorname{rank}_{\Q}N=\operatorname{rank}_{\Q}M.
\]
Indeed, a minor nonzero modulo $p$ is nonzero over $\Q$. If this lower bound meets an upper bound from the dimensions or from independent relations verified on a spanning set, it gives the rational rank. To prove that an integer vanishes, it suffices to check this modulo distinct primes whose product exceeds a bound for its absolute value. For determinants we use Hadamard's inequality.

\subsection{Relations in the Chen Lie algebra}\label{app:chen}
Let $4\le n\le8$ and $J=J_n^F$. Satoh \cite[UTMS version, Thms.~5.1--5.2]{SatLow} determined the cokernels of the second and third Johnson homomorphisms for $n\ge3$. Over $\Q$ they are $S^2H$ and $S^3H\oplus\Lambda^3H$, respectively. Thus the Witt formula gives
\begin{align*}
 \dim J(2)&=n(n^3-n)/3-\tbinom{n+1}{2},\\
 \dim J(3)&=n(n^4-n^2)/4-(n^3+2n)/3 .
\end{align*}
By \S\ref{sec:second}, brackets and triple brackets of degree-one elements span $J(2)$ and $J(3)$, respectively. To bound the Chen layers we use two successive relation maps.
\begin{align*}
 {\textstyle\bigwedge^3} \mathfrak c_1&\longrightarrow \mathfrak c_1\otimes J(2),\\[-2pt]
 u\wedge v\wedge w&\longmapsto
 u\otimes[v,w]-v\otimes[u,w]+w\otimes[u,v],\\
 {\textstyle\bigwedge^2} \mathfrak c_1\otimes J(2)&\longrightarrow \mathfrak c_1\otimes J(3),\\[-2pt]
 (v\wedge w)\otimes D&\longmapsto v\otimes[w,D]-w\otimes[v,D].
\end{align*}
The first cokernel surjects onto $\mathfrak c_3$ by Jacobi and $\mathfrak c_2\cong J(2)$. Once the first bound proves $\mathfrak c_3\cong J(3)$, the second cokernel surjects onto $\mathfrak c_4$ by commutativity of the actions.

To obtain coordinates in $J(2)$ and $J(3)$, take brackets with the Magnus basis elements $X_i\mapsto[X_a,X_b]$ ($a<b$, zero elsewhere). Use the Leibniz rule and $[D,E](X_i)=D(E(X_i))-E(D(X_i))$ in the tensor algebra. In each degree the rank modulo $101$ reaches the dimension above. The selected independent columns thus form a rational basis with a pivot minor invertible in $\Z_{(101)}$. Solving on the pivot rows gives coordinates over $\Z_{(101)}$, so reduction modulo $101$ can only increase the cokernel dimensions.

Permuting the indices preserves both ranks, so it suffices to consider one weight in each orbit. The Magnus generator above has weight $\epsilon_a+\epsilon_b-\epsilon_i$. Combine each standard exterior basis element with the basis vectors of complementary weight in the remaining factor. For instance, in degree four at $n=7$ only $(1,1,1,1),(2,2),(2,1,1)$ contribute, with dimensions $3,1,1$. Counting their translates gives $3\binom74+\binom72+7\binom62=231$. The two cokernel dimensions modulo $101$ are $\dim J(3)$ and $\dim S^2(\Lambda^2H)$, respectively. Table~\ref{tab:chen} uses \S\ref{sec:second} for equality in both bounds and for the last two columns.
\begin{center}\begin{minipage}{\linewidth}\centering
\captionof{table}{Chen layers and rational first homology of $\A(2)$}\label{tab:chen}
\begin{tabular}{@{}rrrrrr@{}}
\toprule
$n$ & $\dim \mathfrak c_2$ & $\dim \mathfrak c_3$ & $\dim \mathfrak c_4$ & $\dim \mathfrak c_5$ & $\dim H_1(\A(2);\Q)$\\
\midrule
4 & 70 & 216 & 21 & 0 & 307\\
5 & 185 & 705 & 55 & 0 & 945\\
6 & 399 & 1814 & 120 & 0 & 2333\\
7 & 756 & 3997 & 231 & 0 & 4984\\
8 & 1308 & 7888 & 406 & 0 & 9602\\
\bottomrule
\end{tabular}
\end{minipage}\end{center}

\subsection{Multiplicities in images of equivariant maps}\label{app:brackets}
\subsubsection{Contractions and the rank criterion}\label{app:graphs}
Let $\beta:S\to T$ be as in \S\ref{sec:six}. For a partition $\lambda$ of $\ell$ of length at most $g$ and a rational $\Sp(H)$-module $X$, set
\[
 A_\lambda(X)\coloneqq\Hom_{\mathfrak S_\ell}
 \bigl(S^\lambda,\Hom_{\Sp(H)}(X,H^{\langle\ell\rangle})\bigr).
\]
By \S\ref{sec:six}, the multiplicity of $[\lambda]_{\Sp}$ in $\im(\beta)$ is the rank of the middle arrow below. We test it with $w$ columns and $r$ evaluations:
\[
 \Q^w \xrightarrow{\ \mathrm{columns}\ } A_\lambda(T)
 \xrightarrow{\ A_\lambda(\beta)\ } A_\lambda(S)
 \xrightarrow{\ \mathrm{evaluations}\ } \Q^r .
\]
The composite detects this rank if the columns span $A_\lambda(T)$ and the evaluations separate $A_\lambda(S)$. Even without these conditions, a nonzero minor of order $\dim A_\lambda(T)$ proves surjectivity of $\beta$ on this type. A smaller rank may reflect a loss at either end.

To treat all partitions of $\ell$ together we keep the $\mathfrak S_\ell$-action on the pullback of maps to $H^{\langle\ell\rangle}$. The multiplicity of $S^\lambda$ in its image is the one we seek. The total rank weights each multiplicity by $\dim S^\lambda$. For a single partition we can instead evaluate the composite above directly (Appendix~\ref{app:small-boxes}). On invariants we can also work with $\beta:S^{\Sp(H)}\to T^{\Sp(H)}$ itself (Appendix~\ref{app:twelve}).

\paragraph{Contractions.}
Assume $g\ge3$ and write $J=J_{g,1}^\Sigma$. For $a,b\ge1$ with $a+b=m$, read the consecutive triples of a pure tensor $t\in H^{\otimes3m}$ as oriented tripods $T_1,\ldots,T_m$. With left-normed brackets in each block and a singleton denoting the tripod itself, set
\[
 F_{a,b}(t)=\eta_m\!\left(\Bigl[\bigl[\cdots[T_1,T_2],\ldots,T_a\bigr],\bigl[\cdots[T_{a+1},T_{a+2}],\ldots,T_m\bigr]\Bigr]\right)
 \in H^{\otimes(m+2)}.
\]
Here $\eta_m$ sums over all roots as in \S\ref{sec:filtration}. By Theorem~\ref{known:generation} and Jacobi, $\im(F_{a,b})=[J(a),J(b)]$. In particular, $\im(F_{1,m-1})=J(m)$.

For a partial matching $P$ of $n$ positions with $\ell$ free positions numbered $1,\ldots,\ell$, let
$C_P:H^{\otimes n}\to H^{\langle\ell\rangle}$ act on $x_1\otimes\cdots\otimes x_n$ by contracting each pair $i<j$ with $\omega(x_i,x_j)$ and projecting the remaining tensor, in the numbered order, onto the harmonic part.
For $n=m+2$ the restrictions of these maps span the equivariant maps from $\im(F_{a,b})$ to $H^{\langle\ell\rangle}$. Indeed, extend each map equivariantly to the tensor power and apply the first fundamental theorem \cite[Thm.~4.8(1)]{LZ}. Diagrams inserting the inverse form factor through $H^{\otimes(\ell-2)}$ and hence have zero harmonic projection.

The contractions give a matrix for pullback along $F_{a,b}$. Its column for an output matching $P$ records the coefficients of the input matchings $Q$ on $3m$ positions:
\[
 C_P\circ F_{a,b}=\sum_Q A_{Q,P}\,C_Q
 \quad\text{in }\Hom_{\Sp(H)}(H^{\otimes 3m},H^{\langle\ell\rangle}).
\]
Indeed, precomposition is injective on maps defined on $\im(F_{a,b})$. For $g\ge(3m+\ell)/2$ one can read off each row by evaluation. Give the two positions of each pair of $Q$, in increasing order, the letters $-b_i,a_i$ on a fresh handle, and give the free positions distinct $a_j$ on further handles in label order. Write $t_Q$ for this tensor. Only the prescribed pairs contribute, each with factor $1$. The remaining tensor is harmonic and the order of its letters distinguishes the numberings. Its coefficient in $C_P(F_{a,b}(t_Q))$ is therefore $A_{Q,P}$, proving uniqueness.

For a row $Q$, regard each pair as an edge between tripods, allowing loops. A gluing chooses one edge at each bracket, joining its two factors from left to right. An edge is eligible only where its endpoints first meet. Thus every nonzero row arises by completing such a tree of valence at most three with pairs on the unused leaves and numbering the $\ell$ free leaves. One representative per edge multiset before numbering suffices, since permutations at a tripod contribute only an overall sign.

The coefficient $A_{Q,P}$ sums over \emph{all} compatible gluings. For each tree use the cyclic sum of its expansion at one root, by $\lvert x[y,z]\rvert=\lvert[x,y]z\rvert$ in cyclic words. Before the final bracket take this sum separately in each factor. Each reversal of a contracted pair changes the sign. Permute the free labels on full rows before restricting columns.

\paragraph{Reduction of the column set.}
For $\ell\ge2$ we show that a linear combination of rows $z=(z_P)_P$ is determined by the columns with free letters $1,2$ in the first two positions, in that order.
Arbitrarily number the $r=(m+2-\ell)/2$ pairs of $P$ and introduce $2r$ distinct letters $p_i,q_i$ ($1\le i\le r$). In the word $w(P,\sigma,\epsilon)$ keep the free letters and fill pair $s$ in increasing order with $p_{\sigma(s)},q_{\sigma(s)}$, interchanging them if $\epsilon_s=1$. Form the multilinear tensor
\[
 \sum_P z_P\sum_{\substack{\sigma\in\mathfrak S_r\\
             \epsilon\in\{0,1\}^r}}
 (-1)^{|\epsilon|} w(P,\sigma,\epsilon).
\]
Each word determines the matching, the labeling and the reversals, so its coefficient is exactly $\pm z_P$. For a single row this construction relabels the unglued leaves of each tree in all these ways. Indeed, the sign of a reversed pair in the contraction cancels the sign of the same reversal in the sum. Thus the tensor is still a sum over all roots.
Remove the initial $1$ from the words starting with $1$. The result is a multilinear Lie polynomial, which Jacobi expresses in left-normed brackets $[\cdots[[2,x_3],x_4],\ldots,x_{m+2}]$. Each such bracket has just one associative word starting with $2$, with coefficient $1$. The retained columns therefore recover the part rooted at $1$, and cyclic rotation recovers the whole tensor, hence $z$.
For $\ell=1$ cyclic symmetry lets us place the free letter first. For $\ell=0$ we retain all columns.

\paragraph{Characters from independent rows.}
To recover the character we need the action on a basis of the row space. Write independent rows as $(A\ B)$ with $A$ a nonsingular pivot block and let $A_\pi$ be the same block after relabeling by $\pi$. The pivot coordinates give both a test for spanning and the character on the resulting basis:
\[
 z=(z_1,z_2)\in\operatorname{Row}_{\Q}(A\ B)
 \quad\Longleftrightarrow\quad
 z_1(DA^{-1}B)=D z_2,\qquad
 \chi(\pi)=\operatorname{tr}(A_\pi A^{-1}).
\]
Here $D>0$ clears denominators. We test the equality on each chosen row under each adjacent transposition and on one numbering of every diagram. The first tests give invariance under all permutations, so the second cover all numberings. We always relabel before the injective column restriction. Since the relabeled basis has coordinate matrix $A_\pi A^{-1}$, the trace formula follows. It gives the character on the dual column space as well, by self-duality of Specht modules. Inner products with irreducible characters now give all multiplicities. The integral trace has absolute value at most the rank, so reduction modulo a prime exceeding twice the rank determines it if $A$ remains invertible.

\subsubsection{Characters of the images in degrees six to eight}\label{app:six}
By Theorem~\ref{th:surface} we need only $\ell\le m-2$, so $g\ge2m-1$ suffices to separate all input matchings. This gives a finite procedure for each $m$.

\paragraph{Degrees six and seven.}
For $m=6$ and $g\ge11$, Table~\ref{tab:six} counts graphs on fixed vertices before numbering the free leaves. We used all numberings, integral elimination and rational traces.
\begin{center}\begin{minipage}{\linewidth}\centering
\captionof{table}{Image multiplicities in degree six}\label{tab:six}
\begin{tabular}{@{}ccrrll@{}}
\toprule
$\ell$ & Cut & Graphs & Rank & Partitions & Multiplicities\\
\midrule
0 & $1+5$ & 625 & 2 & $\varnothing$ & $2$\\
  & $2+4$ & 341 & 0 &  & $0$\\
  & $3+3$ & 307 & 2 &  & $2$\\
\midrule
2 & $1+5$ & 3012 & 9 & $(2),(1^2)$ & $3,6$\\
  & $2+4$ & 1696 & 7 &  & $3,4$\\
  & $3+3$ & 1436 & 6 &  & $1,5$\\
\midrule
4 & $1+5$ & 2761 & 62 & $(4),(31),(2^2),(21^2),(1^4)$ & $4,6,9,6,4$\\
  & $2+4$ & 1481 & 56 &  & $4,6,7,6,2$\\
  & $3+3$ & 1229 & 46 &  & $4,4,7,4,4$\\
\bottomrule
\end{tabular}
\end{minipage}\end{center}
The rows for $1+5$ agree with the character of $J(6)$ in Morita--Sakasai--Suzuki \cite[Table~4]{MSS}. Their table also gives invariant dimensions zero in $J(2)\otimes J(4)$ and two in $\Lambda^2J(3)$. The rank for $3+3$ at $\ell=0$ shows that both copies survive the bracket.

\phantomsection\label{app:seven}Naef and Willwacher \cite[\S3.3]{NW} list the usual Johnson cokernels in degrees seven and eight. They credit Morita, Sakasai and Suzuki with the degree-seven calculation and all but one summand in degree eight. For the bracket cokernels we also need the ranks of the individual brackets inside the Johnson image.

For $m=7$ and $g\ge13$, the cuts $1+6$ and $3+4$ give the target and image in Theorem~\ref{th:seven}. For $\ell=1,3,5$ the respective column counts after restriction are $105,105,630$. We chose pivot blocks invertible modulo $65537$ and checked the row relations of Appendix~\ref{app:graphs} over $\Z$ for every adjacent transposition of each basis row and one numbering of every diagram. Thus the identity entries in Table~\ref{tab:seven} are exact ranks. Since $2\cdot460<65537$, the modular traces determine the remaining entries.
\begin{center}\begin{minipage}{\linewidth}\centering
\captionof{table}{Characters of the two images in degree seven}\label{tab:seven}
\begin{tabular}{@{}crrlll@{}}
\toprule
 & \multicolumn{2}{c}{Diagrams} & & \multicolumn{2}{c}{Character values}\\
\cmidrule(lr){2-3}\cmidrule(l){5-6}
$\ell$ & $1+6$ & $3+4$ & Cycle types & $1+6$ & $3+4$\\
\midrule
1 & 16756 & 6264 & $1$ & $(6)$ & $(6)$\\
3 & 34960 & 12305 & $1^3,21,3$ & $(65,-1,2)$ & $(63,-3,0)$\\
5 & 21822 & 7091 & $1^5,21^3,2^2 1,31^2,32,41,5$ & $(460,-2,-8,1,1,0,0)$ & $(454,-2,-6,1,1,0,-1)$\\
\bottomrule
\end{tabular}
\end{minipage}\end{center}
The character difference for $\ell=3$ is twice the trivial character. For $\ell=5$ it is the character of the exterior square of the standard representation. This gives the degree-seven decomposition of Theorem~\ref{th:seven}.

\paragraph{Degree eight.}\phantomsection\label{app:eight}
Appendix~\ref{sec:eight-graph} leaves only the invariant part of $J(8)$ to be accounted for by $3+5$ and $4+4$. In the stable range Morita, Sakasai and Suzuki \cite[Thm.~4.3, Table~4]{MSS15} give invariant dimensions two for $\Ker(q_J)_8$ and zero for the space of outer derivations containing $J_g^\Sigma(8)$. Hence~\eqref{eq:closed-capping} gives stable invariant dimension two for $J(8)$. For $\ell=0$ the composites $C_P\circ F_{1,7}$ are linear combinations of products of twelve intersection numbers with coefficients independent of $g$. These products are linearly independent for $g\ge12$, so the rank stays at its stable value and $\dim J(8)^{\Sp}=2$ for $g\ge12$.

It therefore suffices to exhibit two images whose projections to invariants are linearly independent. We test this with two complete contractions using $3+5$ alone. In the notation of Appendix~\ref{app:graphs}, row $i$ uses the tensor $t_{Q_i}$ for a matching of the $3m=24$ input positions, and column $j$ uses the contraction $C_{P_j}$ for a matching of the $m+2=10$ output positions.
\begin{center}\begin{minipage}{\linewidth}
Each triple lists the leaves of one tripod in cyclic order. Read the entire row from left to right, placing $-b_i$ at the first occurrence of $i$ and $a_i$ at the second.
\par\smallskip\centering
\(\setlength{\arraycolsep}{3pt}
\begin{array}{@{}c|ccc|ccccc@{}}
 &\multicolumn{3}{c|}{\text{Left factor}}&\multicolumn{5}{c}{\text{Right factor}}\\ \hline
 Q_1&(1,2,3)&(1,4,5)&(2,6,7)&(6,8,9)&(7,8,10)&(3,10,11)&(4,9,12)&(5,11,12)\\
 Q_2&(1,2,3)&(1,4,5)&(2,4,6)&(3,7,8)&(7,9,10)&(6,8,11)&(9,11,12)&(5,10,12)
\end{array}
\)
\par\smallskip
\begin{tikzpicture}[x=.60cm,y=.55cm,baseline=0pt,line cap=round]
 \node[anchor=east] at (.6,0) {$P_1$};
 \foreach \i/\j in {1/2,3/4,5/8,6/10,7/9}{
  \draw[ink,line width=.72pt,preaction={draw=white,line width=2.6pt}]
    (\i,0) arc[start angle=180,end angle=0,radius={(\j-\i)/2}];
 }
 \foreach \i in {1,...,10}{
  \fill (\i,0) circle (1.18pt);
  \node[below=1pt,inner sep=1pt,font=\small] at (\i,0) {$\i$};
 }
\end{tikzpicture}\qquad
\begin{tikzpicture}[x=.60cm,y=.55cm,baseline=0pt,line cap=round]
 \node[anchor=east] at (.6,0) {$P_2$};
 \foreach \i/\j in {1/2,3/5,4/7,6/10,8/9}{
  \draw[ink,line width=.72pt,preaction={draw=white,line width=2.6pt}]
    (\i,0) arc[start angle=180,end angle=0,radius={(\j-\i)/2}];
 }
 \foreach \i in {1,...,10}{
  \fill (\i,0) circle (1.18pt);
  \node[below=1pt,inner sep=1pt,font=\small] at (\i,0) {$\i$};
 }
\end{tikzpicture}
\par\smallskip
{\small Output matchings of $F_{3,5}$. Contract each arc from left to right by $\omega$. Crossings contribute no vertex or sign.}
\[
 \bigl(C_{P_j}(F_{3,5}(t_{Q_i}))\bigr)_{i,j=1}^2
 =\begin{pmatrix}1&1\\23-13&25-25\end{pmatrix}
 =\begin{pmatrix}1&1\\10&0\end{pmatrix},
 \qquad \det=-10.
\]
\end{minipage}\end{center}
The differences count positive and negative terms over all compatible gluings ($2\cdot5$ for $Q_1$ and $2^3\cdot3$ for $Q_2$). Complete contractions are unchanged by projection to invariants. The determinant thus proves that $3+5$ is surjective on invariants.

\paragraph{Separating the individual images.}
For Appendix~\ref{app:single} we need the images separately, including $2+6$. To certify a rank deficit by restriction, we choose columns that separate the entire target. The $24$ input positions require $g\ge(24+\ell)/2$ for the matching test, while the complete pairing test with ten auxiliary positions uses $17$ handles. Table~\ref{tab:eight-ranks} weights multiplicities at size $\ell$ by Specht dimensions.
\begin{center}\begin{minipage}{\linewidth}\centering
\captionof{table}{Degree-eight coefficient dimensions weighted by Specht dimensions}\label{tab:eight-ranks}
\begin{tabular}{@{}crrrrr@{}}
\toprule
$\ell$ & Target $J(8)$ & $2+6$ & $3+5$ & $4+4$ & Sum of $(3+5),(4+4)$\\ \midrule
0 & 2 & 2 & 2 & 2 & 2\\
2 & 61 & 57 & 53 & 41 & 61\\
4 & 556 & 538 & 532 & 383 & 556\\
6 & 3840 & 3795 & 3805 & 2940 & 3840\\ \bottomrule
\end{tabular}
\end{minipage}\end{center}
Since $[J(1),J(7)]=J(8)$, the contraction matrix for the bracket $J(1)\otimes J(7)\to J(8)$ has rank equal to the target coefficient dimension $N$. For $\ell=6$ we first project the rows by a primitive Young idempotent of shape $\lambda$ as below. Then $N=\dim A_\lambda(J(8))$ is the multiplicity in Table~\ref{tab:eight-types} for this $\lambda$. Choose $N$ linearly independent columns. Restriction to these columns is injective on the target row space, which contains the rows for every cut since each bracket has image in $J(8)$. For each image we selected $r$ rows independent modulo $65537$ and computed $N-r$ independent integral forms spanning their rational annihilator.

For $\ell=2,4$ we checked the forms on adjacent transpositions and on every diagram with one numbering as in Appendix~\ref{app:graphs}. Thus the rank is $r$ and $65537>2N$ suffices to recover the character.
For instance, at $3+5$ the character for $\ell=4$ on the classes of cycle types $1^4,21^2,2^2,31,4$ is $(532,6,-20,-2,-2)$. Its inner product with $(3,1,-1,0,-1)$ gives multiplicity $71$ for $(3,1)$, leaving $74-71=3$ copies in the cokernel.

For $\ell=6$ let $R_t,C_t$ be the row and column groups of the tableau $t$ filled in row order, and $h_\lambda$ the hook product. Use the primitive idempotent
\[
 e=\frac{1}{h_\lambda}
 \sum_{\rho\in R_t,\ \kappa\in C_t}\operatorname{sgn}(\kappa)\,\rho\kappa .
\]
It selects one dimension per copy of $S^\lambda$. The action on rows is on the right, so a row $z$ relabeled by $\sigma$ and then projected becomes $z(\sigma e)$. A nonzero minor identifies $\dim S^\lambda$ independent left translates $\sigma e$. They span the left ideal generated by $e$, which has that dimension. We checked the forms on each of these translates of every diagram, clearing the denominator $h_\lambda$.
This covers every permutation of the free leaves. For $2+6,3+5,4+4$ the respective input counts are $75\,601,46\,166,39\,177$.
Distributing nine edges among seven brackets gives at most $2^{9-7}=4$ gluings. Combining terms rooted at any free leaf bounds the sum of the absolute values of coefficients for each input by $4\cdot6\cdot2^8=6144$.
After clearing denominators let $M$ be the largest absolute coefficient of the forms pulled back through projection and permutation. We start with $p=1\,000\,000\,007$ and successively take the least prime greater than $p+100$, updating $p$ at each step. For each test we verified vanishing modulo these primes until their product exceeded $2\cdot6144M$. Hence the forms vanish integrally, giving the required upper bounds.

Table~\ref{tab:eight-types} gives the multiplicities before weighting. Each digit in a $\lambda$ column denotes one part of a partition. Subtract each cut column from the $J(8)$ column for the cokernels in Appendices~\ref{app:single} and~\ref{app:layers}.
\begin{center}\begin{minipage}{\linewidth}\centering
\captionof{table}{Degree-eight multiplicities in the target and individual images}\label{tab:eight-types}
\begin{tabular}{@{}crrrr@{\qquad}crrrr@{}}
\toprule
$\lambda$ & $J(8)$ & $2+6$ & $3+5$ & $4+4$ &
$\lambda$ & $J(8)$ & $2+6$ & $3+5$ & $4+4$\\
\midrule
$2$ & 38 & 34 & 31 & 25 & $6$ & 8 & 8 & 7 & 8\\
$11$ & 23 & 23 & 22 & 16 & $51$ & 24 & 24 & 24 & 20\\
$4$ & 20 & 20 & 20 & 13 & $42$ & 55 & 54 & 54 & 44\\
$31$ & 74 & 71 & 71 & 52 & $411$ & 49 & 49 & 49 & 37\\
$22$ & 40 & 40 & 40 & 27 & $33$ & 20 & 20 & 20 & 16\\
$211$ & 72 & 69 & 67 & 49 & $321$ & 85 & 84 & 85 & 65\\
$1111$ & 18 & 18 & 18 & 13 & $3111$ & 58 & 57 & 57 & 42\\
 & & & &  & $222$ & 34 & 33 & 32 & 26\\
 & & & &  & $2211$ & 41 & 41 & 41 & 32\\
 & & & &  & $21111$ & 29 & 28 & 28 & 21\\
 & & & &  & $111111$ & 3 & 3 & 3 & 3\\
\bottomrule
\end{tabular}
\end{minipage}\end{center}
For example, the deficits at size six for $3+5$ are $1,1,1,2,1$ for $6,42,3111,222,21111$. Their weighted sum is $1+9+10+2\cdot5+5=3840-3805=35$, a difference of coefficient dimensions. The dimension of the corresponding cokernel summands would use symplectic dimensions instead.

\subsubsection{Determining the rank by evaluation on the domain}\label{app:small-boxes}
For a fixed partition $\lambda$ of $h$ we can avoid computing the character of the entire image. We apply Appendix~\ref{app:graphs} to $\beta_9$ for $g\ge27$ and $\beta_{10}$ for $g\ge30$ in Theorem~\ref{prop:intro-depth4-small-boxes}. With $S$ the source of $\beta_k$, the dimensions of $A_\lambda(S)$ and $A_\lambda(J(k))$ are known from \S\ref{sec:seven}. For $J(k)$ we list the contributions of the closed Torelli Lie algebra and $\Ker(q_J)_k$ in that order.

In degree nine and on the invariants in degree ten we need exact ranks. We test the rows on the source before taking the bracket and the columns on the whole target, independently of the image in question. Only then do relations in the evaluated matrix give upper bounds. For the other types considered in degree ten, a minor of full target order suffices.

Use the contractions $C_P$ of Appendix~\ref{app:graphs} with $h$ free positions. For a tensor product allow pairs across the two blocks. By cyclic symmetry we may assume that each block containing a free position begins with one.
For $X=S$ or $J(k)$, applying Young symmetrizers to the free positions gives columns in $A_\lambda(X)$. Equivalently, for a contraction $C_P$ and a polytabloid $e_t$ use
\[
 v\longmapsto\sum_{\sigma\in\mathfrak S_h}(v,\sigma e_t)\,\sigma C_P,
\]
with the invariant inner product for which the tabloids are orthonormal. Reindexing proves equivariance. We take fixed signed sums of columns on each side. This cannot increase rank. One may equally use all columns.

A row is determined by a partial matching of the $3k$ input positions with $h$ numbered free leaves and a standard tableau of shape $\lambda$. Allow all such matchings, including pairs across the cut. Let $x\in S$ be the resulting input and $u\in S^\lambda$ the orthogonal projection of the corresponding tabloid. With brackets denoting coefficient extraction, the evaluation and the pullback are given by
\[
 \begin{aligned}
 F&\longmapsto [a_1\otimes\cdots\otimes a_h]\,F(u)(x)
      &&(F\in A_\lambda(S)),\\
 A_\lambda(\beta_k)(G)(u)(x)&=G(u)(\beta_k(x))
      &&(G\in A_\lambda(J(k))).
 \end{aligned}
\]
The entries are integral. Pairing $u$ with $\sigma e_t$ extracts the coefficient of the chosen tabloid in $\sigma e_t$, and the free letters are mutually orthogonal for $\omega$.

Thus one matching and tableau suffice for both evaluations. We reserve $a_1,\ldots,a_h$ for the free leaves. The gluing rule of Appendix~\ref{app:graphs} gives zero if a bracket within either comb has no edge joining its factors.

\paragraph{The standard representation in degree nine.}
We show that $H$ has multiplicity $43$ in the image of $\beta_9$ and $6$ in its cokernel. For the source $S=J(4)\otimes J(5)$ the dimension of $\Hom_{\Sp(H)}(S,H)$ is $53$. By self-duality and the Pieri rule \cite[Cor.~3.6(1)]{Okada}, this is the sum of the products of multiplicities over pairs of partitions differing by one box, one from each factor. In $J(9)$ the multiplicity is $13+36=49$.

Use thirteen input pairs and one free letter $a_j$ as in Appendix~\ref{app:graphs}. Before the bracket contract the two outputs of lengths six and seven together, leaving one letter in either factor and reading its $a_j$ coefficient. By cyclic symmetry we may assume that the free letter is first in its factor. All pairings of the remaining twelve positions are allowed. The rank reaches $53$ modulo $65537$, so the selected evaluations form a dual basis over $\Q$. On the same inputs after the bracket, put the free letter first and pair the remaining ten letters in all ways.
These $945$ columns span by Appendix~\ref{app:graphs}. The $53\times945$ matrix has a nonzero $43\times43$ minor over $\Z$. Each of the other ten rows is a rational combination of these $43$ rows, verified after clearing denominators in all $945$ columns. Thus the rank is exactly $43$ and the cokernel multiplicity is $49-43=6$.

\paragraph{The trivial representation in degree ten.}\phantomsection\label{app:ten}
On invariants the images for $4+6$ and $5+5$ have a sum of dimension $51$ and an intersection of dimension $6$. Use the characters $\chi_j$ of $J(j)$ recalled in \S\ref{sec:seven}. By self-duality, the trivial multiplicity in $J(4)\otimes J(6)$ is the sum of the products of corresponding irreducible multiplicities. For $\Lambda^2J(5)$ take the trivial coefficient of $(\chi_5(t)^2-\chi_5(t^2))/2$. Thus for the two domains we obtain
\[
 \dim(J(4)\otimes J(6))^{\Sp}=\dim(\Lambda^2J(5))^{\Sp}=31 .
\]
In the target, the closed Torelli Lie algebra \cite{GGdata,KRW} contributes $20$ invariant dimensions and point-pushing \cite[Table~4]{MSS15} contributes $34$, giving $\dim J(10)^{\Sp}=20+34=54$.
For both cuts pair all $30$ input leaves using $15$ distinct handles.
Before taking the bracket, sum over the roots of each tree and apply complete contractions to the two outputs together. On the diagonal use $x\otimes y-y\otimes x$ for $x\wedge y$ and divide by two when applying the bracket to this tensor.
The evaluations on both sources have rank $31$ modulo $65537$, so the projected inputs span the respective invariant subspaces over $\Q$.

After taking the bracket evaluate both blocks against all complete contractions of the target. These separate invariants by the first fundamental theorem. The bracket commutes with projection to invariants. A nonzero minor gives the lower bound below and eleven independent integral relations among the $62$ rows give the upper bound:
\[
 51\le \dim\left(\bigl([J(4),J(6)]+[J(5),J(5)]\bigr)^{\Sp}\right)\le 62-11=51 .
\]
In the resulting basis of $51$ rows the two coordinate blocks for $4+6$ and $5+5$ have ranks $26$ and $31$, respectively, by separate row reduction over $\Q$. Thus the intersection has dimension $26+31-51=6$. Three rows from $3+7$ raise the rank successively to $52,53,54$, giving a basis modulo the sum.

\paragraph{Constituents indexed by partitions of size two in degree ten.}
Suppose $g\ge30$. In $J(10)$ the multiplicities of $[2]_{\Sp},[1^2]_{\Sp}$ are $83+174=257$ and $98+191=289$, respectively.
For each of the brackets $4+6$ and $5+5$, choose $14$ input pairs as before and assign $a_i,a_j$ from two further distinct handles to the two free leaves.
For each cut contract all but two output letters and apply both operators to the remaining letters. The symmetrizer $1+(12)$ detects $[2]_{\Sp}$ and the antisymmetrizer $1-(12)$ detects $[1^2]_{\Sp}$. Indeed, since $\omega(a_i,a_j)=0$, the alternating tensor $a_i\wedge a_j$ lies in the primitive part of $\Lambda^2 H$.
For the two cuts together the ranks modulo $65537$ are $257,289$, attaining both target multiplicities. Appendix~\ref{sec:ten-graph} treats sizes at least eight.

\paragraph{The remaining types.}\phantomsection\label{app:paired}
In Table~\ref{tab:paired} the three entries for each partition $\lambda$ are the multiplicities in the source, target and image. For example, $22111$ denotes $(2^2 1^3)$ and indexes $[2^2 1^3]_{\Sp}$. For $\Lambda^2J(5)$ use $(\chi(u)^2-\chi(u^2))/2$ with $\chi=\operatorname{ch}J(5)$.
Only $(p_1^9-p_3^3)/9-p_1^7$ in $\operatorname{ch}(\Ker(q_J)_9)$ can contribute to $[7]_{\Sp}$. Contracting one pair and symmetrizing the rest gives a basis of $\Hom_{\Sp(H)}(H^{\otimes9},S^7H)$. A permutation of type $(3,3,3)$ fixes no pair, so the multiplicity is $\binom92/9-1=3$. The two copies in $\gr^\Gamma_9\mathcal I_g\otimes\Q$ \cite{GGdata} give a total of five in the target of Table~\ref{tab:paired}.

For every degree-nine type in Table~\ref{tab:paired}, the $\dim A_\lambda(S)$ selected source evaluations have full rank modulo $65537$ and hence form a dual basis over $\Q$. Evaluating the target columns on $1+8$ gives rank $\dim A_\lambda(J(9))$ modulo the same prime, proving that they span. On the retained rows evaluate those columns at $\beta_9(x)$ with the same tableau. Whenever the modular rank falls short of the target multiplicity, exact elimination over $\Q$ gives the image multiplicity in the table.

For degree ten the two summands use the same target columns, with the diagonal bracket alternating. For each type in the right half of the table the rank modulo $65537$ reaches the target multiplicity.

\begin{center}\begin{minipage}{\linewidth}\centering
\captionof{table}{Multiplicities for the depth-four brackets in degrees nine and ten}\label{tab:paired}
\begin{tabular}{@{}rrrr@{\qquad}rrrr@{}}
\toprule
\multicolumn{4}{c}{$k=9$}&\multicolumn{4}{c}{$k=10$}\\
\cmidrule(r){1-4}\cmidrule(l){5-8}
$\lambda$&Source&Target&Image&$\lambda$&Source&Target&Image\\
\midrule
$7$ & 14 & 5 & 5 & $6$ & 199 & 74 & 74\\
$61$ & 92 & 42 & 42 & $51$ & 966 & 386 & 386\\
$52$ & 219 & 96 & 96 & $42$ & 1738 & 668 & 668\\
$511$ & 229 & 111 & 110 & $411$ & 1891 & 767 & 767\\
$43$ & 214 & 98 & 98 & $33$ & 945 & 401 & 401\\
$421$ & 530 & 247 & 247 & $321$ & 3009 & 1211 & 1211\\
$4111$ & 299 & 142 & 142 & $3111$ & 1861 & 743 & 743\\
$331$ & 308 & 153 & 152 & $222$ & 940 & 366 & 366\\
$322$ & 309 & 144 & 144 & $2211$ & 1660 & 702 & 702\\
$3211$ & 510 & 250 & 249 & $21111$ & 914 & 374 & 374\\
$31111$ & 217 & 102 & 102 & $111111$ & 177 & 85 & 85\\
$2221$ & 198 & 98 & 97 & $4$ & 530 & 273 & 273\\
$22111$ & 196 & 102 & 101 & $31$ & 1556 & 743 & 743\\
$211111$ & 79 & 42 & 42 & $22$ & 1030 & 546 & 546\\
$1111111$ & 10 & 8 & 7 & $211$ & 1518 & 741 & 741\\
$5$ & 69 & 43 & 40 & $1111$ & 497 & 272 & 272\\
$41$ & 289 & 175 & 173 &  & & & \\
$32$ & 349 & 218 & 213 &  & & & \\
$311$ & 429 & 264 & 263 &  & & & \\
$221$ & 339 & 218 & 211 &  & & & \\
$2111$ & 270 & 175 & 171 &  & & & \\
$11111$ & 60 & 43 & 40 &  & & & \\
$3$ & 130 & 92 & 90 &  & & & \\
$21$ & 250 & 192 & 182 &  & & & \\
$111$ & 120 & 99 & 91 &  & & & \\
\bottomrule
\end{tabular}
\end{minipage}\end{center}

\subsubsection{Separating the target by an additional bracket}\label{sec:12}\label{app:twelve}
For $g\ge36$ the characters of \S\ref{sec:seven} give the following invariant dimensions in degree twelve. The two terms for the target come from the closed Torelli Lie algebra \cite{GG,GGdata,KRW} and point-pushing \cite[Table~4]{MSS15}.
\[
 \dim (J(5)\otimes J(7))^{\Sp}=339,\qquad
 \dim (\Lambda^2 J(6))^{\Sp}=149,\qquad
 \dim J(12)^{\Sp}=94+259=353.
\]
The question is whether the two cuts allowed at depth five span all $353$ invariant dimensions. Project pairs of combs on twelve tripods to invariants. Complete contractions have the same values before and after projection. Applied to the two factors together before the bracket, they give ranks $339$ and $149$ modulo $1009$, so the projected inputs span both invariant sources over $\Q$.

After the bracket it suffices to separate points of $J(12)^{\Sp}$ by linear combinations of complete contractions, and an auxiliary row from $4+8$ will show that the $509$ sums $L_j$ defined below do so. By complete reducibility, the first map in the following diagram has image $B_{5,12}(J)^{\Sp}$.
\[
 (J(5)\otimes J(7))^{\Sp}\oplus(\Lambda^2J(6))^{\Sp}
 \xrightarrow{\ [-,-]\ } J(12)^{\Sp}
 \xrightarrow{\ (L_j)_{j\in\Z/509\Z}\ } \Q^{509}.
\]
The $488\times509$ matrix of evaluations has rank $352$ modulo $1009$. This leaves two possibilities even if its rational rank is $352$: the image may have codimension one, or the evaluations may have lost a dimension. To distinguish them we adjoin one row from a projected bracket of type $4+8$. The rank modulo $1009$ rises to $353$, so the second arrow is injective over $\Q$. Since $4<5$, this extra row tests the evaluations alone. The rational rank of the original matrix, without the extra row, therefore equals $\dim B_{5,12}(J)^{\Sp}$ and is at least $352$.

For this matrix \emph{without} the extra row, every squared row norm is at most $802392<2^{20}$. Modulo each of the first $122$ primes above $2^{29}$ (last prime $536873213$), the rank is at most $352$. Their product $P$ thus divides every minor $\Delta$ of order $353$. By Hadamard's inequality
\[
 |\Delta|\le 802392^{353/2}<2^{3530}<2^{29\cdot122}<P,
\]
so every such minor vanishes. Thus $[J(5),J(7)]+[J(6),J(6)]$ has invariant dimension $352$. A linear form zero on the original rows and one on the extra row pulls back to an invariant functional detecting the missing class.

\paragraph{Orbit sums.}
Pair the $36$ leaves on $18$ distinct handles and sum over all compatible gluings. For the source rotate the two blocks of lengths $a+2,14-a$ independently, also allowing their interchange for $6+6$. For the target rotate the single block of length $14$. Let $w$ be a tensor obtained by fixing one root per tree and $w_{\mathrm{sum}}$ the sum over these operations, with a minus sign for a block interchange.

In each orbit $\mathcal O$ take the matching $P_0=P_0(\mathcal O)$ with lexicographically least list of partner positions. Transport its pairs, oriented from smaller to larger position, to $P\in\mathcal O$. The sign $\varepsilon_P$ includes a minus sign for each pair reversal and for a block interchange. A sign-reversing stabilizer makes the orbit contribute zero. Otherwise the sign is well defined and
\[
 \frac{C_{P_0}(w_{\mathrm{sum}})}{|\operatorname{Stab}(P_0)|}
   =\sum_{P\in\mathcal O}\varepsilon_P C_P(w).
\]
Indeed, the transformations giving $P$ form a stabilizer coset. The right side counts each matching once and is integral on our inputs. Order the orbits by their least lists. Let $\nu(\mathcal O)$ count all preceding orbits, including those with zero contribution. On the target we use
\[
 L_j=\sum_{\substack{\mathcal O\\ \nu(\mathcal O)\equiv j\pmod{509}}}
 \frac{C_{P_0(\mathcal O)}}{|\operatorname{Stab}(P_0(\mathcal O))|},
 \qquad j\in\Z/509\Z,
\]
where we sum only over orbits with no sign-reversing stabilizer. Apply the same rule separately to each source.

\paragraph{Inputs for the norm bound.}
Only the ranks matter for spanning. To specify the matrix for the norm bound, we use one sequence for each cut $a+(12-a)$:
\[
 x_0=a,\qquad x_{n+1}\equiv1664525x_n+1013904223\pmod{2^{32}},
 \qquad 0\le x_{n+1}<2^{32}.
\]
Draw $n\ge1$ removes the entry in position $1+\lfloor sx_n/2^{32}\rfloor$ of a list of length $s$, preserving the remaining order. Each of the $36$ leaves is drawn once, so candidate $i\ge0$ uses draws $36i+1,\ldots,36i+36$, even if rejected.

For each candidate the left comb precedes the right. Each comb starts with the three leaves of its first tripod. At each subsequent tripod a draw from the current list pairs with a draw from the tripod, in that order. The other two leaves join the end of the list. Throughout, the leaves of a tripod are listed in cyclic order from its first leaf. The two lists now have lengths $a+2$ and $14-a$. The remaining draws give
\[
 a+2-2\bigl(i\bmod(\lfloor(a+2)/2\rfloor+1)\bigr)
\]
cross pairs (left draw first), then consecutive pairs within the left list and finally within the right. In tripod order the first occurrence of each pair determines its number $j$ and the two occurrences receive $a_j,b_j$, respectively.
For $a=5,6$ retain each row that increases the source rank modulo $1009$ until the ranks reach $339,149$, respectively. The last candidate indices are $1629,1827$. For $a=4$ use only the image of candidate $i=16$ under the bracket as the auxiliary row.

\input{paper/push_verification}

%% file: paper/push_verification.tex
\subsubsection{Contraction identities and polynomial evaluations}\label{app:push-six}
For point-pushing we need rank increases in degree six and identities of maps in degree seven. Both can be checked before fixing the genus. Expand each contraction into formal products of pairings and covector evaluations on the input letters. Their coefficients are polynomials in $X$, where a closed loop contributes $X$ up to sign. Specialization at $X=2g$ gives the actual contraction, even when the products are dependent in that genus.

Indeed, expand the right-normed brackets $D(x_1,\ldots,x_m)$ from the last letter by~\eqref{eq:push-rec} and the Leibniz rule. In $H^{\otimes 2}$ we use $\Omega=\sum_i(a_i\otimes b_i-b_i\otimes a_i)$ with the contraction rules
\[
 (\omega(-,y)\otimes 1)\Omega=y,\qquad
 \omega(\Omega)=2g,\qquad
 (a_i^*\otimes a_j^*)\Omega=0 .
\]
Reversing a pair changes the sign, so we work over $\Z[X]$. Thus interpolation determines the minors in degree six, whereas comparison of formal coefficients proves the identities in degree seven.

\paragraph{Rank increase in degree six.}
Let $A$ be the matrix for $3+3$ in Appendix~\ref{app:six} and $B$ the point-pushing rows below. Since the stacked matrix has kernel $\Ker(A)\cap\Ker(B)$,
\[
 \operatorname{rank}\begin{pmatrix}A\\ B\end{pmatrix}
 -\operatorname{rank}(A)=\operatorname{rank}\bigl(B|_{\Ker(A)}\bigr).
\]
Each element of $\Ker(A)$ gives a combination of contractions $C_P$ vanishing on $[J(3),J(3)]$. Its restriction to $\Ker(q_J)_6$ factors through the image of $\Ker(q_J)_6$ in the cokernel. Thus the increase is bounded by the Specht-weighted multiplicities of this image, at most $2,8$ for $\ell=2,4$ by the proof of Theorem~\ref{th:allclosed}.

For $\ell=2,4$ the matrix $A$ has $15,90$ columns and ranks $6,46$, respectively. Thus nonzero minors of orders $8,54$ in the stacked matrices attain the two upper bounds. We use the inputs in Table~\ref{tab:push-input}.
\begin{center}\begin{minipage}{\linewidth}\centering
\captionof{table}{Inputs from point-pushing in degree six}\label{tab:push-input}
\(
\begin{array}{c|ll}
\ell&\multicolumn{2}{c}{(x_1,\ldots,x_6)}\\ \hline
2 &(a_1,a_3,a_2,b_3,a_4,b_4)&(a_2,a_3,a_1,b_3,a_4,b_4)\\ \hline
4 &(a_1,a_2,a_5,a_3,b_5,a_4)&(a_1,a_3,a_5,a_2,b_5,a_4)\\
&(a_2,a_1,a_5,a_3,b_5,a_4)&(a_3,a_1,a_5,a_2,b_5,a_4)\\
&(a_4,a_1,a_5,a_2,b_5,a_3)&(a_2,a_3,a_5,a_1,b_5,a_4)\\
&(a_3,a_2,a_5,a_1,b_5,a_4)&(a_4,a_2,a_5,a_1,b_5,a_3)
\end{array}
\)
\end{minipage}\end{center}
Each column evaluates the first two positions against $a_1^*,a_2^*$, the other free positions against some permutation of $a_3^*,\ldots,a_\ell^*$, and contracts the remaining positions in the specified pairs.
Since these covectors span an isotropic subspace, we may evaluate before projecting to the harmonic part.
For the $3+3$ inputs we label each pair by $-b_i,a_i$ in that order. In both families of inputs a root $u$ represents $\omega(u,-)$.

The minors in Table~\ref{tab:push-minors} are specified by two rank tests over $\Q$. The rows of $A$ are ordered lexicographically, first by the sorted multiset of edges and then by the list of free leaves in label order. At each tripod the ends of the edges occupy the slots in the order of the sorted list, followed by the free leaves. We retain each row that increases the rank, then append the rows of $B$ in Table~\ref{tab:push-input}, read across each line from left to right.

Columns are ordered lexicographically by the word in positions three through eight. A free position carries its covector and both ends of the $j$th pair in order of first occurrence carry $p_j$.
\[
 \begin{array}{c|lc}
  \ell &\text{alphabet in increasing order}&\text{columns}\\ \hline
  2 &p_1<p_2<p_3 &15\\
  4 &a_4^*<a_3^*<p_1<p_2&90
 \end{array}
\]
At $X=36$ we scan the stacked matrix from left to right, retaining each column that increases the rank. These column indices are fixed for every $X$.
\begin{center}\begin{minipage}{\linewidth}\centering
\captionof{table}{Minors after adjoining the point-pushing rows ($X=2g$)}\label{tab:push-minors}
\(
\begin{array}{c|rrl}
\ell&\text{order}&\deg\ \text{bound}&\det\\ \hline
2&8&4&1024\\
4&54&16&-7599824371187712\,(X+1)^2
\end{array}
\)
\end{minipage}\end{center}
Only the added rows depend on $X$. Counting the root, each term of~\eqref{eq:push-rec} has one copy of $\Omega$ plus one for each pair of inputs contracted in the expansion. For $\ell=2$ the contraction of $a_4,b_4$ in $[D_{a_4},D_{b_4}]$ gives $-2\ad(\Omega)$. Its bracket with $D_{b_3}$ is zero since $D_{b_3}(\Omega)=0$. Thus only $a_3,b_3$ can contribute an extra copy, and for $\ell=4$ only $a_5,b_5$ can. Each loop uses at least one copy, so each row has degree at most two. The two and eight added rows give bounds $4$ and $16$, so the integer determinants at $X=0,\ldots,4$ and $X=0,\ldots,16$, respectively, determine the two polynomials. These are formal evaluations, requiring no realization of the inputs in small genus. For $g\ge18$ neither minor vanishes at $2g$, giving the increases $8-6=2$ and $54-46=8$.

\paragraph{The bracket image in degree seven.}\phantomsection\label{app:det}
For $g\ge3$, regard $F_{3,4}$ as a map to $J(7)$. Since its image is $[J(3),J(4)]$, Lemma~\ref{lem:det} amounts to the identities
\[
 \Phi_7^{(i)}\circ F_{3,4}=0 \qquad (i=1,2,3).
\]
For the maps of \S\ref{sec:marked} take $u^*=a_1^*, v^*=a_2^*, w^*=a_3^*$. We test the two $S^3H$ components against $(u^*)^3$ and the third at $(u^*,v^*,w^*)$, since the orbit of each functional spans the corresponding irreducible dual.

By Appendix~\ref{app:graphs}, the six gluings followed by three or two contractions give the $12305$ or $7091$ diagrams of Table~\ref{tab:seven}. In the signed cyclic sum only terms pairing the first two positions contribute to $t_7$. For $\Phi_7^{(1)},\Phi_7^{(2)}$ put $u^*$ in all three free positions. For $\Phi_7^{(3)}$ choose the positions of $v^*,w^*$ in $5\cdot4$ ways and put $u^*$ in the others. All coefficients vanish in each of the two-term expressions and in the eleven-term expression.

\paragraph{Point-pushing in degree seven.}\phantomsection\label{app:push-seven}
For descent to a closed surface we evaluate the three induced maps on the generators $D(x_1,\ldots,x_7)$ of $\Ker(q_J)_7$. Table~\ref{tab:push-seven} gives the polynomial identities we need. For the first two values $u,v$ it gives $(g+2)u+(g+1)v=0$ at $X=2g$, and the third vanishes, as required in Theorem~\ref{th:pointpush}.

After~\eqref{eq:push-rec} and the initial contraction $t_7$, each term in the first two evaluations has two input pairs and three letters evaluated by $u^*$. In the third it has one pair and five letters evaluated by $u^*,u^*,u^*,v^*,w^*$.
Isolate one such product formally by assigning a fresh $a_i,b_i$ to each pair and $a_1,a_2,a_3$ to positions evaluated by $u^*,v^*,w^*$. Only the specified product has nonzero value, with sign determined by the orientations of the pairs. Each isolating input contains $a_1$. Jacobi expresses its bracket as a sum of right-normed brackets ending in that occurrence of $a_1$. Thus we append $a_1$ to each order in Table~\ref{tab:push-seven}. Place $a_i$ before $b_i$ in each pair, and in the first row put $a_2$ before $a_3$ by renaming the handles. This leaves $6!/(2!\,2^2\,2!)=45$ and $6!/(2!\,2)=180$ orders.
\begin{center}\begin{minipage}{\linewidth}\centering
\captionof{table}{Degree-seven contractions on point-pushing classes}\label{tab:push-seven}
\begin{tabular}{@{}llrl@{}}
\toprule
Map & First six letters & Orders & Value \\ \midrule
$\Phi_7^{(1)}\oplus\Phi_7^{(2)}$ & $a_1,a_1,a_2,b_2,a_3,b_3$ & $45$ & $m(X+2,-X-4)$\\
$\Phi_7^{(3)}$ & $a_1,a_1,a_2,a_3,a_4,b_4$ & $180$ & $0$\\ \bottomrule
\end{tabular}
\end{minipage}\end{center}
For each of the $45$ orders let $m$ be the coefficient of $X$ in $u$. The expansion gives zero for every coefficient of $u-m(X+2)$ and $v+m(X+4)$, and gives the zero polynomial in all $180$ cases in the second row. The fourth handle serves only to extract formal coefficients. The identities therefore hold also at $g=3$.

%% file: paper/verification.tex
\subsection{Vanishing by graph relations}\label{app:verification}
To exclude all constituents of $Q_{d,k}$ above a given size, Lemma~\ref{lem:pair} asks for the vanishing of bracket words with sufficiently many free leaves. We can test this without decomposing the image of any bracket. We first impose relations depending only on adjacency and then use IHX to relate different graphs.

\subsubsection{From commuting letters to relations on a lattice}\label{sec:algorithm}
For a connected simple graph $\mathsf G$ on $k\ge d$ vertices consider the free partially commutative Lie algebra \cite{DKLie}
\[
 \LL_{\Z}(x_v:v\in V(\mathsf{G}))/
 \langle [x_v,x_w]:v\ne w,\ vw\notin E(\mathsf{G})\rangle_{\mathrm{Lie}} .
\]
By Duchamp and Krob \cite{DKgroup}, this is the graded Lie algebra over $\Z$ of the lower central series of the right-angled Artin group on the complement graph, since here nonadjacent vertices commute.

Consider the part in which every letter occurs once. In this multidegree the abelianization of the Lie subalgebra of degrees at least $d$ is the quotient by the cuts
\[
 [u,v],\qquad
 \operatorname{supp}(u)\sqcup\operatorname{supp}(v)=V(\mathsf G),
 \qquad \deg u,\deg v\ge d .
\]
Indeed, multidegrees add. For each coloring of Lemma~\ref{lem:pair}, nonadjacent tripods commute and the cuts evaluate into $B_{d,k}$. Evaluation therefore maps this quotient to $Q_{d,k}$, even for a graph with parallel edges and simple support $\mathsf G$.

\paragraph{The integral lattice.}
For fixed genus and $h=3k-2e$ free leaves let $\Lambda_h\subset Q_{d,k}$ be the subgroup generated by the values of words on simple graphs with $e$ edges, for all basis colorings and vertex orientations. Include also loopless graphs with the same $h$ and parallel edges if their simple support has zero formal quotient modulo two by cuts alone. This last test depends only on adjacency, even though collapsing the edges changes the number of free leaves.

For each simple support $\mathsf G$, write $V_{\mathsf G}$ for the formal space of words modulo two, initially with the cut relations. A generating set with only the verified relations suffices, since we need a surjection. With $c$ recording the edge multiplicities, basis coloring and vertex orientations, the integral evaluations induce
\[
 \operatorname{ev}_{\mathsf G,c}:V_{\mathsf G}\longrightarrow\Lambda_h/2\Lambda_h,
 \qquad
 \bigoplus_{(\mathsf G,c)} V_{\mathsf G}
 \overset{\sum\operatorname{ev}_{\mathsf G,c}}{\twoheadrightarrow}
 \Lambda_h/2\Lambda_h .
\]
The second map is onto by definition, and the permitted parallel edges contribute zero by cuts alone. This surjection persists as we factor out relations killed by every evaluation on the corresponding graph. Hence
\[
 \bigl(\forall\mathsf G,\ V_{\mathsf G}=0\bigr)
 \ \Longrightarrow\ \Lambda_h/2\Lambda_h=0
 \ \Longrightarrow\ \Lambda_h=0 .
\]
The last implication uses that $\Lambda_h$ is a finitely generated subgroup of a rational vector space, hence free abelian. Surviving coordinates need not have nonzero images in $Q_{d,k}$. The separate reduction to simple graphs in Lemma~\ref{lem:simple} is over $\Q$.

\paragraph{Generators and cuts.}
Let $V=V(\mathsf G)$ be the vertex set and fix any $r\in V$. We use the same symbol for a vertex and its tripod. As in Lemma~\ref{lem:simple}, alternation and Jacobi over $\Z$ express every bracket as a linear combination of right-normed combs
\[
 \ad_{v_{k-1}}\cdots\ad_{v_1}(r),
 \qquad \{v_1,\ldots,v_{k-1}\}=V\setminus\{r\}.
\]
Now reduce modulo two and read the comb from the inside out in the order $r,v_1,\ldots,v_{k-1}$. If $v_i$ has no earlier neighbor, its tripod commutes with the bracket formed so far, and the word vanishes. Thus we need only consider orders in which every vertex other than $r$ is adjacent to at least one earlier vertex.

Orienting each edge from the earlier to the later endpoint then gives an acyclic orientation with unique source $r$. Conversely, every linear extension of such an orientation satisfies the adjacency condition. Any two linear extensions are related by adjacent swaps of incomparable vertices. Such vertices are nonadjacent in the graph, so their adjoint actions commute. It therefore suffices to take one comb for each such orientation. We use only this integral spanning result and its reduction modulo two. For the corresponding right-normed basis over $\mathbb C$ before imposing the cuts, see Arunkumar, Kus and Venkatesh \cite[Thm.~2, \S4.9]{AKV}.

For $S\subseteq V\setminus\{r\}$ with $d\le |S|\le k-d$, let $u,v$ be combs on $S,V\setminus S$, respectively. Then $[u,v]$ vanishes in the quotient by the allowed cuts. By the same argument we may fix any one vertex of $S$ as the innermost letter of $u$ and take $r$ as that of $v$.
The identity
\[
 \ad_{[x,u]}=\ad_x\circ\ad_u-\ad_u\circ\ad_x
\]
shows that $\ad_x$ acts last in the first term and first in the second. Modulo two the signs agree. Thus we read $u$ from the inside out, inserting each new letter at either end and retaining both terms. For $u=[c,[b,a]]$ the orders in $\ad_u$ are
\[
 (a,b,c)+(b,a,c)+(c,a,b)+(c,b,a).
\]
On each side of a cut, choose one linear extension for each admissible orientation. For each resulting pair $u,v$, expanding $\ad_u(v)=[u,v]=0$ in the above generators gives a relation determined by adjacency alone. Terms that violate the adjacency condition vanish.

\paragraph{Relations between graphs.}
Apply IHX at the first edge $ij$ of a comb on a simple graph as in Definition~\ref{def:tripod} and Lemma~\ref{lem:simple}. The four leaf colors are mutually orthogonal and $h$ is unchanged. Omit the triple if any term has forbidden parallel edges. As the common order of the $k-2$ outer letters varies, the triples span a space $R$. Keep the three summands separate even for isomorphic graphs. Identifying the first summand with its coordinate subspace, we use
\[
 R\subset V_I\oplus V_H\oplus V_X,\qquad
 V_I\twoheadrightarrow V_I\big/\bigl(R\cap V_I\bigr),
 \qquad R\cap V_I=\{v\in V_I:(v,0,0)\in R\}.
\]
Indeed, IHX kills the sum of the three evaluations for compatible colorings. Every coloring of the first term extends to the others by retaining the four colors and the internal pair. Thus each evaluation on $V_I$ kills $R\cap V_I$. The projection of $R$ could also contain terms that cancel only against the other two components. The same argument applies to $V_H$ and $V_X$.

Enumerate admissible orders beginning with $i,j$ up to exchanges of nonadjacent outer letters. IHX preserves the graph induced by the outer vertices and the set of those adjacent to at least one of $i,j$. Thus the same exchanges are allowed and the adjacency test gives the same result in all three terms. Transport each term to its graph representative by a fixed isomorphism. Restore the chosen vertex $r$ of that representative to the innermost position by expanding the adjoint of the inner word as for a cut.

At each step take the image of the space of IHX triples in the direct sum of the current quotients. Divide each summand by its intersection with this image. Repeat until all summands are unchanged. The process terminates since every strict reduction decreases the sum of the dimensions.

\paragraph{One free leaf.}
Only for $(d,k,h)=(5,13,1)$ and $g\ge27$ do we use additional symmetries. In the proof of Theorem~\ref{th:fifth}(2) a putative nonzero equivariant map $f:Q_{5,13}\to H$ gives normalized integral coefficients $f([w])=c(w)x$, where $x$ is the free letter. The relations preserve $x$, so they hold for the coefficients. In particular cuts kill the parallel-edge coefficients modulo two.

A graph isomorphism $\sigma$ gives $c(\sigma w)=\pm c(w)$ by equivariance. Indeed, handle permutations and $(a_i,b_i)\mapsto(b_i,-a_i)$ match the colors up to sign, and reordering leaves changes only the exterior sign. Only for the scalar coefficients modulo two do we impose $w+\sigma w=0$ for every generating comb $w$ and every $\sigma\in\operatorname{Aut}(\mathsf G)$, restoring $r$ to the innermost position of $\sigma w$ by Jacobi. In IHX, terms on the same representative now share the functional $w\mapsto c(w)\bmod 2$, so add their coordinates before elimination. We make no such identification in $\Lambda_1$. If no coordinates remain, all normalized coefficients are even, a contradiction.

\subsubsection{Applications to the stopping degrees}\label{sec:eleven}
We enumerate connected simple graphs of maximum degree at most three, up to isomorphism. Add a new vertex joined to one, two or three vertices of degree less than three. This is exhaustive since deleting a leaf of a spanning tree preserves connectivity.

At each stage a graph $\mathsf{G}$ survives if its formal quotient $V_{\mathsf{G}}$ is nonzero. The coordinate count $\sum_{\mathsf{G}}\dim_{\mathbb F_2}V_{\mathsf{G}}$ for each row gives neither $\dim Q_{d,k}$ nor a multiplicity.

\paragraph{Degree eleven.}
For $d=4$ and $k=11$ the $33$ inputs and $13$ test positions give $23$ pairs in Lemma~\ref{lem:pair}. Thus $g\ge23$ suffices. Table~\ref{tab:eleven} gives the dimensions after the cuts.
\begin{center}\begin{minipage}{\linewidth}\centering
\captionof{table}{Graphs and formal coordinates after cuts in degree eleven}\label{tab:eleven}
\begin{tabular}{@{}rrrr@{}}
\toprule
Edges & Graphs & Surviving graphs & Remaining coordinates\\ \midrule
10&66&0&0\\
11&395&2&2\\
12&1092&31&47\\
13&1694&188&393\\
14&1492&459&2003\\
15&671&359&4524\\
16&114&78&3124\\ \midrule
Total&5524&1117&10093\\ \bottomrule
\end{tabular}
\end{minipage}\end{center}
For $14{,}027$ pairs of a surviving graph and an edge the initial IHX span is nonzero. Iterating the component quotients eliminates all $10{,}093$ coordinates.
Hence every $\Lambda_h$ is zero and Lemmas~\ref{lem:simple} and~\ref{lem:pair} give $Q_{4,11}=0$.

\paragraph{Degrees eight and ten.}\phantomsection\label{sec:eight-graph}
For $d=3$, $k=8$ and $g\ge24$, apply the same test separately for each $h=24-2e$ in Table~\ref{tab:eight-graph}. The test on simple supports requires no induction on $h$.
\begin{center}\begin{minipage}{\linewidth}\centering
\captionof{table}{Graphs and formal coordinates after cuts and IHX in degree eight}\label{tab:eight-graph}
\(
\begin{array}{c|rrrrrr}
 e&7&8&9&10&11&12\\ \hline
 \text{Graphs}&11&38&63&54&23&5\\
 \mathrm{cut}&0&1&7&22&56&58\\
 \mathrm{IHX}&0&0&0&0&0&52
\end{array}
\)
\end{minipage}\end{center}
Thus $\Lambda_h=2\Lambda_h$ for $h>0$, hence $\Lambda_h=0$. The last entry for $h=0$ is a count of formal coordinates only. Appendix~\ref{app:eight} settles the invariant part separately.

\phantomsection\label{sec:ten-graph}For $d=4$, $k=10$ and $g\ge30$, Table~\ref{tab:ten-graph} covers all connected simple graphs with $h=30-2e\ge8$.
\begin{center}\begin{minipage}{\linewidth}\centering
\captionof{table}{Graphs and formal coordinates in degree ten for $h\ge8$}\label{tab:ten-graph}
\(
\begin{array}{c|rrr}
 e&9&10&11\\ \hline
 \text{Graphs}&37&180&424\\
 \mathrm{cut}&4&35&342\\
 \mathrm{IHX}&0&0&0
\end{array}
\)
\end{minipage}\end{center}
Thus $\Lambda_h=0$ for $h\ge8$. Lemma~\ref{lem:pair} with $b=6$ excludes all types of size at least eight from $Q_{4,10}$.

\paragraph{Degree thirteen.}\phantomsection\label{sec:graphs}
For the cuts $5+8$ and $6+7$ apply Appendix~\ref{sec:algorithm} with $5\le |S|\le8$ and eleven common outer letters in IHX. Group the $69{,}322$ connected simple graphs on thirteen vertices of maximum degree at most three by $h=39-2e$.
For $g\ge27$ the reduction in Lemma~\ref{lem:simple} applies. Use the three separate IHX components for $h\ge3$ and the scalar relations of Appendix~\ref{sec:algorithm} only for $h=1$.
\begin{center}\begin{minipage}{\linewidth}\centering
\captionof{table}{Graphs, orientations and formal coordinates in degree thirteen}\label{tab:thirteen}
\begin{tabular}{@{}rrrrrrr@{}}
\toprule
$h$ & $e$ & Graphs & Orientations & After cuts & After symmetry & After IHX\\ \midrule
15&12&265&265&10&---&0\\
13&13&2055&7613&241&---&0\\
11&14&7494&96148&4178&---&0\\
9&15&16005&670605&39932&---&0\\
7&16&20818&2664710&217046&---&0\\
5&17&15773&5729496&620992&---&0\\
3&18&6073&5766139&796739&---&0\\
1&19&839&1891402&316208&224609&0\\ \bottomrule
\end{tabular}
\end{minipage}\end{center}
For $h=1$ let $V_I^{(0)}$ be the space for the graph representative $I$ after imposing symmetry. The intersection rule in Appendix~\ref{sec:algorithm} gives the simultaneous update
\[
 V_I^{(n+1)}
 =V_I^{(n)}\Big/\sum_e\bigl(R_e^{(n)}\cap V_I^{(n)}\bigr).
\]
The sum runs over admissible edges $e$ of $I$ with $\dim V_H^{(n)}+\dim V_X^{(n)}\le512$, counting the two terms separately even when $H$ and $X$ are isomorphic. For each such edge, $R_e^{(n)}$ is the image of its IHX triples in the stage-$n$ quotients after adding the coordinates on equal representatives. Thus each intersection is taken before summing. This gives
\[
 \begin{array}{c|rrrrr}
 n &0&1&8&15&16\\ \hline
 \sum_I\dim_{\mathbb F_2}V_I^{(n)} &224{,}609&201{,}396&87{,}638&215&0
 \end{array}
\]

In Table~\ref{tab:thirteen} a dash means that no symmetry relation was imposed. For $h\ge3$ the last column gives $\Lambda_h/2\Lambda_h=0$, hence $\Lambda_h=0$. For $h=1$ it forces the reduced coefficient of every simple input to vanish. The permitted parallel-edge inputs already have zero coefficient by the cuts.

%% file: paper/tables.tex
\clearpage
\section{Bracket cokernels and irreducible decompositions}\label{app:tables}
The joint cokernel $Q_{d,k}$ surjects onto the corresponding homology layer by Proposition~\ref{prop:canonical-comparison}. This is an isomorphism for one boundary component by Lemma~\ref{prop:graded}. Write $J=J_n^F$ or $J_{g,1}^\Sigma$ as appropriate.
\subsection{Cokernels for a single cut}\label{app:single}
Suppose that $n\ge a+b+2$ for free groups and $g\ge15$ for surfaces with one boundary component. Table~\ref{tab:cuts} gives $J(a+b)/[J(a),J(b)]$ over the rationals.
Write $\mathcal L_j=\mathcal L_j(H)$. We denote irreducible representations in the surface case by $[\lambda]_{\Sp}$.
\begin{center}\begin{minipage}{\linewidth}\centering
\captionof{table}{Cokernels of individual brackets through degree eight}\label{tab:cuts}
\begin{tabular}{@{}cll@{}}\toprule
$a+b$ & Free groups & One boundary component\\ \midrule
$2+2$ & $S^2(\Lambda^2H)$ & $0$\\
$2+3$ & $0$ & $0$\\
$2+4$ & $S^3(\Lambda^2H)$ & Theorem~\ref{th:six}\\
$3+3$ & $2S^2(\LL_3)$ & Theorem~\ref{th:six}\\
$2+5$ & $0$ & $0$\\
$3+4$ & $0$ & $[31^2]_{\Sp}+2[3]_{\Sp}$\\
$2+6$ & $S^4(\Lambda^2H)$ & \eqref{eq:cut26}\\
$3+5$ & $0$ & \eqref{eq:cut35}\\
$4+4$ & Table~\ref{tab:top}, row $d=4$ & \eqref{eq:q48}\\ \bottomrule
\end{tabular}
\end{minipage}\end{center}
The free group column follows from Theorem~\ref{th:fixed}. For surfaces, $J(4)=[J(2),J(2)]$ by Sakasai (Theorem~\ref{known:four}). Thus $Q_{2,4}=0$, and Lemma~\ref{lem:propagate} gives $Q_{2,5}=Q_{2,6}=Q_{2,7}=0$. In particular, $2+3$ spans $J(5)$, and $2+5$ and $3+4$ together span $J(7)$. Jacobi gives $[J(3),[J(2),J(2)]]\subseteq[J(2),J(5)]$, so the cut $2+5$ alone suffices.
For degree eight, Appendix~\ref{app:eight} and Table~\ref{tab:eight-types} give the following two decompositions. The bound $g\ge15$ suffices throughout Table~\ref{tab:cuts}. Indeed, in degree eight both inputs have degree at least two, $t(8)=10$ and each partition has at most ten rows. Lemma~\ref{lem:transfer} thus transfers the multiplicities of the target and each image from $g\ge24$. In degrees six and seven Theorems~\ref{th:six} and~\ref{th:seven} require only $g\ge11$ and $g\ge13$, respectively.
\begin{align}
 J(8)/[J(2),J(6)]&\cong [42]_{\Sp}+[321]_{\Sp}+[31^3]_{\Sp}+[2^3]_{\Sp}+[21^4]_{\Sp}\notag\\ &\quad{}+3[31]_{\Sp}+3[21^2]_{\Sp}+4[2]_{\Sp},\label{eq:cut26}\\
 J(8)/[J(3),J(5)]&\cong [6]_{\Sp}+[42]_{\Sp}+[31^3]_{\Sp}+2[2^3]_{\Sp}+[21^4]_{\Sp}\notag\\ &\quad{}+3[31]_{\Sp}+5[21^2]_{\Sp}+7[2]_{\Sp}+[1^2]_{\Sp}.\label{eq:cut35}
\end{align}

\paragraph{Depth three for closed surfaces.}
The entries in Table~\ref{tab:closed-cuts} are multiplicities of the indicated irreducible type. In degree six, $[2]_{\Sp}$ is absent from the source. In degree seven, the difference of the target and source multiplicities of $[3]_{\Sp}$ gives a lower bound, which Theorem~\ref{th:pointpush} shows to be sharp.
\begin{center}\begin{minipage}{\linewidth}\centering
\captionof{table}{Selected multiplicities at depth three on a closed surface}\label{tab:closed-cuts}
\begin{tabular}{@{}ccrrrrl@{}}\toprule
$a+b$&Type&Source&Target&Image&Cokernel&Range\\ \midrule
$3+3$&$[2]_{\Sp}$&0&1&0&1&$g\ge3$\\
$3+4$&$[3]_{\Sp}$&3&4&3&1&$g\ge21$\\ \bottomrule
\end{tabular}
\end{minipage}\end{center}

For the full decompositions see Theorem~\ref{th:allclosed} in degree six ($g\ge18$) and Theorem~\ref{th:pointpush} in degree seven ($g\ge13$). Appendix~\ref{app:depththree} compares both with the case of one boundary component for $g\ge24$. The differences between target and source multiplicities alone do not establish the occurrence of $[321]_{\Sp}$ in degree six and $[31^2]_{\Sp}$ in degree seven. For $g\ge10$ we have $Q_{3,k}(J_g^\Sigma)=0$ for all $k\ge8$ by Theorem~\ref{th:pointpush}.

\clearpage
\subsection{Sums of bracket images at fixed depth}\label{app:sums}
For free groups let $d\ge2$, $k\ge2d$ and $n\ge k+2$. At $k=2d$ only the diagonal bracket occurs (Table~\ref{tab:top} and Theorem~\ref{th:fixed}). For $k>2d$ both $d$ and $d+1$ are allowed cut positions, even though they give the same image when $k=2d+1$. Since $\gcd(k,d,d+1)=1$, Theorem~\ref{th:fixed} gives zero cokernel.

\paragraph{Surfaces with one boundary component.}
Let $J=J_{g,1}^\Sigma$. For $2\le d\le5$ we list the cuts from degree $2d$ through the first degree in which their images span the target. The bound $g\ge30$ suffices for all rows. The bracket map is
\[
 \beta_{d,k}\colon
 \bigoplus_{\substack{a+b=k\\d\le a<b}}J(a)\otimes J(b)
 \ \oplus\!
 \bigoplus_{\substack{2a=k\\a\ge d}}\Lambda^2J(a)
 \longrightarrow J(k),\qquad x\otimes y\longmapsto[x,y],\quad x\wedge y\longmapsto[x,y].
\]
Each cut $a+b$ contributes $[J(a),J(b)]$ to the sum $B_{d,k}=\im(\beta_{d,k})$. Table~\ref{tab:sums} lists the quotients $Q_{d,k}=J(k)/B_{d,k}$. We denote the trivial representation by $[0]_{\Sp}$.

\begin{center}\begin{minipage}{\linewidth}\centering
\captionof{table}{Joint cokernels for one boundary component through the stopping degree}\label{tab:sums}
\renewcommand{\arraystretch}{1.14}
\begin{tabular}{@{}ccll@{}}
\toprule
$d$ & $k$ & Cuts & $Q_{d,k}$ or known part\\ \midrule
2&4&$2+2$&$0$\\ \midrule
3&6&$3+3$&Theorem~\ref{th:six}\\
 &7&$3+4$&$[31^2]_{\Sp}+2[3]_{\Sp}$\\
 &8&$3+5,\ 4+4$&$0$\\ \midrule
4&8&$4+4$&\eqref{eq:q48}\\
 &9&$4+5$&\eqref{eq:q49}\\
 &10&$4+6,\ 5+5$&$3[0]_{\Sp}$\\
 &11&$4+7,\ 5+6$&$0$\\ \midrule
5&10&$5+5$&trivial part $23[0]_{\Sp}$\\
 &11&$5+6$&nonzero by propagation\\
 &12&$5+7,\ 6+6$&trivial part $[0]_{\Sp}$\\
 &13&$5+8,\ 6+7$&$0$\\ \bottomrule
\end{tabular}
\end{minipage}\end{center}
For $d=2,3,4$ the last column determines the full cokernel (Theorems~\ref{known:four}, \ref{th:six}, \ref{th:seven}, \ref{th:stop34} and~\ref{prop:intro-depth4-small-boxes}, Appendix~\ref{app:eight}). In degree eight neither $3+5$ nor $4+4$ suffices alone, but their images together span $J(8)$ (Appendix~\ref{app:single}).

At depth five the entries in degrees ten and twelve specify only the trivial part. In degree ten the cut $5+5$ alone gives multiplicity $54-31=23$ (Appendix~\ref{app:ten}). In degree twelve, $Q_{5,12}^{\Sp(H)}$ is one-dimensional (Appendix~\ref{sec:12}). Theorem~\ref{th:fifth} gives $Q_{5,12}\ne0$ and $Q_{5,13}=0$. By Lemma~\ref{lem:propagate}, $Q_{5,11}\ne0$ and $Q_{5,k}=0$ for every $k\ge13$.

By Theorem~\ref{th:surface}, no type of size $k+2$ occurs in the cokernel. Size $k$ is also absent when the allowed cut positions together with $k$ have greatest common divisor one. For $5+5$, the multiplicities in size ten are those in the Schur decomposition of $2S^2(\LL_5(H^+))$ on the Lagrangian $H^+\subset H$.

%% file: paper/layers.tex
\clearpage
\subsection{Irreducible decompositions of the graded quotients at depths three and four}\label{app:layers}
The lists below give the graded quotients of the filtered modules in Sections~\ref{sec:aut-characters} and~\ref{sec:augmentation}. Below degree $2d$ the Johnson characters suffice. From degree $2d$ on we subtract the character of the sum of the bracket images. Each $\oplus$ denotes a direct sum within one layer. For the action between layers see the block matrix following Definition~\ref{def:extension}.

\subsubsection{Automorphisms of free groups}
Put $J=J_n^F$. The layers $J(4),J(5)$ are common to both depths in Corollary~\ref{cor:intro-aut-layers34}.
For a partition $\lambda=(\lambda_1,\ldots,\lambda_\ell)$ set $[\lambda]_{\operatorname{GL}}=\mathbb S_\lambda(H)$. If $\ell+1\le n$, let $[\lambda;1]_{\operatorname{GL}}$ denote the irreducible rational representation of highest weight
\[
 (\lambda_1,\ldots,\lambda_\ell,
          \underbrace{0,\ldots,0}_{n-\ell-1},-1).
\]
This nonpolynomial summand is the common kernel of the contractions on $H^*\otimes\mathbb S_\lambda H$. We order the terms by box count, assigning $|\lambda|+1$ boxes to $[\lambda;1]_{\GL}$.
\[
\begin{aligned}
 J(3)&\cong [31;1]_{\GL}\oplus[21^{2};1]_{\GL}\oplus2[21]_{\GL}.\\[8pt]
 J(4)&\cong [41;1]_{\GL}\oplus[32;1]_{\GL}\oplus[31^{2};1]_{\GL}\oplus[2^{2}1;1]_{\GL}\oplus[21^{3};1]_{\GL}\oplus3[31]_{\GL}\\
 &\quad{}\oplus [2^{2}]_{\GL}\oplus2[21^{2}]_{\GL}\oplus[1^{4}]_{\GL}.\\[8pt]
 J(5)&\cong [51;1]_{\GL}\oplus[42;1]_{\GL}\oplus2[41^{2};1]_{\GL}\oplus[3^{2};1]_{\GL}\oplus3[321;1]_{\GL}\oplus[31^{3};1]_{\GL}\oplus2[2^{2}1^{2};1]_{\GL}\\
 &\quad{}\oplus [21^{4};1]_{\GL}\oplus4[41]_{\GL}\oplus4[32]_{\GL}\oplus4[31^{2}]_{\GL}\oplus4[2^{2}1]_{\GL}\oplus4[21^{3}]_{\GL}.\\[8pt]
 J(6)&\cong [61;1]_{\GL}\oplus2[52;1]_{\GL}\oplus2[51^{2};1]_{\GL}\oplus2[43;1]_{\GL}\oplus5[421;1]_{\GL}\oplus3[41^{3};1]_{\GL}\\
 &\quad{}\oplus 3[3^{2}1;1]_{\GL}\oplus3[32^{2};1]_{\GL}\oplus5[321^{2};1]_{\GL}\oplus2[31^{4};1]_{\GL}\oplus2[2^{3}1;1]_{\GL}\oplus2[2^{2}1^{3};1]_{\GL}\\
 &\quad{}\oplus [21^{5};1]_{\GL}\oplus5[51]_{\GL}\oplus7[42]_{\GL}\oplus8[41^{2}]_{\GL}\oplus4[3^{2}]_{\GL}\oplus14[321]_{\GL}\oplus8[31^{3}]_{\GL}\\
 &\quad{}\oplus 3[2^{3}]_{\GL}\oplus8[2^{2}1^{2}]_{\GL}\oplus4[21^{4}]_{\GL}\oplus[1^{6}]_{\GL}.\\[8pt]
 J(7)&\cong [71;1]_{\GL}\oplus2[62;1]_{\GL}\oplus3[61^{2};1]_{\GL}\oplus4[53;1]_{\GL}\oplus8[521;1]_{\GL}\oplus4[51^{3};1]_{\GL}\oplus[4^{2};1]_{\GL}\\
 &\quad{}\oplus 9[431;1]_{\GL}\oplus6[42^{2};1]_{\GL}\oplus12[421^{2};1]_{\GL}\oplus4[41^{4};1]_{\GL}\oplus6[3^{2}2;1]_{\GL}\oplus6[3^{2}1^{2};1]_{\GL}\\
 &\quad{}\oplus 9[32^{2}1;1]_{\GL}\oplus8[321^{3};1]_{\GL}\oplus3[31^{5};1]_{\GL}\oplus[2^{4};1]_{\GL}\oplus4[2^{3}1^{2};1]_{\GL}\oplus2[2^{2}1^{4};1]_{\GL}\oplus[21^{6};1]_{\GL}\\
 &\quad{}\oplus 6[61]_{\GL}\oplus12[52]_{\GL}\oplus12[51^{2}]_{\GL}\oplus12[43]_{\GL}\oplus30[421]_{\GL}\oplus18[41^{3}]_{\GL}\oplus18[3^{2}1]_{\GL}\\
 &\quad{}\oplus 18[32^{2}]_{\GL}\oplus30[321^{2}]_{\GL}\oplus12[31^{4}]_{\GL}\oplus12[2^{3}1]_{\GL}\oplus12[2^{2}1^{3}]_{\GL}\oplus6[21^{5}]_{\GL}.\\[8pt]
 Q_{3,6}&\cong 2[42]_{\GL}\oplus2[321]_{\GL}\oplus2[31^{3}]_{\GL}\oplus2[2^{3}]_{\GL}.\\[8pt]
 Q_{4,8}&\cong 3[62]_{\GL}\oplus[53]_{\GL}\oplus6[521]_{\GL}\oplus5[51^{3}]_{\GL}\oplus4[4^{2}]_{\GL}\oplus6[431]_{\GL}\oplus8[42^{2}]_{\GL}\\
 &\quad{}\oplus 7[421^{2}]_{\GL}\oplus5[41^{4}]_{\GL}\oplus2[3^{2}2]_{\GL}\oplus8[3^{2}1^{2}]_{\GL}\oplus6[32^{2}1]_{\GL}\oplus6[321^{3}]_{\GL}\\
 &\quad{}\oplus 2[31^{5}]_{\GL}\oplus3[2^{4}]_{\GL}\oplus[2^{3}1^{2}]_{\GL}\oplus3[2^{2}1^{4}]_{\GL}\oplus[1^{8}]_{\GL}.
\end{aligned}
\]
For $J(k)$ with $n\ge k+2$ we follow \cite[Table~3]{ESFree} with the two corrections in \S\ref{sec:aut-characters}. Equations~\eqref{eq:intro-aut-final-general} and~\eqref{eq:four} give $Q_{3,6}$ for $n\ge8$ and $Q_{4,8}$ for $n\ge10$. To recover the group abelianizations, Corollary~\ref{cor:intro-aut-layers34} assumes $n\ge20$ at depth three and $n\ge28$ at depth four.

\clearpage
\subsubsection{Depth three for surfaces}\label{app:depththree}
For $g\ge24$ we compare the five layers of the finite truncations in Corollaries~\ref{cor:closed-h1} and~\ref{cor:boundary-h1}(2). Write $J=J_{g,1}^\Sigma$. The first three rows follow from the capping sequence~\eqref{eq:closed-capping} and the characters in \S\ref{sec:seven}.
\par\medskip\noindent
\begin{minipage}[t]{.487\linewidth}
\vspace{0pt}\textbf{Closed surface}\par\smallskip
\noindent\(\begin{aligned}[t]
 &\mathmakebox[5.5em][r]{J_g^\Sigma(3)}\cong [31^{2}]_{\Sp}.
\end{aligned}\)\par
\end{minipage}\hfill
\begin{minipage}[t]{.487\linewidth}
\vspace{0pt}\textbf{One boundary component}\par\smallskip
\noindent\(\begin{aligned}[t]
 &\mathmakebox[5.5em][r]{J(3)}\cong [31^{2}]_{\Sp}\oplus[21]_{\Sp}.
\end{aligned}\)\par
\end{minipage}\par\vspace{\baselineskip}
\noindent
\begin{minipage}[t]{.487\linewidth}
\vspace{0pt}
\noindent\(\begin{aligned}[t]
 &\mathmakebox[5.5em][r]{J_g^\Sigma(4)}\cong [42]_{\Sp}\oplus[31^{3}]_{\Sp}\oplus[2^{3}]_{\Sp}\\
 &\hspace{5.5em}{}\oplus [31]_{\Sp}\oplus[2]_{\Sp}.
\end{aligned}\)\par
\end{minipage}\hfill
\begin{minipage}[t]{.487\linewidth}
\vspace{0pt}
\noindent\(\begin{aligned}[t]
 &\mathmakebox[5.5em][r]{J(4)}\cong [42]_{\Sp}\oplus[31^{3}]_{\Sp}\oplus[2^{3}]_{\Sp}\\
 &\hspace{5.5em}{}\oplus 2[31]_{\Sp}\oplus[21^{2}]_{\Sp}\oplus2[2]_{\Sp}.
\end{aligned}\)\par
\end{minipage}\par\vspace{\baselineskip}
\noindent
\begin{minipage}[t]{.487\linewidth}
\vspace{0pt}
\noindent\(\begin{aligned}[t]
 &\mathmakebox[5.5em][r]{J_g^\Sigma(5)}\cong [51^{2}]_{\Sp}\oplus[421]_{\Sp}\\
 &\hspace{5.5em}{}\oplus [3^{2}1]_{\Sp}\oplus[321^{2}]_{\Sp}\oplus[2^{2}1^{3}]_{\Sp}\\
 &\hspace{5.5em}{}\oplus [41]_{\Sp}\oplus[32]_{\Sp}\oplus[31^{2}]_{\Sp}\oplus[2^{2}1]_{\Sp}\\
 &\hspace{5.5em}{}\oplus [21^{3}]_{\Sp}\oplus[21]_{\Sp}\oplus[1^{3}]_{\Sp}.
\end{aligned}\)\par
\end{minipage}\hfill
\begin{minipage}[t]{.487\linewidth}
\vspace{0pt}
\noindent\(\begin{aligned}[t]
 &\mathmakebox[5.5em][r]{J(5)}\cong [51^{2}]_{\Sp}\oplus[421]_{\Sp}\\
 &\hspace{5.5em}{}\oplus [3^{2}1]_{\Sp}\oplus[321^{2}]_{\Sp}\oplus[2^{2}1^{3}]_{\Sp}\\
 &\hspace{5.5em}{}\oplus 2[41]_{\Sp}\oplus2[32]_{\Sp}\oplus2[31^{2}]_{\Sp}\\
 &\hspace{5.5em}{}\oplus 2[2^{2}1]_{\Sp}\oplus2[21^{3}]_{\Sp}\\
 &\hspace{5.5em}{}\oplus [3]_{\Sp}\oplus3[21]_{\Sp}\oplus2[1^{3}]_{\Sp}\oplus[1]_{\Sp}.
\end{aligned}\)\par
\end{minipage}\par\vspace{\baselineskip}
\noindent
\begin{minipage}[t]{.487\linewidth}
\vspace{0pt}
\noindent\(\begin{aligned}[t]
 &\mathmakebox[5.5em][r]{Q_{3,6}(J_g^\Sigma)}\cong [42]_{\Sp}\oplus[321]_{\Sp}\\
 &\hspace{5.5em}{}\oplus [31^{3}]_{\Sp}\oplus[2^{3}]_{\Sp}\\
 &\hspace{5.5em}{}\oplus [31]_{\Sp}\oplus[2^{2}]_{\Sp}\oplus[21^{2}]_{\Sp}\oplus[2]_{\Sp}.
\end{aligned}\)\par
\end{minipage}\hfill
\begin{minipage}[t]{.487\linewidth}
\vspace{0pt}
\noindent\(\begin{aligned}[t]
 &\mathmakebox[5.5em][r]{Q_{3,6}(J)}\cong [42]_{\Sp}\oplus[321]_{\Sp}\oplus[31^{3}]_{\Sp}\\
 &\hspace{5.5em}{}\oplus [2^{3}]_{\Sp}\oplus2[31]_{\Sp}\oplus2[2^{2}]_{\Sp}\\
 &\hspace{5.5em}{}\oplus 2[21^{2}]_{\Sp}\oplus2[2]_{\Sp}\oplus[1^{2}]_{\Sp}.
\end{aligned}\)\par
\end{minipage}\par\vspace{\baselineskip}
\noindent
\begin{minipage}[t]{.487\linewidth}
\vspace{0pt}
\noindent\(\begin{aligned}[t]
 &\mathmakebox[5.5em][r]{Q_{3,7}(J_g^\Sigma)}\cong [31^{2}]_{\Sp}\oplus[3]_{\Sp}.
\end{aligned}\)\par
\end{minipage}\hfill
\begin{minipage}[t]{.487\linewidth}
\vspace{0pt}
\noindent\(\begin{aligned}[t]
 &\mathmakebox[5.5em][r]{Q_{3,7}(J)}\cong [31^{2}]_{\Sp}\oplus2[3]_{\Sp}.
\end{aligned}\)\par
\end{minipage}\par\medskip

For the last two rows the bounds are lower. On the closed surface $g\ge18$ suffices in degree six and $g\ge13$ in degree seven (Theorems~\ref{th:allclosed} and~\ref{th:pointpush}). With one boundary component the corresponding bounds are $g\ge11$ and $g\ge13$ (Theorems~\ref{th:six} and~\ref{th:seven}).

\clearpage
\subsubsection{Depth four for surfaces with one boundary component}
The first two layers of $E_{4,10}$ are $J(4)$ and $J(5)$, listed in Appendix~\ref{app:depththree}. The remaining five layers are as follows.
\[
\begin{aligned}
 J(6)&\cong [62]_{\Sp}\oplus[521]_{\Sp}\oplus[51^{3}]_{\Sp}\oplus[4^{2}]_{\Sp}\oplus[431]_{\Sp}\oplus2[42^{2}]_{\Sp}\oplus[421^{2}]_{\Sp}\oplus[41^{4}]_{\Sp}\oplus2[3^{2}1^{2}]_{\Sp}\\
 &\quad{}\oplus [32^{2}1]_{\Sp}\oplus[321^{3}]_{\Sp}\oplus[2^{4}]_{\Sp}\oplus[2^{2}1^{4}]_{\Sp}\oplus3[51]_{\Sp}\oplus3[42]_{\Sp}\oplus4[41^{2}]_{\Sp}\oplus3[3^{2}]_{\Sp}\\
 &\quad{}\oplus 7[321]_{\Sp}\oplus3[31^{3}]_{\Sp}\oplus[2^{3}]_{\Sp}\oplus5[2^{2}1^{2}]_{\Sp}\oplus2[21^{4}]_{\Sp}\oplus[1^{6}]_{\Sp}\oplus4[4]_{\Sp}\oplus6[31]_{\Sp}\\
 &\quad{}\oplus 9[2^{2}]_{\Sp}\oplus6[21^{2}]_{\Sp}\oplus4[1^{4}]_{\Sp}\oplus3[2]_{\Sp}\oplus6[1^{2}]_{\Sp}\oplus2[0]_{\Sp}.\\[8pt]
 J(7)&\cong [71^{2}]_{\Sp}\oplus[63]_{\Sp}\oplus[621]_{\Sp}\oplus[61^{3}]_{\Sp}\oplus3[531]_{\Sp}\oplus[52^{2}]_{\Sp}\oplus3[521^{2}]_{\Sp}\oplus[4^{2}1]_{\Sp}\oplus2[432]_{\Sp}\\
 &\quad{}\oplus 3[431^{2}]_{\Sp}\oplus3[42^{2}1]_{\Sp}\oplus3[421^{3}]_{\Sp}\oplus[41^{5}]_{\Sp}\oplus2[3^{3}]_{\Sp}\oplus2[3^{2}21]_{\Sp}\oplus[3^{2}1^{3}]_{\Sp}\oplus[32^{3}]_{\Sp}\\
 &\quad{}\oplus 3[32^{2}1^{2}]_{\Sp}\oplus[321^{4}]_{\Sp}\oplus[31^{6}]_{\Sp}\oplus[2^{3}1^{3}]_{\Sp}\oplus3[61]_{\Sp}\oplus6[52]_{\Sp}\oplus6[51^{2}]_{\Sp}\oplus6[43]_{\Sp}\\
 &\quad{}\oplus 15[421]_{\Sp}\oplus9[41^{3}]_{\Sp}\oplus9[3^{2}1]_{\Sp}\oplus9[32^{2}]_{\Sp}\oplus15[321^{2}]_{\Sp}\oplus6[31^{4}]_{\Sp}\oplus6[2^{3}1]_{\Sp}\\
 &\quad{}\oplus 6[2^{2}1^{3}]_{\Sp}\oplus3[21^{5}]_{\Sp}\oplus3[5]_{\Sp}\oplus15[41]_{\Sp}\oplus18[32]_{\Sp}\oplus25[31^{2}]_{\Sp}\oplus18[2^{2}1]_{\Sp}\\
 &\quad{}\oplus 16[21^{3}]_{\Sp}\oplus3[1^{5}]_{\Sp}\oplus11[3]_{\Sp}\oplus21[21]_{\Sp}\oplus12[1^{3}]_{\Sp}\oplus6[1]_{\Sp}.
\end{aligned}
\]
The character formula in \S\ref{sec:seven} gives $J(6)$ for $g\ge18$ and $J(7)$ for $g\ge21$. The following decompositions hold for $g\ge24,27,30$, respectively. For $Q_{4,8}$ use Appendix~\ref{app:eight}, subtracting the $4+4$ column in Table~\ref{tab:eight-types} from the target in sizes two, four and six. The last two layers follow from Theorem~\ref{prop:intro-depth4-small-boxes}.
\begin{align}
 Q_{4,8}(J)&\cong [62]_{\Sp}\oplus[53]_{\Sp}\oplus3[521]_{\Sp}\oplus2[51^{3}]_{\Sp}\oplus[4^{2}]_{\Sp}\oplus3[431]_{\Sp}\oplus4[42^{2}]_{\Sp}\notag\\
 &\quad{}\oplus 5[421^{2}]_{\Sp}\oplus3[41^{4}]_{\Sp}\oplus2[3^{2}2]_{\Sp}\oplus3[3^{2}1^{2}]_{\Sp}\oplus4[32^{2}1]_{\Sp}\oplus4[321^{3}]_{\Sp}\oplus2[31^{5}]_{\Sp}\notag\\
 &\quad{}\oplus [2^{4}]_{\Sp}\oplus[2^{3}1^{2}]_{\Sp}\oplus[2^{2}1^{4}]_{\Sp}\oplus4[51]_{\Sp}\oplus11[42]_{\Sp}\oplus12[41^{2}]_{\Sp}\oplus4[3^{2}]_{\Sp}\notag\\
 &\quad{}\oplus 20[321]_{\Sp}\oplus16[31^{3}]_{\Sp}\oplus8[2^{3}]_{\Sp}\oplus9[2^{2}1^{2}]_{\Sp}\oplus8[21^{4}]_{\Sp}\oplus7[4]_{\Sp}\oplus22[31]_{\Sp}\notag\\
 &\quad{}\oplus 13[2^{2}]_{\Sp}\oplus23[21^{2}]_{\Sp}\oplus5[1^{4}]_{\Sp}\oplus13[2]_{\Sp}\oplus7[1^{2}]_{\Sp}.\label{eq:q48}\\[6pt]
 Q_{4,9}(J)&\cong [51^2]_{\Sp}\oplus[3^21]_{\Sp}\oplus[321^2]_{\Sp}\oplus[2^31]_{\Sp}\oplus[2^21^3]_{\Sp}\oplus[1^7]_{\Sp}\notag\\
  &\quad{}\oplus3[5]_{\Sp}\oplus2[41]_{\Sp}\oplus5[32]_{\Sp}\oplus[31^2]_{\Sp}\notag\\
  &\quad{}\oplus7[2^21]_{\Sp}\oplus4[21^3]_{\Sp}\oplus3[1^5]_{\Sp}\notag\\
  &\quad{}\oplus2[3]_{\Sp}\oplus10[21]_{\Sp}\oplus8[1^3]_{\Sp}\oplus6[1]_{\Sp}.\label{eq:q49}\\[6pt]
 Q_{4,10}(J)&\cong 3[0]_{\Sp}.\label{eq:q410}
\end{align}
When $g\ge33$, Corollary~\ref{cor:boundary-h1}(2) identifies $E_{4,10}$ with $\Ker((\dCM)_*:H_1(\M(4);\Q)\to\Q)$. The maps $c^\theta$ in \S\ref{sec:group-comparison} describe how conjugation links the seven layers. Theorem~\ref{th:casson-presentation} gives the Torelli action.

%% file: main.bbl
\small
\begin{thebibliography}{99}
\setlength{\itemsep}{.8pt}
\bibitem{Akin} V.~Akin, \href{https://doi.org/10.1016/j.jalgebra.2019.09.008}{An algebraic characterization of the point-pushing subgroup}, J. Algebra 541 (2020), 98--125.
\bibitem{Andreadakis} S.~Andreadakis, \href{https://doi.org/10.1112/plms/s3-15.1.239}{On the automorphisms of free groups and free nilpotent groups}, Proc. London Math. Soc. (3) 15 (1965), 239--268.
\bibitem{AKV} G.~Arunkumar, D.~Kus and R.~Venkatesh, \href{https://doi.org/10.1016/j.jalgebra.2017.11.050}{Root multiplicities for Borcherds algebras and graph coloring}, J. Algebra 499 (2018), 538--569 (\href{https://arxiv.org/abs/1612.01320v1}{arXiv:1612.01320v1}).
\bibitem{AsadaKaneko} M.~Asada and M.~Kaneko, \href{https://doi.org/10.2969/ASPM/01210137}{On the automorphism group of some pro-$\ell$ fundamental groups}, Adv. Stud. Pure Math. 12 (1987), 137--159.
\bibitem{AsadaNakamura} M.~Asada and H.~Nakamura, \href{https://doi.org/10.1007/BF02783208}{On graded quotient modules of mapping class groups of surfaces}, Israel J. Math. 90 (1995), 93--113.
\bibitem{BL} D.~E.-C.~Ben-Ezra and A.~Lubotzky, \href{https://doi.org/10.1515/jgth-2021-0039}{The congruence subgroup problem for finitely generated nilpotent groups}, J. Group Theory 25 (2022), 411--432.
\bibitem{CEP} T.~Church, M.~Ershov and A.~Putman,
\href{https://doi.org/10.4171/JEMS/1157}{On finite generation of the Johnson filtrations}, J. Eur. Math. Soc. 24 (2022), 2875--2914.
\bibitem{Conant} J.~Conant, \href{https://doi.org/10.2140/agt.2015.15.801}{The Johnson cokernel and the Enomoto--Satoh invariant}, Algebr. Geom. Topol. 15 (2015), 801--821.
\bibitem{Darne} J.~Darné, \href{https://doi.org/10.1016/j.jpaa.2019.04.010}{On the stable Andreadakis problem}, J. Pure Appl. Algebra 223 (2019), 5484--5525.
\bibitem{DHP} A.~Dimca, R.~Hain and S.~Papadima, \href{https://doi.org/10.4171/JEMS/447}{The abelianization of the Johnson kernel}, J. Eur. Math. Soc. 16 (2014), 805--822.
\bibitem{Dot} V.~Dotsenko,
\href{https://doi.org/10.1112/S0010437X25007055}{Stable homology of Lie algebras of derivations and homotopy invariants of wheeled operads}, Compos. Math. 161 (2025), 756--799 (\href{https://arxiv.org/abs/2311.18594v5}{arXiv:2311.18594v5}).
\bibitem{DKLie} G.~Duchamp and D.~Krob, \href{https://doi.org/10.1016/0001-8708(92)90045-M}{The free partially commutative Lie algebra: bases and ranks}, Adv. Math. 95 (1992), 92--126.
\bibitem{DKgroup} G.~Duchamp and D.~Krob, \href{https://doi.org/10.1007/BF03025778}{The lower central series of the free partially commutative group}, Semigroup Forum 45 (1992), 385--394.
\bibitem{ESFree} N.~Enomoto and T.~Satoh, \href{https://doi.org/10.2140/agt.2011.11.2861}{On the derivation algebra of the free Lie algebra and trace maps}, Algebr. Geom. Topol. 11 (2011), 2861--2901.
\bibitem{ES} N.~Enomoto and T.~Satoh, \href{https://doi.org/10.2140/agt.2014.14.627}{New series in the Johnson cokernels of the mapping class groups of surfaces}, Algebr. Geom. Topol. 14 (2014), 627--669.
\bibitem{EH} M.~Ershov and S.~He, \href{https://doi.org/10.1215/00127094-2018-0005}{On finiteness properties of the Johnson filtrations}, Duke Math. J. 167 (2018), 1713--1759.
\bibitem{FaesJ4} Q.~Faes, \href{https://doi.org/10.1090/tran/8718}{Triviality of the $J_4$-equivalence among homology 3-spheres}, Trans. Amer. Math. Soc. 375 (2022), 6597--6620 (\href{https://arxiv.org/abs/2105.14253v2}{arXiv:2105.14253v2}).
\bibitem{FaesHandlebody} Q.~Faes, \href{https://doi.org/10.2140/agt.2023.23.243}{The handlebody group and the images of the second Johnson homomorphism}, Algebr. Geom. Topol. 23 (2023), 243--293.
\bibitem{Faes} Q.~Faes, \href{https://doi.org/10.1093/imrn/rnaf121}{Torsion in the cokernels of the Johnson homomorphisms}, Int. Math. Res. Not. 2025 (2025), no.~10, rnaf121.
\bibitem{FM} Q.~Faes and G.~Massuyeau, \href{https://doi.org/10.5802/aif.3713}{On the non-triviality of the torsion subgroup of the abelianized Johnson kernel}, Ann. Inst. Fourier 76 (2026), 425--475.
\bibitem{FMS2} Q.~Faes, G.~Massuyeau and M.~Sato, \href{https://doi.org/10.1017/S0305004125101539}{On the degree-two part of the associated graded of the lower central series of the Torelli group}, Math. Proc. Cambridge Philos. Soc. 180 (2026), 303--341.
\bibitem{FMS3} Q.~Faes, G.~Massuyeau and M.~Sato, \href{https://arxiv.org/abs/2609.26409v1}{On the $\mathrm{Sp}$-structure of the torsion of the Lie algebra of homology cylinders}, arXiv:2609.26409v1.
\bibitem{FNW} M.~Felder, F.~Naef and T.~Willwacher, \href{https://doi.org/10.1007/s00029-023-00830-5}{Stable cohomology of graph complexes}, Selecta Math. (N.S.) 29 (2023), Paper No.~23.
\bibitem{Filip} S.~Filip, \href{https://arxiv.org/abs/1308.1529v1}{The Lie algebra of the fundamental group of a surface as a symplectic module}, arXiv:1308.1529v1.
\bibitem{Gaif} A.~Gaifullin, \href{https://arxiv.org/abs/2507.20710v2}{Finite generation of abelianizations of the genus 3 Johnson kernel and the commutator subgroup of the Torelli group for $\operatorname{Out}(F_3)$}, arXiv:2507.20710v2.
\bibitem{GG} S.~Garoufalidis and E.~Getzler,
\href{https://arxiv.org/abs/1712.03606v1}{Graph complexes and the symplectic character of the Torelli group}, arXiv:1712.03606v1.
\bibitem{GGdata} S.~Garoufalidis and E.~Getzler,
\href{https://people.mpim-bonn.mpg.de/stavros/publications/mcgroup.data/index.html}{Symplectic character tables}, weights 2--12.
\bibitem{HM} K.~Habiro and G.~Massuyeau, \href{https://doi.org/10.1016/j.jalgebra.2018.05.031}{Generalized Johnson homomorphisms for extended N-series}, J. Algebra 510 (2018), 205--258 (\href{https://massuyea.perso.math.cnrs.fr/papers/tg1.pdf}{authors' version}).
\bibitem{Hain97} R.~Hain, \href{https://doi.org/10.1090/S0894-0347-97-00235-X}{Infinitesimal presentations of the Torelli groups}, J. Amer. Math. Soc. 10 (1997), 597--651.
\bibitem{HainGoldman} R.~Hain, \href{https://doi.org/10.2140/gt.2020.24.1841}{Hodge theory of the Goldman bracket}, Geom. Topol. 24 (2020), 1841--1906 (\href{https://arxiv.org/abs/1710.06053v4}{arXiv:1710.06053v4}).
\bibitem{Hain} R.~Hain, \href{https://doi.org/10.4171/EMSS/36}{Johnson homomorphisms}, EMS Surv. Math. Sci. 7 (2020), 33--116 (\href{https://arxiv.org/abs/1909.03914v3}{arXiv:1909.03914v3}).
\bibitem{Heap} A.~Heap, \href{https://doi.org/10.1016/j.top.2006.06.001}{Bordism invariants of the mapping class group}, Topology 45 (2006), 851--886.
\bibitem{Johnson} D.~Johnson, \href{https://doi.org/10.1007/BF01363897}{An abelian quotient of the mapping class group $\mathcal I_g$}, Math. Ann. 249 (1980), 225--242.
\bibitem{Johnson85} D.~Johnson, \href{https://doi.org/10.1016/0040-9383(85)90050-3}{The structure of the Torelli group III: The abelianization of $\mathcal I_g$}, Topology 24 (1985), 127--144.
\bibitem{KawazumiMagnus} N.~Kawazumi, \href{https://arxiv.org/abs/math/0505497v3}{Cohomological aspects of Magnus expansions}, arXiv:math/0505497v3.
\bibitem{Kosuge} R.~Kosuge, \href{https://doi.org/10.2140/agt.2026.26.1465}{The rational abelianization of the Chillingworth subgroup of the mapping class group of a surface}, Algebr. Geom. Topol. 26 (2026), 1465--1505.
\bibitem{KRW} A.~Kupers and O.~Randal-Williams,
\href{https://doi.org/10.1017/fmp.2023.10}{On the Torelli Lie algebra}, Forum Math. Pi 11 (2023), e13.
\bibitem{Labute} J.~P.~Labute, \href{https://doi.org/10.1016/0021-8693(70)90130-4}{On the descending central series of groups with a single defining relation}, J. Algebra 14 (1970), 16--23.
\bibitem{LZ} G.~I.~Lehrer and R.~B.~Zhang, \href{https://doi.org/10.4171/JEMS/558}{The Brauer category and invariant theory}, J. Eur. Math. Soc. 17 (2015), 2311--2351.
\bibitem{Mass} G.~Massuyeau, \href{https://doi.org/10.24033/bsmf.2625}{Infinitesimal Morita homomorphisms and the tree-level of the LMO invariant}, Bull. Soc. Math. France 140 (2012), 101--161.
\bibitem{MassSak} G.~Massuyeau and T.~Sakasai, \href{https://doi.org/10.1142/S179352531950064X}{Morita's trace maps on the group of homology cobordisms}, J. Topol. Anal. 12 (2020), 775--818 (\href{https://arxiv.org/abs/1606.08244v4}{arXiv:1606.08244v4}).
\bibitem{Morita89} S.~Morita, \href{https://doi.org/10.1016/0040-9383(89)90011-6}{Casson's invariant for homology 3-spheres and characteristic classes of surface bundles I}, Topology 28 (1989), 305--323.
\bibitem{Morita91} S.~Morita, \href{https://doi.org/10.1016/0040-9383(91)90042-3}{On the structure of the Torelli group and the Casson invariant}, Topology 30 (1991), 603--621.
\bibitem{Morita93} S.~Morita, \href{https://doi.org/10.1215/S0012-7094-93-07017-2}{Abelian quotients of subgroups of the mapping class group of surfaces}, Duke Math. J. 70 (1993), 699--726.
\bibitem{Morita99} S.~Morita, \href{https://doi.org/10.2140/gtm.1999.2.349}{Structure of the mapping class groups of surfaces: a survey and a prospect}, Geom. Topol. Monogr. 2 (1999), 349--406.
\bibitem{MSS13} S.~Morita, T.~Sakasai and M.~Suzuki, \href{https://doi.org/10.1215/00127094-2140560}{Abelianizations of derivation Lie algebras of the free associative algebra and the free Lie algebra}, Duke Math. J. 162 (2013), 965--1002 (\href{https://arxiv.org/abs/1107.3686v2}{arXiv:1107.3686v2}).
\bibitem{MSS15} S.~Morita, T.~Sakasai and M.~Suzuki, \href{https://doi.org/10.1016/j.aim.2015.06.017}{Structure of symplectic invariant Lie subalgebras of symplectic derivation Lie algebras}, Adv. Math. 282 (2015), 291--334.
\bibitem{MSS} S.~Morita, T.~Sakasai and M.~Suzuki, \href{https://doi.org/10.4171/qt/138}{Torelli group, Johnson kernel, and invariants of homology spheres}, Quantum Topol. 11 (2020), 379--410 (\href{https://arxiv.org/abs/1711.07855v3}{arXiv:1711.07855v3}).
\bibitem{MSS26} S.~Morita, T.~Sakasai and M.~Suzuki, \href{https://arxiv.org/abs/2608.17673v1}{The first Galois obstruction in the Johnson cokernel}, arXiv:2608.17673v1.
\bibitem{NW} F.~Naef and T.~Willwacher, \href{https://arxiv.org/abs/2602.09915v2}{The Johnson homomorphism, embedding calculus and graph complexes}, arXiv:2602.09915v2.
\bibitem{Okada} S.~Okada,
\href{https://doi.org/10.37236/6214}{Pieri rules for classical groups and equinumeration between generalized oscillating tableaux and semistandard tableaux}, Electron. J. Combin. 23 (2016), P4.43.
\bibitem{PSChen} S.~Papadima and A.~I.~Suciu,
\href{https://doi.org/10.1155/S1073792804132017}{Chen Lie algebras}, Int. Math. Res. Not. 2004 (2004), no.~21, 1057--1086 (\href{https://arxiv.org/abs/math/0307087v1}{arXiv:math/0307087v1}).
\bibitem{PSJohnson} S.~Papadima and A.~I.~Suciu,
\href{https://doi.org/10.1112/jtopol/jts023}{Homological finiteness in the Johnson filtration of the automorphism group of a free group}, J. Topol. 5 (2012), 909--944 (\href{https://arxiv.org/abs/1011.5292v2}{arXiv:1011.5292v2}).
\bibitem{Pettet} A.~Pettet, \href{https://doi.org/10.2140/agt.2005.5.725}{The Johnson homomorphism and the second cohomology of $\mathrm{IA}_n$}, Algebr. Geom. Topol. 5 (2005), 725--740.
\bibitem{PR} W.~Pitsch and R.~Riba, \href{https://arxiv.org/abs/2311.09924v5}{Finite type invariants in low degrees and the Johnson filtration}, arXiv:2311.09924v5.
\bibitem{Putman} A.~Putman, \href{https://doi.org/10.1515/crelle-2015-0017}{The Johnson homomorphism and its kernel}, J. Reine Angew. Math. 735 (2018), 109--141 (\href{https://arxiv.org/abs/0904.0467v4}{arXiv:0904.0467v4}).
\bibitem{Sakasai} T.~Sakasai, \href{https://doi.org/10.1017/S0305004107000564}{The second Johnson homomorphism and the second rational cohomology of the Johnson kernel}, Math. Proc. Cambridge Philos. Soc. 143 (2007), 627--648 (\href{https://arxiv.org/abs/math/0601314v2}{arXiv:math/0601314v2}).
\bibitem{SatLow} T.~Satoh, \href{https://doi.org/10.1112/S0024610706022976}{New obstructions for the surjectivity of the Johnson homomorphism of the automorphism group of a free group}, J. London Math. Soc. (2) 74 (2006), 341--360 (\href{https://www.ms.u-tokyo.ac.jp/preprint/pdf/2005-11.pdf}{UTMS 2005--11}).
\bibitem{Sat} T.~Satoh, \href{https://doi.org/10.1016/j.jpaa.2011.08.006}{On the lower central series of the IA-automorphism group of a free group}, J. Pure Appl. Algebra 216 (2012), 709--717.
\bibitem{Weibel} C.~A.~Weibel, \href{https://doi.org/10.1017/CBO9781139644136.008}{Lie algebra homology and cohomology}, in \emph{An introduction to homological algebra}, Cambridge Stud. Adv. Math. 38, Cambridge Univ. Press, Cambridge, 1994, 216--253.
\bibitem{Weyman} J.~Weyman, \href{https://doi.org/10.1017/CBO9780511546556}{Cohomology of vector bundles and syzygies}, Cambridge Tracts in Math. 149, Cambridge Univ. Press, Cambridge, 2003.
\end{thebibliography}
